\documentclass[11pt,reqno,a4paper]{amsart}

\usepackage[utf8]{inputenc}
\usepackage[T1]{fontenc}
\usepackage{lmodern}
\usepackage{microtype}
\usepackage[margin=2.4cm]{geometry}
\usepackage{enumitem}

\usepackage{amsmath,amssymb,mathtools}
\allowdisplaybreaks[2]
\usepackage{amsthm}
\usepackage{mathdots}
\usepackage{easybmat}

\usepackage{tikz}
\usetikzlibrary{decorations.pathreplacing}
\usepackage{tikz-cd}
\usepackage{dynkin-diagrams}
\usepackage{rotating}
\usepackage{wasysym}
\usepackage{subcaption}
\usepackage{multirow}
\usepackage{float}

\usepackage[usenames,dvipsnames,svgnames,table]{xcolor}
\usepackage[textsize=tiny,
            backgroundcolor=todocolor,
            bordercolor=todocolor,
            linecolor=todocolor,
            textwidth=3.9cm]{todonotes}

\usepackage{xspace}
\usepackage{comment}
\usepackage{tabularx}
\usepackage{xltabular}
\usepackage{cite}
\usepackage{bibentry}

\usepackage{xr-hyper}
\usepackage[
pdftex,
bookmarks=true,
colorlinks=true,
debug=true,
pdfnewwindow=true]{hyperref}
\hypersetup{bookmarksdepth = 3}

\newcommand\AddLabel[1]{%
  \refstepcounter{equation}
  (\theequation)
  \label{#1}
}

\makeatletter
\let\@wraptoccontribs\wraptoccontribs
\makeatother

\theoremstyle{plain}
\newtheorem{Thm}[equation]{Theorem}
\newtheorem{Cor}[equation]{Corollary}
\newtheorem{Lem}[equation]{Lemma}
\newtheorem{Prop}[equation]{Proposition}

\newtheorem*{Thm-non}{Theorem}

\theoremstyle{definition}
\newtheorem{Def}[equation]{Definition}

\theoremstyle{remark}

\newtheorem{Rem}[equation]{Remark}

\numberwithin{equation}{section}

\makeatletter
\g@addto@macro\bfseries{\boldmath}
\makeatother

\makeatletter
\newcases{rrcases}{\quad}{%
  \hfil$\m@th\displaystyle{##}$}{$\m@th\displaystyle{##}$\hfil}{\lbrace}{.}
\makeatother

\newcommand{\ol}{\overline}
\newcommand{\bbar}[1]{\bar{\mathbf{#1}}}

\newcommand{\iso}{\,\vphantom{j^{X^2}}\smash{\overset{\sim}{\vphantom{\rule{0pt}{0.20em}}\smash{\longrightarrow}}}\,}

\renewcommand{\arraystretch}{1.5}

\newcommand{\wh}{\widehat}
\newcommand{\wt}{\widetilde}
\newcommand{\sfrac}[2]{{\textstyle\frac{#1}{#2}}}

\newcommand{\BZ}{\mathbb{Z}}
\newcommand{\BC}{\mathbb{C}}

\newcommand{\BK}{\mathbb{K}}

\newcommand{\fg}{\mathfrak{g}}
\newcommand{\fh}{\mathfrak{h}}

\newcommand{\gl}{\mathfrak{gl}}
\newcommand{\ssl}{\mathfrak{sl}}
\newcommand{\psl}{\mathfrak{psl}}

\newcommand{\fR}{\mathfrak{R}}

\newcommand{\CA}{\mathcal{A}}
\newcommand{\CB}{\mathcal{B}}

\newcommand{\CD}{\mathcal{D}}

\newcommand{\CH}{\mathcal{H}}

\newcommand{\CJ}{\mathcal{J}}

\newcommand{\CT}{\mathcal{T}}
\newcommand{\CU}{\mathcal{U}}

\newcommand{\sfh}{{\mathsf{h}}}

\newcommand{\sse}{\mathsf{e}}
\newcommand{\ssf}{\mathsf{f}} 
\newcommand{\ssh}{\mathsf{h}}
\newcommand{\ssH}{\mathsf{H}}

\newcommand{\bfe}{\mathbf{e}}
\newcommand{\bff}{\mathbf{f}}
\newcommand{\bfh}{\mathbf{h}}

\newcommand{\bfE}{\mathbf{E}}
\newcommand{\bfF}{\mathbf{F}}
\newcommand{\bfH}{\mathbf{H}}
\newcommand{\bfK}{\mathbf{K}}

\newcommand{\Dr}{\mathrm{Dr}}
\newcommand{\DrJ}{\mathrm{DJ}}

\newcommand{\RLL}{\textrm{RLL}}
\newcommand{\ext}{\mathrm{e}}

\newcommand{\uqgl}{U_{q}^{\DrJ}(\gl(V))}
\newcommand{\uqsl}{U_{q}^{\DrJ}(\ssl(V))}

\newcommand{\uqasl}{U_{q}^{\DrJ}(\wh{\ssl}(V))}

\newcommand{\End}{\mathrm{End}}

\newcommand{\opp}{\mathrm{op}}
\newcommand{\copp}{\mathrm{cop}}

\newcommand{\ID}{\mathrm{I}}
\newcommand{\rmu}{\mathrm{u}}
\newcommand{\rms}{\mathrm{s}}
\newcommand{\inv}{\mathrm{inv}}

\DeclareMathOperator{\Id}{Id}

\DeclareMathOperator{\Hom}{Hom}

\DeclareMathOperator{\Span}{Span}
\DeclareMathOperator{\st}{st}

\renewcommand{\Im}{\mathrm{Im}}

\newmuskip\pFqmuskip
\newcommand*\pFq[6][8]{%
    \begingroup
    \pFqmuskip=#1mu\relax
    \mathcode`\,=\string"8000
    \begingroup\lccode`\~=`\,
    \lowercase{\endgroup\let~}\pFqcomma
    {}_{#2}F_{#3}{\left(\genfrac..{0pt}{}{#4}{#5};#6\right)}%
    \endgroup}
\newcommand{\pFqcomma}{\mskip\pFqmuskip}

\def\be{\begin{eqnarray}}
\def\ee{\end{eqnarray}}

\begin{document}

\title[Triality of quantum affine superalgebras in type $A$]
{\large{\textbf{Triality of quantum affine superalgebras in type $A$}}}

\author{Kyungtak Hong}
\address{K.H.: Purdue University, Department of Mathematics, West Lafayette, IN 47907, USA}
\email{hong420@purdue.edu}

\author{Vinit Sinha}
\address{V.S.: Purdue University, Department of Mathematics, West Lafayette, IN 47907, USA}
\email{sinha175@purdue.edu}

\author{Alexander Tsymbaliuk}
\address{A.T.: Purdue University, Department of Mathematics, West Lafayette, IN 47907, USA}
\email{sashikts@gmail.com}

\begin{abstract}
We establish isomorphisms between the Drinfeld--Jimbo, Drinfeld, and $\RLL$ realizations of quantum affine superalgebras of type $A$ for arbitrary parity sequences.
\end{abstract}

\maketitle
\tableofcontents


\section{Introduction}
\label{sec:intro}


\subsection{Summary}
\label{ssec:summary}
\

The original definition of quantum groups (both of finite type $U^{\DrJ}_q(\fg)$ and affine type $U^{\DrJ}_q(\widehat{\fg})$)
for any simple Lie algebra $\fg$ is due to Drinfeld and Jimbo (hence the superscript $\DrJ$), where these algebras are realized as
Hopf algebras with a finite set of generators. However, the representation theory of $U^{\DrJ}_q(\widehat{\fg})$ is best developed
using their alternative (new) Drinfeld realization
\begin{equation}\label{eq:DJ-to-Dr intro}
  U^{\DrJ}_q(\widehat{\fg}) \simeq U^{\Dr}_q(\widehat{\fg}).
\end{equation}
We note that Drinfeld proposed an explicit construction of the isomorphism $\Psi\colon U^{\DrJ}_q(\widehat{\fg}) \to U^{\Dr}_q(\widehat{\fg})$
in~\cite{d1} (the verification that it gives rise to an algebra epimorphism was outlined in~\cite{jin}). On the other hand, Beck constructed
an epimorphism $\Phi_B\colon U^{\Dr}_q(\widehat{\fg}) \to U^{\DrJ}_q(\widehat{\fg})$ in~\cite{b} through the action of the extended braid
group. The injectivity of this map was overlooked in~\cite{b} and was established more recently by Damiani in~\cite{da}.
However, we note that in each classical type, a direct verification (similar to that from~\cite{jin}) shows that maps $\Psi$ and $\Phi_B$ 
are indeed inverse to each other, up to a simple ``rescaling'' automorphism of each algebra.
We also note that despite the algebra isomorphism~\eqref{eq:DJ-to-Dr intro}, the Hopf algebra structure is not known for the generators
of $U^{\Dr}_q(\widehat{\fg})$.

For simple Lie algebras $\fg$ of classical type, the quantum groups $U^{\RLL}_q(\fg)$ first implicitly appeared in the work
of Faddeev's school on the \emph{quantum inverse scattering method}, see e.g.~\cite{frt}. In this \emph{$\RLL$-realization},
the algebra generators are encoded by two square matrices $L^\pm$ subject to the famous \emph{$\RLL$-relations}
$RL^\pm_1L^\pm_2=L^\pm_2L^\pm_1R$, $RL^+_1L^-_2=L^-_2L^+_1R$ (along with central reduction), where $R$ is a solution of the
\emph{quantum Yang--Baxter equation} $R_{12}R_{13}R_{23} = R_{23}R_{13}R_{12}$. The Hopf algebra structure on $U^{\RLL}_q(\fg)$
is naturally given via $\Delta(L^\pm)=L^\pm\otimes L^\pm$, $S(L^\pm)=(L^\pm)^{-1}$, $\epsilon(L^\pm)=\ID$.
This was further generalized to the affine setup in~\cite{rs}, giving rise to the algebra $U^{\RLL}_q(\widehat{\fg})$ whose
generators are encoded by two formal power series matrices $L^\pm(u)$ subject to similar \emph{$\RLL$-relations}
\begin{align*}
  R_{12}(u/v)L^{\pm}_{1}(u)L^{\pm}_{2}(v) &= L^{\pm}_{2}(v)L^{\pm}_{1}(u) R_{12}(u/v) \,, \\
  R_{12}(q^{c}u/v)L^{+}_{1}(u)L^{-}_{2}(v) &= L^{-}_{2}(v)L^{+}_{1}(u) R_{12}(q^{-c}u/v) \,,
\end{align*}
where $q^{\pm c}$ are central and $R(z)$ is a solution of the parameter-dependent \emph{quantum Yang--Baxter equation}
\begin{equation*}
  R_{12}(u/v) R_{13}(u/w) R_{23}(v/w) = R_{23}(v/w) R_{13}(u/w) R_{12}(u/v) \,.
\end{equation*}

To relate the algebras $U^{\RLL}_q(\widehat{\fg})$ and $U^{\Dr}_q(\widehat{\fg})$, one considers $R(z)$ arising through
the evaluation of the universal $R$-matrix $\mathfrak{R}$ (corresponding to the canonical tensor with respect to the Drinfeld
double realization of $U^{\DrJ}_q(\widehat{\fg})$) on the tensor product of two evaluation modules $V(u)\otimes V(v)$, where $z=u/v$.
In type $A$, the corresponding isomorphism
\begin{equation}\label{eq:Ding-Frenkel}
  \Xi\colon U^{\Dr}_q(\widehat{\gl}_n) \iso U^{\RLL}_q(\widehat{\gl}_n)
\end{equation}
was constructed in the seminal work~\cite{df} through the Gauss decomposition of the generating matrices $L^\pm(u)$.
The generalization to classical types is due to~\cite{hm}, with a more detailed treatment appearing more recently in~\cite{jlm1,jlm2}.
In the above setup, we shall denote $U^{\RLL}_q(\widehat{\fg})$ rather by $U(R(z))$.

Combining~\eqref{eq:DJ-to-Dr intro} for $\fg=\ssl_n$ with~\eqref{eq:Ding-Frenkel}, one obtains an algebra embedding
\begin{equation*}
  \Upsilon=\Xi\circ \Psi \colon U^{\DrJ}_q(\widehat{\ssl}_n) \hookrightarrow U^{\RLL}_q(\widehat{\gl}_n)^{\copp}.
\end{equation*}
Notably, this map is compatible both with the Hopf algebra structures and the skew-pairings available both on the domain and codomain.
This allows to think of structures on $U^{\Dr}_q(\widehat{\ssl}_n)$ that are ``pushed'' from those on $U^{\DrJ}_q(\widehat{\ssl}_n)$
through~\eqref{eq:DJ-to-Dr intro} also as being ``pulled'' from the respective structures on $U^{\RLL}_q(\widehat{\gl}_n)$
through~\eqref{eq:Ding-Frenkel}. This is nowhere more apparent than in the construction of shifted coproduct maps 
from~\cite{ft} which was naturally interpreted through the RLL realization~in~\cite{fpt,lt}.

\medskip

The theory of quantum supergroups associated with Lie superalgebras is still far from a full development, though their
Drinfeld--Jimbo realizations (both for finite and affine types) appeared more than two decades ago in~\cite{y}.
A new feature of the super setup is the presence of additional higher-order Serre relations, which crucially depend
on the choice of a Dynkin diagram of the underlying Lie superalgebra. However, the major deficiency lies in the absence of
a uniform (new) Drinfeld realization of such algebras akin to $U^{\Dr}_q(\widehat{\fg})$, except for super types $A$ and
$D(2,1;\alpha)$. More precisely,~\cite[\S8]{y} contained only the candidate for $U^{\Dr}_q(\widehat{\fg})$ in super type $A$
together with a super analogue of Beck's epimorphism $\Phi_{B}$. This map was shown to be an isomorphism much more recently in~\cite{lyz},
under the assumption that there are no adjacent odd simple roots.
A combinatorial shuffle realization of such $U^{\Dr}_q(\widehat{\fg})$ giving rise to PBWD bases was established in~\cite{ts1,ts2} (cf.\ also~\cite{nt}).

On the other hand, the corresponding parameter-dependent solution of the quantum Yang--Baxter equation appeared in physics literature
much earlier~\cite{ps}, and is known as a Perk--Schultz $R$-matrix. Several attempts were made in~\cite{cwwz,fhs,yz} to establish a
super analogue of the Ding--Frenkel isomorphism~\eqref{eq:Ding-Frenkel}. However, they were mostly restricted to the detailed treatment
of $m=n=1$ case, presenting little to no details for the general case of $m,n$ (and some contained sign inconsistencies). Furthermore,
all of them failed to establish injectivity of the corresponding map, since the representation-theoretic argument of~\cite{df} does not
directly apply in the super setup (also~\cite{df} implicitly utilized the isomorphism~\eqref{eq:DJ-to-Dr intro} whose super analogue was not known).

\medskip

The present note pursues the above triality between Drinfeld--Jimbo, Drinfeld, and RLL realizations of quantum affine superalgebras in type $A$.
To this end, we construct epimorphisms (see Section~\ref{sec:realizations} for notations)
\begin{equation}\label{eq:Xi-Psi-intro}
  \Xi \colon U_{q}^{\ol{\Dr}}(\wh{\gl}(V)) \twoheadrightarrow U(\ol{R}(z))
  \qquad \mathrm{and} \qquad
  \Psi \colon U_{q}^{\DrJ,\ext}(\wh{\ssl}(V)) \twoheadrightarrow U_{q}^{\Dr,\ext}(\wh{\ssl}(V))
\end{equation}
that are direct super analogues of the constructions from~\cite{df} and~\cite{d1}, respectively.      
We use the compatibility of pairings for the composition map
  $$\Upsilon = \Xi \circ \Psi \colon U_{q}^{\DrJ,\ext}(\wh{\ssl}(V)) \to U(\ol{R}(z))^{\copp}$$
together with non-degeneracy of the pairing on the source for $m\ne n$ to establish injectivity of $\Upsilon$ and hence of $\Psi$, thus 
establishing a super analogue of~\eqref{eq:DJ-to-Dr intro} for $m\ne n$. Invoking the central series, known as \emph{quantum Berezinians}, 
we can then easily derive that $\Xi$ is an isomorphism for $m\ne n$, a super analogue of~\eqref{eq:Ding-Frenkel}. 
The $m=n$ version of the latter result is then easily deduced through standard ``rank reduction'' maps. Finally, to prove that 
the epimorphism $\Psi$ is also an isomorphism for $m=n$, we verify that it is inverse to the aforementioned Yamane's epimorphism. 
While the latter argument applies to $m\ne n$ case as well, we chose to present a slightly different argument that relies on two fundamental observations:
\begin{enumerate}[leftmargin=0.7cm]

\item[$\bullet$] the composed superalgebra map $\Upsilon$ is compatible with generalized double structures on both sides;

\item[$\bullet$] the injectivity of $\Upsilon$ for $m\ne n$ thus intrinsically relies on the fact that Yamane's Serre relations 
generate the radicals of the natural skew-pairing.

\end{enumerate}
The above triality among Drinfeld--Jimbo, Drinfeld, and RLL realizations also allows to detect Yamane's loop generators 
through elementary Gauss decomposition of the generating $L$-matrices.

\medskip

While we were preparing the present note, a somewhat related work~\cite{xlz} appeared that also established the super-analogue
of~\cite{df} by utilizing another classical approach of integral forms.


\subsection{Outline}
\label{ssec:outline}
\

The structure of the present paper is the following:

\smallskip
\noindent
$\bullet$
In Section~\ref{sec:prelim}, we recall the standard conventions on affine Lie superalgebras of type $A$.

\smallskip
\noindent
$\bullet$
In Section~\ref{sec:realizations}, we recall the definition of Drinfeld--Jimbo and Drinfeld quantum affine 
superalgebras of $\ssl(V)$ as well as RLL and Drinfeld realizations of quantum affine superalgebras of $\gl(V)$.

\smallskip
\noindent
$\bullet$
In Section~\ref{sec:Dr-to-RLL}, we construct superalgebra epimorphism 
$\Xi \colon U_{q}^{\ol{\Dr}}(\wh{\gl}(V)) \twoheadrightarrow U(\ol{R}(z))$ from~\eqref{eq:Xi-Psi-intro}. 
The proofs solely utilize the key quadratic relations on half-currents that we postpone to Appendix~\ref{sec:RLL-computations}.

\smallskip
\noindent
$\bullet$
In Section~\ref{sec:DJ-to-Dr}, we construct superalgebra epimorphism
$\Psi \colon U_{q}^{\DrJ,\ext}(\wh{\ssl}(V)) \twoheadrightarrow U_{q}^{\Dr,\ext}(\wh{\ssl}(V))$ from~\eqref{eq:Xi-Psi-intro}. 
The proof iteratively uses the standard technique of generalized super-Jacobi identities.

\smallskip
\noindent
$\bullet$
In Section~\ref{sec:double-structures}, we realize both superalgebras $U_{q}^{\DrJ,\ext}(\wh{\ssl}(V))$, 
$\CU^{\geq}(\ol{R}(z))$ as generalized doubles and verify that the composition $\Upsilon = \Xi \circ \Psi$ 
is compatible with skew-pairings. 
Invoking the non-degeneracy~\cite{y} of the skew-pairing on $U_{q}^{\DrJ,\ext}(\wh{\ssl}(V))$ for $m\ne n$, 
we derive the injectivity of~$\Upsilon$.

\smallskip
\noindent
$\bullet$
In Section~\ref{sec:isomorphisms}, we derive that both $\Xi$ and $\Psi$ are superalgebra isomorphisms for $m\ne n$, 
see Theorem~\ref{thm:main-iso-m-neq-n}. The proof for the former relies on important tensor-product decompositions, 
splitting both Drinfeld and RLL realizations of quantum affine $\wh{\gl}(V)$ into the $\wh{\ssl}(V)$ part and 
the Heisenberg-type subalgebras generated by coefficients of quantum Berezinians (when $m\ne n$).

\smallskip
\noindent
$\bullet$
In Section~\ref{sec:iso-m-eq-n}, we derive that both $\Xi$ and $\Psi$ are also superalgebra isomorphisms for $m=n$ case (with $m=n>2$ for the latter), 
see Theorems~\ref{thm:Dr-RLL-iso-all} and~\ref{thm:DJ-Dr-iso-all}. While the former is easily derived from the $m\ne n$ case through rank reduction, 
the latter is established by showing that $\Psi$ is inverse to Yamane's epimorphism, up to ``rescaling'' automorphisms.

\smallskip
\noindent
$\bullet$
In Appendix~\ref{sec:prefactor}, we refine~\cite[Theorem~A.18]{ht1} by computing the scalar prefactor relating the evaluated 
universal $R$-matrix $R(z)$ of $U_{q}^{\DrJ,\ext}(\wh{\ssl}(V))$ (for $m\ne n$) to the unitary $\ol{R}(z)$ of~\eqref{eq:R-affine-A}.

\smallskip
\noindent
$\bullet$
In Appendix~\ref{sec:RLL-computations}, we record key half-current relations, in a close analogy with~\cite{df}, from which we derive all quadratic relations~\eqref{eq:Gauss-kk-same}--\eqref{eq:Gauss-e-f} in $U(\ol{R}(z))$.


\subsection{Acknowledgement}\label{ssec:acknowl}
\

A.T.\ is grateful to H.~Yamane for the discussion of~\cite[Theorem 8.5.1]{y} and its upgrade to the $m=n$ case;
to L.~Bezerra, V.~Futorny, I.~Kashuba for the correspondence on closely related topics;
to A.~Negu\c{t} for impactful discussions on quantum affine algebras that inspired this work.
A.T.\ acknowledges NSF Grant DMS-2302661 and is extremely grateful to the Simons Fellowship MPS-SFM-00020373
for the unique opportunity to focus on research during a year-long sabbatical.
A.T.\ is indebted to the MPIM Bonn for the hospitality and support in 2026, where part of this project was carried out.


\smallskip

\section{Preliminaries}\label{sec:prelim}


\subsection{Finite Lie superalgebras of type \texorpdfstring{$A$}{A}}\label{ssec:finite_A}
\

For conventions regarding superalgebras and Lie superalgebras, we refer the reader to \cite[Subsection 2.1]{ht2}.
Throughout the paper, a superspace $W = W_{\bbar{0}} \oplus W_{\bbar{1}}$ is called \emph{purely even} if it is concentrated in degree $\bbar{0} \in \BZ_{2}$, i.e.\ $W_{\bbar{1}} = 0$; any ordinary algebra or Hopf algebra is tacitly viewed as a purely even superalgebra or Hopf superalgebra.

Let $V$ be a superspace of dimension $(m,n)$ over $\BC$ with $m, n \in \BZ_{\geq 0}$ and $N \coloneqq m+n \geq 2$.
We fix a homogeneous basis $\{ v_{1}, \ldots, v_{N} \}$ for $V$ and record the $\BZ_{2}$-degrees of these basis vectors in the parity sequence:
\begin{equation*}
\gamma_{V} \coloneqq (\ol{1}, \ldots, \ol{N}) = (|v_{1}|, \ldots, |v_{N}|) \in \{\bbar{0}, \bbar{1}\}^{N}\,.
\end{equation*}

The \emph{general linear Lie superalgebra} $\gl(V)$ is defined as the superspace $\End_{\BC}(V)$ of all $\BC$-linear maps from $V$ to itself, equipped with the supercommutator.
Explicitly, identifying $\gl(V)$ with the space of $N \times N$ matrices, the elementary matrices $\{E_{ij}\}_{i,j=1}^{N}$ form a homogeneous basis for $\gl(V)$ with $\BZ_{2}$-degrees $|E_{ij}| = \ol{i} + \ol{j}$, and the Lie superbracket is given by:
\begin{equation}\label{eq:gl-bracket}
[E_{ij}, E_{kl}] = \delta_{jk} E_{il} - (-1)^{(\ol{i}+\ol{j})(\ol{k}+\ol{l})} \delta_{li} E_{kj}\,.
\end{equation}
Recall the supertrace morphism $\mathrm{sTr} \colon \gl(V) \to \BC$ defined on the basis elements by $\mathrm{sTr}(E_{ij}) = \delta_{ij} (-1)^{\ol{i}}$. The \emph{special linear Lie superalgebra} $\ssl(V)$ is defined as the kernel of the supertrace:
\begin{equation*}
\ssl(V) \coloneqq \{ X \in \gl(V) \mid \mathrm{sTr}(X) = 0 \}\,,
\end{equation*}
which forms an ideal of $\gl(V)$.

Fix the Cartan subalgebras $\fh_{\gl} \subset \gl(V)$ and $\fh_{\ssl} \subset \ssl(V)$ consisting of the diagonal matrices. By defining the following elements:
\begin{equation*}
  \ssH_{k} = (-1)^{\ol{k}} E_{kk} \quad \text{for } 1 \leq k \leq N \,,\qquad 
  \ssh_{i} = \ssH_{i} - \ssH_{i+1} \quad \text{for } 1 \leq i < N \,,
\end{equation*}
it follows that the sets $\{\ssH_{k}\}_{k=1}^{N}$ and $\{\ssh_{i}\}_{i=1}^{N-1}$ form bases for $\fh_{\gl}$ and $\fh_{\ssl}$, respectively.
We also define the linear functionals $\{\varepsilon_{i}\}_{i=1}^N$ in $\fh_{\gl}^*$ as the dual basis to $\{E_{ii}\}_{i=1}^N$, i.e.\ $\varepsilon_i(E_{jj}) = \delta_{ij}$ for all $i,j$.
The root system of $\gl(V)$ corresponding to our choice of Cartan subalgebra is given by:
\begin{equation*}
  \Phi = \big\{ \varepsilon_a - \varepsilon_b \,\big|\, 1 \leq a, b \leq N,\ a \neq b \big\} \subset \fh_{\gl}^{*} \,.
\end{equation*}
The root system has a decomposition $\Phi = \Phi_{\bbar{0}} \cup \Phi_{\bbar{1}}$ into \emph{even} and \emph{odd} parts, 
where
\begin{equation*}
  \Phi_{\bbar{0}} = \big\{ \varepsilon_a - \varepsilon_b \in \Phi \,\big|\, \ol{a} = \ol{b} \big\} \,,\qquad
  \Phi_{\bbar{1}} = \big\{ \varepsilon_a - \varepsilon_b \in \Phi \,\big|\, \ol{a} \neq \ol{b} \big\} \,.
\end{equation*}

We further fix the Borel subalgebras of $\gl(V)$ and $\ssl(V)$ to consist of the upper triangular matrices. This provides the following polarization of the root system:
\begin{equation}\label{eq:gl-polarization}
  \Phi^{+} = \big\{ \varepsilon_a - \varepsilon_b \,\big|\, a < b \big\} \,, \qquad 
  \Phi^{-} = \big\{ \varepsilon_a - \varepsilon_b \,\big|\, a > b \big\} \,,
\end{equation}
along with the simple roots and their corresponding root vectors:
\begin{equation}\label{eq:gl-Lie-action}
  \alpha_{i} = \varepsilon_{i} - \varepsilon_{i+1} \,, \qquad 
  \sse_{i} = E_{i,i+1} \,, \qquad \ssf_{i} = (-1)^{\ol{i}} E_{i+1,i} \quad \text{for } 1 \leq i < N \,.
\end{equation}

Define the lattice $P \coloneqq \bigoplus_{k=1}^{N} \BZ\varepsilon_{k}$,
the root lattice $Q \coloneqq \bigoplus_{i=1}^{N-1} \BZ\alpha_{i} \subseteq P$,
and $Q^{+} \coloneqq \bigoplus_{i=1}^{N-1} \BZ_{\geq 0}\alpha_{i}$, equipped with the partial order on $P$ given by $\mu \leq \nu \Leftrightarrow \nu - \mu \in Q^{+}$.
We also define the lattice $P^{\vee} \coloneqq \bigoplus_{k=1}^{N} \BZ\ssH_{k}$ and the coroot lattice $Q^{\vee} \coloneqq \bigoplus_{i=1}^{N-1} \BZ\ssh_{i} \subseteq P^{\vee}$.
Then \eqref{eq:gl-bracket} guarantees that $\gl(V)$ is graded by $Q$ (and therefore by $P$) via:
\begin{equation*}
  \deg(E_{ij}) = \varepsilon_{i} - \varepsilon_{j} \,,
\end{equation*}
which restricts to a $Q$-grading on $\ssl(V)$ and remains compatible with the $\BZ_{2}$-grading through the group homomorphism
\begin{equation}\label{eq:gl-grading-compatible}
  P \to \BZ_{2}\,, \qquad \varepsilon_{i} \mapsto \ol{i} \,.
\end{equation}
In particular, we have
\begin{equation*}
  \deg(\sse_i) = \alpha_i \,,\qquad \deg(\ssf_i) = -\alpha_i \,,\qquad \deg(\ssh_i) = 0 \,,\qquad \deg(\ssH_k) = 0 \,.
\end{equation*}

\begin{Rem}\label{rem:finite-lattice-terminology}
The lattices $P$ and $P^{\vee}$ are the weight and coweight lattices of $\gl(V)$, respectively.
\end{Rem}

We consider the non-degenerate invariant \emph{supertrace} bilinear form $(\cdot,\cdot) \colon \gl(V) \times \gl(V) \to \BC$ 
given by
\begin{equation}\label{eq:gl-str-form}
  (X,Y) = \mathrm{sTr}(XY) \,,\qquad \forall \, X,Y\in \gl(V) \,.
\end{equation}
Its restriction to the Cartan subalgebra $\fh_{\gl}$ remains non-degenerate, yielding an identification 
$\fh_{\gl}^{*} \simeq \fh_{\gl}$ via $\varepsilon_{k} \leftrightarrow \ssH_{k} = (-1)^{\ol{k}} E_{kk}$ and inducing a bilinear 
form $(\cdot, \cdot) \colon \fh_{\gl}^{*} \times \fh_{\gl}^{*} \to \BC$ satisfying 
\begin{equation}\label{eq:gl-epsilon-pairing}
  (\varepsilon_{k}, \varepsilon_{l}) = \delta_{kl} (-1)^{\ol{k}} \qquad \textrm{for all} \qquad 1 \leq k,l \leq N \,.
\end{equation}
An odd root $\alpha \in \Phi_{\bbar{1}}$ is called \emph{isotropic} if $(\alpha,\alpha)=0$.


\subsection{Affine Lie superalgebras of type \texorpdfstring{$A$}{A}}\label{ssec:affine_A}
\

We define the \emph{affine general linear Lie superalgebra} $\wh{\gl}(V)$ as the central extension of the loop superalgebra $\gl(V) \otimes \BC[z, z^{-1}]$ by a one-dimensional center $\BC c$, adjoined with the degree operator $d$, where both $c$ and $d$ have $\BZ_{2}$-degree $\bbar{0}$. As a superspace, it decomposes as:
\begin{equation*}
\wh{\gl}(V) = \big( \gl(V) \otimes \BC[z, z^{-1}] \big) \oplus \BC c \oplus \BC d\,,
\end{equation*}
and is endowed with the Lie superbracket:
\begin{align*}
[X \otimes z^r, Y \otimes z^s] &= [X,Y] \otimes z^{r+s} + r \delta_{r,-s} \cdot \mathrm{sTr}(XY) c\,, \\
[c, \wh{\gl}(V)] &= 0\,, \qquad [d, X \otimes z^r] = r \cdot X \otimes z^r\,,
\end{align*}
for all $X,Y \in \gl(V)$ and $r,s \in \BZ$. The subspace
\begin{equation*}
\wh{\ssl}(V) = \big( \ssl(V) \otimes \BC[z, z^{-1}] \big) \oplus \BC c \oplus \BC d
\end{equation*}
is the \emph{affine special linear Lie superalgebra}, which forms a subalgebra of $\wh{\gl}(V)$.
We also consider the corresponding subalgebras without the degree operator:
\begin{equation*}
\wt{\gl}(V) \coloneqq \big( \gl(V) \otimes \BC[z, z^{-1}] \big) \oplus \BC c\,, \qquad
\wt{\ssl}(V) \coloneqq \big( \ssl(V) \otimes \BC[z, z^{-1}] \big) \oplus \BC c\,.
\end{equation*}

The affine Cartan subalgebras of $\wh{\gl}(V)$ and $\wh{\ssl}(V)$ are defined as:
\begin{equation*}
\wh{\fh}_{\gl} = \fh_{\gl} \oplus \BC c \oplus \BC d\,, \qquad
\wh{\fh}_{\ssl} = \fh_{\ssl} \oplus \BC c \oplus \BC d\,.
\end{equation*}
We view $\fh_{\gl}^{*}$ as a subspace of $\wh{\fh}_{\gl}^{*}$ by extending functionals in $\fh_{\gl}^{*}$ by zero on $c$ and $d$.
In addition, we define the null root $\delta \in \wh{\fh}_{\gl}^{*}$ by $\delta(d) = 1$ and $\delta(c) = \delta(\fh_{\gl}) = 0$.
The affine root system of $\wh{\gl}(V)$ is then:
\begin{equation*}
  \wh{\Phi} = \big\{ \alpha + m\delta \,\big|\, \alpha \in \Phi, m \in \BZ \big\} \cup \big\{ m\delta \,\big|\, m \in \BZ \setminus \{0\} \big\} \subset \wh{\fh}_{\gl}^{*} \,.
\end{equation*}
It decomposes into \emph{even} and \emph{odd} parts $\wh{\Phi} = \wh{\Phi}_{\bbar{0}} \cup \wh{\Phi}_{\bbar{1}}$, where each $\alpha + m\delta$ inherits the parity of $\alpha \in \Phi$ and all imaginary roots $m\delta$ are even.
Let $\theta = \varepsilon_1 - \varepsilon_N$ be the highest root of $\gl(V)$ with respect to the previously fixed polarization.
We define the lattice $\wh{P} \coloneqq P \oplus \BZ\delta$ and the affine root lattice $\wh{Q} \coloneqq Q \oplus \BZ\alpha_0$, where $\alpha_0 \coloneqq \delta - \theta$.
We also define $\wh{Q}^{+} \coloneqq \bigoplus_{i=0}^{N-1} \BZ_{\geq 0}\alpha_{i}$, and equip $\wh{P}$ with the partial order given by $\mu \leq \nu \Leftrightarrow \nu - \mu \in \wh{Q}^{+}$.
Since $\wh{Q}^{+} \cap P = Q^{+}$, this partial order on $\wh{P}$ restricts to the partial order on $P \subset \wh{P}$ from Subsection~\ref{ssec:finite_A}.

The supertrace bilinear form $(\cdot, \cdot) \colon \fh_{\gl} \times \fh_{\gl} \to \BC$ defined in \eqref{eq:gl-str-form} can be extended to a non-degenerate symmetric bilinear form on $\wh{\fh}_{\gl}$ via:
\begin{equation}\label{eq:affine-gl-str-form}
    (c,c) = 0\,, \quad
    (d,d) = 0\,, \quad
    (c,d) = (d,c) = 1\,,
\end{equation}
with both $c$ and $d$ pairing trivially with $\fh_{\gl}$.
By non-degeneracy, we obtain a bilinear form on $\wh{\fh}_{\gl}^*$ via the identification $\wh{\fh}_{\gl}^* \simeq \wh{\fh}_{\gl}$.
Under this identification, the imaginary root $\delta$ corresponds to $c$. This naturally extends the bilinear pairing $(\cdot, \cdot)$ on $P$ to $\wh{P}$ by setting $(\delta, \delta) = (\delta, \varepsilon_i) = (\varepsilon_i, \delta) = 0$ for all $1 \leq i \leq N$.
The \emph{(symmetrized) extended Cartan matrix} $(a_{ij})_{i,j=0}^{N-1}$ of $\wh{\gl}(V)$ is then defined by $a_{ij} = (\alpha_i, \alpha_j)$.

Analogously to the finite-dimensional setup, $\wh{\gl}(V)$ is canonically graded by $\wh{Q}$ (and thus by $\wh{P}$). This extends the grading of the finite case via
\begin{equation}\label{eq:affine-Q-grading}
  \deg(E_{ij} \otimes z^{r}) = \varepsilon_i - \varepsilon_j + r\delta \,,\qquad \deg(c) = \deg(d) = 0 \,,
\end{equation}
which restricts to a $\wh{Q}$-grading on $\wh{\ssl}(V)$, $\wt{\gl}(V)$, and $\wt{\ssl}(V)$, and remains compatible with the $\BZ_{2}$-grading through the group homomorphism (cf.~\eqref{eq:gl-grading-compatible}):
\begin{equation}\label{eq:affine-grading-compatible}
  \wh{P} \to \BZ_{2}\,, \qquad \varepsilon_{i} \mapsto \ol{i} \,,\qquad \delta \mapsto \bbar{0} \,.
\end{equation}

Define the following elements in $\wt{\ssl}(V) \subset \wh{\ssl}(V)$:
\begin{equation}\label{eq:affine-gl-Lie-action}
  \sse_0 = E_{N,1} \otimes z \,,\qquad \ssf_0 = (-1)^{\ol{N}} E_{1,N} \otimes z^{-1} \,,\qquad \ssh_0 = [\sse_0, \ssf_0] = (-1)^{\ol{N}} E_{NN} - (-1)^{\ol{1}} E_{11} + c \,.
\end{equation}
We also define the affine coroot lattice $\wh{Q}^{\vee} \coloneqq \bigoplus_{i=0}^{N-1} \BZ \ssh_{i} = Q^{\vee} \oplus \BZ c$ and the lattice $\wh{P}^{\vee} \coloneqq P^{\vee} \oplus \BZ c = \bigoplus_{k=1}^{N} \BZ \ssH_{k} \oplus \BZ c$.
It follows from~\eqref{eq:affine-Q-grading} that the $\wh{Q}$-degrees of the elements $\sse_i, \ssf_i, \ssh_i$ are:
\begin{equation}\label{eq:affine-gen-Q-grading}
  \deg(\sse_i) = \alpha_i \,,\qquad \deg(\ssf_i) = -\alpha_i \,,\qquad \deg(\ssh_i) = 0 \qquad \text{for all } \; 0 \leq i < N \,,
\end{equation}
and the set $\{\sse_i, \ssf_i, \ssh_i\}_{i=0}^{N-1}$ satisfies the following Chevalley-type relations:
\begin{equation}\label{eq:affine-chevalley}
  [\ssh_i, \ssh_j] = 0 \,,\qquad [\ssh_i, \sse_j] = a_{ij} \sse_j \,,\qquad [\ssh_i, \ssf_j] = -a_{ij} \ssf_j \,,\qquad [\sse_i, \ssf_j] = \delta_{ij} \ssh_i \,,
\end{equation}
for all $0 \leq i,j < N$.
When $(m,n) \neq (1,1),\,(2,2)$, as shown in~\cite{y}, $\wt{\ssl}(V)$ is isomorphic to the Lie superalgebra generated by $\{\sse_{i}, \ssf_{i}, \ssh_{i}\}_{i=0}^{N-1}$, subject to the $\BZ_{2}$-grading induced from the $\wh{Q}$-grading~\eqref{eq:affine-gen-Q-grading}, the Chevalley-type relations~\eqref{eq:affine-chevalley}, and the standard and higher-order Serre relations.
We refer the interested reader to~\cite[Theorem 4.1.1]{y} for the explicit form of the Serre relations.

\begin{Rem}\label{rem:affine-lattice-terminology}
The lattices $\wh{P} = P \oplus \BZ\delta$ and $\wh{P}^{\vee} = P^{\vee} \oplus \BZ c$ are the weight and coweight lattices of $\wt{\gl}(V)$, respectively.
\end{Rem}


\smallskip

\section{Quantum affine superalgebras of type \texorpdfstring{$A$}{A}}\label{sec:realizations}


\subsection{Drinfeld--Jimbo quantum affine superalgebras}\label{ssec:A-DJ}
\

Throughout this subsection, we assume $(m,n) \neq (1,1),\,(2,2)$ (cf.\ Remark~\ref{rem:intertwiner-vs-universal-R}(c)).
Analogously to the finite setup~\cite[Subsection~2.4]{ht2}, we define a family of Drinfeld--Jimbo quantum affine superalgebras $U_{q}^{\DrJ}(\Gamma)$ parameterized by an additive subgroup $\Gamma \subseteq \wh{P}^{\vee} \oplus \BZ d$ containing the affine coroot lattice $\wh{Q}^{\vee}$.

\begin{Rem}\label{rem:Cartan-notation-affine}
Following the physics literature, we use formal exponentials $q^{H}$ (such as $q^{\pm h_i}$, $q^{\pm H_k}$, $q^{\pm c}$, and $q^{\pm d}$) instead of the more common $k_i^{\pm 1}$, $K_k^{\pm 1}$, $\gamma^{\pm 1}$, and $D^{\pm 1}$.
To avoid confusion, whenever $\ssh_i$ or $\ssH_k$ is used in a formal exponent within the quantum superalgebra setup, we will write $q^{h_i}$ or $q^{H_k}$ instead of $q^{\ssh_i}$ or $q^{\ssH_k}$ to distinguish it from the Lie superalgebra setup.
\end{Rem}

\begin{Def}\label{def:quantum-affine-lattice}
For a fixed additive subgroup $\Gamma \subseteq \wh{P}^{\vee} \oplus \BZ d$ containing $\wh{Q}^{\vee}$, the quantum affine superalgebra $U_{q}^{\DrJ}(\Gamma)$ is the $\BC(q)$-superalgebra generated by $\{e_i, f_i\}_{i=0}^{N-1}$ and the formal symbols $\{q^{H} \mid H \in \Gamma\}$.
It is equipped with the $\wh{Q}$-grading (cf.~\eqref{eq:affine-gen-Q-grading}):
\begin{equation}\label{eq:uqasl-Q-grading}
  \deg(e_i) = \alpha_i \,,\qquad \deg(f_i) = -\alpha_i \,,\qquad \deg(q^{H}) = 0 \,,
\end{equation}
for all $0 \leq i < N$ and $H \in \Gamma$, and the compatible $\BZ_{2}$-grading, see~\eqref{eq:affine-grading-compatible}.
These generators are subject to the Chevalley-type relations:
\begin{align}
  & q^{H} q^{H'} = q^{H+H'} \,, \qquad q^{0} = 1 \,, \label{eq:q-affine-chevalley-rel-hh}\\
  & q^{H} e_j q^{-H} = q^{\alpha_j(H)} e_j \,, \qquad q^{H} f_j q^{-H} = q^{-\alpha_j(H)} f_j \,, \label{eq:q-affine-chevalley-rel-he} \\
  & [e_i, f_j] = \delta_{ij} \frac{q^{h_i} - q^{-h_i}}{q - q^{-1}} \,, \label{eq:q-affine-chevalley-rel-ef}
\end{align}
for all $H,H' \in \Gamma$ and $0 \leq i,j < N$, where $\alpha_j(H)$ denotes the evaluation of the simple root $\alpha_j \in \wh{\fh}_{\gl}^*$ on the Cartan element $H \in \Gamma \subseteq \wh{\fh}_{\gl}$, together with the Serre relations below.
Recalling the $q$-supercommutator (cf.~\cite[(2.20)]{ht2}):
\begin{equation}\label{eq:q-affine-superbracket}
  [\![ a,b ]\!]_{q} \coloneqq ab - (-1)^{|a||b|} q^{(\deg(a), \deg(b))} \cdot ba \,,
\end{equation}
for any $\wh{Q}$- and $\BZ_{2}$-homogeneous elements $a,b$ of a $\wh{Q}$-graded $\BC(q)$-superalgebra, the Serre relations of $U_{q}^{\DrJ}(\Gamma)$ are given as follows (cf.~\cite[Proposition~6.7.1, Theorem~6.8.2]{y}), with indices understood modulo $N$:
\begin{itemize}[leftmargin=0.6cm]
  \item For $N \geq 3$:
  \begin{align}
    & [\![e_i,e_j]\!]_{q}=0 \,,\quad [\![f_i,f_j]\!]_{q}=0  \qquad \text{if \ } a_{ij}=0 \,, 
      \label{eq:q-affine-serre-rel-standard-1}\\ 
    & [\![e_i,[\![e_i,e_j]\!]_{q}]\!]_{q}=0 \,,\quad [\![f_i,[\![f_i,f_j]\!]_{q}]\!]_{q}=0
      \qquad \text{if \ } j = i \pm 1 \text{ \ and \ } \alpha_i \in \wh{\Phi}_{\bbar{0}} \,, 
      \label{eq:q-affine-serre-rel-standard-2}\\
    & [\![[\![[\![e_{i-1},e_{i}]\!]_{q},e_{i+1}]\!]_{q},e_i]\!]_{q} = 0 \,,\quad 
      [\![[\![[\![f_{i-1},f_{i}]\!]_{q},f_{i+1}]\!]_{q},f_i]\!]_{q} = 0
      \qquad\text{if \ } N \geq 4 \text{ \ and \ } \alpha_{i} \in \wh{\Phi}_{\bbar{1}} \,, 
      \label{eq:q-affine-serre-rel-standard-3}
  \end{align}
  together with, for $N = 3$ and any $\{i,j,k\} = \{0,1,2\}$ with $\alpha_{i}, \alpha_{j} \in \wh{\Phi}_{\bbar{1}}$:
  \begin{equation}\label{eq:q-affine-serre-rel-N3}
  \begin{split}
    [\![e_{i}, [\![e_{j}, [\![e_{i}, [\![e_{j}, e_{k}]\!]_{q}]\!]_{q}]\!]_{q}]\!]_{q}
    &= [\![e_{j}, [\![e_{i}, [\![e_{j}, [\![e_{i}, e_{k}]\!]_{q}]\!]_{q}]\!]_{q}]\!]_{q} \,, \\
    [\![f_{i}, [\![f_{j}, [\![f_{i}, [\![f_{j}, f_{k}]\!]_{q}]\!]_{q}]\!]_{q}]\!]_{q}
    &= [\![f_{j}, [\![f_{i}, [\![f_{j}, [\![f_{i}, f_{k}]\!]_{q}]\!]_{q}]\!]_{q}]\!]_{q} \,.
  \end{split}
  \end{equation}
  \item For $N = 2$ (so $\alpha_{0}, \alpha_{1} \in \wh{\Phi}_{\bbar{0}}$):
  \begin{equation}\label{eq:q-affine-serre-rel-N2-even}
    [\![e_{i}, [\![e_{i}, [\![e_{i}, e_{j}]\!]_{q}]\!]_{q}]\!]_{q} = 0 \,,\quad
    [\![f_{i}, [\![f_{i}, [\![f_{i}, f_{j}]\!]_{q}]\!]_{q}]\!]_{q} = 0 \qquad (i \neq j) \,.
  \end{equation}
\end{itemize}
\end{Def}

\medskip

\begin{Rem}\label{rem:opposite-q-commutator}
Alongside~\eqref{eq:q-affine-superbracket}, one may also consider the $q^{-1}$-supercommutator used in~\cite{y}, defined for $\wh{Q}$-homogeneous elements $a,b$ by replacing $q$ with $q^{-1}$:
\begin{equation*}
  [\![ a,b ]\!]_{q^{-1}} \coloneqq ab - (-1)^{|a||b|} q^{-(\deg(a), \deg(b))} \cdot ba \,.
\end{equation*}
Replacing $[\![ -,- ]\!]_{q}$ with $[\![ -,- ]\!]_{q^{-1}}$ throughout the Serre relations~\eqref{eq:q-affine-serre-rel-standard-1}--\eqref{eq:q-affine-serre-rel-N2-even} generates the same two-sided ideal and hence defines the same quantum superalgebra $U_{q}^{\DrJ}(\Gamma)$.
This can be seen directly using the notation $[a,b]_{\nu} \coloneqq ab - (-1)^{|a||b|} \nu ba$ for $\BZ_{2}$-homogeneous elements $a,b$ and $\nu \in \BC(q)^{\times}$:
\begin{itemize}[leftmargin=0.6cm]
  \item For~\eqref{eq:q-affine-serre-rel-standard-1}, we have $a_{ij} = 0$, so $[\![e_{i}, e_{j}]\!]_{q} = [e_{i}, e_{j}]_{1} = [\![e_{i}, e_{j}]\!]_{q^{-1}}$ identically;
  in particular, for $\alpha_{i} \in \wh{\Phi}_{\bbar{1}}$, both $[\![e_{i}, e_{i}]\!]_{q} = 0$ and $[\![e_{i}, e_{i}]\!]_{q^{-1}} = 0$ reduce to $e_{i}^{2} = 0$.
  \item For~\eqref{eq:q-affine-serre-rel-standard-2}, $\alpha_{i} \in \wh{\Phi}_{\bbar{0}}$ implies $|e_{i}| = \bbar{0}$ and $(\alpha_{i}, \alpha_{i} + \alpha_{j}) = -(\alpha_{i}, \alpha_{j})$.
  Setting $\nu \coloneqq q^{(\alpha_{i}, \alpha_{j})}$, we obtain
  \begin{equation*}
    [\![e_{i}, [\![e_{i}, e_{j}]\!]_{q}]\!]_{q}
    = [e_{i}, [e_{i}, e_{j}]_{\nu}]_{\nu^{-1}}
    = e_{i}^{2} e_{j} - (\nu + \nu^{-1}) e_{i} e_{j} e_{i} + e_{j} e_{i}^{2} \,,
  \end{equation*}
  which is invariant under $q \mapsto q^{-1}$ and therefore coincides with $[\![e_{i}, [\![e_{i}, e_{j}]\!]_{q^{-1}}]\!]_{q^{-1}}$.
  \item For~\eqref{eq:q-affine-serre-rel-standard-3} (with $N \geq 4$), we have $(\alpha_{i-1}, \alpha_{i+1}) = 0$, while $\alpha_{i} \in \wh{\Phi}_{\bbar{1}}$ implies $|e_{i}| = \bbar{1}$, $(\alpha_{i}, \alpha_{i}) = 0$, and $(\alpha_{i}, \alpha_{i+1}) = -(\alpha_{i-1}, \alpha_{i})$.
  Setting $a = e_{i-1}$, $x = e_{i}$, $b = e_{i+1}$, and $\nu \coloneqq q^{(\alpha_{i-1}, \alpha_{i})}$, we have $x^{2} = 0$ and $ab = (-1)^{|a||b|} ba$ by~\eqref{eq:q-affine-serre-rel-standard-1}, so expanding directly gives
  {\medmuskip=1.5mu\thickmuskip=2mu
  \begin{equation}\label{eq:Serre-deg4-expanded}
  \begin{split}
    &[\![[\![[\![a, x]\!]_{q}, b]\!]_{q}, x]\!]_{q} = [[[a, x]_{\nu}, b]_{\nu^{-1}}, x]_{1} \\
    &= axbx + (-1)^{|a||b|+|a|+|b|} bxax + (-1)^{|a|+|b|} xaxb + (-1)^{|a||b|} xbxa - (-1)^{|a|}(\nu + \nu^{-1}) xabx \,.
  \end{split}
  \end{equation}}
  This expression is again invariant under $q \mapsto q^{-1}$, so it coincides with $[\![[\![[\![a, x]\!]_{q^{-1}}, b]\!]_{q^{-1}}, x]\!]_{q^{-1}}$ modulo~\eqref{eq:q-affine-serre-rel-standard-1}.
  \item For~\eqref{eq:q-affine-serre-rel-N3} (with $N = 3$ and $\alpha_{i}, \alpha_{j} \in \wh{\Phi}_{\bbar{1}}$), setting $x = e_{i}$, $y = e_{j}$, $z = e_{k}$, and $\nu \coloneqq q^{(\alpha_{i}, \alpha_{j})}$, we have $|x| = |y| = \bbar{1}$, $|z| = \bbar{0}$, $x^{2} = y^{2} = 0$ by~\eqref{eq:q-affine-serre-rel-standard-1}, and $(\alpha_{j}, \alpha_{k}) = (\alpha_{i}, \alpha_{k}) = -(\alpha_{i}, \alpha_{j})$, so expanding directly gives
  \begin{align*}
    &[\![x, [\![y, [\![x, [\![y, z]\!]_{q}]\!]_{q}]\!]_{q}]\!]_{q} - [\![y, [\![x, [\![y, [\![x, z]\!]_{q}]\!]_{q}]\!]_{q}]\!]_{q} \\
    &\quad = [x, [y, [x, [y, z]_{\nu^{-1}}]_{1}]_{1}]_{\nu} - [y, [x, [y, [x, z]_{\nu^{-1}}]_{1}]_{1}]_{\nu} \\
    &\quad = (xyxyz - yxyxz) + (zyxyx - zxyxy) \\
    &\qquad + (\nu + \nu^{-1})(yxyzx - xyxzy + yxzxy - xyzyx + xzyxy - yzxyx) \,,
  \end{align*}
  which is invariant under $q \mapsto q^{-1}$.
  \item For~\eqref{eq:q-affine-serre-rel-N2-even}, $\alpha_{i} \in \wh{\Phi}_{\bbar{0}}$ implies $|e_{i}| = \bbar{0}$ and $(\alpha_{i}, \alpha_{j}) = -(\alpha_{i}, \alpha_{i}) = -2(-1)^{\ol{1}}$, so expanding yields
  \begin{equation*}
    [\![e_{i}, [\![e_{i}, [\![e_{i}, e_{j}]\!]_{q}]\!]_{q}]\!]_{q}
    = e_{i}^{3} e_{j} - (q^{2} + 1 + q^{-2}) e_{i}^{2} e_{j} e_{i} + (q^{2} + 1 + q^{-2}) e_{i} e_{j} e_{i}^{2} - e_{j} e_{i}^{3} \,,
  \end{equation*}
  which is invariant under $q \mapsto q^{-1}$.
\end{itemize}
The exact same calculations apply to the $f$-relations.
\end{Rem}

\medskip

\begin{Rem}\label{rem:DJ-Serre-general-parity}
The Serre relations~\eqref{eq:q-affine-serre-rel-standard-2} (for $N \geq 3$) and~\eqref{eq:q-affine-serre-rel-standard-3} (for $N \geq 4$) in fact hold for all parities of $\alpha_{i}$, for both $[\![ -,- ]\!]_{q}$ and $[\![ -,- ]\!]_{q^{-1}}$, and with $e_{i-1}, e_{i+1}$ (resp.\ $f_{i-1}, f_{i+1}$) interchanged in~\eqref{eq:q-affine-serre-rel-standard-3}.
Indeed, for $\alpha_{i} \in \wh{\Phi}_{\bbar{1}}$ ($N \geq 4$), the explicit expansion~\eqref{eq:Serre-deg4-expanded} (using $ab = (-1)^{|a||b|} ba$) immediately shows that swapping $e_{i-1} \leftrightarrow e_{i+1}$ multiplies the left-hand side of~\eqref{eq:q-affine-serre-rel-standard-3} by $(-1)^{|e_{i-1}||e_{i+1}|+|e_{i-1}|+|e_{i+1}|}$.
By Remark~\ref{rem:opposite-q-commutator}, it remains to check~\eqref{eq:q-affine-serre-rel-standard-2} for $\alpha_{i} \in \wh{\Phi}_{\bbar{1}}$ and~\eqref{eq:q-affine-serre-rel-standard-3} for $\alpha_{i} \in \wh{\Phi}_{\bbar{0}}$, for both $[\![ -,- ]\!]_{q}$ and $[\![ -,- ]\!]_{q^{-1}}$ (we consider the $e$-relations; the $f$-relations are identical):
\begin{itemize}[leftmargin=0.6cm]
  \item \emph{Relation~\eqref{eq:q-affine-serre-rel-standard-2} with $\alpha_{i} \in \wh{\Phi}_{\bbar{1}}$ ($N \geq 3$):}
  Here $|e_{i}| = \bbar{1}$ and $a_{ii} = 0$, so~\eqref{eq:q-affine-serre-rel-standard-1} gives $e_{i}^{2} = 0$.
  Setting $\nu \coloneqq q^{\pm(\alpha_{i},\alpha_{j})}$, we obtain
  \begin{equation*}
    [\![e_{i}, [\![e_{i}, e_{j}]\!]_{q^{\pm 1}}]\!]_{q^{\pm 1}}
    = [e_{i}, [e_{i}, e_{j}]_{\nu}]_{\nu}
    = e_{i}^{2} e_{j} - \nu^{2} e_{j} e_{i}^{2} = 0 \,.
  \end{equation*}

  \item \emph{Relation~\eqref{eq:q-affine-serre-rel-standard-3} with $\alpha_{i} \in \wh{\Phi}_{\bbar{0}}$ ($N \geq 4$):}
  Set $x \coloneqq e_{i}$, $\{a, b\} = \{e_{i-1}, e_{i+1}\}$ (in either order), and $\nu \coloneqq q^{\pm(\alpha_{i},\alpha_{i+1})} = q^{\pm(\alpha_{i-1},\alpha_{i})}$.
  Since $|x| = \bbar{0}$ and $(\alpha_{i-1} + \alpha_{i} + \alpha_{i+1}, \alpha_{i}) = 0$, the left-hand side of~\eqref{eq:q-affine-serre-rel-standard-3} (with $[\![ -,- ]\!]_{q^{\pm 1}}$) equals $[[[a, x]_{\nu}, b]_{\nu}, x]$.
  By~\eqref{eq:q-affine-serre-rel-standard-1}--\eqref{eq:q-affine-serre-rel-standard-2} and Remark~\ref{rem:opposite-q-commutator}, we have $ab = (-1)^{|a||b|} ba$ and the degree-$3$ Serre relations
  \begin{equation}\label{eq:Serre-deg3-sub}
    (\nu + \nu^{-1}) xax = x^{2}a + ax^{2} \,, \qquad
    (\nu + \nu^{-1}) xbx = x^{2}b + bx^{2} \,.
  \end{equation}
  Substituting these into the expansion of $(\nu + \nu^{-1}) [[[a, x]_{\nu}, b]_{\nu}, x]$ gives
  \begin{equation}\label{eq:Serre-deg4-even-calc}
  \begin{split}
    & (\nu + \nu^{-1}) [[[a, x]_{\nu}, b]_{\nu}, x] \\
    &= (\nu + \nu^{-1})\Big( (axbx - xaxb) + \nu(x^{2}ab - abx^{2}) + (-1)^{|a||b|} \nu^{2}(bxax - xbxa) \Big) \\
    &\overset{\eqref{eq:Serre-deg3-sub}}{=} \big(a(x^{2}b + bx^{2}) - (x^{2}a + ax^{2})b\big) + (1 + \nu^{2})(x^{2}ab - abx^{2}) \\
    &\qquad + (-1)^{|a||b|} \nu^{2}\big(b(x^{2}a + ax^{2}) - (x^{2}b + bx^{2})a\big) \\
    &= (abx^{2} - x^{2}ab) + (1 + \nu^{2})(x^{2}ab - abx^{2}) + (-1)^{|a||b|} \nu^{2}(bax^{2} - x^{2}ba) = 0 \,,
  \end{split}
  \end{equation}
  where the last equality uses $ba = (-1)^{|a||b|} ab$.
  Since $\nu + \nu^{-1} = q + q^{-1} \neq 0$, this gives $[\![[\![[\![a, x]\!]_{q^{\pm 1}}, b]\!]_{q^{\pm 1}}, x]\!]_{q^{\pm 1}} = 0$ (cf.\ Lemma~\ref{lem:Jing-commutator}).
\end{itemize}
\end{Rem}

\medskip

Specializing $\Gamma$ to the lattices $\wh{Q}^{\vee} \oplus \BZ d$, $\wh{Q}^{\vee}$, $\wh{P}^{\vee} \oplus \BZ d$, and $\wh{P}^{\vee}$ yields the four Drinfeld--Jimbo quantum affine superalgebras of interest:
\begin{align*}
  \uqasl &\coloneqq U_{q}^{\DrJ}(\wh{Q}^{\vee} \oplus \BZ d)\,, &
  U_{q}^{\DrJ}(\wt{\ssl}(V)) &\coloneqq U_{q}^{\DrJ}(\wh{Q}^{\vee})\,, \\
  U_{q}^{\DrJ,\ext}(\wh{\ssl}(V)) &\coloneqq U_{q}^{\DrJ}(\wh{P}^{\vee} \oplus \BZ d)\,, &
  U_{q}^{\DrJ,\ext}(\wt{\ssl}(V)) &\coloneqq U_{q}^{\DrJ}(\wh{P}^{\vee})\,.
\end{align*}

\begin{Rem}\label{rem:DJ-finite-generators}
Since any $\Gamma \subseteq \wh{P}^{\vee} \oplus \BZ d$ is a free abelian group of finite rank, $U_{q}^{\DrJ}(\Gamma)$ admits a presentation with finitely many generators by restricting the Cartan generators to $\{q^{\pm h}\}$ as $h$ ranges over a $\BZ$-basis of $\Gamma$:
\begin{enumerate}[label=(\alph*),leftmargin=0.7cm]
  \item For $\wh{Q}^{\vee}$ (and $\wh{Q}^{\vee} \oplus \BZ d$), choosing the basis $\{\ssh_i\}_{i=0}^{N-1}$ (together with $d$) recovers the standard presentation generated by $\{e_i, f_i, q^{\pm h_i}\}_{i=0}^{N-1}$ (and $q^{\pm d}$).
  Since $c = \sum_{i=0}^{N-1} \ssh_i$ satisfies $\alpha_j(c) = 0$ and $\alpha_j(d) = \delta_{0j}$, the element $q^{\pm c} = \prod_{i=0}^{N-1} q^{\pm h_i}$ is central and $q^{d} e_j q^{-d} = q^{\delta_{0j}} e_j$, $q^{d} f_j q^{-d} = q^{-\delta_{0j}} f_j$.
  \item For $\wh{P}^{\vee}$ (and $\wh{P}^{\vee} \oplus \BZ d$), choosing the basis $\{\ssH_k\}_{k=1}^{N} \cup \{c\}$ (together with $d$) yields a finite presentation generated by $\{e_i, f_i\}_{i=0}^{N-1} \cup \{q^{\pm H_k}\}_{k=1}^{N} \cup \{q^{\pm c}\}$ (and $q^{\pm d}$), where the elements $q^{\pm h_i}$ in~\eqref{eq:q-affine-chevalley-rel-ef} are expressed via
  \begin{equation}\label{eq:q-affine-h-from-H}
    q^{\pm h_i} = q^{\pm H_i} q^{\mp H_{i+1}} \quad \text{for } 1 \leq i < N\,, \qquad
    q^{\pm h_0} = q^{\pm c} q^{\pm H_N} q^{\mp H_1}\,.
  \end{equation}
\end{enumerate}
\end{Rem}

The quantum superalgebra $U_{q}^{\DrJ}(\Gamma)$ is naturally endowed with a $\wh{Q}$-graded Hopf superalgebra structure.
On the generators, the comultiplication $\Delta$, counit $\epsilon$, and antipode $S$ are defined by:
\begin{equation}\label{eq:affine-comult}
\begin{split}
  & \Delta(e_i) = q^{h_i} \otimes e_i + e_i \otimes 1 \,,\qquad
  \Delta(f_i) = 1 \otimes f_i + f_i \otimes q^{-h_i} \, ,\qquad
  \Delta(q^{H}) = q^{H} \otimes q^{H} \, , \\
  & \epsilon(e_i) = 0 \,,\quad \epsilon(f_i) = 0 \,,\quad \epsilon(q^{H}) = 1 \,,\\
  & S(e_i) = -q^{-h_i} e_i \,,\quad S(f_i) = -f_i q^{h_i} \,,\quad S(q^{H}) = q^{-H} \,,
\end{split}
\end{equation}
for all $0 \leq i < N$ and $H \in \Gamma$.

Let $U_{q}^{\DrJ,>}$, $U_{q}^{\DrJ,<}$, and $U_{q}^{\DrJ,0}(\Gamma)$ denote the subalgebras of $U_{q}^{\DrJ}(\Gamma)$ generated by $\{e_i\}_{i=0}^{N-1}$, $\{f_i\}_{i=0}^{N-1}$, and $\{q^{H} \,|\, H \in \Gamma\}$, respectively.
Analogously to the finite setup~\cite[Subsection~2.5]{ht2}, the superalgebra $U_{q}^{\DrJ}(\Gamma)$ admits the following \emph{triangular decomposition}:

\begin{Prop}\label{prop:affine-DJ-tri-decomp}
\begin{enumerate}[label=(\alph*),leftmargin=0.7cm]
  \item Multiplication induces an isomorphism of $\wh{Q}$-graded superspaces:
  \begin{equation}\label{eq:affine-DJ-tri-decomp}
    U_{q}^{\DrJ,<} \otimes U_{q}^{\DrJ,0}(\Gamma) \otimes U_{q}^{\DrJ,>} \iso U_{q}^{\DrJ}(\Gamma) \,.
  \end{equation}
  \item The Cartan subalgebra $U_{q}^{\DrJ,0}(\Gamma)$ is isomorphic to the group superalgebra $\BC(q)[\Gamma]$, while $U_{q}^{\DrJ,>}$ and $U_{q}^{\DrJ,<}$ are isomorphic to the abstract $\BC(q)$-superalgebras generated by $\{e_i\}_{i=0}^{N-1}$ and $\{f_i\}_{i=0}^{N-1}$, respectively, subject solely to the Serre relations~\eqref{eq:q-affine-serre-rel-standard-1}--\eqref{eq:q-affine-serre-rel-N2-even}.
\end{enumerate}
\end{Prop}

The proof of Proposition~\ref{prop:affine-DJ-tri-decomp} is analogous to~\cite[Theorem~4.21]{jan} (see also~\cite[(6.4.2)--(6.4.3), Proposition~6.8.1]{y}).
In particular, $U_{q}^{\DrJ,>}$ and $U_{q}^{\DrJ,<}$ are independent of the choice of $\Gamma$, and any inclusion of lattices $\Gamma_1 \subseteq \Gamma_2$ induces an embedding of Hopf superalgebras $U_{q}^{\DrJ}(\Gamma_1) \hookrightarrow U_{q}^{\DrJ}(\Gamma_2)$.

The \emph{positive} and \emph{negative Borel subalgebras} $U_{q}^{\DrJ,\geq}(\Gamma)$ and $U_{q}^{\DrJ,\leq}(\Gamma)$ are defined as the subalgebras generated by $\{e_i\}_{i=0}^{N-1} \cup U_{q}^{\DrJ,0}(\Gamma)$ and $\{f_i\}_{i=0}^{N-1} \cup U_{q}^{\DrJ,0}(\Gamma)$, respectively.
These form Hopf subalgebras of $U_{q}^{\DrJ}(\Gamma)$.

\begin{Rem}\label{rem:finite-DJ-subalgebra}
\begin{enumerate}[label=(\alph*),leftmargin=0.7cm]
  \item Recall the finite Drinfeld--Jimbo quantum superalgebras $\uqsl$, $\uqgl$ from~\cite[Subsection~2.4]{ht2}.
  Since the defining relations of $\uqgl$ and $\uqsl$ form subsets of those of $U_{q}^{\DrJ,\ext}(\wt{\ssl}(V))$ and $U_{q}^{\DrJ}(\wt{\ssl}(V))$, respectively, there are canonical $Q$-graded Hopf superalgebra morphisms
  \begin{equation*}
    \uqgl \to U_{q}^{\DrJ,\ext}(\wt{\ssl}(V)) \,, \qquad
    \uqsl \to U_{q}^{\DrJ}(\wt{\ssl}(V)) \,.
  \end{equation*}
  By the triangular decompositions~\cite[(2.29)]{ht2} and~\eqref{eq:affine-DJ-tri-decomp}, their injectivity reduces to that of their restrictions to each factor of the triangular decompositions.
  For $U_{q}^{\DrJ,>}(\gl(V)) = U_{q}^{\DrJ,>}(\ssl(V)) \to U_{q}^{\DrJ,>}$, setting $e_{i} \mapsto e_{i}$ ($1 \leq i < N$) and $e_{0} \mapsto 0$ defines a superalgebra homomorphism $U_{q}^{\DrJ,>} \to U_{q}^{\DrJ,>}(\gl(V))$ whose composition with $U_{q}^{\DrJ,>}(\gl(V)) \to U_{q}^{\DrJ,>}$ is the identity, proving injectivity of the latter; the case of $U_{q}^{\DrJ,<}(\gl(V)) = U_{q}^{\DrJ,<}(\ssl(V)) \to U_{q}^{\DrJ,<}$ is identical.
  On the Cartan subalgebras, injectivity is immediate from the lattice inclusions $P^{\vee} \hookrightarrow \wh{P}^{\vee}$ and $Q^{\vee} \hookrightarrow \wh{Q}^{\vee}$.
  This allows us to view $\uqgl \subset U_{q}^{\DrJ,\ext}(\wt{\ssl}(V))$ and $\uqsl \subset U_{q}^{\DrJ}(\wt{\ssl}(V))$ as Hopf subalgebras.

  \item Alternatively, the injectivity of $\uqgl \to U_{q}^{\DrJ,\ext}(\wt{\ssl}(V))$ (and hence of $\uqsl \to U_{q}^{\DrJ}(\wt{\ssl}(V))$) can be deduced from the non-degeneracy of the skew-pairing on $\uqgl$ (cf.~\cite[Proposition~2.11(a)]{ht2}) and its compatibility with the affine skew-pairing $(\cdot,\cdot)_{\DrJ}$ of Proposition~\ref{prop:DJ-double}(a).
\end{enumerate}
\end{Rem}


\subsection{The evaluation module and the unitary \texorpdfstring{$R$}{R}-matrix}\label{ssec:eval-and-R}
\

To apply the $\RLL$ construction of~\cite{frt, rs} in the affine setup, we first recall the evaluation module over $U_{q}^{\DrJ,\ext}(\wh{\ssl}(V))$ and the associated unitary $R$-matrix $\ol{R}(z)$ from~\cite[Appendix~A]{ht1}.

Consider the superspace $V_{q} \coloneqq \BC(q) \otimes_{\BC} V$ and the loop superspace
\begin{equation*}
  V_{q,z} \coloneqq V_{q}[z,z^{-1}]\,.
\end{equation*}
This superspace is naturally endowed with a $\wh{P}$-grading defined by
\begin{equation*}
  \deg(v_{i} \otimes z^k) = \varepsilon_{i} + k\delta \qquad \text{for any } 1 \leq i \leq N \text{ and } k \in \BZ\,,
\end{equation*}
and the compatible $\BZ_2$-grading via~\eqref{eq:affine-grading-compatible}.

Since $V_{q,z}$ is infinite-dimensional, we consider the $\wh{P}$-graded subalgebra $\End^{\wh{P}}(V_{q,z}) \subset \End_{\BC(q)}(V_{q,z})$ under composition:
\begin{equation*}
  \End^{\wh{P}}(V_{q,z}) \coloneqq \bigoplus_{\gamma \in \wh{P}} \End^{\wh{P}}(V_{q,z})_{\gamma}\,,
\end{equation*}
consisting of finite sums of homogeneous $\BC(q)$-linear maps of degree $\gamma \in \wh{P}$, where
\begin{align*}
  \End^{\wh{P}}(V_{q,z})_{\gamma} &\coloneqq \big\{ f \in \End_{\BC(q)}(V_{q,z}) \mid f((V_{q,z})_{\alpha}) \subseteq (V_{q,z})_{\alpha+\gamma} \text{ for all } \alpha \in \wh{P} \big\}\\
  &= \prod_{\alpha \in \wh{P}} \Hom_{\BC(q)}\big((V_{q,z})_{\alpha}, (V_{q,z})_{\alpha+\gamma}\big)\,,
\end{align*}
with $(V_{q,z})_{\alpha}$ denoting the degree $\alpha$ component of $V_{q,z}$.

\begin{Def}\label{def:eval-module}
Assume $(m,n) \neq (1,1),\,(2,2)$.
The \emph{evaluation module} over $U_{q}^{\DrJ,\ext}(\wh{\ssl}(V))$ is the superspace $V_{q,z}$ equipped with the action $\varrho_{z} \colon U_{q}^{\DrJ,\ext}(\wh{\ssl}(V)) \to \End^{\wh{P}}(V_{q,z})$ defined by (cf.~\cite[Propositions~A.16--A.17]{ht1}):
\begin{equation*}
  \varrho_{z}(e_i) = \sse_i\,, \qquad 
  \varrho_{z}(f_i) = \ssf_i\,, \qquad 
  \varrho_{z}(q^{H}) = \sum_{a=1}^{N} q^{\varepsilon_{a}(H)} E_{aa}\,,
\end{equation*}
for $0 \leq i < N$ and $H \in \wh{P}^{\vee}$, where $\sse_i, \ssf_i$ are the elements of $\wt{\ssl}(V)$ defined in~\eqref{eq:gl-Lie-action} and~\eqref{eq:affine-gl-Lie-action}, while the degree operator $q^{\pm d}$ acts diagonally via:
\begin{equation*}
  \varrho_{z}(q^{\pm d})(w \otimes z^k) = q^{\pm k} \cdot w \otimes z^{k} \qquad \forall\, w \in V_q \,,\; k \in \BZ \,.
\end{equation*}
In particular, since $\varepsilon_{a}(c) = 0$ for all $1 \leq a \leq N$, the central elements $q^{\pm c}$ act as $\varrho_{z}(q^{\pm c}) = \ID$.
This assignment preserves the $\wh{P}$-grading, and by restriction endows $V_{q,z}$ with a $U_{q}^{\DrJ}(\Gamma)$-module structure for any $\wh{Q}^{\vee} \subseteq \Gamma \subseteq \wh{P}^{\vee} \oplus \BZ d$, in particular for $\uqasl$.
\end{Def}

\begin{Rem}\label{rem:eval-module-target}
If we restrict the action $\varrho_{z}$ to $U_{q}^{\DrJ,\ext}(\wt{\ssl}(V))$ or $U_{q}^{\DrJ}(\wt{\ssl}(V))$, the target space can be reduced to the smaller superalgebra $\End(V_{q})[z,z^{-1}]$.
\end{Rem}

Consider the tensor product of evaluation modules $V_{q,u} \otimes V_{q,v} = (V_{q} \otimes V_{q}) \otimes_{\BC(q)} \BC(q)[u, u^{-1}, v, v^{-1}]$ and set $z \coloneqq u/v$.
Following~\cite[Theorem~A.18]{ht1}, the \emph{unitary affine $R$-matrix} $\ol{R}(z) \in \BC(q)(z) \otimes_{\BC(q)} \End(V_{q})^{\otimes 2}$ is defined by the explicit formula:
{\small\medmuskip=2mu\thickmuskip=3mu
\begin{equation}\label{eq:R-affine-A}
\begin{split}
  & (zq - q^{-1}) \ol{R}(z) \\
  &\coloneqq (z-1) \Big( \sum_{i,j = 1}^{N} q^{(\varepsilon_{i}, \varepsilon_{j})} E_{ii} \otimes E_{jj} + (q-q^{-1}) \sum_{i>j} (-1)^{\ol{j}} E_{ij} \otimes E_{ji} \Big) + (q-q^{-1}) \sum_{i,j = 1}^{N} (-1)^{\ol{j}} E_{ij} \otimes E_{ji}\\
  &= \sum_{i,j=1}^{N} \big(zq^{(\varepsilon_{i},\varepsilon_{j})} - q^{-(\varepsilon_{i},\varepsilon_{j})}\big) E_{ii} \otimes E_{jj} + z(q-q^{-1}) \sum_{i>j} (-1)^{\ol{j}} E_{ij} \otimes E_{ji} + (q-q^{-1}) \sum_{i<j} (-1)^{\ol{j}} E_{ij} \otimes E_{ji}\,.
\end{split}
\end{equation}}
When $(m,n) \neq (1,1),\,(2,2)$, as shown in~\cite[Theorem~A.18]{ht1}, the operator $\check{R}(u/v) \coloneqq \tau \circ \ol{R}(u/v)$ is a $U_{q}^{\DrJ,\ext}(\wh{\ssl}(V))$-module intertwiner $V_{q,u} \otimes V_{q,v} \to V_{q,v} \otimes V_{q,u}$ (after extending scalars to $\BC(q)(u,v)$):
\begin{equation}\label{eq:R-bar-intertwiner}
  \check{R}(u/v) \circ (\varrho_{u} \otimes \varrho_{v})\Delta(x) = (\varrho_{v} \otimes \varrho_{u})\Delta(x) \circ \check{R}(u/v) \qquad \forall\, x \in U_{q}^{\DrJ,\ext}(\wh{\ssl}(V))\,.
\end{equation}

\begin{Rem}\label{rem:R-unitary}
The factor $(zq - q^{-1})$ in~\eqref{eq:R-affine-A} is chosen to normalize $\ol{R}(z)$ so that it is \emph{unitary}:
\begin{equation}\label{eq:R-unitary}
  \ol{R}(z)\ol{R}_{21}(z^{-1}) = \ID = \ol{R}_{21}(z^{-1})\ol{R}(z)\,,
\end{equation}
with $\ol{R}_{21}(z)$ following the leg-numbering notation established in~\cite[Subsection~3.2]{ht2}.
For $(m,n) \neq (1,1),\,(2,2)$, relation~\eqref{eq:R-unitary} follows from~\eqref{eq:R-bar-intertwiner}:
after extending scalars of $V_{q,u} \otimes V_{q,v}$ from $\BC(q)[u, u^{-1}, v, v^{-1}]$ to $\BC(q)(u,v)$, the resulting superspace is generated over $\BC(q)(u,v)$ by $v_{1} \otimes v_{1}$ under the action of $U_{q}^{\DrJ}(\wt{\ssl}(V))$, while~\eqref{eq:R-bar-intertwiner} implies that the $\BC(q)(u,v)$-linear operator $\ol{R}_{21}(z^{-1})\ol{R}(z) = \check{R}(z^{-1})\check{R}(z)$ commutes with this action.
It therefore suffices to check by direct computation that $\ol{R}_{21}(z^{-1})\ol{R}(z)$ fixes $v_{1} \otimes v_{1}$, which yields $\ol{R}_{21}(z^{-1})\ol{R}(z) = \ID$.
Conjugating by $\tau$ and replacing $z$ with $z^{-1}$ then also gives $\ol{R}(z)\ol{R}_{21}(z^{-1}) = \ID$.
\end{Rem}

\begin{Rem}\label{rem:YBE}
We note that $\ol{R}(z)$ satisfies the parameter-dependent \emph{quantum Yang--Baxter equation}~\cite[Appendix~A]{ht1}:
\begin{equation}\label{eq:YBE}
  \ol{R}_{12}(u/v)\ol{R}_{13}(u/w)\ol{R}_{23}(v/w) = \ol{R}_{23}(v/w)\ol{R}_{13}(u/w)\ol{R}_{12}(u/v)\,.
\end{equation}
\end{Rem}

\begin{Rem}\label{rem:intertwiner-vs-universal-R}
While the intertwining property~\eqref{eq:R-bar-intertwiner}, unitarity~\eqref{eq:R-unitary}, and the Yang--Baxter equation~\eqref{eq:YBE} hold for all $(m,n) \neq (1,1),\,(2,2)$, the interpretation of $\ol{R}(z)$ and its relation to the universal $R$-matrix of $U_{q}^{\DrJ,\ext}(\wh{\ssl}(V))$ depend on $(m,n)$ as follows:
\begin{enumerate}[label=(\alph*),leftmargin=0.7cm]
  \item When $m \neq n$, the skew-pairing on $U_{q}^{\DrJ,\ext}(\wh{\ssl}(V))$ is non-degenerate by~\cite[Proposition~6.2.1, Theorem~6.8.2]{y}, see also Proposition~\ref{prop:DJ-double}(a).
  This endows $U_{q}^{\DrJ,\ext}(\wh{\ssl}(V))$ with a universal $R$-matrix $\fR$ whose evaluation $R(z) \coloneqq (\varrho_{u} \otimes \varrho_{v})\fR$ on $V_{q,u} \otimes V_{q,v}$ coincides with $\ol{R}(z)$ up to a scalar power series $f(z) \in \BC(q)[\![z]\!]^{\times}$, which we compute explicitly in Appendix~\ref{sec:prefactor}.
  \item When $m = n \geq 3$, the identity matrix $\ID$ lies in $\ssl(V)$ and satisfies $\mathrm{sTr}(\ID \cdot X) = 0$ for all $X \in \ssl(V)$, so the supertrace form on $\ssl(V)$ admits a nontrivial radical $\BC\ID$.
  Analogously, the skew-pairing on $U_{q}^{\DrJ,\ext}(\wh{\ssl}(V))$ is degenerate on the imaginary root spaces (cf.~\cite[Proposition~8.4.2]{y}), which prevents the construction of a universal $R$-matrix for $U_{q}^{\DrJ,\ext}(\wh{\ssl}(V))$.
  At the classical level, passing to the simple quotient $\psl(V) \coloneqq \ssl(V)/\BC\ID$ and its affinization $\wh{\psl}(V) \coloneqq \big(\psl(V) \otimes \BC[z,z^{-1}]\big) \oplus \BC c \oplus \BC d$ removes this degeneracy; at the quantum level, passing to the corresponding quantum affine superalgebra $U_{q}(\wh{\psl}(V))$ of type $A(m-1,m-1)^{(1)}$ (see~\cite[Section~8]{y}) restores a non-degenerate skew-pairing, but the evaluation representation $\varrho_{z}$ of $\uqasl$ does not factor through $U_{q}(\wh{\psl}(V))$.
  Consequently, $\ol{R}(z)$ is simply the normalized intertwiner~\eqref{eq:R-bar-intertwiner} rather than the evaluation of a universal $R$-matrix.
  \item When $(m,n) = (1,1)$, the Drinfeld--Jimbo quantum affine superalgebra is not defined in~\cite{y}, while for $(m,n) = (2,2)$ its presentation requires higher-order Serre relations beyond~\eqref{eq:q-affine-serre-rel-standard-1}--\eqref{eq:q-affine-serre-rel-standard-3} (see the Errata to~\cite{y}).
  Nevertheless, the explicit $R$-matrix formula~\eqref{eq:R-affine-A} still makes sense, and both unitarity~\eqref{eq:R-unitary} and the Yang--Baxter equation~\eqref{eq:YBE} remain valid and can be verified by direct computation.
\end{enumerate}
\end{Rem}


\subsection{RLL quantum affine superalgebras}\label{ssec:RLL-algebras}
\

Following the construction in~\cite{frt, rs}, we now define the $\RLL$-realization $U(\ol{R}(z))$ of the general linear quantum affine superalgebra, associated with the matrix $\ol{R}(z)$.
We employ the standard leg-numbering notation, see~\cite[Subsection~3.2]{ht2} for details.

Consider the free $\BC(q)$-superalgebra
\begin{equation*}
  \CT \coloneqq \BC(q) \big\langle \ell^{\pm}_{ij}[\mp r] \,,\, q^{\pm c} \,,\, q^{\pm d} \,\big|\, 1 \leq i,j \leq N\,, \; r \geq 0 \big\rangle
\end{equation*}
equipped with the $\wh{Q}$-grading
\begin{equation}\label{eq:uR-Q-grading}
  \deg(\ell^{\pm}_{ij}[\mp r]) = -\varepsilon_{i} + \varepsilon_{j} \mp r\delta\,,
  \qquad \deg(q^{\pm c}) = \deg(q^{\pm d}) = 0\,,
\end{equation}
and the compatible $\BZ_{2}$-grading via~\eqref{eq:affine-grading-compatible}:
\begin{equation*}
  \big|\ell^{\pm}_{ij}[\mp r]\big| = \ol{i} + \ol{j} = |E_{ij}| \,, \qquad \big|q^{\pm c}\big| = \big|q^{\pm d}\big| = \bbar{0} \,.
\end{equation*}
We organize these generators into generating series
\begin{equation*}
  \ell^{\pm}_{ij}(z) \coloneqq \sum_{r \geq 0} \ell^{\pm}_{ij}[\mp r] z^{\pm r} \in \CT[\![z^{\pm 1}]\!]
\end{equation*}
and matrices
\begin{equation*}
  L^{\pm}(z) \coloneqq \sum_{i,j=1}^{N} \ell^{\pm}_{ij}(z) \otimes E_{ij}
  \in \CT[\![z^{\pm 1}]\!] \otimes_{\BC(q)} \End(V_{q}) \,.
\end{equation*}

\begin{Def}\label{def:rll-algebra}
The $\BC(q)$-superalgebra $U(\ol{R}(z))$ is the quotient of $\CT$ by the following relations:
\begin{align}
  & q^{\pm c} q^{\mp c} = 1\,, \qquad q^{\pm c} \;\; \textrm{central}\,, \label{eq:gl-rtt-center-rel}\\
  & q^{\pm d} q^{\mp d} = 1\,, \qquad q^{d} \ell^{\pm}_{ij}[\mp r] q^{-d} = q^{\mp r} \ell^{\pm}_{ij}[\mp r] \quad (1 \leq i,j \leq N\,, \; r \geq 0)\,, \label{eq:gl-rtt-degree-rel}\\
  & \ell^{+}_{ij}[0] = \ell^{-}_{ji}[0] = 0 \quad (1 \leq j < i \leq N)\,, \qquad
    \ell^{\pm}_{ii}[0] \ell^{\mp}_{ii}[0] = 1 \quad (1 \leq i \leq N)\,, \label{eq:gl-rtt-diag-rel}
\end{align}
together with all matrix coefficients in $\CT$ of the following matrix relations:
\begin{align}
  \ol{R}_{12}(u/v)L^{\pm}_{1}(u)L^{\pm}_{2}(v) &= L^{\pm}_{2}(v)L^{\pm}_{1}(u)\ol{R}_{12}(u/v)\,,
    \label{eq:gl-rtt-rel-1} \\
  \ol{R}_{12}(q^{c}u/v)L^{+}_{1}(u)L^{-}_{2}(v) &= L^{-}_{2}(v)L^{+}_{1}(u)\ol{R}_{12}(q^{-c}u/v)\,.
    \label{eq:gl-rtt-rel-2}
\end{align}
We also denote by $U'(\ol{R}(z)) \subset U(\ol{R}(z))$ the subalgebra without the degree operator $q^{\pm d}$.
\end{Def}

\begin{Rem}\label{rem:expansion-convention}
Throughout the paper, in each formal-series identity involving rational functions of $u/v$ (or $z/w$), all rational functions in the identity are expanded in a common direction (in $u/v$ or $v/u$) so that all products are well-defined and compatible with the powers on both sides (e.g.\ in $u/v$ in~\eqref{eq:gl-rtt-rel-2}).
Whenever both directions are possible (as in~\eqref{eq:gl-rtt-rel-1}), they yield equivalent relations.
\end{Rem}

\begin{Rem}\label{rem:L-invertible}
\begin{enumerate}[label=(\alph*),leftmargin=0.7cm]
  \item As $\ol{R}(z)$ is of $\wh{Q}$-degree zero, the relations~\eqref{eq:gl-rtt-center-rel}--\eqref{eq:gl-rtt-rel-2} are $\wh{Q}$-homogeneous, and~\eqref{eq:uR-Q-grading} indeed defines a $\wh{Q}$-grading on $U(\ol{R}(z))$.

  \item Relations~\eqref{eq:gl-rtt-diag-rel} imply that the matrices $L^{\pm}[0] \coloneqq \sum_{i,j=1}^{N} \ell^{\pm}_{ij}[0] \otimes E_{ij}$ are upper and lower triangular, respectively, with invertible diagonal entries.
  Consequently, $L^{\pm}(z)$ are invertible in $U(\ol{R}(z))[\![z^{\pm 1}]\!] \otimes \End(V_{q})$.
\end{enumerate}
\end{Rem}

Furthermore, following~\cite{rs}, the superalgebra $U(\ol{R}(z))$ is naturally endowed with the structure of a $\wh{Q}$-graded Hopf superalgebra.
The comultiplication $\Delta$ and the counit $\epsilon$ are determined by the following formulas:
\begin{equation}\label{eq:affine-gl-rtt-coalg}
\begin{gathered}
  \Delta(L^{+}(z)) = L^{+}_{(1)}(z) L^{+}_{(2)}(z q^{-c_{(1)}}) \,, \qquad
  \Delta(L^{-}(z)) = L^{-}_{(1)}(z q^{-c_{(2)}}) L^{-}_{(2)}(z) \,, \\
  \epsilon(L^{\pm}(z)) = \ID \in \End(V_{q}) \,,
\end{gathered}
\end{equation}
where $q^{\pm c_{(1)}} \coloneqq q^{\pm c} \otimes 1$ and $q^{\pm c_{(2)}} \coloneqq 1 \otimes q^{\pm c}$ (cf.~\cite[Subsection~3.2]{ht2}).
Component-wise, this can be written on the individual generators as:
\begin{equation}\label{eq:affine-gl-rtt-coalg-component}
\begin{split}
  \Delta(\ell^{+}_{ij}[-r]) &= \sum_{a=1}^{N} \sum_{r'=0}^{r} (-1)^{(\ol{i}+\ol{a})(\ol{a}+\ol{j})} \ell^{+}_{ia}[-r'] q^{-(r-r')c} \otimes \ell^{+}_{aj}[-(r-r')] \,, \\
  \Delta(\ell^{-}_{ij}[r]) &= \sum_{a=1}^{N} \sum_{r'=0}^{r} (-1)^{(\ol{i}+\ol{a})(\ol{a}+\ol{j})} \ell^{-}_{ia}[r'] \otimes q^{r' c} \ell^{-}_{aj}[r-r'] \,, \\
  \epsilon(\ell^{\pm}_{ij}[\mp r]) &= \delta_{r0}\delta_{ij} \,,
\end{split}
\end{equation}
for all $1 \leq i,j \leq N$ and $r \geq 0$.
The central element $q^{\pm c}$ and the degree operator $q^{\pm d}$ are defined to be group-like:
\begin{equation*}
  \Delta(q^{\pm c}) = q^{\pm c} \otimes q^{\pm c} \,,\quad \epsilon(q^{\pm c}) = 1 \,,\qquad \Delta(q^{\pm d}) = q^{\pm d} \otimes q^{\pm d} \,,\quad \epsilon(q^{\pm d}) = 1 \,.
\end{equation*}
The antipode $S$ is uniquely determined by $S(q^{\pm c}) = q^{\mp c}$ and $S(q^{\pm d}) = q^{\mp d}$, together with the following:
\begin{equation}\label{eq:affine-gl-rtt-antipode}
  S(L^{\pm}(z)) = \big(L^{\pm}(z q^{c})\big)^{-1} \quad\in\quad U(\ol{R}(z))[\![z^{\pm 1}]\!] \otimes \End(V_{q}) \,.
\end{equation}

\begin{Rem}\label{rem:RLL-involution}
Recall the \emph{supertranspose} $\st \colon \End(V_{q}) \to \End(V_{q})$, defined on the elementary matrices by
\begin{equation}\label{eq:supertranspose}
  (E_{ij})^{\st} \coloneqq (-1)^{\ol{j}(\ol{i}+\ol{j})} E_{ji} \qquad \forall\, 1 \leq i,j \leq N \,,
\end{equation}
which induces the partial supertransposes $\st_{a}$ on the $a$-th factor of $\End(V_{q})^{\otimes s}$ ($1 \leq a \leq s$) and the \emph{full supertranspose} $\st \coloneqq \st_{1} \cdots \st_{s}$.
Analogously to the finite setup~\cite[Remark~3.9]{ht2}, the following assignment yields a Hopf superalgebra isomorphism:
\begin{equation*}
  \omega_{R}\colon U(\ol{R}(z)) \iso U(\ol{R}(z))^{\copp} \,, \qquad
  \left\{
  \begin{aligned}
    L^{\pm}(z) &\mapsto \Theta^{-1}\big(L^{\mp}(z^{-1})\big)^{\st}\Theta \,, \\
    q^{\pm c} &\mapsto q^{\mp c} \,, \\
    q^{\pm d} &\mapsto q^{\mp d} \,,
  \end{aligned}
  \right.
\end{equation*}
where $\Theta = \sum_{i=1}^{N} q^{(\varepsilon_{i},\varepsilon_{i})/2} E_{ii}$.
Indeed, direct computation using formula~\eqref{eq:R-affine-A} shows that
\begin{equation}\label{eq:R-bar-st}
  \big(\ol{R}_{12}(z)\big)^{\st} = \ol{R}_{21}(z) = \Theta_{1}\Theta_{2} \cdot \ol{R}_{21}(z) \cdot (\Theta_{1}\Theta_{2})^{-1} \,.
\end{equation}
Applying the full supertranspose to~\eqref{eq:gl-rtt-rel-2} and using $(XY)^{\st} = (-1)^{|X||Y|} Y^{\st}X^{\st}$ for homogeneous matrices with supercommuting entries (cf.~\cite[(3.20)]{ht2}) together with $|\ol{R}_{12}(z)| = |L^{\pm}(z)| = \bbar{0}$, we obtain
\begin{equation*}
  \big(L^{+}_{1}(u)L^{-}_{2}(v)\big)^{\st} \big(\ol{R}_{12}(q^{c}u/v)\big)^{\st}
  = \big(\ol{R}_{12}(q^{-c}u/v)\big)^{\st} \big(L^{-}_{2}(v)L^{+}_{1}(u)\big)^{\st} \,.
\end{equation*}
Using~\eqref{eq:R-bar-st} and expanding the supertransposes of the products (cf.~\cite[(3.23)]{ht2}) then yields
\begin{equation*}
  \big(L^{+}_{1}(u)\big)^{\st}\big(L^{-}_{2}(v)\big)^{\st} \Theta_{1}\Theta_{2} \ol{R}_{21}(q^{c}u/v) (\Theta_{1}\Theta_{2})^{-1}
  = \Theta_{1}\Theta_{2} \ol{R}_{21}(q^{-c}u/v) (\Theta_{1}\Theta_{2})^{-1} \big(L^{-}_{2}(v)\big)^{\st}\big(L^{+}_{1}(u)\big)^{\st} \,.
\end{equation*}
Conjugating both sides by $(\Theta_{1}\Theta_{2})^{-1}$ gives
\begin{align*}
  &\big(\Theta_{1}^{-1}(L^{+}_{1}(u))^{\st}\Theta_{1}\big) \big(\Theta_{2}^{-1}(L^{-}_{2}(v))^{\st}\Theta_{2}\big) \ol{R}_{21}(q^{c}u/v) \\
  &\qquad = \ol{R}_{21}(q^{-c}u/v) \big(\Theta_{2}^{-1}(L^{-}_{2}(v))^{\st}\Theta_{2}\big) \big(\Theta_{1}^{-1}(L^{+}_{1}(u))^{\st}\Theta_{1}\big) \,,
\end{align*}
and applying the permutation operator $\tau_{12}$ to both sides then yields
\begin{align*}
  &\big(\Theta_{2}^{-1}(L^{+}_{2}(u))^{\st}\Theta_{2}\big) \big(\Theta_{1}^{-1}(L^{-}_{1}(v))^{\st}\Theta_{1}\big) \ol{R}_{12}(q^{c}u/v) \\
  &\qquad = \ol{R}_{12}(q^{-c}u/v) \big(\Theta_{1}^{-1}(L^{-}_{1}(v))^{\st}\Theta_{1}\big) \big(\Theta_{2}^{-1}(L^{+}_{2}(u))^{\st}\Theta_{2}\big) \,.
\end{align*}
Finally, substituting $(u,v) \mapsto (v^{-1}, u^{-1})$ gives
\begin{align*}
  &\big(\Theta_{2}^{-1}(L^{+}_{2}(v^{-1}))^{\st}\Theta_{2}\big) \big(\Theta_{1}^{-1}(L^{-}_{1}(u^{-1}))^{\st}\Theta_{1}\big) \ol{R}_{12}(q^{c}u/v) \\
  &\qquad = \ol{R}_{12}(q^{-c}u/v) \big(\Theta_{1}^{-1}(L^{-}_{1}(u^{-1}))^{\st}\Theta_{1}\big) \big(\Theta_{2}^{-1}(L^{+}_{2}(v^{-1}))^{\st}\Theta_{2}\big) \,,
\end{align*}
which coincides with the image of~\eqref{eq:gl-rtt-rel-2} under $\omega_{R}$.
The verification for~\eqref{eq:gl-rtt-rel-1} is analogous, and compatibility with~\eqref{eq:gl-rtt-center-rel}--\eqref{eq:gl-rtt-diag-rel} is immediate.
Moreover, by~\eqref{eq:affine-gl-rtt-coalg} and~\cite[(3.20)]{ht2}, we have
\begin{align*}
  \Delta\big(\Theta^{-1}(L^{-}(z^{-1}))^{\st}\Theta\big)
  &= \Theta^{-1}\big(L^{-}_{(1)}(z^{-1} q^{-c_{(2)}}) L^{-}_{(2)}(z^{-1})\big)^{\st}\Theta \\
  &= \Theta^{-1}\big(L^{-}_{(2)}(z^{-1})\big)^{\st}\Theta \cdot \Theta^{-1}\big(L^{-}_{(1)}(z^{-1} q^{-c_{(2)}})\big)^{\st}\Theta
  = (\omega_{R} \otimes \omega_{R})\Delta^{\copp}\big(L^{+}(z)\big) \,, \\
  \Delta\big(\Theta^{-1}(L^{+}(z^{-1}))^{\st}\Theta\big)
  &= \Theta^{-1}\big(L^{+}_{(1)}(z^{-1}) L^{+}_{(2)}(z^{-1} q^{-c_{(1)}})\big)^{\st}\Theta \\
  &= \Theta^{-1}\big(L^{+}_{(2)}(z^{-1} q^{-c_{(1)}})\big)^{\st}\Theta \cdot \Theta^{-1}\big(L^{+}_{(1)}(z^{-1})\big)^{\st}\Theta
  = (\omega_{R} \otimes \omega_{R})\Delta^{\copp}\big(L^{-}(z)\big) \,,
\end{align*}
showing that $\omega_{R}$ is a Hopf superalgebra isomorphism.
Furthermore, on the subalgebras introduced below, $\omega_{R}$ restricts to superbialgebra isomorphisms $U^{\pm}(\ol{R}(z)) \iso U^{\mp}(\ol{R}(z))^{\copp}$ and Hopf superalgebra isomorphisms $U^{\geq}(\ol{R}(z)) \iso U^{\leq}(\ol{R}(z))^{\copp}$ and $U^{\leq}(\ol{R}(z)) \iso U^{\geq}(\ol{R}(z))^{\copp}$.
\end{Rem}

\begin{Def}\label{def:RLL-Borels}
\begin{enumerate}[label=(\alph*),leftmargin=0.7cm]
  \item Let $U^{+}(\ol{R}(z))$ and $U^{-}(\ol{R}(z))$ be the subalgebras of $U(\ol{R}(z))$ generated respectively by $\{\ell^{+}_{ij}[-r] \mid 1 \leq i, j \leq N, \, r \geq 0\} \cup \{q^{-c}, q^{-d}\}$ and $\{\ell^{-}_{ij}[r] \mid 1 \leq i, j \leq N, \, r \geq 0\} \cup \{q^{c}, q^{d}\}$.
  By~\eqref{eq:affine-gl-rtt-coalg-component}, $U^{+}(\ol{R}(z))$ and $U^{-}(\ol{R}(z))$ are subbialgebras of $U(\ol{R}(z))$.
  \item The \emph{Borel subalgebras} $U^{\geq}(\ol{R}(z))$ and $U^{\leq}(\ol{R}(z))$ are the subalgebras of $U(\ol{R}(z))$ generated respectively by $U^{+}(\ol{R}(z)) \cup \{\ell^{-}_{kk}[0]\}_{k=1}^{N} \cup \{q^{c}, q^{d}\}$ and $U^{-}(\ol{R}(z)) \cup \{\ell^{+}_{kk}[0]\}_{k=1}^{N} \cup \{q^{-c}, q^{-d}\}$.
  Since $L^{+}(z q^{c})$ and $L^{-}(z q^{c})$ are invertible in $U^{\geq}(\ol{R}(z))[\![z]\!] \otimes \End(V_{q})$ and $U^{\leq}(\ol{R}(z))[\![z^{-1}]\!] \otimes \End(V_{q})$, respectively, $U^{\geq}(\ol{R}(z))$ and $U^{\leq}(\ol{R}(z))$ are closed under the antipode~\eqref{eq:affine-gl-rtt-antipode} and thus form Hopf subalgebras of $U(\ol{R}(z))$.
\end{enumerate}
\end{Def}

\begin{Rem}\label{rem:finite-RLL-subalgebra}
Recall the finite $A$-type $R$-matrix $R$ from~\cite[(3.5)]{ht2}:
\begin{equation*}
  R = q^{-1}\ol{R}(0) = \sum_{i,j=1}^{N} q^{-(\varepsilon_i, \varepsilon_j)} E_{ii} \otimes E_{jj} - (q - q^{-1}) \sum_{i < j} (-1)^{\ol{j}} E_{ij} \otimes E_{ji}\,.
\end{equation*}
Evaluating the zero-mode components ($u = 0$ or $v = \infty$) in~\eqref{eq:gl-rtt-rel-1}--\eqref{eq:gl-rtt-rel-2} and~\eqref{eq:affine-gl-rtt-coalg} yields a canonical Hopf superalgebra homomorphism from the finite $\RLL$-realization $U(R)$ of~\cite[Section~3]{ht2} onto the ``zero-mode'' subalgebra of $U'(\ol{R}(z))$ (and of $U(\ol{R}(z))$) generated by $\{\ell^{+}_{ij}[0], \ell^{-}_{ji}[0]\}_{1 \leq i \leq j \leq N}$ (note that the $Q$-grading~\eqref{eq:uR-Q-grading} at $r = 0$ is opposite to that of~\cite[Subsection~3.3]{ht2}, matching the UDL Gauss decomposition used in Section~\ref{sec:Dr-to-RLL}).
Specializing $u=0$, $v = \infty$ in the first formula of~\eqref{eq:RLL-pairing-gen} and using $q^{-1}\ol{R}(0) = R$, this homomorphism is compatible with the finite skew-pairing of~\cite[Proposition~3.10(a), Remark~3.13]{ht2} and the affine skew-pairing $(\cdot,\cdot)_{\ol{R}}$ of Corollary~\ref{cor:RLL-subalgebras-abstract}(b).
Therefore, the injectivity of the above homomorphism follows from the non-degeneracy of the finite skew-pairing (established via~\cite[Proposition~2.11(a), Theorem~3.21]{ht2}), so this ``zero-mode'' subalgebra is canonically isomorphic to $U(R)$.
\end{Rem}


\subsection{Drinfeld quantum affine superalgebras}\label{ssec:A-Dr}
\

We now introduce the (new) Drinfeld realization of the general linear quantum affine superalgebra associated with the unitary $R$-matrix $\ol{R}(z)$, and then define its special linear subalgebra.
For each $0 \leq i \leq N$, set $r_{i} \coloneqq \sum_{k=1}^{i} (\varepsilon_{k}, \varepsilon_{k}) \in \BZ$ (with $r_{0} \coloneqq 0$, so that $r_{a} - r_{a-1} = (\varepsilon_{a}, \varepsilon_{a}) = (-1)^{\ol{a}}$ for $1 \leq a \leq N$ and $r_{N} = m - n$).

\begin{Def}\label{def:Dr-affine-gl-unitary}
The \emph{Drinfeld general linear quantum affine superalgebra} $U_{q}^{\ol{\Dr}}(\wh{\gl}(V))$ associated with $\ol{R}(z)$ is the $\BC(q)$-superalgebra generated by
\begin{equation*}
  \big\{ x_{i,r}^{\pm} \,\big|\, 1 \leq i < N\,,\, r \in \BZ \big\} \cup \big\{ K_{a,\pm m}^{\pm} \,\big|\, 1 \leq a \leq N\,,\, m \geq 0 \big\} \cup \big\{ q^{\pm c}\,, q^{\pm d} \big\}\,,
\end{equation*}
equipped with the $\wh{Q}$-grading $\deg(x_{i,r}^{\pm}) = \pm \alpha_{i} + r\delta$, $\deg(K_{a,\pm m}^{\pm}) = \pm m\delta$, $\deg(q^{\pm c}) = \deg(q^{\pm d}) = 0$, and the compatible $\BZ_{2}$-grading via~\eqref{eq:affine-grading-compatible}.
Assembling these generators into the formal currents
\begin{equation*}
  x_{i}^{\pm}(z) \coloneqq \sum_{r \in \BZ} x_{i,r}^{\pm} z^{-r} \,,\qquad
  K_{a}^{\pm}(z) \coloneqq \sum_{m \geq 0} K_{a,\pm m}^{\pm} z^{\mp m} \,,
\end{equation*}
and setting $\delta(z) \coloneqq \sum_{r \in \BZ} z^{r}$, the defining relations are (for all $1 \leq a,b \leq N$ and $1 \leq i,j < N$):
\begin{align}
  & q^{\pm c} \text{ central} \,,\qquad q^{\pm c} q^{\mp c} = 1 \,,\qquad q^{\pm d} q^{\mp d} = 1 \,,\qquad K_{a,0}^{\pm} K_{a,0}^{\mp} = 1 \,, \label{eq:Dr-gl-cd-rel}\\
  & q^{d} x_{i}^{\pm}(z) q^{-d} = x_{i}^{\pm}(zq^{-1}) \,,\qquad q^{d} K_{a}^{\pm}(z) q^{-d} = K_{a}^{\pm}(zq^{-1}) \,, \label{eq:Dr-gl-d-rel}\\
  & K_{a}^{\pm}(z)K_{b}^{\pm}(w) = K_{b}^{\pm}(w)K_{a}^{\pm}(z) \,, \label{eq:Dr-gl-kk-same}\\
  & \frac{q^{(\varepsilon_{a},\varepsilon_{b})}q^{\mp c}\frac{z}{w} - q^{-(\varepsilon_{a},\varepsilon_{b})}}{q \cdot q^{\mp c}\frac{z}{w} - q^{-1}} K_{b}^{\pm}(z)K_{a}^{\mp}(w)
    = \frac{q^{(\varepsilon_{a},\varepsilon_{b})}q^{\pm c}\frac{z}{w} - q^{-(\varepsilon_{a},\varepsilon_{b})}}{q \cdot q^{\pm c}\frac{z}{w} - q^{-1}} K_{a}^{\mp}(w)K_{b}^{\pm}(z) \quad (a \leq b) \,, \label{eq:Dr-gl-kk-opp}\\
  & K_{a}^{+}(z)^{-1}x_{i}^{+}(w)K_{a}^{+}(z)
    = \frac{q^{-(\varepsilon_{a},\alpha_{i})}\frac{zq^{r_{i}}}{w} - q^{(\varepsilon_{a},\alpha_{i})}}{\frac{zq^{r_{i}}}{w} - 1} x_{i}^{+}(w) \,, \label{eq:Dr-gl-kplus-e}\\
  & K_{a}^{-}(z)^{-1}x_{i}^{+}(w)K_{a}^{-}(z)
    = \frac{q^{-(\varepsilon_{a},\alpha_{i})}q^{-c}\frac{zq^{r_{i}}}{w} - q^{(\varepsilon_{a},\alpha_{i})}}{q^{-c}\frac{zq^{r_{i}}}{w} - 1} x_{i}^{+}(w) \,, \label{eq:Dr-gl-kminus-e}\\
  & K_{a}^{+}(z)x_{i}^{-}(w)K_{a}^{+}(z)^{-1}
    = \frac{q^{-(\varepsilon_{a},\alpha_{i})}q^{-c}\frac{zq^{r_{i}}}{w} - q^{(\varepsilon_{a},\alpha_{i})}}{q^{-c}\frac{zq^{r_{i}}}{w} - 1} x_{i}^{-}(w) \,, \label{eq:Dr-gl-kplus-f}\\
  & K_{a}^{-}(z)x_{i}^{-}(w)K_{a}^{-}(z)^{-1}
    = \frac{q^{-(\varepsilon_{a},\alpha_{i})}\frac{zq^{r_{i}}}{w} - q^{(\varepsilon_{a},\alpha_{i})}}{\frac{zq^{r_{i}}}{w} - 1} x_{i}^{-}(w) \,, \label{eq:Dr-gl-kminus-f}\\
  & \left(\frac{z}{w} - q^{\pm a_{ij}}\right) x_{i}^{\pm}(z) x_{j}^{\pm}(w)
    = (-1)^{|x_{i,0}^{\pm}||x_{j,0}^{\pm}|} \left(q^{\pm a_{ij}}\frac{z}{w} - 1\right) x_{j}^{\pm}(w) x_{i}^{\pm}(z) \,, \label{eq:Dr-vertex}\\
  &\begin{aligned}
    [x_{i}^{+}(z), x_{j}^{-}(w)]
      = \frac{\delta_{ij}}{q-q^{-1}} \Big( &\delta(q^{-c}z/w) K_{i}^{+}(zq^{-r_{i}})K_{i+1}^{+}(zq^{-r_{i}})^{-1} \\
      &- \delta(q^{c}z/w) K_{i}^{-}(wq^{-r_{i}})K_{i+1}^{-}(wq^{-r_{i}})^{-1} \Big)
  \end{aligned} \label{eq:Dr-gl-ef}
\end{align}
(with rational functions expanded according to Remark~\ref{rem:expansion-convention}), together with the Serre relations:
\begin{align}
  & [\![ x_{i}^{\pm}(z), x_{j}^{\pm}(w) ]\!]_{q} = 0 \qquad \text{if \ } a_{ij} = 0 \,, \label{eq:Dr-serre-1}\\
  & \mathrm{Sym}_{z_{1}, z_{2}} \, [\![ x_{i}^{\pm}(z_{1}), [\![ x_{i}^{\pm}(z_{2}), x_{j}^{\pm}(w) ]\!]_{q} ]\!]_{q} = 0 \qquad \text{if \ } j = i \pm 1 \text{ \ and \ } \alpha_{i} \in \Phi_{\bbar{0}} \,, \label{eq:Dr-serre-2}\\
  &\begin{aligned}
    &\mathrm{Sym}_{z_{1}, z_{2}} \, [\![ [\![ [\![ x_{i-1}^{\pm}(w_{i-1}), x_{i}^{\pm}(z_{1}) ]\!]_{q}, x_{i+1}^{\pm}(w_{i+1}) ]\!]_{q}, x_{i}^{\pm}(z_{2}) ]\!]_{q} = 0 \\
    &\hspace{190pt} \text{if \ } 2 \leq i \leq N-2 \text{ \ and \ } \alpha_{i} \in \Phi_{\bbar{1}} \,.
  \end{aligned} \label{eq:Dr-serre-3}
\end{align}
We denote by $U_{q}^{\ol{\Dr}}(\wt{\gl}(V))$ the subalgebra without the degree operator $q^{\pm d}$.
\end{Def}

\begin{Rem}\label{rem:Dr-vertex-props}
\begin{enumerate}[label=(\alph*),leftmargin=0.7cm]
  \item Since $a_{ij} = a_{ji}$, relation~\eqref{eq:Dr-vertex} for $(i, j)$ is equivalent to that for $(j, i)$ upon swapping $z \leftrightarrow w$.
  \item When $a_{ij} = 0$, relation~\eqref{eq:Dr-vertex} reduces to $(z/w - 1)[x_{i}^{\pm}(z), x_{j}^{\pm}(w)] = 0$, which is directly implied by the degree-$2$ Serre relation~\eqref{eq:Dr-serre-1}.
  However,~\eqref{eq:Dr-vertex} alone does not imply~\eqref{eq:Dr-serre-1}
  (for example, $(z/w - 1)\delta(z/w) = 0$).
\end{enumerate}
\end{Rem}

\begin{Rem}\label{rem:Dr-serre-1-sym}
When $i = j$ and $\alpha_{i} \in \Phi_{\bbar{1}}$ (so $a_{ii} = 0$),~\eqref{eq:Dr-serre-1} is equivalent to the symmetrized relation $\mathrm{Sym}_{z,w} \, [\![ x_{i}^{\pm}(z), x_{i}^{\pm}(w) ]\!]_{q} = 0$.
\end{Rem}

\begin{Rem}\label{rem:Dr-opposite-q-commutator}
Replacing $[\![ -,- ]\!]_{q}$ with $[\![ -,- ]\!]_{q^{-1}}$ in the Serre relations~\eqref{eq:Dr-serre-1}--\eqref{eq:Dr-serre-3} yields an equivalent set of defining relations for $U_{q}^{\ol{\Dr}}(\wh{\gl}(V))$;
the verification is analogous to Remark~\ref{rem:opposite-q-commutator} (using $\mathrm{Sym}_{z_{1}, z_{2}}$ together with~\eqref{eq:Dr-serre-1}).
\end{Rem}

\begin{Rem}\label{rem:Dr-Serre-general-parity}
Analogously to Remark~\ref{rem:DJ-Serre-general-parity}, the Serre relations~\eqref{eq:Dr-serre-2} and~\eqref{eq:Dr-serre-3} in fact hold for all parities of $\alpha_{i}$, for both $[\![ -,- ]\!]_{q}$ and $[\![ -,- ]\!]_{q^{-1}}$, and with $x_{i-1}^{\pm}(w_{i-1}), x_{i+1}^{\pm}(w_{i+1})$ interchanged in~\eqref{eq:Dr-serre-3}.
The verification is identical to that in Remark~\ref{rem:DJ-Serre-general-parity} upon symmetrizing in $z_{1}, z_{2}$.
\end{Rem}

Let $U_{q}^{\ol{\Dr},>}$, $U_{q}^{\ol{\Dr},<}$, and $U_{q}^{\ol{\Dr},0}$ denote the subalgebras of $U_{q}^{\ol{\Dr}}(\wh{\gl}(V))$ generated by $\{x_{i,r}^{+}\}_{1 \leq i < N}^{r \in \BZ}$, $\{x_{i,r}^{-}\}_{1 \leq i < N}^{r \in \BZ}$, and $\{K_{a,\pm m}^{\pm}\}_{1 \leq a \leq N}^{m \geq 0} \cup \{q^{\pm c}, q^{\pm d}\}$, respectively.
Analogously to Proposition~\ref{prop:affine-DJ-tri-decomp}, the superalgebra $U_{q}^{\ol{\Dr}}(\wh{\gl}(V))$ admits the following \emph{triangular decomposition} (cf.~\cite{he} for the non-super setup, while a general shuffle approach is presented in~\cite{nt}):

\begin{Prop}\label{prop:Dr-gl-tri-decomp}
\begin{enumerate}[label=(\alph*),leftmargin=0.7cm]
  \item Multiplication induces an isomorphism of $\wh{Q}$-graded superspaces:
  \begin{equation}\label{eq:Dr-gl-tri-decomp}
    U_{q}^{\ol{\Dr},<} \otimes U_{q}^{\ol{\Dr},0} \otimes U_{q}^{\ol{\Dr},>} \iso U_{q}^{\ol{\Dr}}(\wh{\gl}(V)) \,.
  \end{equation}
  \item The subalgebras $U_{q}^{\ol{\Dr},>}$ and $U_{q}^{\ol{\Dr},<}$ are isomorphic to the abstract $\BC(q)$-superalgebras generated by $\{x_{i,r}^{+}\}_{1 \leq i < N}^{r \in \BZ}$ and $\{x_{i,r}^{-}\}_{1 \leq i < N}^{r \in \BZ}$, respectively, subject solely to~\eqref{eq:Dr-vertex} and~\eqref{eq:Dr-serre-1}--\eqref{eq:Dr-serre-3}, while $U_{q}^{\ol{\Dr},0}$ is presented by~\eqref{eq:Dr-gl-cd-rel}--\eqref{eq:Dr-gl-kk-opp}.
\end{enumerate}
\end{Prop}

Since $K_{a,0}^{\pm}$ are invertible, $U_{q}^{\ol{\Dr}}(\wh{\gl}(V))$ is equivalently generated by $\{x_{i,r}^{\pm}\}_{1 \leq i < N}^{r \in \BZ}$, $\{K_{a,0}^{\pm}\}_{a=1}^{N}$, $\{q^{\pm c}, q^{\pm d}\}$, and the \emph{logarithmic} modes $\{H_{a,\pm m}\}_{1 \leq a \leq N}^{m \geq 1}$ defined by
\begin{equation*}
  K_{a}^{\pm}(z) = K_{a,0}^{\pm} \exp\left(\pm (q - q^{-1}) \sum_{m \geq 1} H_{a,\pm m} z^{\mp m}\right) \,.
\end{equation*}
Taking logarithms in~\eqref{eq:Dr-gl-d-rel}--\eqref{eq:Dr-gl-kminus-f}, these relations are equivalent to the commutativity of $\{K_{a,0}^{\pm}\}_{a=1}^{N}$ with all $K_{b,0}^{\pm}$ and $H_{b,\pm m}$, the degree relations
\begin{equation*}
  q^{d} x_{i}^{\pm}(z) q^{-d} = x_{i}^{\pm}(zq^{-1}) \,, \quad
  q^{d} K_{a,0}^{\pm} q^{-d} = K_{a,0}^{\pm} \,, \quad
  q^{d} H_{a,\pm m} q^{-d} = q^{\pm m} H_{a,\pm m} \,,
\end{equation*}
together with (for all $m, n \geq 1$):
\begin{align}
  & [H_{a,m}, H_{b,n}] = [H_{a,-m}, H_{b,-n}] = 0 \qquad (1 \leq a,b \leq N) \,, \label{eq:Dr-gl-log-same}\\
  & [H_{a,m}, H_{b,-n}] = \delta_{mn} \frac{1 - q^{2m}}{m(q-q^{-1})^{2}} (q^{mc} - q^{-mc}) \qquad (1 \leq a < b \leq N) \,, \label{eq:Dr-gl-log-opp-1}\\
  & [H_{b,m}, H_{a,-n}] = \delta_{mn} \frac{q^{-2m} - q^{-2m(\varepsilon_{a},\varepsilon_{b})}}{m(q-q^{-1})^{2}} (q^{mc} - q^{-mc}) \qquad (1 \leq a \leq b \leq N) \,, \label{eq:Dr-gl-log-opp-2}\\
  & K_{a,0}^{\pm} x_{i}^{+}(w) (K_{a,0}^{\pm})^{-1} = q^{\pm (\varepsilon_{a},\alpha_{i})} x_{i}^{+}(w) \,, \qquad
    K_{a,0}^{\pm} x_{i}^{-}(w) (K_{a,0}^{\pm})^{-1} = q^{\mp (\varepsilon_{a},\alpha_{i})} x_{i}^{-}(w) \,, \label{eq:Dr-gl-k0-ef}\\
  & [H_{a,m}, x_{i}^{+}(w)] = \frac{q^{2m(\varepsilon_{a},\alpha_{i})} - 1}{m(q - q^{-1})} q^{-m r_{i}} w^{m} x_{i}^{+}(w) \,, \label{eq:Dr-gl-log-hp-e}\\
  & [H_{a,-m}, x_{i}^{+}(w)] = \frac{1 - q^{-2m(\varepsilon_{a},\alpha_{i})}}{m(q - q^{-1})} q^{m r_{i}} q^{-mc} w^{-m} x_{i}^{+}(w) \,, \label{eq:Dr-gl-log-hm-e}\\
  & [H_{a,m}, x_{i}^{-}(w)] = -\frac{q^{2m(\varepsilon_{a},\alpha_{i})} - 1}{m(q - q^{-1})} q^{-m r_{i}} q^{mc} w^{m} x_{i}^{-}(w) \,, \label{eq:Dr-gl-log-hp-f}\\
  & [H_{a,-m}, x_{i}^{-}(w)] = -\frac{1 - q^{-2m(\varepsilon_{a},\alpha_{i})}}{m(q - q^{-1})} q^{m r_{i}} w^{-m} x_{i}^{-}(w) \,. \label{eq:Dr-gl-log-hm-f}
\end{align}

Inside $U_{q}^{\ol{\Dr}}(\wh{\gl}(V))$, we define the Cartan currents ($1 \leq i < N$):
\begin{equation}\label{eq:Dr-sl-cartan-def}
  k_{i}^{\pm}(z) = \sum_{m \geq 0} k_{i,\pm m}^{\pm} z^{\mp m} \coloneqq K_{i}^{\pm}(zq^{-r_{i}}) K_{i+1}^{\pm}(zq^{-r_{i}})^{-1} \,,
\end{equation}
and their \emph{logarithmic} modes $\{h_{i,\pm m} \mid 1 \leq i < N,\, m \geq 1\}$ via
\begin{equation}\label{eq:Dr-sl-log-def}
  k_{i}^{\pm}(z) = k_{i,0}^{\pm} \exp\left(\pm (q - q^{-1}) \sum_{m \geq 1} h_{i,\pm m} z^{\mp m}\right) \,,
\end{equation}
so that $h_{i,\pm m} = q^{\pm m r_{i}} (H_{i,\pm m} - H_{i+1,\pm m})$ and $k_{i,0}^{\pm} = K_{i,0}^{\pm} K_{i+1,0}^{\mp}$.

\begin{Def}\label{def:Dr-affine-sl}
\begin{enumerate}[label=(\alph*),leftmargin=0.7cm]
  \item The \emph{Drinfeld special linear quantum affine superalgebra} $U_{q}^{\Dr}(\wh{\ssl}(V))$ is the subalgebra of $U_{q}^{\ol{\Dr}}(\wh{\gl}(V))$ generated by $\{x_{i,r}^{\pm}, k_{i,\pm m}^{\pm} \mid 1 \leq i < N,\, r \in \BZ,\, m \geq 0\} \cup \{q^{\pm c}, q^{\pm d}\}$.
  We also denote by $U_{q}^{\Dr,\ext}(\wh{\ssl}(V))$ the subalgebra of $U_{q}^{\ol{\Dr}}(\wh{\gl}(V))$ generated by $U_{q}^{\Dr}(\wh{\ssl}(V))$ together with $\{K_{a,0}^{\pm}\}_{a=1}^{N}$.

  \item We denote by $U_{q}^{\Dr}(\wt{\ssl}(V))$, $U_{q}^{\Dr,\ext}(\wt{\ssl}(V))$ the respective subalgebras of $U_{q}^{\ol{\Dr}}(\wt{\gl}(V))$ without $q^{\pm d}$.
\end{enumerate}
\end{Def}

\begin{Rem}\label{rem:Dr-sl-presentation}
The subalgebra $U_{q}^{\Dr}(\wh{\ssl}(V))$ admits a presentation by the generators $\{x_{i,r}^{\pm}, k_{i,\pm m}^{\pm} \mid 1 \leq i < N,\, r \in \BZ,\, m \geq 0\} \cup \{q^{\pm c}, q^{\pm d}\}$ subject to~\eqref{eq:Dr-vertex}, \eqref{eq:Dr-serre-1}--\eqref{eq:Dr-serre-3}, and the following relations involving Cartan currents (obtained directly from~\eqref{eq:Dr-gl-cd-rel}--\eqref{eq:Dr-gl-kminus-f}, \eqref{eq:Dr-gl-ef} via~\eqref{eq:Dr-sl-cartan-def}):
\begin{align}
  & q^{\pm c} \text{ central} \,,\qquad q^{\pm c} q^{\mp c} = 1 \,,\qquad q^{\pm d} q^{\mp d} = 1 \,,\qquad k_{i,0}^{\pm} k_{i,0}^{\mp} = 1 \,, \label{eq:Dr-cd-rel}\\
  & q^{d} x_{i}^{\pm}(z) q^{-d} = x_{i}^{\pm}(zq^{-1}) \,,\qquad q^{d} k_{i}^{\pm}(z) q^{-d} = k_{i}^{\pm}(zq^{-1}) \,, \label{eq:Dr-d-conjugation}\\
  & k_{i}^{\pm}(z) k_{j}^{\pm}(w) = k_{j}^{\pm}(w) k_{i}^{\pm}(z) \,, \label{eq:Dr-phi-phi-same}\\
  & \frac{q^{a_{ij}}q^{-c}\frac{z}{w} - 1}{q^{-c}\frac{z}{w} - q^{a_{ij}}} k_{i}^{+}(z) k_{j}^{-}(w)
    = \frac{q^{a_{ij}}q^{c}\frac{z}{w} - 1}{q^{c}\frac{z}{w} - q^{a_{ij}}} k_{j}^{-}(w) k_{i}^{+}(z) \,, \label{eq:Dr-phi-phi-opp}\\
  & k_{i}^{+}(z) x_{j}^{+}(w) k_{i}^{+}(z)^{-1}
    = \frac{q^{a_{ij}}\frac{z}{w} - 1}{\frac{z}{w} - q^{a_{ij}}} x_{j}^{+}(w) \,, \label{eq:Dr-phiplus-xplus}\\
  & k_{i}^{-}(z) x_{j}^{+}(w) k_{i}^{-}(z)^{-1}
    = \frac{q^{a_{ij}}q^{-c}\frac{z}{w} - 1}{q^{-c}\frac{z}{w} - q^{a_{ij}}} x_{j}^{+}(w) \,, \label{eq:Dr-phiminus-xplus}\\
  & k_{i}^{+}(z)^{-1} x_{j}^{-}(w) k_{i}^{+}(z)
    = \frac{q^{a_{ij}}q^{-c}\frac{z}{w} - 1}{q^{-c}\frac{z}{w} - q^{a_{ij}}} x_{j}^{-}(w) \,, \label{eq:Dr-phiplus-xminus}\\
  & k_{i}^{-}(z)^{-1} x_{j}^{-}(w) k_{i}^{-}(z)
    = \frac{q^{a_{ij}}\frac{z}{w} - 1}{\frac{z}{w} - q^{a_{ij}}} x_{j}^{-}(w) \,, \label{eq:Dr-phiminus-xminus}\\
  & [x_{i}^{+}(z), x_{j}^{-}(w)] = \frac{\delta_{ij}}{q - q^{-1}} \Big( \delta(q^{-c}z/w) k_{i}^{+}(z) - \delta(q^{c}z/w) k_{i}^{-}(w) \Big) \,. \label{eq:Dr-xplus-xminus}
\end{align}
Indeed, let $\CU$ be the abstract $\BC(q)$-superalgebra defined by these generators and relations, with subalgebras $\CU^{>}$, $\CU^{<}$, and $\CU^{0}$ generated by $\{x_{i,r}^{+}\}$, $\{x_{i,r}^{-}\}$, and $\{k_{i,\pm m}^{\pm}\} \cup \{q^{\pm c}, q^{\pm d}\}$, respectively.
The canonical homomorphism $\CU \to U_{q}^{\ol{\Dr}}(\wh{\gl}(V))$ has image $U_{q}^{\Dr}(\wh{\ssl}(V))$ and restricts to isomorphisms $\CU^{>} \iso U_{q}^{\ol{\Dr},>}$ and $\CU^{<} \iso U_{q}^{\ol{\Dr},<}$ by~\eqref{eq:Dr-gl-tri-decomp}.
Since multiplication $\CU^{<} \otimes \CU^{0} \otimes \CU^{>} \to \CU$ is surjective by~\eqref{eq:Dr-phiplus-xplus}--\eqref{eq:Dr-xplus-xminus}, comparing with~\eqref{eq:Dr-gl-tri-decomp} reduces the injectivity of $\CU \to U_{q}^{\ol{\Dr}}(\wh{\gl}(V))$ (and hence the triangular decomposition $\CU \simeq \CU^{<} \otimes \CU^{0} \otimes \CU^{>}$) to that of $\CU^{0} \to U_{q}^{\ol{\Dr},0}$.
The latter follows directly from the PBW theorem for the purely even Heisenberg-type superalgebras generated by the logarithmic modes $\{H_{a,\pm m}\}$ and $\{h_{i,\pm m}\}$ (see~\eqref{eq:Dr-gl-log-same}--\eqref{eq:Dr-gl-log-opp-2} and~\eqref{eq:Dr-sl-log-def}), together with the linear independence of $\{h_{i,\pm m}\}_{i=1}^{N-1}$ for each $m \geq 1$ and the lattice inclusion $\wh{Q}^{\vee} \oplus \BZ d \hookrightarrow \wh{P}^{\vee} \oplus \BZ d$.

Analogously, $U_{q}^{\Dr,\ext}(\wh{\ssl}(V))$ admits a presentation by the generators $\{x_{i,r}^{\pm}, k_{i,\pm m}^{\pm} \mid 1 \leq i < N,\, r \in \BZ,\, m > 0\} \cup \{K_{a,0}^{\pm}\}_{a=1}^{N} \cup \{q^{\pm c}, q^{\pm d}\}$, where $k_{i,0}^{\pm} \coloneqq K_{i,0}^{\pm} K_{i+1,0}^{\mp}$, subject to~\eqref{eq:Dr-vertex}, \eqref{eq:Dr-serre-1}--\eqref{eq:Dr-serre-3}, \eqref{eq:Dr-cd-rel}--\eqref{eq:Dr-xplus-xminus}, and the zero-mode specializations of~\eqref{eq:Dr-gl-cd-rel}--\eqref{eq:Dr-gl-kminus-f} for $\{K_{a,0}^{\pm}\}_{a=1}^{N}$ (cf.~\eqref{eq:Dr-gl-k0-ef}).
\end{Rem}

\begin{Rem}\label{rem:Dr-sl-log-relations}
In terms of the logarithmic Cartan modes $\{h_{i,\pm m} \mid 1 \leq i < N,\, m \geq 1\}$ defined in~\eqref{eq:Dr-sl-log-def}, the Cartan relations~\eqref{eq:Dr-d-conjugation}--\eqref{eq:Dr-phiminus-xminus} of $U_{q}^{\Dr}(\wh{\ssl}(V))$ are equivalent to the commutativity of $\{k_{i,0}^{\pm}\}_{i=1}^{N-1}$ with all $k_{j,0}^{\pm}$ and $h_{j,\pm m}$, the degree relations
\begin{equation*}
  q^{d} x_{i}^{\pm}(z) q^{-d} = x_{i}^{\pm}(zq^{-1}) \,, \quad
  q^{d} k_{i,0}^{\pm} q^{-d} = k_{i,0}^{\pm} \,, \quad
  q^{d} h_{i,\pm m} q^{-d} = q^{\pm m} h_{i,\pm m} \,,
\end{equation*}
together with (for all $1 \leq i,j < N$ and $m,n \geq 1$, where $[k]_{q} \coloneqq \frac{q^{k}-q^{-k}}{q-q^{-1}}$):
\begin{align}
  & [h_{i,m}, h_{j,n}] = [h_{i,-m}, h_{j,-n}] = 0 \,, \nonumber\\
  & [h_{i,m}, h_{j,-n}] = \delta_{mn} \frac{[m a_{ij}]_{q}}{m} \frac{q^{mc} - q^{-mc}}{q - q^{-1}} \,, \nonumber\\
  & k_{i,0}^{\pm} x_{j}^{+}(w) (k_{i,0}^{\pm})^{-1} = q^{\pm a_{ij}} x_{j}^{+}(w) \,, \qquad
    k_{i,0}^{\pm} x_{j}^{-}(w) (k_{i,0}^{\pm})^{-1} = q^{\mp a_{ij}} x_{j}^{-}(w) \,, \nonumber\\
  & [h_{i,m}, x_{j}^{+}(w)] = \frac{[m a_{ij}]_{q}}{m} w^{m} x_{j}^{+}(w) \,, \qquad
    [h_{i,-m}, x_{j}^{+}(w)] = \frac{[m a_{ij}]_{q}}{m} q^{-mc} w^{-m} x_{j}^{+}(w) \,, \label{eq:Dr-sl-log-h-e}\\
  & [h_{i,m}, x_{j}^{-}(w)] = -\frac{[m a_{ij}]_{q}}{m} q^{mc} w^{m} x_{j}^{-}(w) \,, \qquad
    [h_{i,-m}, x_{j}^{-}(w)] = -\frac{[m a_{ij}]_{q}}{m} w^{-m} x_{j}^{-}(w) \,. \label{eq:Dr-sl-log-h-f}
\end{align}
\end{Rem}


\smallskip

\section{The epimorphism \texorpdfstring{$\Xi$}{Xi}}\label{sec:Dr-to-RLL}

In this section, we construct a surjective superalgebra homomorphism from the Drinfeld realization $U_{q}^{\ol{\Dr}}(\wh{\gl}(V))$ to the $\RLL$ realization $U(\ol{R}(z))$ via Gauss decomposition.
All results in this section hold for arbitrary dimensions $(m,n)$ and arbitrary parity sequences $\gamma_{V}$.

Recall that a square matrix admits a unique UDL (resp.\ LDU) Gauss decomposition if and only if all of its lower-right (resp.\ upper-left) $k \times k$ submatrices ($1 \leq k \leq N$) are invertible.
Thus, by~\eqref{eq:gl-rtt-diag-rel} and Remark~\ref{rem:L-invertible}(b), $L^{\pm}(z)$ admit unique UDL Gauss decompositions:
\begin{equation}\label{eq:L-Gauss-decomp}
  L^{\pm}(z) = \bfF^{\pm}(z) \bfK^{\pm}(z) \bfE^{\pm}(z)\,,
\end{equation}
where $\bfK^{\pm}(z) = \sum_{a=1}^{N} \bfK^{\pm}_{a}(z) \otimes E_{aa}$ is diagonal with invertible entries, and
\begin{equation*}
  \bfF^{\pm}(z) = \ID \,+ \sum_{1 \leq a < b \leq N} \bff^{\pm}_{ab}(z) \otimes E_{ab}\,,\qquad
  \bfE^{\pm}(z) = \ID \,+ \sum_{1 \leq a < b \leq N} \bfe^{\pm}_{ba}(z) \otimes E_{ba}
\end{equation*}
are unit upper and lower triangular, respectively.
Explicitly, expanding~\eqref{eq:L-Gauss-decomp} in the superalgebra $U(\ol{R}(z))[\![z^{\pm 1}]\!] \otimes \End(V_{q})$ gives
\begin{equation}\label{eq:L-Gauss-entries}
  \ell^{\pm}_{ab}(z) = \sum_{i = \max(a,b)}^{N} (-1)^{(\ol{a}+\ol{i})(\ol{i}+\ol{b})} \bff^{\pm}_{ai}(z) \bfK^{\pm}_{i}(z) \bfe^{\pm}_{ib}(z) \qquad (1 \leq a,b \leq N)\,,
\end{equation}
with the convention $\bff^{\pm}_{aa}(z) = \bfe^{\pm}_{aa}(z) = 1$.
Write the mode expansions of the entries of $\bfE^{\pm}(z)$, $\bfF^{\pm}(z)$, and $\bfK^{\pm}(z)$ as
\begin{equation*}
  \bfe^{\pm}_{ba}(z) = \sum_{k \geq 0} \bfe^{\pm}_{ba}[\mp k] z^{\pm k}\,,\qquad
  \bff^{\pm}_{ab}(z) = \sum_{k \geq 0} \bff^{\pm}_{ab}[\mp k] z^{\pm k}\,,\qquad
  \bfK^{\pm}_{a}(z) = \sum_{k \geq 0} \bfK^{\pm}_{a}[\mp k] z^{\pm k}\,.
\end{equation*}
Solving~\eqref{eq:L-Gauss-entries} recursively by descending induction on $\max(a,b) = N, \ldots, 1$ (using~\eqref{eq:uR-Q-grading}) shows that these coefficients are $\wh{Q}$-homogeneous of degrees
\begin{equation*}
  \deg(\bff^{\pm}_{ab}[\mp k]) = -\varepsilon_{a} + \varepsilon_{b} \mp k\delta\,, \qquad
  \deg(\bfe^{\pm}_{ba}[\mp k]) = -\varepsilon_{b} + \varepsilon_{a} \mp k\delta\,, \qquad
  \deg(\bfK^{\pm}_{a}[\mp k]) = \mp k\delta\,,
\end{equation*}
with the compatible $\BZ_{2}$-degrees via~\eqref{eq:affine-grading-compatible}.
Moreover, the triangularity conditions~\eqref{eq:gl-rtt-diag-rel} imply
\begin{equation}\label{eq:Gauss-zero-modes}
  \bfe^{+}_{ba}[0] = 0 = \bff^{-}_{ab}[0] \quad (1 \leq a < b \leq N)\,,\qquad
  \bfK^{\pm}_{a}[0] \bfK^{\mp}_{a}[0] = 1 \quad (1 \leq a \leq N)\,.
\end{equation}
For each $1 \leq i < N$, we set $\bfe^{\pm}_{i}(z) = \sum_{k \geq 0} \bfe^{\pm}_{i}[\mp k] z^{\pm k} \coloneqq \bfe^{\pm}_{i+1,i}(z)$, $\bff^{\pm}_{i}(z) = \sum_{k \geq 0} \bff^{\pm}_{i}[\mp k] z^{\pm k} \coloneqq \bff^{\pm}_{i,i+1}(z)$, and define the full Gauss currents:
\begin{equation}\label{eq:full-Gauss-currents}
  \bfe_{i}(z) \coloneqq \bfe^{+}_{i}(q^{c}z) - \bfe^{-}_{i}(z) = \sum_{k \in \BZ} \bfe_{i}[k] z^{-k}\,,\qquad
  \bff_{i}(z) \coloneqq \bff^{+}_{i}(z) - \bff^{-}_{i}(q^{c}z) = \sum_{k \in \BZ} \bff_{i}[k] z^{-k}\,.
\end{equation}
In particular, $\bfe_{i}[0] = -\bfe^{-}_{i}[0]$ and $\bff_{i}[0] = \bff^{+}_{i}[0]$ by~\eqref{eq:Gauss-zero-modes}.

\begin{Thm}\label{thm:Dr-gl-to-RLL}
The following assignment on the generating currents and Cartan elements defines a surjective $\wh{Q}$-graded superalgebra homomorphism
\begin{equation*}
  \Xi \colon U_{q}^{\ol{\Dr}}(\wh{\gl}(V)) \twoheadrightarrow U(\ol{R}(z))
  \qquad \big(\text{and by restriction } U_{q}^{\ol{\Dr}}(\wt{\gl}(V)) \twoheadrightarrow U'(\ol{R}(z))\big)\,:
\end{equation*}
\begin{align}
  q^{\pm c} &\mapsto q^{\pm c}\,,\qquad q^{\pm d} \mapsto q^{\pm d}\,, \label{eq:Xi-cd}\\
  K^{\pm}_{a}(z) &\mapsto \bfK^{\mp}_{a}(z) \qquad (1 \leq a \leq N)\,, \label{eq:Xi-K}\\
  x^{+}_{i}(z) &\mapsto -\frac{(-1)^{\ol{i+1}}}{q - q^{-1}} \bfe_{i}(zq^{-r_{i}}) = -\frac{(-1)^{\ol{i+1}}}{q - q^{-1}} \Big( \bfe^{+}_{i}(q^{c}zq^{-r_{i}}) - \bfe^{-}_{i}(zq^{-r_{i}}) \Big) \qquad (1 \leq i < N)\,, \label{eq:Xi-xplus}\\
  x^{-}_{i}(z) &\mapsto -\frac{1}{q - q^{-1}} \bff_{i}(zq^{-r_{i}}) = -\frac{1}{q - q^{-1}} \Big( \bff^{+}_{i}(zq^{-r_{i}}) - \bff^{-}_{i}(q^{c}zq^{-r_{i}}) \Big) \qquad (1 \leq i < N)\,. \label{eq:Xi-xminus}
\end{align}
\end{Thm}

The proof of Theorem~\ref{thm:Dr-gl-to-RLL} occupies Subsections~\ref{ssec:rank-reduction}--\ref{ssec:Xi-surjectivity}.


\subsection{Variants of the RLL relations and rank reduction}\label{ssec:rank-reduction}
\

We first record several equivalent variants of the defining relations~\eqref{eq:gl-rtt-rel-1}--\eqref{eq:gl-rtt-rel-2} that will be used repeatedly in the proof of Theorem~\ref{thm:Dr-gl-to-RLL}.
Following~\cite{df}, inverting the $L$-matrices in~\eqref{eq:gl-rtt-rel-1}--\eqref{eq:gl-rtt-rel-2} yields:
\begin{align}
  (L^{\pm}_{2}(v))^{-1}\ol{R}_{12}(u/v)L^{\pm}_{1}(u) &= L^{\pm}_{1}(u)\ol{R}_{12}(u/v)(L^{\pm}_{2}(v))^{-1}\,,
    \label{eq:rll-var-1}\\
  (L^{-}_{2}(v))^{-1}\ol{R}_{12}(q^{c}u/v)L^{+}_{1}(u) &= L^{+}_{1}(u)\ol{R}_{12}(q^{-c}u/v)(L^{-}_{2}(v))^{-1}\,,
    \label{eq:rll-var-2}\\
  (L^{\pm}_{1}(u))^{-1}(L^{\pm}_{2}(v))^{-1}\ol{R}_{12}(u/v) &= \ol{R}_{12}(u/v)(L^{\pm}_{2}(v))^{-1}(L^{\pm}_{1}(u))^{-1}\,,
    \label{eq:rll-var-3}\\
  (L^{+}_{1}(u))^{-1}(L^{-}_{2}(v))^{-1}\ol{R}_{12}(q^{c}u/v) &= \ol{R}_{12}(q^{-c}u/v)(L^{-}_{2}(v))^{-1}(L^{+}_{1}(u))^{-1}\,.
    \label{eq:rll-var-4}
\end{align}
Swapping $u \leftrightarrow v$, applying unitarity~\eqref{eq:R-unitary}, conjugating by $\tau$, and inverting the $L$-matrices in~\eqref{eq:gl-rtt-rel-2} similarly yields:
\begin{align}
  L^{+}_{2}(v)L^{-}_{1}(u)\ol{R}_{12}(q^{c}u/v) &= \ol{R}_{12}(q^{-c}u/v)L^{-}_{1}(u)L^{+}_{2}(v)\,,
    \label{eq:rll-var-5}\\
  L^{-}_{1}(u)\ol{R}_{12}(q^{c}u/v)(L^{+}_{2}(v))^{-1} &= (L^{+}_{2}(v))^{-1}\ol{R}_{12}(q^{-c}u/v)L^{-}_{1}(u)\,,
    \label{eq:rll-var-6}\\
  \ol{R}_{12}(q^{c}u/v)(L^{+}_{2}(v))^{-1}(L^{-}_{1}(u))^{-1} &= (L^{-}_{1}(u))^{-1}(L^{+}_{2}(v))^{-1}\ol{R}_{12}(q^{-c}u/v)\,.
    \label{eq:rll-var-7}
\end{align}
In particular, for invertible matrices $L^{\pm}(z)$, relation~\eqref{eq:gl-rtt-rel-1} is equivalent to each of~\eqref{eq:rll-var-1} and~\eqref{eq:rll-var-3}, while relation~\eqref{eq:gl-rtt-rel-2} is equivalent to each of~\eqref{eq:rll-var-2}, \eqref{eq:rll-var-4}, and~\eqref{eq:rll-var-5}--\eqref{eq:rll-var-7}.

Next, assuming $N \geq 3$, we construct two rank-reduction homomorphisms that allow us to reduce the verification of the relations in $U(\ol{R}(z))$ to lower-rank cases.
To avoid confusion, we use the superscript $[N]$ (resp.\ $[N-1]$) to indicate objects associated with an $N$-dimensional (resp.\ $(N-1)$-dimensional) superspace when necessary.
Inside $V_{q} = V^{[N]}_{q}$, consider the $(N-1)$-dimensional subspaces $V^{[N-1]}_{q} \coloneqq \Span_{\BC(q)}\{v_{1}, \ldots, v_{N-1}\}$ and $V'^{[N-1]}_{q} \coloneqq \Span_{\BC(q)}\{v_{2}, \ldots, v_{N}\}$, with homogeneous bases $\{v_{1}, \ldots, v_{N-1}\}$ and $\{v_{2}, \ldots, v_{N}\}$, respectively.
Let $U(\ol{R}^{[N-1]}(z))$ and $U(\ol{R}'^{[N-1]}(z))$ denote the $\RLL$ superalgebras of Definition~\ref{def:rll-algebra} corresponding to the unitary $R$-matrices $\ol{R}^{[N-1]}(z) \in \BC(q)(z) \otimes_{\BC(q)} \End(V^{[N-1]}_{q})^{\otimes 2}$ and $\ol{R}'^{[N-1]}(z) \in \BC(q)(z) \otimes_{\BC(q)} \End(V'^{[N-1]}_{q})^{\otimes 2}$, respectively, with generating matrices $L^{\pm[N-1]}(z)$ and $L'^{\pm[N-1]}(z)$.
The direct sum decompositions
\begin{equation}\label{eq:V-rank-red-decomp}
  V^{[N]}_{q} = V^{[N-1]}_{q} \oplus \BC(q) v_{N} = \BC(q) v_{1} \oplus V'^{[N-1]}_{q}
\end{equation}
induce direct sum decompositions of $\End(V^{[N]}_{q})^{\otimes r}$ for any $r \geq 1$, having $\End(V^{[N-1]}_{q})^{\otimes r}$ and $\End(V'^{[N-1]}_{q})^{\otimes r}$ as direct summands.
For any $\BC(q)$-superalgebra $\CA$ and $M \in \CA \otimes_{\BC(q)} \End(V^{[N]}_{q})^{\otimes r}$, we denote the corresponding projections by $M|_{V^{[N-1]}_{q}}$ and $M|_{V'^{[N-1]}_{q}}$.
By~\eqref{eq:R-affine-A}, $\ol{R}^{[N]}(z)$ preserves both $(V^{[N-1]}_{q})^{\otimes 2}$ and its direct sum complement in $(V^{[N]}_{q})^{\otimes 2}$ induced by~\eqref{eq:V-rank-red-decomp} (and analogously for $(V'^{[N-1]}_{q})^{\otimes 2}$), and its restrictions to $(V^{[N-1]}_{q})^{\otimes 2}$ and $(V'^{[N-1]}_{q})^{\otimes 2}$ coincide with $\ol{R}^{[N-1]}(z)$ and $\ol{R}'^{[N-1]}(z)$, respectively.
Moreover, since $\bfF^{\pm[N]}(z)$, $\bfK^{\pm[N]}(z)$, and $\bfE^{\pm[N]}(z)$ are unit upper triangular, diagonal, and unit lower triangular, respectively, their inverses satisfy
\begin{equation*}
  X^{-1}\big|_{V^{[N-1]}_{q}} = \big(X\big|_{V^{[N-1]}_{q}}\big)^{-1}
  \qquad \text{for } X \in \big\{\bfE^{\pm[N]}(z),\, \bfK^{\pm[N]}(z),\, \bfF^{\pm[N]}(z)\big\}\,,
\end{equation*}
and direct computation yields
\begin{align}
  \big(L^{\pm[N]}(z)\big)^{-1}\big|_{V^{[N-1]}_{q}} &= \big(\bfE^{\pm[N]}(z)\big|_{V^{[N-1]}_{q}}\big)^{-1} \big(\bfK^{\pm[N]}(z)\big|_{V^{[N-1]}_{q}}\big)^{-1} \big(\bfF^{\pm[N]}(z)\big|_{V^{[N-1]}_{q}}\big)^{-1}\,, \label{eq:rank-red-Gauss-upper}\\
  L^{\pm[N]}(z)\big|_{V'^{[N-1]}_{q}} &= \big(\bfF^{\pm[N]}(z)\big|_{V'^{[N-1]}_{q}}\big) \big(\bfK^{\pm[N]}(z)\big|_{V'^{[N-1]}_{q}}\big) \big(\bfE^{\pm[N]}(z)\big|_{V'^{[N-1]}_{q}}\big)\,. \label{eq:rank-red-Gauss-lower}
\end{align}
In particular, $\big(L^{\pm[N]}(z)\big)^{-1}\big|_{V^{[N-1]}_{q}}$ is invertible, and by~\eqref{eq:Gauss-zero-modes} both its inverse and $L^{\pm[N]}(z)\big|_{V'^{[N-1]}_{q}}$ satisfy~\eqref{eq:gl-rtt-diag-rel} (as well as~\eqref{eq:gl-rtt-degree-rel}).
Projecting~\eqref{eq:rll-var-3}--\eqref{eq:rll-var-4} onto $\End(V^{[N-1]}_{q})^{\otimes 2}$ and~\eqref{eq:gl-rtt-rel-1}--\eqref{eq:gl-rtt-rel-2} onto $\End(V'^{[N-1]}_{q})^{\otimes 2}$ (together with the equivalence of~\eqref{eq:rll-var-3}--\eqref{eq:rll-var-4} with~\eqref{eq:gl-rtt-rel-1}--\eqref{eq:gl-rtt-rel-2} for invertible matrices) therefore yields two superalgebra homomorphisms:
\begin{align}
  \iota_{1} \colon U(\ol{R}^{[N-1]}(z)) &\to U(\ol{R}^{[N]}(z))\,, &
  \big(L^{\pm[N-1]}(z)\big)^{-1} &\mapsto \big(L^{\pm[N]}(z)\big)^{-1}\big|_{V^{[N-1]}_{q}}\,, \label{eq:rank-red-upper}\\
  \iota_{2} \colon U(\ol{R}'^{[N-1]}(z)) &\to U(\ol{R}^{[N]}(z))\,, &
  L'^{\pm[N-1]}(z) &\mapsto L^{\pm[N]}(z)\big|_{V'^{[N-1]}_{q}}\,, \label{eq:rank-red-lower}
\end{align}
both mapping $q^{\pm c} \mapsto q^{\pm c}$ and $q^{\pm d} \mapsto q^{\pm d}$, and preserving the affine root lattice gradings under the canonical embeddings $\wh{Q}^{[N-1]} \hookrightarrow \wh{Q}^{[N]}$ and $\wh{Q}'^{[N-1]} \hookrightarrow \wh{Q}^{[N]}$.
By uniqueness of the respective Gauss decompositions, the factorizations~\eqref{eq:rank-red-Gauss-upper} and~\eqref{eq:rank-red-Gauss-lower} coincide with the LDU and UDL Gauss decompositions of $\iota_{1}\big((L^{\pm[N-1]}(z))^{-1}\big)$ and $\iota_{2}\big(L'^{\pm[N-1]}(z)\big)$, so both $\iota_{1}$ and $\iota_{2}$ are compatible with the Gauss generators, sending $\bfe^{\pm}_{ba}(z), \bff^{\pm}_{ab}(z), \bfK^{\pm}_{a}(z)$ (for $1 \leq a < b \leq N-1$ and $2 \leq a < b \leq N$, respectively) to the corresponding series in $U(\ol{R}^{[N]}(z))$.


\subsection{Quadratic relations}\label{ssec:Cartan-quadratic}
\

Relations~\eqref{eq:Dr-gl-cd-rel} follow immediately from~\eqref{eq:gl-rtt-center-rel}--\eqref{eq:gl-rtt-degree-rel} and~\eqref{eq:Gauss-zero-modes}.
Moreover, by~\eqref{eq:gl-rtt-degree-rel} we have $q^{d} L^{\pm}(z) q^{-d} = L^{\pm}(zq^{-1})$, so uniqueness of the Gauss decomposition~\eqref{eq:L-Gauss-decomp} gives $q^{d} \bfK^{\pm}_{a}(z) q^{-d} = \bfK^{\pm}_{a}(zq^{-1})$, $q^{d} \bfe_{i}(z) q^{-d} = \bfe_{i}(zq^{-1})$, and $q^{d} \bff_{i}(z) q^{-d} = \bff_{i}(zq^{-1})$, verifying~\eqref{eq:Dr-gl-d-rel}.

For any pair of indices, iterating the rank-reduction homomorphisms~\eqref{eq:rank-red-upper}--\eqref{eq:rank-red-lower} reduces the verification of the remaining relations~\eqref{eq:Dr-gl-kk-same}--\eqref{eq:Dr-gl-ef} to the extreme-index pairs (namely, pairs involving indices $1$ and $N$ for $\bfK^{\pm}$, or $1$ and $N-1$ for $\bfe, \bff$) in the $N = 2$, $N = 3$, and $N > 3$ cases.
By direct component-wise computation from~\eqref{eq:gl-rtt-rel-1}--\eqref{eq:gl-rtt-rel-2} and~\eqref{eq:rll-var-1}--\eqref{eq:rll-var-7} (carried out in detail in Appendix~\ref{sec:RLL-computations}), the Gauss currents satisfy:
\begin{align}
  \bfK_{a}^{\pm}(u)\bfK_{b}^{\pm}(v) &= \bfK_{b}^{\pm}(v)\bfK_{a}^{\pm}(u)\,, \label{eq:Gauss-kk-same}\\
  \frac{q^{(\varepsilon_{a},\varepsilon_{b})}q^{\pm c}\frac{u}{v} - q^{-(\varepsilon_{a},\varepsilon_{b})}}{q \cdot q^{\pm c}\frac{u}{v} - q^{-1}} \bfK_{b}^{\pm}(u)\bfK_{a}^{\mp}(v)
    &= \frac{q^{(\varepsilon_{a},\varepsilon_{b})}q^{\mp c}\frac{u}{v} - q^{-(\varepsilon_{a},\varepsilon_{b})}}{q \cdot q^{\mp c}\frac{u}{v} - q^{-1}} \bfK_{a}^{\mp}(v)\bfK_{b}^{\pm}(u) \qquad (a \leq b)\,, \label{eq:Gauss-kk-opp}
\end{align}
together with:
\begin{align}
  \bfK_{a}^{+}(u)^{-1}\bfe_{j}(v)\bfK_{a}^{+}(u)
    &= \frac{q^{-(\varepsilon_{a},\alpha_{j})}q^{-c}\frac{u}{v} - q^{(\varepsilon_{a},\alpha_{j})}}{q^{-c}\frac{u}{v} - 1} \bfe_{j}(v)\,, \label{eq:Gauss-kplus-e}\\
  \bfK_{a}^{-}(u)^{-1}\bfe_{j}(v)\bfK_{a}^{-}(u)
    &= \frac{q^{-(\varepsilon_{a},\alpha_{j})}\frac{u}{v} - q^{(\varepsilon_{a},\alpha_{j})}}{\frac{u}{v} - 1} \bfe_{j}(v)\,, \label{eq:Gauss-kminus-e}\\
  \bfK_{a}^{+}(u)\bff_{j}(v)\bfK_{a}^{+}(u)^{-1}
    &= \frac{q^{-(\varepsilon_{a},\alpha_{j})}\frac{u}{v} - q^{(\varepsilon_{a},\alpha_{j})}}{\frac{u}{v} - 1} \bff_{j}(v)\,, \label{eq:Gauss-kplus-f}\\
  \bfK_{a}^{-}(u)\bff_{j}(v)\bfK_{a}^{-}(u)^{-1}
    &= \frac{q^{-(\varepsilon_{a},\alpha_{j})}q^{-c}\frac{u}{v} - q^{(\varepsilon_{a},\alpha_{j})}}{q^{-c}\frac{u}{v} - 1} \bff_{j}(v)\,, \label{eq:Gauss-kminus-f}
\end{align}
\begin{align}
  &\left(q^{(\alpha_{i},\varepsilon_{j+1})}\frac{u}{v} - q^{-(\alpha_{i},\varepsilon_{j+1})}\right) \bfe_{i}(u)\bfe_{j}(v) \nonumber\\
  &\hspace{60pt}= (-1)^{(\ol{i}+\ol{i+1})(\ol{j}+\ol{j+1})} \left(q^{(\alpha_{i},\varepsilon_{j})}\frac{u}{v} - q^{-(\alpha_{i},\varepsilon_{j})}\right) \bfe_{j}(v)\bfe_{i}(u)\,, \label{eq:Gauss-e-e}\\
  &\left(q^{(\alpha_{i},\varepsilon_{j})}\frac{u}{v} - q^{-(\alpha_{i},\varepsilon_{j})}\right) \bff_{i}(u)\bff_{j}(v) \nonumber\\
  &\hspace{60pt}= (-1)^{(\ol{i}+\ol{i+1})(\ol{j}+\ol{j+1})} \left(q^{(\alpha_{i},\varepsilon_{j+1})}\frac{u}{v} - q^{-(\alpha_{i},\varepsilon_{j+1})}\right) \bff_{j}(v)\bff_{i}(u)\,, \label{eq:Gauss-f-f}
\end{align}
and
\begin{equation}\label{eq:Gauss-e-f}
\begin{split}
  [\bfe_{i}(u), \bff_{j}(v)]
  = \delta_{ij} (-1)^{\ol{i+1}}(q-q^{-1}) \Big(&\delta(q^{-c}u/v) \bfK_{i}^{-}(u)\bfK_{i+1}^{-}(u)^{-1} \\
  &- \delta(q^{c}u/v) \bfK_{i}^{+}(v)\bfK_{i+1}^{+}(v)^{-1}\Big)\,.
\end{split}
\end{equation}
Under the assignment~\eqref{eq:Xi-K}--\eqref{eq:Xi-xminus} (substituting $u = zq^{-r_{i}}$ and $v = wq^{-r_{j}}$, and using $r_{i+1} - r_{i} = (\varepsilon_{i+1}, \varepsilon_{i+1})$), identities~\eqref{eq:Gauss-kk-same}--\eqref{eq:Gauss-e-f} verify~\eqref{eq:Dr-gl-kk-same}--\eqref{eq:Dr-gl-ef}, except for~\eqref{eq:Dr-vertex} when $a_{ij} = 0$ (see Remark~\ref{rem:Gauss-vertex-zero}).
In the latter case,~\eqref{eq:Dr-vertex} follows instead from the degree-$2$ Serre relation~\eqref{eq:Dr-serre-1} (cf.\ Remark~\ref{rem:Dr-vertex-props}(b)) established in Subsection~\ref{ssec:Serre-lifting} (which uses only~\eqref{eq:Gauss-kplus-e}--\eqref{eq:Gauss-kminus-f}).

\begin{Rem}\label{rem:Gauss-vertex-zero}
When $a_{ij} = 0$, identity~\eqref{eq:Gauss-e-e} specializes to
\begin{equation*}
  \begin{cases}
    \left(q^{r_{j}-r_{i}}\frac{z}{w} - 1\right)\big[\bfe_{i}(zq^{-r_{i}}), \bfe_{j}(wq^{-r_{j}})\big] = 0 & \text{if } |i - j| > 1\,, \\[4pt]
    \left(q^{(\varepsilon_{i},\varepsilon_{i})}\frac{z}{w} - q^{-(\varepsilon_{i},\varepsilon_{i})}\right)\big[\bfe_{i}(zq^{-r_{i}}), \bfe_{i}(wq^{-r_{i}})\big] = 0 & \text{if } i = j \text{ and } \alpha_{i} \in \Phi_{\bbar{1}}\,,
  \end{cases}
\end{equation*}
and analogously for $\bff$ via~\eqref{eq:Gauss-f-f}.
Since these linear prefactors are zero divisors (cf.\ Remark~\ref{rem:Dr-vertex-props}(b)), they cannot be canceled or replaced by $\frac{z}{w} - 1$ to obtain~\eqref{eq:Dr-vertex}.
We note, however, that for $|i - j| > 1$ the stronger relations $[\bfe_{i}(u), \bfe_{j}(v)] = 0 = [\bff_{i}(u), \bff_{j}(v)]$ (which directly imply~\eqref{eq:Dr-vertex}) can also be deduced directly from rank reduction and Table~\ref{table:app-higher}, without appealing to Subsection~\ref{ssec:Serre-lifting}.
\end{Rem}

\begin{Rem}\label{rem:Gauss-ef-ij-sym}
For any $i \neq j$, we have $(\alpha_{i}, \varepsilon_{j+1}) = -(\alpha_{j}, \varepsilon_{i})$ and $(\alpha_{i}, \varepsilon_{j}) = -(\alpha_{j}, \varepsilon_{i+1})$.
Hence~\eqref{eq:Gauss-e-e}--\eqref{eq:Gauss-f-f} for $(i, j)$ are equivalent to those for $(j, i)$ upon swapping $u \leftrightarrow v$ (cf.\ Remark~\ref{rem:Dr-vertex-props}(a)).
\end{Rem}


\subsection{Affine Serre relations}\label{ssec:Serre-lifting}
\

By Remark~\ref{rem:finite-RLL-subalgebra} and the finite isomorphism of~\cite[Section~3]{ht2} (adapted to the UDL Gauss decomposition~\eqref{eq:L-Gauss-decomp}),
the zero modes $\bfe_{i}[0] = -\bfe^{-}_{i}[0]$ and $\bff_{i}[0] = \bff^{+}_{i}[0]$ satisfy the finite Serre relations in $U(\ol{R}(z))$:
\begin{equation}\label{eq:A-finite-Serre-in-RLL}
\begin{split}
  & [\![\bfe_{i}[0], \bfe_{j}[0]]\!]_{q} = 0\,,\qquad
    [\![\bff_{i}[0], \bff_{j}[0]]\!]_{q} = 0
    \qquad \text{if } a_{ij} = 0\,,\\
  & [\![\bfe_{i}[0], [\![\bfe_{i}[0], \bfe_{j}[0]]\!]_{q}]\!]_{q} = 0\,,\qquad
    [\![\bff_{i}[0], [\![\bff_{i}[0], \bff_{j}[0]]\!]_{q}]\!]_{q} = 0
    \qquad \text{if } j = i \pm 1 \text{ and } \alpha_{i} \in \Phi_{\bbar{0}}\,,\\
  & \left\{\begin{aligned}
      & [\![[\![[\![\bfe_{i-1}[0], \bfe_{i}[0]]\!]_{q}, \bfe_{i+1}[0]]\!]_{q}, \bfe_{i}[0]]\!]_{q} = 0\,,\\
      & [\![[\![[\![\bff_{i-1}[0], \bff_{i}[0]]\!]_{q}, \bff_{i+1}[0]]\!]_{q}, \bff_{i}[0]]\!]_{q} = 0
    \end{aligned}\right.
    \qquad \text{if } 2 \leq i \leq N-2 \text{ and } \alpha_{i} \in \Phi_{\bbar{1}}\,.
\end{split}
\end{equation}

To lift~\eqref{eq:A-finite-Serre-in-RLL} to the affine Serre relations~\eqref{eq:Dr-serre-1}--\eqref{eq:Dr-serre-3}, observe that the constant term of $\bfK^{\pm}_{a}[0]^{-1}\bfK^{\pm}_{a}(u)$ equals $1$, so we may define the (rescaled) logarithmic generators
\begin{equation*}
\begin{split}
  \bfH^{\pm}_{a}(u) = \sum_{n \geq 1} \bfH^{\pm}_{a}[\mp n] u^{\pm n}
  &\coloneqq \log\big(\bfK^{\pm}_{a}[0]^{-1}\bfK^{\pm}_{a}(u)\big) \\
  &= \sum_{r \geq 1} \frac{(-1)^{r-1}}{r} \big(\bfK^{\pm}_{a}[0]^{-1}\bfK^{\pm}_{a}(u) - 1\big)^{r}
  \in U(\ol{R}(z))[\![u^{\pm 1}]\!]\,.
\end{split}
\end{equation*}
Taking logarithms in~\eqref{eq:Gauss-kplus-e}--\eqref{eq:Gauss-kminus-f} and extracting coefficients of $u^{\pm n}$ ($n \geq 1$) yields
{\medmuskip=2mu\thickmuskip=3mu
\begin{equation}\label{eq:log-h-ef}
\begin{alignedat}{2}
  [\bfH^{+}_{a}[-n], \bfe_{j}(v)]
    &= \frac{q^{-2n(\varepsilon_{a},\alpha_{j})} - 1}{n} q^{-nc} v^{-n} \bfe_{j}(v)\,, &\quad
  [\bfH^{-}_{a}[n], \bfe_{j}(v)]
    &= \frac{q^{2n(\varepsilon_{a},\alpha_{j})} - 1}{n} v^{n} \bfe_{j}(v)\,, \\
  [\bfH^{+}_{a}[-n], \bff_{j}(v)]
    &= \frac{1 - q^{-2n(\varepsilon_{a},\alpha_{j})}}{n} v^{-n} \bff_{j}(v)\,, &\quad
  [\bfH^{-}_{a}[n], \bff_{j}(v)]
    &= \frac{1 - q^{2n(\varepsilon_{a},\alpha_{j})}}{n} q^{nc} v^{n} \bff_{j}(v)\,.
\end{alignedat}
\end{equation}}
For each $1 \leq i < N$, define the dual Cartan series
\begin{equation*}
\begin{split}
  \bfh^{\perp,e}_{i}(u)
  &\coloneqq \sum_{a=1}^{i} \sum_{n \geq 1}
  \left(
    \frac{n \, q^{2n(r_{i}-r_{a})}}{q^{-2n(\varepsilon_{a},\varepsilon_{a})} - 1} q^{nc} \bfH^{+}_{a}[-n] u^{n}
    + \frac{n \, q^{-2n(r_{i}-r_{a})}}{q^{2n(\varepsilon_{a},\varepsilon_{a})} - 1} \bfH^{-}_{a}[n] u^{-n}
  \right)\,,\\
  \bfh^{\perp,f}_{i}(u)
  &\coloneqq \sum_{a=1}^{i} \sum_{n \geq 1}
  \left(
    \frac{n \, q^{2n(r_{i}-r_{a})}}{q^{-2n(\varepsilon_{a},\varepsilon_{a})} - 1} \bfH^{+}_{a}[-n] u^{n}
    + \frac{n \, q^{-2n(r_{i}-r_{a})}}{q^{2n(\varepsilon_{a},\varepsilon_{a})} - 1} q^{-nc} \bfH^{-}_{a}[n] u^{-n}
  \right)\,.
\end{split}
\end{equation*}
Using $(\varepsilon_{a},\alpha_{j}) = \delta_{a,j}(\varepsilon_{j},\varepsilon_{j}) - \delta_{a,j+1}(\varepsilon_{j+1},\varepsilon_{j+1})$ and $r_{j+1} = r_{j} + (\varepsilon_{j+1},\varepsilon_{j+1})$, the sum
\begin{equation*}
  \sum_{a=1}^{i} q^{\pm 2n(r_{i}-r_{a})}
  \frac{q^{\mp 2n(\varepsilon_{a},\alpha_{j})} - 1}{q^{\mp 2n(\varepsilon_{a},\varepsilon_{a})} - 1}
  = \sum_{a=1}^{i} \big(\delta_{a,j} \, q^{\pm 2n(r_{i}-r_{j})} - \delta_{a,j+1} \, q^{\pm 2n(r_{i}-r_{j})}\big)
  = \delta_{ij}
\end{equation*}
combines with~\eqref{eq:log-h-ef} to give
\begin{equation}\label{eq:h-perp-action}
  [\bfh^{\perp,e}_{i}(u), \bfe_{j}(v)] = \delta_{ij}\big(\delta(u/v) - 1\big) \bfe_{i}(v)\,,\qquad
  [\bfh^{\perp,f}_{i}(u), \bff_{j}(v)] = -\delta_{ij}\big(\delta(u/v) - 1\big) \bff_{i}(v)\,,
\end{equation}
and taking the constant term in $v$ yields
\begin{equation}\label{eq:h-perp-action-zero}
  [\bfh^{\perp,e}_{i}(u), \bfe_{j}[0]] = \delta_{ij}\big(\bfe_{i}(u) - \bfe_{i}[0]\big)\,,\qquad
  [\bfh^{\perp,f}_{i}(u), \bff_{j}[0]] = -\delta_{ij}\big(\bff_{i}(u) - \bff_{i}[0]\big)\,.
\end{equation}

\begin{Rem}\label{rem:Serre-lifting-gl-vs-sl}
Working with the $\wh{\gl}(V)$ Cartan generators $\{\bfH^{\pm}_{a}[\mp n]\}_{a=1}^{N}$ is essential for constructing the dual Cartan series $\bfh^{\perp,e}_{i}(u)$ and $\bfh^{\perp,f}_{i}(u)$ uniformly for all dimensions $(m,n)$.
Indeed, an analogous construction using only the $\wh{\ssl}(V)$ Cartan modes breaks down when $m = n$, as the matrix $([k a_{ij}]_{q})_{i,j=1}^{N-1}$ is degenerate for every $k \geq 1$.
\end{Rem}

By~\eqref{eq:h-perp-action}, all modes $\bfe_{j}[m]$ with $j \neq r$ and $m \in \BZ$ are annihilated by $[\bfh^{\perp,e}_{r}(u), -]$ (and analogously for $\bff_{j}[m]$ and $[\bfh^{\perp,f}_{r}(u), -]$).
Using~\eqref{eq:h-perp-action}--\eqref{eq:h-perp-action-zero}, we can lift any multilinear relation among the zero modes $\bfe_{i}[0]$ (or $\bff_{i}[0]$) to the full currents one index at a time, in a standard way:

\begin{Prop}\label{prop:finite-to-affine-Serre}
Fix $1 \leq r < N$ and $k \geq 1$.
Let $M \colon U(\ol{R}(z))^{k} \to U(\ol{R}(z))$ be a $\BC(q)$-multilinear map satisfying the Leibniz rule with respect to $[\bfh^{\perp,e}_{r}(u), -]$:
\begin{equation}\label{eq:Serre-Leibniz}
  \big[\bfh^{\perp,e}_{r}(u),\, M(x_{1}, \ldots, x_{k})\big]
  = \sum_{p=1}^{k} M\big(x_{1}, \ldots, [\bfh^{\perp,e}_{r}(u), x_{p}], \ldots, x_{k}\big)
\end{equation}
for all $x_{1}, \ldots, x_{k} \in U(\ol{R}(z))$.
If $M(\bfe_{r}[0], \ldots, \bfe_{r}[0]) = 0$, then
\begin{equation*}
  \mathrm{Sym}_{w_{1}, \ldots, w_{k}} \, M\big(\bfe_{r}(w_{1}), \ldots, \bfe_{r}(w_{k})\big) = 0\,.
\end{equation*}
The analogous statement holds with $\bfe_{r}$ and $\bfh^{\perp,e}_{r}(u)$ replaced by $\bff_{r}$ and $\bfh^{\perp,f}_{r}(u)$.
\end{Prop}

\begin{proof}
We prove the case of $\bfe_{r}$; the case of $\bff_{r}$ is identical using $\bfh^{\perp,f}_{r}(u)$.
Define the symmetrized multilinear map $\wt{M} \colon U(\ol{R}(z))^{k} \to U(\ol{R}(z))$ by
\begin{equation*}
  \wt{M}(x_{1}, \ldots, x_{k}) \coloneqq \sum_{\sigma \in S_{k}} M(x_{\sigma(1)}, \ldots, x_{\sigma(k)})\,.
\end{equation*}
Summing~\eqref{eq:Serre-Leibniz} over $\sigma \in S_{k}$ shows that $\wt{M}$ satisfies~\eqref{eq:Serre-Leibniz} as well.
We prove by induction on $0 \leq s \leq k$ that
\begin{equation}\label{eq:Serre-lift-step}
  \wt{M}\big(\bfe_{r}(w_{1}), \ldots, \bfe_{r}(w_{s}), \underbrace{\bfe_{r}[0], \ldots, \bfe_{r}[0]}_{k - s}\big) = 0\,.
\end{equation}
For $s = 0$, the left-hand side equals $k!\, M(\bfe_{r}[0], \ldots, \bfe_{r}[0]) = 0$.
Assuming~\eqref{eq:Serre-lift-step} holds for some $0 \leq s < k$, applying $[\bfh^{\perp,e}_{r}(w_{s+1}), -]$ to both sides via~\eqref{eq:Serre-Leibniz} for $\wt{M}$ yields
\begin{align*}
  0 &= \big[\bfh^{\perp,e}_{r}(w_{s+1}),\, \wt{M}\big(\bfe_{r}(w_{1}), \ldots, \bfe_{r}(w_{s}), \bfe_{r}[0], \ldots, \bfe_{r}[0]\big)\big] \\
    &= \sum_{p=1}^{s} \wt{M}\big(\bfe_{r}(w_{1}), \ldots, [\bfh^{\perp,e}_{r}(w_{s+1}), \bfe_{r}(w_{p})], \ldots, \bfe_{r}(w_{s}), \bfe_{r}[0], \ldots, \bfe_{r}[0]\big) \\
    &\quad + \sum_{p=s+1}^{k} \wt{M}\big(\bfe_{r}(w_{1}), \ldots, \bfe_{r}(w_{s}), \underbrace{\bfe_{r}[0], \ldots, [\bfh^{\perp,e}_{r}(w_{s+1}), \bfe_{r}[0]], \ldots, \bfe_{r}[0]}_{k - s}\big)\,,
\end{align*}
where the supercommutator appears in the $p$-th argument in each sum.
By~\eqref{eq:h-perp-action} and the multilinearity of $\wt{M}$, the first sum equals
\begin{equation*}
  \sum_{p=1}^{s} \big(\delta(w_{s+1}/w_{p}) - 1\big)\, \wt{M}\big(\bfe_{r}(w_{1}), \ldots, \bfe_{r}(w_{s}), \bfe_{r}[0], \ldots, \bfe_{r}[0]\big) = 0
\end{equation*}
by the induction hypothesis.
By~\eqref{eq:h-perp-action-zero} and the symmetry of $\wt{M}$, each of the $k - s$ summands in the second sum equals
\begin{equation*}
  \wt{M}\big(\bfe_{r}(w_{1}), \ldots, \bfe_{r}(w_{s+1}), \bfe_{r}[0], \ldots, \bfe_{r}[0]\big)
  - \wt{M}\big(\bfe_{r}(w_{1}), \ldots, \bfe_{r}(w_{s}), \bfe_{r}[0], \ldots, \bfe_{r}[0]\big)\,,
\end{equation*}
whose second term vanishes by the induction hypothesis.
Combining both sums therefore yields
\begin{equation*}
  0 = (k - s)\, \wt{M}\big(\bfe_{r}(w_{1}), \ldots, \bfe_{r}(w_{s+1}), \bfe_{r}[0], \ldots, \bfe_{r}[0]\big)\,,
\end{equation*}
and dividing by $k - s > 0$ establishes~\eqref{eq:Serre-lift-step} for $s + 1$.
Setting $s = k$ yields
\begin{equation*}
  \mathrm{Sym}_{w_{1}, \ldots, w_{k}}\, M\big(\bfe_{r}(w_{1}), \ldots, \bfe_{r}(w_{k})\big)
  = \wt{M}\big(\bfe_{r}(w_{1}), \ldots, \bfe_{r}(w_{k})\big) = 0\,.\qedhere
\end{equation*}
\end{proof}

By~\eqref{eq:h-perp-action}, the derivation $[\bfh^{\perp,e}_{r}(u), -]$ annihilates all modes $\bfe_{j}[m]$ ($j \neq r$, $m \in \BZ$), so any multilinear expression built from products of $x_{1}, \ldots, x_{k}$ and modes $\bfe_{j}[m]$ ($j \neq r$) satisfies~\eqref{eq:Serre-Leibniz} (and analogously for $\bff$).
Applying Proposition~\ref{prop:finite-to-affine-Serre} to~\eqref{eq:A-finite-Serre-in-RLL} for each index $1 \leq r < N$ in turn and rescaling the spectral parameters as in~\eqref{eq:Xi-xplus}--\eqref{eq:Xi-xminus} yields the affine Serre relations~\eqref{eq:Dr-serre-1}--\eqref{eq:Dr-serre-3} (cf.\ Remark~\ref{rem:Dr-serre-1-sym}).
Combining with Subsection~\ref{ssec:Cartan-quadratic}, we conclude that $\Xi$ is a well-defined $\wh{Q}$-graded superalgebra homomorphism.


\subsection{Surjectivity}\label{ssec:Xi-surjectivity}
\

We prove by induction on $N \geq 2$ (for arbitrary parity sequences) that $\Xi$ is surjective.
By~\eqref{eq:L-Gauss-entries}, the superalgebra $U(\ol{R}(z))$ is generated by $q^{\pm c}, q^{\pm d}$, the coefficients of $\bfK^{\pm}_{a}(u)$ ($1 \leq a \leq N$), and the coefficients of $\bfe^{\pm}_{ba}(u), \bff^{\pm}_{ab}(u)$ ($1 \leq a < b \leq N$).
By~\eqref{eq:Xi-cd}--\eqref{eq:Xi-xminus} and~\eqref{eq:Gauss-zero-modes}, $q^{\pm c}, q^{\pm d}$ and all coefficients of $\bfK^{\pm}_{a}(u)$ ($1 \leq a \leq N$) and $\bfe^{\pm}_{i}(u), \bff^{\pm}_{i}(u)$ ($1 \leq i < N$) lie in $\Im(\Xi)$.
This immediately establishes the base case $N = 2$.

Assume now that $N \geq 3$ and that surjectivity holds in dimension $N - 1$.
By the induction hypothesis and the compatibility of the rank-reduction homomorphisms $\iota_{1}, \iota_{2}$ of~\eqref{eq:rank-red-upper}--\eqref{eq:rank-red-lower} with the Gauss decomposition, $\Im(\iota_{1})$ and $\Im(\iota_{2})$ are generated by $q^{\pm c}, q^{\pm d}$ together with the coefficients of $\bfK^{\pm}_{a}(u), \bfe^{\pm}_{i}(u), \bff^{\pm}_{i}(u)$ for $1 \leq a \leq N-1$, $1 \leq i < N-1$ and $2 \leq a \leq N$, $2 \leq i < N$, respectively.
In particular, $\Im(\iota_{1}), \Im(\iota_{2}) \subseteq \Im(\Xi)$, so all coefficients of $\bfe^{\pm}_{ba}(u), \bff^{\pm}_{ab}(u)$ with $(a,b) \neq (1,N)$ lie in $\Im(\Xi)$.
Moreover, by~\eqref{eq:gl-rtt-center-rel}--\eqref{eq:gl-rtt-degree-rel}, \eqref{eq:Gauss-zero-modes}, and~\eqref{eq:Gauss-kk-same}--\eqref{eq:Gauss-kminus-f}, for all choices of signs, $\bfK^{\pm}_{1}[0]$ commute with all generators of $\Im(\iota_{2})$ above, hence with the entire subalgebra $\Im(\iota_{2})$ (in particular with $\bfK^{\pm}_{N}(u)$, $\bfe^{\pm}_{N,2}(u)$, and $\bff^{\pm}_{2,N}(u)$), while $\bfK^{\pm}_{N}(u)$ commute with $\bfe^{\pm}_{1}(v)$ and $\bff^{\pm}_{1}(v)$ (in particular with $\bfe^{-}_{1}[0]$ and $\bff^{+}_{1}[0]$).
Extracting the $v^{0}$-coefficient of the $E_{N,2} \otimes E_{21}$ component of~\eqref{eq:rll-var-1} (for ``$-$''-sign, expanded in $u/v$) and~\eqref{eq:rll-var-2} therefore yields
\begin{equation}\label{eq:Xi-surj-e}
  (-1)^{\ol{2}}(q - q^{-1}) \bfe^{\pm}_{N,1}(u) = [\![\bfe^{-}_{1}[0], \bfe^{\pm}_{N,2}(u)]\!]_{q}\,,
\end{equation}
and analogously, extracting the $v^{0}$-coefficient of the $E_{2,N} \otimes E_{12}$ component of~\eqref{eq:rll-var-1} (for ``$+$''-sign, expanded in $v/u$) and~\eqref{eq:rll-var-6} yields
\begin{equation}\label{eq:Xi-surj-f}
  (-1)^{\ol{2}} (q - q^{-1}) \bff^{\pm}_{1,N}(u) = (-1)^{(\ol{1}+\ol{2})(\ol{2}+\ol{N})} q^{(\varepsilon_{2},\varepsilon_{2})} [\![\bff^{+}_{1}[0], \bff^{\pm}_{2,N}(u)]\!]_{q}\,.
\end{equation}
Since the right-hand sides of~\eqref{eq:Xi-surj-e}--\eqref{eq:Xi-surj-f} lie in $\Im(\Xi)$, all coefficients of $\bfe^{\pm}_{N,1}(u)$ and $\bff^{\pm}_{1,N}(u)$ lie in $\Im(\Xi)$ as well, completing the induction step (the same argument without $q^{\pm d}$ gives $U_{q}^{\ol{\Dr}}(\wt{\gl}(V)) \twoheadrightarrow U'(\ol{R}(z))$).

This completes the proof of Theorem~\ref{thm:Dr-gl-to-RLL}.


\smallskip

\section{The epimorphism \texorpdfstring{$\Psi$}{Psi}}\label{sec:DJ-to-Dr}

Throughout this section, we assume $(m,n) \neq (1,1),\,(2,2)$ (i.e.\ $N \geq 3$ with $(m,n) \neq (2,2)$, or $N = 2$ with $\alpha_{1} \in \wh{\Phi}_{\bbar{0}}$) with an arbitrary parity sequence $\gamma_{V}$.
We construct a surjective superalgebra homomorphism from the Drinfeld--Jimbo realization $\uqasl$ (and its extended counterpart $U_{q}^{\DrJ,\ext}(\wh{\ssl}(V))$) to the Drinfeld realization $U_{q}^{\Dr}(\wh{\ssl}(V))$ (resp.\ $U_{q}^{\Dr,\ext}(\wh{\ssl}(V))$).

To state the homomorphism concisely, we introduce the following notation in $U_{q}^{\Dr,\ext}(\wh{\ssl}(V))$.
For any $\beta = \sum_{i=1}^{N-1} m_{i}\alpha_{i} \in Q$, we set $q^{\pm h_{\beta}} \coloneqq \prod_{i=1}^{N-1} (k^{\pm}_{i,0})^{m_{i}}$; in particular, $q^{\pm h_{i}} \coloneqq k^{\pm}_{i,0} = K^{\pm}_{i,0} K^{\mp}_{i+1,0}$ for $1 \leq i < N$ and $q^{\pm h_{\theta}} = \prod_{i=1}^{N-1} q^{\pm h_{i}} = K^{\pm}_{1,0} K^{\mp}_{N,0}$.
Using the $q$-supercommutator~\eqref{eq:q-affine-superbracket}, we define the left- and right-nested $q$-supercommutators of $\wh{Q}$-homogeneous elements $a_{1}, \ldots, a_{n}$ ($n \geq 1$) by $[\![a_{1}]\!]_{q} = [\![a_{1}]\!]_{q}' \coloneqq a_{1}$ and, for $n > 1$,
\begin{align*}
  [\![a_{1}, \ldots, a_{n}]\!]_{q} &\coloneqq [\![ \cdots [\![ [\![a_{1}, a_{2}]\!]_{q}, a_{3} ]\!]_{q} \cdots, a_{n} ]\!]_{q} \,, \\
  [\![a_{1}, \ldots, a_{n}]\!]_{q}' &\coloneqq [\![ a_{1}, [\![ a_{2}, \ldots, [\![a_{n-1}, a_{n}]\!]_{q} \cdots ]\!]_{q} ]\!]_{q} \,.
\end{align*}
We also set
\begin{equation}\label{eq:sigma-sign-def}
  \sigma_{i} \coloneqq (-1)^{N - i + 1} (-1)^{\ol{i}(\ol{i} + \ol{N})} (-1)^{\sum_{j=i}^{N-1} \ol{j}\,\ol{j+1}} \in \{\pm 1\} \qquad (1 \leq i \leq N-1) \,.
\end{equation}

\begin{Thm}\label{thm:DJ-to-Dr}
The following assignment on the generators defines a surjective $\wh{Q}$-graded superalgebra homomorphism
\begin{equation*}
  \Psi \colon U_{q}^{\DrJ,\ext}(\wh{\ssl}(V)) \twoheadrightarrow U_{q}^{\Dr,\ext}(\wh{\ssl}(V))
\end{equation*}
(which restricts to $\uqasl \twoheadrightarrow U_{q}^{\Dr}(\wh{\ssl}(V))$, $U_{q}^{\DrJ,\ext}(\wt{\ssl}(V)) \twoheadrightarrow U_{q}^{\Dr,\ext}(\wt{\ssl}(V))$, and $U_{q}^{\DrJ}(\wt{\ssl}(V)) \twoheadrightarrow U_{q}^{\Dr}(\wt{\ssl}(V))$):
\begin{align}
  q^{\pm c} &\mapsto q^{\pm c} \,, \qquad
  q^{\pm d} \mapsto q^{\pm d} \,, \qquad
  q^{\pm H_{a}} \mapsto K^{\pm}_{a,0} \qquad (1 \leq a \leq N) \,, \label{eq:Psi-Cartan} \\
  e_{i} &\mapsto x^{+}_{i,0} \,, \qquad
  f_{i} \mapsto x^{-}_{i,0} \qquad (1 \leq i < N) \,, \label{eq:Psi-finite} \\
  e_{0} &\mapsto \sigma_{1} [\![x^{-}_{1,0}, \ldots, x^{-}_{N-2,0}, x^{-}_{N-1,1}]\!]_{q}' \, q^{c} q^{-h_{\theta}} \,, \label{eq:Psi-e0} \\
  f_{0} &\mapsto (-1)^{\ol{N}} q^{\sum_{i=2}^{N-1}(-1)^{\ol{i}}} q^{-c} q^{h_{\theta}} [\![x^{+}_{1,0}, \ldots, x^{+}_{N-2,0}, x^{+}_{N-1,-1}]\!]_{q}' \,. \label{eq:Psi-f0}
\end{align}
In particular, $\Psi(q^{\pm h_{i}}) = q^{\pm h_{i}} = k^{\pm}_{i,0}$ ($1 \leq i < N$) and $\Psi(q^{\pm h_{0}}) = q^{\pm c} q^{\mp h_{\theta}}$.
\end{Thm}

Note that for $N = 2$ (so $\ol{1} = \ol{2}$), the empty sum $\sum_{i=2}^{1}(-1)^{\ol{i}}$ vanishes and $\sigma_{1} = (-1)^{\ol{1}}$, so~\eqref{eq:Psi-e0}--\eqref{eq:Psi-f0} specialize to
\begin{equation*}
  \Psi(e_{0}) = (-1)^{\ol{1}} x^{-}_{1,1} q^{c} q^{-h_{1}} \,, \qquad
  \Psi(f_{0}) = (-1)^{\ol{2}} q^{-c} q^{h_{1}} x^{+}_{1,-1} \,.
\end{equation*}
The proof of Theorem~\ref{thm:DJ-to-Dr} occupies Subsections~\ref{ssec:DJ-Dr-prelim}--\ref{ssec:Psi-surj-comp}.


\subsection{Preliminary identities}\label{ssec:DJ-Dr-prelim}
\

We collect several algebraic identities in $U_{q}^{\Dr}(\wh{\ssl}(V))$ that will be used in the proof of Theorem~\ref{thm:DJ-to-Dr}.
Throughout, we set $\nu_{a} \coloneqq q^{(\varepsilon_{a},\varepsilon_{a})} = q^{(-1)^{\ol{a}}}$ for $1 \leq a \leq N$.

\begin{itemize}[leftmargin=0.6cm]
  \item For any $\BZ_{2}$-homogeneous (resp.\ $\wh{Q}$-homogeneous) elements $a, b$ and $\nu \in \BC(q)^{\times}$, we have:
  \begin{equation}\label{eq:q-comm-swap}
    [a, b]_{\nu} = -(-1)^{|a||b|} \nu [b, a]_{\nu^{-1}} \,, \qquad
    [\![a, b]\!]_{q} = -(-1)^{|a||b|} q^{(\deg(a), \deg(b))} [\![b, a]\!]_{q^{-1}} \,.
  \end{equation}

  \item For any $\BZ_{2}$-homogeneous elements $a, b, c$ and $\mu_{1}, \mu_{2} \in \BC(q)$, $\mu_{3} \in \BC(q)^{\times}$, direct expansion gives the generalized super-Jacobi identities (cf.~\cite[(6.9.1)]{y}):
  \begin{align}
    [a, [b, c]_{\mu_{1}}]_{\mu_{2}}
      &= [[a, b]_{\mu_{3}}, c]_{\mu_{1}\mu_{2}/\mu_{3}} + (-1)^{|a||b|} \mu_{3} [b, [a, c]_{\mu_{2}/\mu_{3}}]_{\mu_{1}/\mu_{3}} \,, \label{eq:gen-Jacobi-L} \\
    [[b, c]_{\mu_{1}}, a]_{\mu_{2}}
      &= [b, [c, a]_{\mu_{3}}]_{\mu_{1}\mu_{2}/\mu_{3}} + (-1)^{|a||c|} \mu_{3} [[b, a]_{\mu_{2}/\mu_{3}}, c]_{\mu_{1}/\mu_{3}} \,. \label{eq:gen-Jacobi-R}
  \end{align}
  In particular, setting $\mu_{2} = \mu_{3} = 1$ in~\eqref{eq:gen-Jacobi-L} gives the (super)derivation property of $[a,-]$:
  \begin{equation}\label{eq:std-Jacobi}
    [a, [b, c]_{\mu_{1}}] = [[a, b], c]_{\mu_{1}} + (-1)^{|a||b|} [b, [a, c]]_{\mu_{1}} \,,
  \end{equation}
  and whenever $[a, b] = 0$, setting $\mu_{3} = 1$ in~\eqref{eq:gen-Jacobi-L} gives
  \begin{equation}\label{eq:commuting-swap-L}
    [a, [b, c]_{\mu_{1}}]_{\mu_{2}} = (-1)^{|a||b|} [b, [a, c]_{\mu_{2}}]_{\mu_{1}} \,,
  \end{equation}
  while setting $\mu_{3} = \mu_{2}$ in~\eqref{eq:gen-Jacobi-R} (and swapping $a \leftrightarrow b$ and $\mu_{1} \leftrightarrow \mu_{2}$) gives
  \begin{equation}\label{eq:commuting-swap-R}
    [a, [c, b]_{\mu_{1}}]_{\mu_{2}} = [[a, c]_{\mu_{2}}, b]_{\mu_{1}} \,.
  \end{equation}

  \item For any $\beta \in Q$, $\nu \in \BC(q)^{\times}$, and $\wh{Q}$-homogeneous elements $a, b \in U_{q}^{\Dr}(\wh{\ssl}(V))$, we have:
  \begin{equation}\label{eq:Cartan-pullout}
  \begin{split}
    [q^{h_{\beta}} a, b]_{\nu} &= q^{h_{\beta}} [a, b]_{\nu q^{-(\beta,\deg(b))}} \,, \qquad
    [a q^{h_{\beta}}, b]_{\nu} = q^{(\beta,\deg(b))} [a, b]_{\nu q^{-(\beta,\deg(b))}} q^{h_{\beta}} \,, \\
    [b, a q^{h_{\beta}}]_{\nu} &= [b, a]_{\nu q^{(\beta,\deg(b))}} q^{h_{\beta}} \,, \qquad
    [b, q^{h_{\beta}} a]_{\nu} = q^{-(\beta,\deg(b))} q^{h_{\beta}} [b, a]_{\nu q^{(\beta,\deg(b))}} \,.
  \end{split}
  \end{equation}

  \item Comparing coefficients in~\eqref{eq:Dr-xplus-xminus} yields, for all $1 \leq i, j < N$ and $r, s \in \BZ$:
  \begin{equation}\label{eq:Dr-ef-modes}
    [x^{\mp}_{i,r}, x^{\pm}_{j,s}] = 0 \quad (i \neq j) \,, \qquad
    [x^{\mp}_{i,0}, x^{\pm}_{j,0}] = \delta_{ij} (\mp 1)^{\ol{i}+\ol{i+1}} \frac{q^{\mp h_{i}} - q^{\pm h_{i}}}{q - q^{-1}} \,.
  \end{equation}

  \item Comparing the $z^{-1}$-coefficients of~\eqref{eq:Dr-sl-log-def} gives
  \begin{equation*}
    k^{+}_{i,1} = (q - q^{-1}) q^{h_{i}} h_{i,1} \qquad (1 \leq i < N) \,.
  \end{equation*}
  Comparing the $z^{0}w^{-1}$-coefficients of~\eqref{eq:Dr-xplus-xminus} and specializing~\eqref{eq:Dr-sl-log-h-e}--\eqref{eq:Dr-sl-log-h-f} at $m = 1$ then yields, for all $1 \leq i,j < N$ and $r \in \BZ$:
  \begin{equation}\label{eq:Dr-h1-rel}
    [x^{+}_{i,0}, x^{-}_{j,1}] = \delta_{ij} q^{-c} q^{h_{i}} h_{i,1} \,, \qquad
    [h_{i,1}, x^{+}_{j,r}] = [a_{ij}]_{q} \, x^{+}_{j,r+1} \,, \qquad
    [h_{i,1}, x^{-}_{j,r}] = -[a_{ij}]_{q} \, q^{c} x^{-}_{j,r+1} \,.
  \end{equation}

  \item Comparing coefficients in~\eqref{eq:Dr-serre-1} yields, for all $1 \leq i, j < N$ and $r, s \in \BZ$:
  \begin{equation}\label{eq:Dr-comm-modes}
    [x^{\pm}_{i,r}, x^{\pm}_{j,s}] = 0 \qquad \text{if \ } a_{ij} = 0 \,.
  \end{equation}

  \item Comparing the coefficients of $z^{-r}w^{-s-1}$ in~\eqref{eq:Dr-vertex} yields, for all $1 \leq i,j < N$ and $r,s \in \BZ$:
  \begin{equation}\label{eq:Dr-vertex-modes}
    [x^{\pm}_{i,r+1}, x^{\pm}_{j,s}]_{q^{\pm a_{ij}}} + (-1)^{|x^{\pm}_{i,0}||x^{\pm}_{j,0}|} [x^{\pm}_{j,s+1}, x^{\pm}_{i,r}]_{q^{\pm a_{ij}}} = 0 \,.
  \end{equation}
  For adjacent indices $|i - j| = 1$, we obtain:
  \begin{equation}\label{eq:Dr-vertex-swap}
    [\![x^{\pm}_{i,0}, x^{\pm}_{j,\mp 1}]\!]_{q}
    = -(-1)^{|x^{\pm}_{i,0}||x^{\pm}_{j,0}|} [\![x^{\pm}_{j,0}, x^{\pm}_{i,\mp 1}]\!]_{q} \,,
  \end{equation}
  by setting $r = s = -1$ in~\eqref{eq:Dr-vertex-modes} (for ``$+$''-sign), and setting $r = s = 0$ in~\eqref{eq:Dr-vertex-modes} followed by~\eqref{eq:q-comm-swap} (for ``$-$''-sign).
\end{itemize}

We first compute the supercommutator of $x^{\mp}_{i,0}$ with nested $q$-supercommutators of $x^{\pm}$-modes:

\begin{Lem}\label{lem:bracket-nested}
Let $r \geq 2$, $l \in \BZ$, and $i, i_{1}, \ldots, i_{r} \in \{1, \ldots, N-1\}$ with $i \neq i_{1}$.
Setting $n_{s} \coloneqq \sum_{1 \leq s' < s} (\alpha_{i_{s}}, \alpha_{i_{s'}})$ for $2 \leq s \leq r$, we have:
{\small
\begin{equation}\label{eq:bracket-nested-L}
\begin{split}
  &\big[x^{\mp}_{i,0}, [\![x^{\pm}_{i_{1},l}, x^{\pm}_{i_{2},0}, \ldots, x^{\pm}_{i_{r},0}]\!]_{q}\big] \\
  &\quad = \sum_{s=2}^{r} \delta_{i,i_{s}} (\mp 1)^{\ol{i}+\ol{i+1}} (-1)^{\sum_{s'=1}^{s-1}(\ol{i}+\ol{i+1})(\ol{i_{s'}}+\ol{i_{s'}+1})} [n_{s}]_{q}\, q^{\pm h_{i}} [\![x^{\pm}_{i_{1},l}, x^{\pm}_{i_{2},0}, \ldots, \wh{x^{\pm}_{i_{s},0}}, \ldots, x^{\pm}_{i_{r},0}]\!]_{q} \,,
\end{split}
\end{equation}
\begin{equation}\label{eq:bracket-nested-R}
\begin{split}
  &\big[x^{\mp}_{i,0}, [\![x^{\pm}_{i_{r},0}, \ldots, x^{\pm}_{i_{2},0}, x^{\pm}_{i_{1},l}]\!]_{q}'\big] \\
  &\quad = -\sum_{s=2}^{r} \delta_{i,i_{s}} (\mp 1)^{\ol{i}+\ol{i+1}} (-1)^{\sum_{s'=s+1}^{r}(\ol{i}+\ol{i+1})(\ol{i_{s'}}+\ol{i_{s'}+1})} [n_{s}]_{q}\, [\![x^{\pm}_{i_{r},0}, \ldots, \wh{x^{\pm}_{i_{s},0}}, \ldots, x^{\pm}_{i_{2},0}, x^{\pm}_{i_{1},l}]\!]_{q}'\, q^{\mp h_{i}} \,,
\end{split}
\end{equation}}
where the hat $\wh{\,\cdot\,}$ denotes omission of the corresponding entry.
\end{Lem}

\begin{proof}
We prove~\eqref{eq:bracket-nested-L} by induction on $r \geq 2$; the proof of~\eqref{eq:bracket-nested-R} is completely analogous.
\begin{itemize}[leftmargin=0.6cm]
  \item \emph{Base case ($r = 2$):}
  Since $i \neq i_{1}$, we have $[x^{\mp}_{i,0}, x^{\pm}_{i_{1},l}] = 0$ by~\eqref{eq:Dr-ef-modes}.
  If $i \neq i_{2}$, then $[x^{\mp}_{i,0}, x^{\pm}_{i_{2},0}] = 0$ as well by~\eqref{eq:Dr-ef-modes}, so both sides vanish by~\eqref{eq:std-Jacobi}.
  If $i = i_{2}$, then
  \begin{align*}
    \big[x^{\mp}_{i,0}, [x^{\pm}_{i_{1},l}, x^{\pm}_{i,0}]_{q^{n_{2}}}\big]
    &\overset{\eqref{eq:commuting-swap-L},\,\eqref{eq:Dr-ef-modes}}{=} (-1)^{(\ol{i}+\ol{i+1})(\ol{i_{1}}+\ol{i_{1}+1})} \big[x^{\pm}_{i_{1},l}, [x^{\mp}_{i,0}, x^{\pm}_{i,0}]\big]_{q^{n_{2}}} \\
    &\overset{\eqref{eq:Dr-ef-modes}}{=} (\mp 1)^{\ol{i}+\ol{i+1}} (-1)^{(\ol{i}+\ol{i+1})(\ol{i_{1}}+\ol{i_{1}+1})} \Big[x^{\pm}_{i_{1},l}, \frac{q^{\mp h_{i}} - q^{\pm h_{i}}}{q - q^{-1}}\Big]_{q^{n_{2}}} \\
    &\overset{\eqref{eq:Cartan-pullout}}{=} (\mp 1)^{\ol{i}+\ol{i+1}} (-1)^{(\ol{i}+\ol{i+1})(\ol{i_{1}}+\ol{i_{1}+1})} [n_{2}]_{q}\, q^{\pm h_{i}} x^{\pm}_{i_{1},l} \,,
  \end{align*}
  where the last step uses $[x^{\pm}_{i_{1},l}, q^{\mp h_{i}}]_{q^{n_{2}}} = 0$ and $[x^{\pm}_{i_{1},l}, q^{\pm h_{i}}]_{q^{n_{2}}} = (q^{-n_{2}} - q^{n_{2}}) q^{\pm h_{i}} x^{\pm}_{i_{1},l}$.

  \item \emph{Induction step ($r > 2$):}
  Set
  \begin{equation*}
    W^{\pm}_{r-1} \coloneqq [\![x^{\pm}_{i_{1},l}, x^{\pm}_{i_{2},0}, \ldots, x^{\pm}_{i_{r-1},0}]\!]_{q} \,, \qquad
    W^{(s),\pm}_{r-1} \coloneqq [\![x^{\pm}_{i_{1},l}, x^{\pm}_{i_{2},0}, \ldots, \wh{x^{\pm}_{i_{s},0}}, \ldots, x^{\pm}_{i_{r-1},0}]\!]_{q} \quad (2 \leq s \leq r - 1) \,,
  \end{equation*}
  so that $[\![x^{\pm}_{i_{1},l}, \ldots, x^{\pm}_{i_{r},0}]\!]_{q} = [W^{\pm}_{r-1}, x^{\pm}_{i_{r},0}]_{q^{n_{r}}}$.
  Expanding yields
  \begin{equation*}
    \big[x^{\mp}_{i,0}, [W^{\pm}_{r-1}, x^{\pm}_{i_{r},0}]_{q^{n_{r}}}\big]
    \overset{\eqref{eq:std-Jacobi}}{=} \big[[x^{\mp}_{i,0}, W^{\pm}_{r-1}], x^{\pm}_{i_{r},0}\big]_{q^{n_{r}}}
    + (-1)^{|x^{\mp}_{i,0}||W^{\pm}_{r-1}|} \big[W^{\pm}_{r-1}, [x^{\mp}_{i,0}, x^{\pm}_{i_{r},0}]\big]_{q^{n_{r}}} \,.
  \end{equation*}
  By the induction hypothesis, the first term expands as
  \begin{align*}
    &\big[[x^{\mp}_{i,0}, W^{\pm}_{r-1}], x^{\pm}_{i_{r},0}\big]_{q^{n_{r}}} \\
    &\quad = \sum_{s=2}^{r-1} \delta_{i,i_{s}} (\mp 1)^{\ol{i}+\ol{i+1}} (-1)^{\sum_{s'=1}^{s-1}(\ol{i}+\ol{i+1})(\ol{i_{s'}}+\ol{i_{s'}+1})} [n_{s}]_{q}\, \big[q^{\pm h_{i}} W^{(s),\pm}_{r-1}, x^{\pm}_{i_{r},0}\big]_{q^{n_{r}}} \\
    &\quad \overset{\eqref{eq:Cartan-pullout}}{=} \sum_{s=2}^{r-1} \delta_{i,i_{s}} (\mp 1)^{\ol{i}+\ol{i+1}} (-1)^{\sum_{s'=1}^{s-1}(\ol{i}+\ol{i+1})(\ol{i_{s'}}+\ol{i_{s'}+1})} [n_{s}]_{q}\, q^{\pm h_{i}} \big[W^{(s),\pm}_{r-1}, x^{\pm}_{i_{r},0}\big]_{q^{n_{r}} q^{-(\alpha_{i}, \alpha_{i_{r}})}} \\
    &\quad = \sum_{s=2}^{r-1} \delta_{i,i_{s}} (\mp 1)^{\ol{i}+\ol{i+1}} (-1)^{\sum_{s'=1}^{s-1}(\ol{i}+\ol{i+1})(\ol{i_{s'}}+\ol{i_{s'}+1})} [n_{s}]_{q}\, q^{\pm h_{i}} [\![x^{\pm}_{i_{1},l}, x^{\pm}_{i_{2},0}, \ldots, \wh{x^{\pm}_{i_{s},0}}, \ldots, x^{\pm}_{i_{r},0}]\!]_{q} \,,
  \end{align*}
  where the last equality uses $(\deg(W^{(s),\pm}_{r-1}), \deg(x^{\pm}_{i_{r},0})) = n_{r} - (\alpha_{i_{s}}, \alpha_{i_{r}})$.
  For the second term, if $i \neq i_{r}$ it vanishes by~\eqref{eq:Dr-ef-modes}; if $i = i_{r}$, then $(\alpha_{i}, \deg(W^{\pm}_{r-1})) = \pm n_{r}$, so
  \begin{align*}
    &(-1)^{|x^{\mp}_{i,0}||W^{\pm}_{r-1}|} \big[W^{\pm}_{r-1}, [x^{\mp}_{i,0}, x^{\pm}_{i,0}]\big]_{q^{n_{r}}} \\
    &\qquad \overset{\eqref{eq:Dr-ef-modes}}{=} (\mp 1)^{\ol{i}+\ol{i+1}} (-1)^{\sum_{s'=1}^{r-1}(\ol{i}+\ol{i+1})(\ol{i_{s'}}+\ol{i_{s'}+1})} \Big[W^{\pm}_{r-1}, \frac{q^{\mp h_{i}} - q^{\pm h_{i}}}{q - q^{-1}}\Big]_{q^{n_{r}}} \\
    &\qquad \overset{\eqref{eq:Cartan-pullout}}{=} (\mp 1)^{\ol{i}+\ol{i+1}} (-1)^{\sum_{s'=1}^{r-1}(\ol{i}+\ol{i+1})(\ol{i_{s'}}+\ol{i_{s'}+1})} [n_{r}]_{q}\, q^{\pm h_{i}} W^{\pm}_{r-1} \,,
  \end{align*}
  which gives the $s = r$ summand.
  This completes the induction step and concludes the proof. \qedhere
\end{itemize}
\end{proof}

We note the following standard result:

\begin{Lem}\label{lem:Jing-commutator}
Let $y_{1}, y_{2}, y_{3} \in U_{q}^{\Dr}(\wh{\ssl}(V))$ be $\BZ_{2}$-homogeneous with $|y_{1}| = \bbar{0}$, and let $\nu \in \BC(q)^{\times}$ satisfy $\nu^{2} \neq -1$.
Assume that $[y_{2}, y_{3}] = 0$ and $[y_{1}, [y_{1}, y_{s}]_{\nu}]_{\nu^{-1}} = 0$ for $s \in \{2, 3\}$.
Then
\begin{equation*}
  \big[y_{1}, [y_{2}, [y_{1}, y_{3}]_{\nu}]_{\nu}\big] = 0 \,.
\end{equation*}
\end{Lem}

\begin{proof}
Since $[y_{2}, y_{3}] = 0$ and $|y_{1}| = \bbar{0}$, we have
\begin{equation*}
  \big[y_{1}, [y_{2}, [y_{1}, y_{3}]_{\nu}]_{\nu}\big]
  \overset{\eqref{eq:commuting-swap-R}}{=} \big[y_{1}, [[y_{2}, y_{1}]_{\nu}, y_{3}]_{\nu}\big]
  = -\big[[[y_{2}, y_{1}]_{\nu}, y_{3}]_{\nu}, y_{1}\big] \,.
\end{equation*}
Moreover, the hypothesis $[y_{1}, [y_{1}, y_{s}]_{\nu}]_{\nu^{-1}} = 0$ ($s \in \{2, 3\}$) is equivalent to $(\nu + \nu^{-1}) y_{1} y_{s} y_{1} = y_{1}^{2} y_{s} + y_{s} y_{1}^{2}$.
Since $\nu + \nu^{-1} \neq 0$, the identity~\eqref{eq:Serre-deg4-even-calc} (with $x = y_{1}$, $a = y_{2}$, $b = y_{3}$) yields $\big[[[y_{2}, y_{1}]_{\nu}, y_{3}]_{\nu}, y_{1}\big] = 0$.
\end{proof}

As an immediate corollary, we obtain:

\begin{Cor}\label{cor:Jing-square-zero}
Let $y_{1}, y_{2} \in U_{q}^{\Dr}(\wh{\ssl}(V))$ be $\BZ_{2}$-homogeneous with $\vert{}y_{1}\vert{} = \bbar{0}$ and $\vert{}y_{2}\vert{} = \bbar{1}$, and let $\nu \in \BC(q)^{\times}$ satisfy $\nu^{2} \neq -1$.
Assume that $[y_{2}, y_{2}] = 0$ and $[y_{1}, [y_{1}, y_{2}]_{\nu}]_{\nu^{-1}} = 0$.
Then
\begin{equation*}
  \big[[y_{1}, y_{2}]_{\nu}, [y_{1}, y_{2}]_{\nu}\big] = 0 \,.
\end{equation*}
\end{Cor}

\begin{proof}
Set $z \coloneqq [y_{1}, y_{2}]_{\nu}$ (so $\vert{}z\vert{} = \bbar{1}$).
Applying~\eqref{eq:gen-Jacobi-R} to $[z, z] = [[y_{1}, y_{2}]_{\nu}, z]$ with $\mu_{3} = \nu$ yields
\begin{equation*}
  [z, z]
  \overset{\eqref{eq:gen-Jacobi-R}}{=} \big[y_{1}, [y_{2}, z]_{\nu}\big] - \nu \big[[y_{1}, z]_{\nu^{-1}}, y_{2}\big] = 0 \,,
\end{equation*}
where the first term vanishes by Lemma~\ref{lem:Jing-commutator} (with $y_{3} = y_{2}$) and the second term vanishes by the hypothesis $[y_{1}, z]_{\nu^{-1}} = 0$.
\end{proof}

Next, we establish two identities for right-nested $q$-supercommutators of consecutive root vectors:

\begin{Lem}\label{lem:vanishing-nested}
For all $1 \leq i \leq j \leq k \leq N-1$ with $i < k$, we have
\begin{equation}\label{eq:vanishing-nested}
  \big[\!\big[x^{\pm}_{j,0}, [\![x^{\pm}_{i,0}, \ldots, x^{\pm}_{k-1,0}, x^{\pm}_{k,\mp 1}]\!]_{q}'\big]\!\big]_{q} = 0 \,.
\end{equation}
\end{Lem}

\begin{proof}
We proceed by induction on $k - i \geq 1$.
\begin{itemize}[leftmargin=0.6cm]
  \item \emph{Base case ($k - i = 1$):}
  For $j = i$, comparing the $z_{1}^{0} z_{2}^{0} w^{\pm 1}$-coefficients of~\eqref{eq:Dr-serre-2} (using Remark~\ref{rem:Dr-Serre-general-parity} for $\alpha_{i} \in \Phi_{\bbar{1}}$) gives $\big[\!\big[x^{\pm}_{i,0}, [\![x^{\pm}_{i,0}, x^{\pm}_{i+1,\mp 1}]\!]_{q}\big]\!\big]_{q} = 0$.
  For $j = i + 1$, we obtain
  \begin{equation*}
    \big[\!\big[x^{\pm}_{i+1,0}, [\![x^{\pm}_{i,0}, x^{\pm}_{i+1,\mp 1}]\!]_{q}\big]\!\big]_{q}
    \overset{\eqref{eq:Dr-vertex-swap}}{=} -(-1)^{|x^{\pm}_{i,0}||x^{\pm}_{i+1,0}|} \big[\!\big[x^{\pm}_{i+1,0}, [\![x^{\pm}_{i+1,0}, x^{\pm}_{i,\mp 1}]\!]_{q}\big]\!\big]_{q}
    = 0 \,,
  \end{equation*}
  again by~\eqref{eq:Dr-serre-2} and Remark~\ref{rem:Dr-Serre-general-parity}.

  \item \emph{Induction step ($k - i \geq 2$):}
  For $i < s \leq k$, set $Z^{\pm}_{s} \coloneqq [\![x^{\pm}_{s,0}, \ldots, x^{\pm}_{k-1,0}, x^{\pm}_{k,\mp 1}]\!]_{q}'$, so that the left-hand side of~\eqref{eq:vanishing-nested} is $[\![x^{\pm}_{j,0}, [\![x^{\pm}_{i,0}, Z^{\pm}_{i+1}]\!]_{q}]\!]_{q}$.
  There are four cases:
  \begin{enumerate}[label=(\alph*),leftmargin=0.7cm]
    \item If $j > i + 1$, then $[x^{\pm}_{j,0}, x^{\pm}_{i,0}] = 0$ by~\eqref{eq:Dr-comm-modes}, so
    \begin{equation*}
      \big[\!\big[x^{\pm}_{j,0}, [\![x^{\pm}_{i,0}, Z^{\pm}_{i+1}]\!]_{q}\big]\!\big]_{q}
      \overset{\eqref{eq:commuting-swap-L}}{=} (-1)^{|x^{\pm}_{j,0}||x^{\pm}_{i,0}|} \big[\!\big[x^{\pm}_{i,0}, [\![x^{\pm}_{j,0}, Z^{\pm}_{i+1}]\!]_{q}\big]\!\big]_{q}
      = 0 \,,
    \end{equation*}
    where $[\![x^{\pm}_{j,0}, Z^{\pm}_{i+1}]\!]_{q} = 0$ by the induction hypothesis (with $i$ replaced by $i + 1$).

    \item If $j = i$, then $[x^{\pm}_{i,0}, x^{\pm}_{s,r}] = 0$ for all $s \geq i + 2$ and $r \in \BZ$ by~\eqref{eq:Dr-comm-modes}, so $[x^{\pm}_{i,0}, Z^{\pm}_{i+2}] = 0$.
    We compute
    \begin{align*}
      \big[\!\big[x^{\pm}_{i,0}, [\![x^{\pm}_{i,0}, [\![x^{\pm}_{i+1,0}, Z^{\pm}_{i+2}]\!]_{q}]\!]_{q}\big]\!\big]_{q}
      &\overset{\eqref{eq:commuting-swap-R}}{=} \big[\!\big[x^{\pm}_{i,0}, [\![[\![x^{\pm}_{i,0}, x^{\pm}_{i+1,0}]\!]_{q}, Z^{\pm}_{i+2}]\!]_{q}\big]\!\big]_{q} \\
      &\overset{\eqref{eq:commuting-swap-R}}{=} \big[\!\big[[\![x^{\pm}_{i,0}, x^{\pm}_{i,0}, x^{\pm}_{i+1,0}]\!]_{q}', Z^{\pm}_{i+2}\big]\!\big]_{q}
      = 0 \,,
    \end{align*}
    where $[\![x^{\pm}_{i,0}, x^{\pm}_{i,0}, x^{\pm}_{i+1,0}]\!]_{q}' = 0$ by~\eqref{eq:Dr-serre-2} and Remark~\ref{rem:Dr-Serre-general-parity}.

    \item If $j = i + 1$ and $k = i + 2$, repeatedly reversing the brackets via~\eqref{eq:q-comm-swap} shows that $\big[\!\big[x^{\pm}_{i+1,0}, [\![x^{\pm}_{i,0}, [\![x^{\pm}_{i+1,0}, x^{\pm}_{i+2,\mp 1}]\!]_{q}]\!]_{q}\big]\!\big]_{q}$ is a nonzero scalar multiple of
    \begin{equation*}
      [\![[\![[\![x^{\pm}_{i+2,\mp 1}, x^{\pm}_{i+1,0}]\!]_{q^{-1}}, x^{\pm}_{i,0}]\!]_{q^{-1}}, x^{\pm}_{i+1,0}]\!]_{q^{-1}}
      = 0 \,,
    \end{equation*}
    the latter obtained by comparing the $w_{i+2}^{\pm 1} z_{1}^{0} w_{i}^{0} z_{2}^{0}$-coefficients of both sides in~\eqref{eq:Dr-serre-3} (with $i$ replaced by $i + 1$) together with Remarks~\ref{rem:Dr-opposite-q-commutator}--\ref{rem:Dr-Serre-general-parity}.

    \item If $j = i + 1$ and $k > i + 2$, then we shall use $[x^{\pm}_{k,0}, x^{\pm}_{s,0}] = 0$ for all $s \leq k - 2$ (by~\eqref{eq:Dr-comm-modes}).
    Rewriting the innermost bracket $[\![x^{\pm}_{k-1,0}, x^{\pm}_{k,\mp 1}]\!]_{q}$ and moving $x^{\pm}_{k,0}$ to the left past $x^{\pm}_{k-2,0}, \ldots, x^{\pm}_{i,0}$ and $x^{\pm}_{i+1,0}$ yields
    \begin{align*}
      &\big[\!\big[x^{\pm}_{i+1,0}, [\![x^{\pm}_{i,0}, \ldots, x^{\pm}_{k-2,0}, [\![x^{\pm}_{k-1,0}, x^{\pm}_{k,\mp 1}]\!]_{q}]\!]_{q}'\big]\!\big]_{q} \\
      &\qquad \overset{\eqref{eq:Dr-vertex-swap}}{=} -(-1)^{(\ol{k-1}+\ol{k})(\ol{k}+\ol{k+1})} \big[\!\big[x^{\pm}_{i+1,0}, [\![x^{\pm}_{i,0}, \ldots, x^{\pm}_{k-2,0}, [\![x^{\pm}_{k,0}, x^{\pm}_{k-1,\mp 1}]\!]_{q}]\!]_{q}'\big]\!\big]_{q} \\
      &\qquad \overset{\eqref{eq:commuting-swap-L}}{=} -(-1)^{(\ol{i}+\ol{i+1}+\ol{i+2}+\ol{k})(\ol{k}+\ol{k+1})} \Big[\!\Big[x^{\pm}_{k,0}, \big[\!\big[x^{\pm}_{i+1,0}, [\![x^{\pm}_{i,0}, \ldots, x^{\pm}_{k-2,0}, x^{\pm}_{k-1,\mp 1}]\!]_{q}'\big]\!\big]_{q}\Big]\!\Big]_{q}
      = 0 \,,
    \end{align*}
    where $\big[\!\big[x^{\pm}_{i+1,0}, [\![x^{\pm}_{i,0}, \ldots, x^{\pm}_{k-2,0}, x^{\pm}_{k-1,\mp 1}]\!]_{q}'\big]\!\big]_{q} = 0$ by the induction hypothesis (with $k$ replaced by $k - 1$). \qedhere
  \end{enumerate}
\end{itemize}
\end{proof}

Finally, the following lemma allows us to reorder the indices in a right-nested $q$-supercommutator by shifting the mode index by $\mp 1$:

\begin{Lem}\label{lem:index-reversal}
For all $1 \leq i \leq j < k \leq N-1$, we have
\begin{equation}\label{eq:index-reversal-gen}
\begin{split}
  &[\![x^{\pm}_{i,0}, \ldots, x^{\pm}_{k-1,0}, x^{\pm}_{k,\mp 1}]\!]_{q}' \\
  &\quad = (-1)^{k-j} (-1)^{\sum_{s=j+1}^{k}(\ol{i}+\ol{s})(\ol{s}+\ol{s+1})} [\![x^{\pm}_{k,0}, x^{\pm}_{k-1,0}, \ldots, x^{\pm}_{j+1,0}, x^{\pm}_{i,0}, \ldots, x^{\pm}_{j-1,0}, x^{\pm}_{j,\mp 1}]\!]_{q}' \,.
\end{split}
\end{equation}
In particular, for $j = i$,
\begin{equation}\label{eq:index-reversal-full}
  [\![x^{\pm}_{i,0}, \ldots, x^{\pm}_{k-1,0}, x^{\pm}_{k,\mp 1}]\!]_{q}'
  = (-1)^{k-i} (-1)^{\sum_{s=i+1}^{k}(\ol{i}+\ol{s})(\ol{s}+\ol{s+1})} [\![x^{\pm}_{k,0}, \ldots, x^{\pm}_{i+1,0}, x^{\pm}_{i,\mp 1}]\!]_{q}' \,.
\end{equation}
\end{Lem}

\begin{proof}
We proceed by induction on $k - j \geq 1$.
\begin{itemize}[leftmargin=0.6cm]
  \item \emph{Base case ($k - j = 1$):}
  Since $[x^{\pm}_{k,0}, x^{\pm}_{s,0}] = 0$ for all $i \leq s \leq k - 2$ by~\eqref{eq:Dr-comm-modes}, we obtain
  \begin{align*}
    [\![x^{\pm}_{i,0}, \ldots, x^{\pm}_{k-2,0}, [\![x^{\pm}_{k-1,0}, x^{\pm}_{k,\mp 1}]\!]_{q}]\!]_{q}'
    &\overset{\eqref{eq:Dr-vertex-swap}}{=} -(-1)^{(\ol{k-1}+\ol{k})(\ol{k}+\ol{k+1})} [\![x^{\pm}_{i,0}, \ldots, x^{\pm}_{k-2,0}, [\![x^{\pm}_{k,0}, x^{\pm}_{k-1,\mp 1}]\!]_{q}]\!]_{q}' \\
    &\overset{\eqref{eq:commuting-swap-L}}{=} -(-1)^{(\ol{i}+\ol{k})(\ol{k}+\ol{k+1})} [\![x^{\pm}_{k,0}, x^{\pm}_{i,0}, \ldots, x^{\pm}_{k-2,0}, x^{\pm}_{k-1,\mp 1}]\!]_{q}' \,.
  \end{align*}

  \item \emph{Induction step ($k - j \geq 2$):}
  Assuming the identity for $j + 1$, applying the base case to the inner bracket $[\![x^{\pm}_{i,0}, \ldots, x^{\pm}_{j,0}, x^{\pm}_{j+1,\mp 1}]\!]_{q}'$ gives
  \begin{align*}
    &[\![x^{\pm}_{i,0}, \ldots, x^{\pm}_{k-1,0}, x^{\pm}_{k,\mp 1}]\!]_{q}' \\
    &\qquad = (-1)^{k-j-1} (-1)^{\sum_{s=j+2}^{k}(\ol{i}+\ol{s})(\ol{s}+\ol{s+1})} [\![x^{\pm}_{k,0}, \ldots, x^{\pm}_{j+2,0}, [\![x^{\pm}_{i,0}, \ldots, x^{\pm}_{j,0}, x^{\pm}_{j+1,\mp 1}]\!]_{q}']\!]_{q}' \\
    &\qquad = (-1)^{k-j} (-1)^{\sum_{s=j+1}^{k}(\ol{i}+\ol{s})(\ol{s}+\ol{s+1})} [\![x^{\pm}_{k,0}, \ldots, x^{\pm}_{j+1,0}, x^{\pm}_{i,0}, \ldots, x^{\pm}_{j-1,0}, x^{\pm}_{j,\mp 1}]\!]_{q}' \,. \qedhere
  \end{align*}
\end{itemize}
\end{proof}


\subsection{Chevalley relations for \texorpdfstring{$e_{0}, f_{0}$}{e\_0, f\_0}}\label{ssec:DJ-Dr-Chevalley}
\

Since the finite generators $\{e_{i}, f_{i}\}_{i=1}^{N-1}$ and Cartan generators $\{q^{\pm H_{a}}\}_{a=1}^{N} \cup \{q^{\pm c}, q^{\pm d}\}$ clearly satisfy all defining relations of $U_{q}^{\DrJ,\ext}(\wh{\ssl}(V))$ not involving $e_{0}$ or $f_{0}$, it suffices to verify the Chevalley relations and Serre relations involving $e_{0}$ and $f_{0}$.
For $1 \leq i \leq N-1$, set
\begin{equation*}
  X_{i} \coloneqq [\![x^{-}_{i,0}, \ldots, x^{-}_{N-2,0}, x^{-}_{N-1,1}]\!]_{q}' \,, \qquad
  Y_{i} \coloneqq [\![x^{+}_{i,0}, \ldots, x^{+}_{N-2,0}, x^{+}_{N-1,-1}]\!]_{q}' \,,
\end{equation*}
so that $\Psi(e_{0}) = \sigma_{1} X_{1} q^{c} q^{-h_{\theta}}$ and $\Psi(f_{0}) = (-1)^{\ol{N}} q^{\sum_{j=2}^{N-1}(-1)^{\ol{j}}} q^{-c} q^{h_{\theta}} Y_{1}$.

Relations~\eqref{eq:q-affine-chevalley-rel-he} are immediate from the $\wh{Q}$-degrees $\deg(\Psi(e_{0})) = \alpha_{0}$ and $\deg(\Psi(f_{0})) = -\alpha_{0}$.
For $1 \leq i < N$ (with $N \geq 3$), we have
\begin{equation*}
  [\Psi(f_{i}), \Psi(e_{0})]
  \overset{\eqref{eq:Cartan-pullout}}{=} \sigma_{1} [\![x^{-}_{i,0}, x^{-}_{1,0}, \ldots, x^{-}_{N-2,0}, x^{-}_{N-1,1}]\!]_{q}' \, q^{c} q^{-h_{\theta}}
  \overset{\eqref{eq:vanishing-nested}}{=} 0
\end{equation*}
(for $N = 2$, see Subsection~\ref{ssec:DJ-Dr-N3}).
The relation $[\Psi(e_{i}), \Psi(f_{0})] = 0$ is proved identically.

For $[\Psi(e_{0}), \Psi(f_{0})]$, we have
\begin{equation*}
  [\Psi(e_{0}), \Psi(f_{0})] \overset{\eqref{eq:Cartan-pullout}}{=} (-1)^{\ol{N}}\sigma_{1} q^{\sum_{j=2}^{N-1}(-1)^{\ol{j}}} [X_{1}, Y_{1}] \,.
\end{equation*}
We prove by descending induction on $i = N-1, \ldots, 1$ that (cf.~\eqref{eq:sigma-sign-def})
\begin{equation}\label{eq:Xi-Yi-induction}
  [X_{i}, Y_{i}] = (-1)^{\ol{N}}\sigma_{i} q^{-\sum_{j=i+1}^{N-1}(-1)^{\ol{j}}} \frac{q^{c} q^{-\sum_{j=i}^{N-1} h_{j}} - q^{-c} q^{\sum_{j=i}^{N-1} h_{j}}}{q - q^{-1}} \,.
\end{equation}
\begin{itemize}[leftmargin=0.6cm]
  \item \emph{Base case ($i = N - 1$):}
  Here $(-1)^{\ol{N}}\sigma_{N-1} = (-1)^{\ol{N-1}+\ol{N}}$, and comparing the $z^{1}w^{-1}$-coefficients of~\eqref{eq:Dr-xplus-xminus} yields $[X_{N-1}, Y_{N-1}] = [x^{-}_{N-1,1}, x^{+}_{N-1,-1}] = (-1)^{\ol{N-1}+\ol{N}} \frac{q^{c} q^{-h_{N-1}} - q^{-c} q^{h_{N-1}}}{q - q^{-1}}$.

  \item \emph{Induction step ($i < N - 1$):}
  Writing $X_{i} = [x^{-}_{i,0}, X_{i+1}]_{\nu_{i+1}^{-1}}$ and $Y_{i} = [x^{+}_{i,0}, Y_{i+1}]_{\nu_{i+1}^{-1}}$, we expand:
  \begin{equation*}
    [X_{i}, Y_{i}]
    \overset{\eqref{eq:std-Jacobi}}{=} \big[[X_{i}, x^{+}_{i,0}], Y_{i+1}\big]_{\nu_{i+1}^{-1}}
      + (-1)^{(\ol{i}+\ol{i+1})(\ol{i}+\ol{N})} \big[x^{+}_{i,0}, [X_{i}, Y_{i+1}]\big]_{\nu_{i+1}^{-1}} \,.
  \end{equation*}
  For the first term, we compute
  \begin{align*}
    \big[[X_{i}, x^{+}_{i,0}], Y_{i+1}\big]_{\nu_{i+1}^{-1}}
    &\overset{\eqref{eq:q-comm-swap}}{=} -(-1)^{(\ol{i}+\ol{i+1})(\ol{i}+\ol{N})} \big[[x^{+}_{i,0}, X_{i}], Y_{i+1}\big]_{\nu_{i+1}^{-1}} \\
    &\overset{\eqref{eq:bracket-nested-R}}{=} -(-1)^{\ol{i+1}} (-1)^{(\ol{i}+\ol{i+1})(\ol{i}+\ol{N})} \big[X_{i+1} q^{h_{i}}, Y_{i+1}\big]_{\nu_{i+1}^{-1}} \\
    &\overset{\eqref{eq:Cartan-pullout}}{=} -(-1)^{\ol{i+1}} (-1)^{(\ol{i}+\ol{i+1})(\ol{i}+\ol{N})} \nu_{i+1}^{-1} [X_{i+1}, Y_{i+1}] q^{h_{i}} \\
    &\overset{\eqref{eq:Xi-Yi-induction}}{=} -(-1)^{\ol{i+1}} (-1)^{(\ol{i}+\ol{i+1})(\ol{i}+\ol{N})} (-1)^{\ol{N}} \sigma_{i+1} q^{-\sum_{j=i+1}^{N-1}(-1)^{\ol{j}}} \\
    &\qquad\qquad \cdot \frac{q^{c} q^{-\sum_{j=i+1}^{N-1} h_{j}} - q^{-c} q^{\sum_{j=i+1}^{N-1} h_{j}}}{q - q^{-1}} q^{h_{i}} \,.
  \end{align*}
  For the second term, since $[x^{-}_{i,0}, Y_{i+1}] = 0$ by~\eqref{eq:Dr-ef-modes}, we have
  \begin{align*}
    \big[x^{+}_{i,0}, [X_{i}, Y_{i+1}]\big]_{\nu_{i+1}^{-1}}
    &\overset{\eqref{eq:commuting-swap-R}}{=} \big[x^{+}_{i,0}, [x^{-}_{i,0}, [X_{i+1}, Y_{i+1}]]_{\nu_{i+1}^{-1}}\big]_{\nu_{i+1}^{-1}} \\
    &\overset{\eqref{eq:Xi-Yi-induction}}{=} (-1)^{\ol{i+1}} (-1)^{\ol{N}} \sigma_{i+1} q^{-\sum_{j=i+2}^{N-1}(-1)^{\ol{j}}} \big[x^{+}_{i,0}, q^{c} q^{-\sum_{j=i+1}^{N-1} h_{j}} x^{-}_{i,0}\big]_{\nu_{i+1}^{-1}} \\
    &\overset{\eqref{eq:Cartan-pullout}}{=} (-1)^{\ol{i+1}} (-1)^{\ol{N}} \sigma_{i+1} q^{-\sum_{j=i+1}^{N-1}(-1)^{\ol{j}}} q^{c} q^{-\sum_{j=i+1}^{N-1} h_{j}} [x^{+}_{i,0}, x^{-}_{i,0}] \\
    &\overset{\eqref{eq:Dr-ef-modes}}{=} (-1)^{\ol{i+1}} (-1)^{\ol{N}} \sigma_{i+1} q^{-\sum_{j=i+1}^{N-1}(-1)^{\ol{j}}} q^{c} q^{-\sum_{j=i+1}^{N-1} h_{j}} \frac{q^{h_{i}} - q^{-h_{i}}}{q - q^{-1}} \,.
  \end{align*}
  Combining both terms and using $-(-1)^{\ol{i+1}} (-1)^{(\ol{i}+\ol{i+1})(\ol{i}+\ol{N})} \sigma_{i+1} = \sigma_{i}$ establishes~\eqref{eq:Xi-Yi-induction}.
\end{itemize}
Setting $i = 1$ gives $[\Psi(e_{0}), \Psi(f_{0})] = \frac{q^{c} q^{-h_{\theta}} - q^{-c} q^{h_{\theta}}}{q - q^{-1}} = \frac{\Psi(q^{h_{0}}) - \Psi(q^{-h_{0}})}{q - q^{-1}}$.


\subsection{Quadratic and cubic Serre relations}\label{ssec:DJ-Dr-quad-cubic}
\

We now verify the quadratic and cubic Serre relations~\eqref{eq:q-affine-serre-rel-standard-1}--\eqref{eq:q-affine-serre-rel-standard-2} involving $e_{0}, f_{0}$ for all $N \geq 3$.
We verify the $e$-relations; the $f$-relations follow identically.
First note that for any parity sequence (with $N \geq 3$), we have $(\alpha_{0}, \alpha_{1}) = -(-1)^{\ol{1}}$ and hence
\begin{equation}\label{eq:Psi-e0-e1}
\begin{split}
  [\![\Psi(e_{0}), \Psi(e_{1})]\!]_{q}
  &\overset{\eqref{eq:Cartan-pullout}}{=} \sigma_{1} \nu_{1}^{-1} [X_{1}, x^{+}_{1,0}] q^{c} q^{-h_{\theta}} \\
  &\overset{\eqref{eq:q-comm-swap}}{=} -(-1)^{(\ol{1}+\ol{2})(\ol{1}+\ol{N})} \sigma_{1} \nu_{1}^{-1} [x^{+}_{1,0}, X_{1}] q^{c} q^{-h_{\theta}} \\
  &\overset{\eqref{eq:bracket-nested-R}}{=} -(-1)^{\ol{2}} (-1)^{(\ol{1}+\ol{2})(\ol{1}+\ol{N})} \sigma_{1} \nu_{1}^{-1} X_{2} q^{c} q^{h_{1}} q^{-h_{\theta}} \,.
\end{split}
\end{equation}
\begin{enumerate}[label=(\alph*),leftmargin=0.7cm]
  \item \emph{$[\Psi(e_{0}), \Psi(e_{i})] = 0$ for $1 < i < N - 1$ (when $N \geq 4$):}
  Since $(\theta, \alpha_{i}) = 0$, we compute
  \begin{align*}
    [\Psi(e_{0}), \Psi(e_{i})]
    &\overset{\eqref{eq:Cartan-pullout}}{=} \sigma_{1} [X_{1}, x^{+}_{i,0}] q^{c} q^{-h_{\theta}} \\
    &\overset{\eqref{eq:q-comm-swap}}{=} -(-1)^{(\ol{1}+\ol{N})(\ol{i}+\ol{i+1})} \sigma_{1} [x^{+}_{i,0}, X_{1}] q^{c} q^{-h_{\theta}} \\
    &\overset{\eqref{eq:bracket-nested-R}}{=} -(-1)^{\ol{i+1}} (-1)^{(\ol{i}+\ol{N})(\ol{i}+\ol{i+1})} \sigma_{1} [\![x^{-}_{1,0}, \ldots, \wh{x^{-}_{i,0}}, \ldots, x^{-}_{N-1,1}]\!]_{q}' \, q^{c} q^{h_{i}} q^{-h_{\theta}} \\
    &\overset{\eqref{eq:Dr-comm-modes}}{=} 0 \,,
  \end{align*}
  where the last equality holds because $[x^{-}_{i-1,0}, x^{-}_{s,r}] = 0$ for all $s \geq i + 1$ and $r \in \BZ$.

  \item \emph{$[\Psi(e_{0}), \Psi(e_{0})] = 0$ when $\alpha_{0} \in \wh{\Phi}_{\bbar{1}}$:}
  By~\eqref{eq:Cartan-pullout}, it suffices to show $[X_{1}, X_{1}] = 0$.
  We prove by descending induction on $k = N-1, \ldots, 1$ that $[X_{k}, X_{k}] = 0$.
  \begin{itemize}[leftmargin=0.6cm]
    \item \emph{Base case ($k = N - 1$):}
    Here $X_{N-1} = x^{-}_{N-1,1}$; if $|X_{N-1}| = \bbar{0}$ there is nothing to prove, while if $|X_{N-1}| = \bbar{1}$ then $[x^{-}_{N-1,1}, x^{-}_{N-1,1}] = 0$ by~\eqref{eq:Dr-comm-modes}.
    \item \emph{Induction step ($k < N - 1$):}
    If $|X_{k}| = \bbar{0}$ there is nothing to prove, so assume $|X_{k}| = \bbar{1}$, whence $|x^{-}_{k,0}|$ and $|X_{k+1}|$ have opposite parities:
    \begin{itemize}[leftmargin=0.6cm]
      \item If $|x^{-}_{k,0}| = \bbar{0}$ and $|X_{k+1}| = \bbar{1}$, then $\nu_{k} = \nu_{k+1} = \nu_{N}^{-1}$ and $[X_{k+1}, X_{k+1}] = 0$ by the induction hypothesis.
      Moreover,~\eqref{eq:vanishing-nested} (with $(i, j, k) = (k, k, N - 1)$) gives
      \begin{equation*}
        \big[x^{-}_{k,0}, [x^{-}_{k,0}, X_{k+1}]_{\nu_{k+1}^{-1}}\big]_{\nu_{k+1}} = 0 \,,
      \end{equation*}
      so applying Corollary~\ref{cor:Jing-square-zero} to $(y_{1}, y_{2}) = (x^{-}_{k,0}, X_{k+1})$ with $\nu = \nu_{k+1}^{-1}$ yields $[X_{k}, X_{k}] = 0$.

      \item If $|x^{-}_{k,0}| = \bbar{1}$ and $|X_{k+1}| = \bbar{0}$, then $\nu_{N} = \nu_{k+1} = \nu_{k}^{-1}$, $[x^{-}_{k,0}, x^{-}_{k,0}] = 0$ by~\eqref{eq:Dr-comm-modes}, and $X_{k} = -\nu_{k+1}^{-1}[X_{k+1}, x^{-}_{k,0}]_{\nu_{k+1}}$ by~\eqref{eq:q-comm-swap}.
      By Corollary~\ref{cor:Jing-square-zero} (applied to $(y_{1}, y_{2}) = (X_{k+1}, x^{-}_{k,0})$ with $\nu = \nu_{k+1}$), it suffices to verify
      \begin{equation}\label{eq:step2b-odd-1}
        \big[X_{k+1}, [X_{k+1}, x^{-}_{k,0}]_{\nu_{k+1}}\big]_{\nu_{k+1}^{-1}}
        \overset{\eqref{eq:q-comm-swap}}{=} -\nu_{k+1} [X_{k+1}, X_{k}]_{\nu_{k+1}^{-1}} = 0 \,.
      \end{equation}
      For $k = N - 2$ this follows from the Serre relation~\eqref{eq:Dr-serre-2}.
      For $k < N - 2$, \eqref{eq:vanishing-nested} gives $[x^{-}_{j,0}, X_{k}] = 0$ for all $k < j < N - 1$, so we obtain
      \begin{equation*}
        [X_{k+1}, X_{k}]_{\nu_{k+1}^{-1}}
        \overset{\eqref{eq:commuting-swap-R}}{=} \big[\!\big[x^{-}_{k+1,0}, \ldots, x^{-}_{N-2,0}, [x^{-}_{N-1,1}, X_{k}]_{\nu_{k+1}^{-1}}\big]\!\big]_{q}' \,.
      \end{equation*}
      Since $\nu_{k+1} = \nu_{N}$ and $[x^{-}_{N-1,1}, x^{-}_{s,0}] = 0$ for all $k \leq s \leq N - 3$ by~\eqref{eq:Dr-comm-modes}, we have
      \begin{equation}\label{eq:step2b-xN1-Xk}
      \begin{split}
        &[x^{-}_{N-1,1}, X_{k}]_{\nu_{N}^{-1}} \\
        &\qquad \overset{\eqref{eq:commuting-swap-L}}{=} (-1)^{(\ol{N-1}+\ol{N})(\ol{k}+\ol{N-2})} \Big[\!\Big[x^{-}_{k,0}, \ldots, x^{-}_{N-3,0}, \big[x^{-}_{N-1,1}, [\![x^{-}_{N-2,0}, x^{-}_{N-1,1}]\!]_{q}\big]_{\nu_{N}^{-1}}\Big]\!\Big]_{q}' \,.
      \end{split}
      \end{equation}
      Applying~\eqref{eq:q-comm-swap} to the innermost bracket and using $q^{-(\alpha_{N-1}, \alpha_{N-1} + \alpha_{N-2})} = \nu_{N}^{-1}$, we obtain
      \begin{equation}\label{eq:step2b-xN1-inner}
      \begin{split}
        &\big[x^{-}_{N-1,1}, [\![x^{-}_{N-2,0}, x^{-}_{N-1,1}]\!]_{q}\big]_{\nu_{N}^{-1}} \\
        &\qquad \overset{\eqref{eq:q-comm-swap}}{=} -(-1)^{(\ol{N-2}+\ol{N-1})(\ol{N-1}+\ol{N})} \nu_{N-1}^{-1} [\![x^{-}_{N-1,1}, [\![x^{-}_{N-1,1}, x^{-}_{N-2,0}]\!]_{q^{-1}}]\!]_{q^{-1}}
        \overset{\eqref{eq:Dr-serre-2}}{=} 0
      \end{split}
      \end{equation}
      by Remarks~\ref{rem:Dr-opposite-q-commutator}--\ref{rem:Dr-Serre-general-parity}, establishing~\eqref{eq:step2b-odd-1}.
    \end{itemize}
  \end{itemize}

  \item \emph{$[\![\Psi(e_{i}), \Psi(e_{i}), \Psi(e_{0})]\!]_{q}' = 0$ for $i \in \{1, N-1\}$:}
  If $\alpha_{i} \in \wh{\Phi}_{\bbar{1}}$, this is trivial since $(x^{+}_{i,0})^{2} = 0$ by~\eqref{eq:Dr-comm-modes} (cf.\ Remark~\ref{rem:DJ-Serre-general-parity}).
  Assume $\alpha_{i} \in \wh{\Phi}_{\bbar{0}}$.
  For $i = 1$ (so $\ol{1} = \ol{2}$, $|x^{+}_{1,0}| = \bbar{0}$, and $\nu_{1} = \nu_{2}$), we have $[\![\Psi(e_{1}), \Psi(e_{1}), \Psi(e_{0})]\!]_{q}' = [\![\Psi(e_{0}), \Psi(e_{1}), \Psi(e_{1})]\!]_{q}$ by direct expansion (cf.\ Remark~\ref{rem:opposite-q-commutator}), and we compute
  \begin{align*}
    [\![\Psi(e_{0}), \Psi(e_{1}), \Psi(e_{1})]\!]_{q}
    &\overset{\eqref{eq:Psi-e0-e1}}{=} -(-1)^{\ol{2}} \sigma_{1} \nu_{1}^{-1} \big[X_{2} q^{c} q^{h_{1}} q^{-h_{\theta}}, x^{+}_{1,0}\big]_{\nu_{2}} \\
    &\overset{\eqref{eq:Cartan-pullout}}{=} -(-1)^{\ol{2}} \sigma_{1} [X_{2}, x^{+}_{1,0}] q^{c} q^{h_{1}} q^{-h_{\theta}}
    \overset{\eqref{eq:Dr-ef-modes}}{=} 0 \,.
  \end{align*}
  The case $i = N - 1$ follows by an analogous computation upon rewriting $X_{1}$ via~\eqref{eq:index-reversal-full}.

  \item \emph{$[\![\Psi(e_{0}), \Psi(e_{0}), \Psi(e_{i})]\!]_{q}' = 0$ for $i \in \{1, N-1\}$:}
  If $\alpha_{0} \in \wh{\Phi}_{\bbar{1}}$, this follows from part~(b) since $\Psi(e_{0})^{2} = 0$ (cf.\ Remark~\ref{rem:DJ-Serre-general-parity}).
  Assume $\alpha_{0} \in \wh{\Phi}_{\bbar{0}}$ (so $\ol{1} = \ol{N}$, $|X_{1}| = \bbar{0}$, and $\nu_{1} = \nu_{N}$).
  For $i = 1$, equality~\eqref{eq:Psi-e0-e1} implies
  \begin{align*}
    [\![\Psi(e_{0}), \Psi(e_{0}), \Psi(e_{1})]\!]_{q}'
    &\overset{\eqref{eq:Cartan-pullout}}{=} -(-1)^{\ol{2}} [X_{1}, X_{2}]_{\nu_{N}} q^{2c} q^{h_{1}} q^{-2h_{\theta}} \\
    &\overset{\eqref{eq:commuting-swap-L},\,\eqref{eq:vanishing-nested}}{=} -(-1)^{\ol{2}} \big[\!\big[x^{-}_{2,0}, \ldots, x^{-}_{N-2,0}, [X_{1}, x^{-}_{N-1,1}]_{\nu_{N}}\big]\!\big]_{q}' \, q^{2c} q^{h_{1}} q^{-2h_{\theta}} = 0 \,,
  \end{align*}
  where the last equality follows from $[X_{1}, x^{-}_{N-1,1}]_{\nu_{N}} = -\nu_{N} [x^{-}_{N-1,1}, X_{1}]_{\nu_{N}^{-1}} = 0$ by~\eqref{eq:q-comm-swap} and the same argument as in part~(b) (cf.~\eqref{eq:step2b-xN1-Xk}--\eqref{eq:step2b-xN1-inner}).
  The case $i = N - 1$ follows by an analogous computation upon rewriting $X_{1}$ via~\eqref{eq:index-reversal-full}.
\end{enumerate}


\subsection{Quartic Serre relations}\label{ssec:DJ-Dr-quartic}
\

We next verify the quartic Serre relations~\eqref{eq:q-affine-serre-rel-standard-3} involving $e_{0}, f_{0}$ for $N \geq 4$.
Again we verify the $e$-relations; the $f$-relations are analogous.
\begin{enumerate}[label=(\alph*),leftmargin=0.7cm]
  \item \emph{$[\![\Psi(e_{i-1}), \Psi(e_{i}), \Psi(e_{i+1}), \Psi(e_{i})]\!]_{q} = 0$ for $i \in \{1, N-1\}$ with $\alpha_{i} \in \wh{\Phi}_{\bbar{1}}$:}
  For $i = 1$, we have $\ol{1} + \ol{2} = \bbar{1}$ and $\nu_{1}\nu_{2} = 1$, so we compute
  \begin{align*}
    [\![\Psi(e_{0}), \Psi(e_{1}), \Psi(e_{2})]\!]_{q}
    &\overset{\eqref{eq:Psi-e0-e1}}{=} -(-1)^{\ol{2}} (-1)^{\ol{1}+\ol{N}} \sigma_{1} \nu_{1}^{-1} \big[X_{2} q^{c} q^{h_{1}} q^{-h_{\theta}}, x^{+}_{2,0}\big]_{\nu_{2}^{-1}} \\
    &\overset{\eqref{eq:Cartan-pullout}}{=} -(-1)^{\ol{2}} (-1)^{\ol{1}+\ol{N}} \sigma_{1} [X_{2}, x^{+}_{2,0}] q^{c} q^{h_{1}} q^{-h_{\theta}} \\
    &\overset{\eqref{eq:q-comm-swap}}{=} (-1)^{\ol{2}} (-1)^{\ol{1}+\ol{N}} (-1)^{(\ol{2}+\ol{N})(\ol{2}+\ol{3})} \sigma_{1} [x^{+}_{2,0}, X_{2}] q^{c} q^{h_{1}} q^{-h_{\theta}} \\
    &\overset{\eqref{eq:bracket-nested-R}}{=} (-1)^{\ol{2}+\ol{3}} (-1)^{\ol{1}+\ol{N}} (-1)^{(\ol{2}+\ol{N})(\ol{2}+\ol{3})} \sigma_{1} X_{3} q^{c} q^{h_{1}} q^{h_{2}} q^{-h_{\theta}} \,,
  \end{align*}
  and therefore
  \begin{align*}
    [\![\Psi(e_{0}), \Psi(e_{1}), \Psi(e_{2}), \Psi(e_{1})]\!]_{q}
    &\overset{\eqref{eq:Cartan-pullout}}{=} (-1)^{\ol{2}+\ol{3}} (-1)^{\ol{1}+\ol{N}} (-1)^{(\ol{2}+\ol{N})(\ol{2}+\ol{3})} \sigma_{1} [X_{3}, x^{+}_{1,0}] q^{c} q^{h_{1}} q^{h_{2}} q^{-h_{\theta}} \\
    &\overset{\eqref{eq:Dr-ef-modes}}{=} 0 \,.
  \end{align*}
  The case $i = N - 1$ follows analogously upon swapping $\Psi(e_{N-2})$ and $\Psi(e_{0})$ (cf.\ Remark~\ref{rem:DJ-Serre-general-parity}) and rewriting $X_{1}$ via~\eqref{eq:index-reversal-full}.

  \item \emph{$[\![\Psi(e_{N-1}), \Psi(e_{0}), \Psi(e_{1}), \Psi(e_{0})]\!]_{q} = 0$ when $\alpha_{0} \in \wh{\Phi}_{\bbar{1}}$:}
  Here $\ol{1} + \ol{N} = \bbar{1}$, $|\Psi(e_{0})| = \bbar{1}$, and $\nu_{1}\nu_{N} = 1$.
  Since $\Psi(e_{0})^{2} = 0$ by Subsection~\ref{ssec:DJ-Dr-quad-cubic}(b) and $[\Psi(e_{N-1}), \Psi(e_{1})] = [x^{+}_{N-1,0}, x^{+}_{1,0}] = 0$ by~\eqref{eq:Dr-comm-modes}, the expansion~\eqref{eq:Serre-deg4-expanded} yields
  \begin{align*}
    [\![\Psi(e_{N-1}), \Psi(e_{0}), \Psi(e_{1}), \Psi(e_{0})]\!]_{q}
    &= [\![\Psi(e_{N-1}), \Psi(e_{0}), \Psi(e_{1}), \Psi(e_{0})]\!]_{q^{-1}} \\
    &= \big[\big[[\Psi(e_{N-1}), \Psi(e_{0})]_{\nu_{1}^{-1}}, \Psi(e_{1})\big]_{\nu_{1}}, \Psi(e_{0})\big] \\
    &\overset{\eqref{eq:gen-Jacobi-R}}{=} \big[[\Psi(e_{N-1}), \Psi(e_{0})]_{\nu_{1}^{-1}}, [\Psi(e_{1}), \Psi(e_{0})]_{\nu_{1}}\big] \,,
  \end{align*}
  where the second summand in the right-hand side of~\eqref{eq:gen-Jacobi-R} vanishes as $|\Psi(e_{0})| = \bbar{1}$ and $\Psi(e_{0})^{2} = 0$ imply
  \begin{equation*}
    \big[[\Psi(e_{N-1}), \Psi(e_{0})]_{\nu_{1}^{-1}}, \Psi(e_{0})\big]_{\nu_{1}^{-1}}
    = \Psi(e_{N-1})\Psi(e_{0})^{2} - \nu_{1}^{-2}\Psi(e_{0})^{2}\Psi(e_{N-1}) = 0 \,.
  \end{equation*}
  Set $\wt{X}_{1} \coloneqq [\![x^{-}_{1,0}, \ldots, x^{-}_{N-3,0}, x^{-}_{N-2,1}]\!]_{q}'$.
  Then we have
  \begin{equation*}
    [\Psi(e_{1}), \Psi(e_{0})]_{\nu_{1}}
    \overset{\eqref{eq:q-comm-swap}}{=} -(-1)^{\ol{1}+\ol{2}} \nu_{1} [\![\Psi(e_{0}), \Psi(e_{1})]\!]_{q}
    \overset{\eqref{eq:Psi-e0-e1}}{=} (-1)^{\ol{2}} \sigma_{1} X_{2} q^{c} q^{h_{1}} q^{-h_{\theta}} \,,
  \end{equation*}
  and
  \begin{align*}
    [\Psi(e_{N-1}), \Psi(e_{0})]_{\nu_{1}^{-1}}
    &\overset{\eqref{eq:Cartan-pullout}}{=} \sigma_{1} [x^{+}_{N-1,0}, X_{1}] q^{c} q^{-h_{\theta}} \\
    &\overset{\eqref{eq:index-reversal-gen}}{=} -(-1)^{(\ol{1}+\ol{N-1})(\ol{N-1}+\ol{N})} \sigma_{1} \big[x^{+}_{N-1,0}, [\![x^{-}_{N-1,0}, \wt{X}_{1}]\!]_{q}\big] q^{c} q^{-h_{\theta}} \\
    &\overset{\eqref{eq:bracket-nested-R}}{=} -(-1)^{\ol{N-1}} (-1)^{(\ol{1}+\ol{N-1})(\ol{N-1}+\ol{N})} \sigma_{1} \wt{X}_{1} q^{c} q^{h_{N-1}} q^{-h_{\theta}} \,.
  \end{align*}
  Combining both factors yields
  \begin{equation*}
    [\![\Psi(e_{N-1}), \Psi(e_{0}), \Psi(e_{1}), \Psi(e_{0})]\!]_{q}
    \overset{\eqref{eq:Cartan-pullout}}{=} -(-1)^{\ol{2}+\ol{N-1}} (-1)^{(\ol{1}+\ol{N-1})(\ol{N-1}+\ol{N})} [\wt{X}_{1}, X_{2}] q^{2c} q^{h_{1}} q^{h_{N-1}} q^{-2h_{\theta}} \,.
  \end{equation*}
  Thus it suffices to show $[X_{2}, \wt{X}_{1}] = 0$.
  Since $[x^{-}_{j,0}, \wt{X}_{1}] = 0$ for $1 < j < N - 2$ by~\eqref{eq:vanishing-nested}, applying~\eqref{eq:commuting-swap-R} gives
  \begin{equation*}
    [X_{2}, \wt{X}_{1}]
    = \Big[\!\Big[x^{-}_{2,0}, \ldots, x^{-}_{N-3,0}, \big[[\![x^{-}_{N-2,0}, x^{-}_{N-1,1}]\!]_{q}, \wt{X}_{1}\big]\Big]\!\Big]_{q}' \,.
  \end{equation*}
  Moreover, since $[x^{-}_{N-2,0}, \wt{X}_{1}]_{\nu_{N-1}} = 0$ by~\eqref{eq:vanishing-nested} and $[x^{-}_{s,0}, x^{-}_{N-2,0}] = [x^{-}_{s,0}, x^{-}_{N-1,1}] = 0$ for $1 \leq s \leq N - 4$ by~\eqref{eq:Dr-comm-modes}, applying~\eqref{eq:gen-Jacobi-R} and~\eqref{eq:commuting-swap-L} yields
  \begin{align*}
    &\big[[\![x^{-}_{N-2,0}, x^{-}_{N-1,1}]\!]_{q}, \wt{X}_{1}\big]
    = \big[x^{-}_{N-2,0}, [x^{-}_{N-1,1}, \wt{X}_{1}]_{\nu_{N-1}^{-1}}\big] \\
    &\qquad = (-1)^{(\ol{1}+\ol{N-3})(\ol{N-2}+\ol{N})} \Big[\!\Big[x^{-}_{1,0}, \ldots, x^{-}_{N-4,0},
    \big[x^{-}_{N-2,0}, [x^{-}_{N-1,1}, [\![x^{-}_{N-3,0}, x^{-}_{N-2,1}]\!]_{q}]_{\nu_{N-1}^{-1}}\big]\Big]\!\Big]_{q}' \,.
  \end{align*}
  Finally, applying~\eqref{eq:Dr-vertex-swap} to $[\![x^{-}_{N-3,0}, x^{-}_{N-2,1}]\!]_{q}$ and reversing the brackets via~\eqref{eq:q-comm-swap} shows that $\big[x^{-}_{N-2,0}, [x^{-}_{N-1,1}, [\![x^{-}_{N-3,0}, x^{-}_{N-2,1}]\!]_{q}]_{\nu_{N-1}^{-1}}\big]$ is a nonzero scalar multiple of
  \begin{equation*}
    [\![[\![[\![x^{-}_{N-3,1}, x^{-}_{N-2,0}]\!]_{q^{-1}}, x^{-}_{N-1,1}]\!]_{q^{-1}}, x^{-}_{N-2,0}]\!]_{q^{-1}} = 0 \,,
  \end{equation*}
  which vanishes by~\eqref{eq:Dr-serre-3} together with Remarks~\ref{rem:Dr-opposite-q-commutator}--\ref{rem:Dr-Serre-general-parity}.
\end{enumerate}


\subsection{Higher-order Serre relations for \texorpdfstring{$N \leq 3$}{N <= 3}}\label{ssec:DJ-Dr-N3}
\

It remains to verify the additional higher-order Serre relations~\eqref{eq:q-affine-serre-rel-N3} and~\eqref{eq:q-affine-serre-rel-N2-even} for $N \leq 3$.

\begin{itemize}[leftmargin=0.6cm]
  \item \emph{Case $N = 3$:}
  We must verify the quintic relations~\eqref{eq:q-affine-serre-rel-N3}:
  \begin{equation*}
    [\![\Psi(e_{j}), \Psi(e_{i}), \Psi(e_{j}), \Psi(e_{i}), \Psi(e_{k})]\!]_{q}'
    = [\![\Psi(e_{i}), \Psi(e_{j}), \Psi(e_{i}), \Psi(e_{j}), \Psi(e_{k})]\!]_{q}'
  \end{equation*}
  whenever $\{i, j, k\} = \{0, 1, 2\}$ and $\alpha_{i}, \alpha_{j} \in \wh{\Phi}_{\bbar{1}}$ (the $f$-relations are proved identically).
  \begin{enumerate}[label=(\alph*),leftmargin=0.7cm]
    \item \emph{Subcase $\{i, j\} = \{1, 2\}$:}
    Here $\ol{1} = \ol{3} \neq \ol{2}$, so $\nu \coloneqq \nu_{1} = \nu_{3} = \nu_{2}^{-1}$, $\sigma_{1} = -1$ (by~\eqref{eq:sigma-sign-def}), $|\Psi(e_{0})| = \bbar{0}$, and $|\Psi(e_{1})| = |\Psi(e_{2})| = \bbar{1}$.
    Setting $\mu_{3} = \nu$ in~\eqref{eq:gen-Jacobi-L} and using Subsection~\ref{ssec:DJ-Dr-quad-cubic}(c) gives
    \begin{equation*}
      [\![\Psi(e_{1}), \Psi(e_{2}), \Psi(e_{1}), \Psi(e_{0})]\!]_{q}'
      \overset{\eqref{eq:gen-Jacobi-L}}{=} \big[[\Psi(e_{1}), \Psi(e_{2})]_{\nu}, [\Psi(e_{1}), \Psi(e_{0})]_{\nu^{-1}}\big]_{\nu^{-1}} \,.
    \end{equation*}
    Applying $[\![\Psi(e_{2}), -]\!]_{q}$ and using~\eqref{eq:gen-Jacobi-L} with $\mu_{3} = \nu^{-1}$ yields
    \begin{align*}
      &[\![\Psi(e_{2}), \Psi(e_{1}), \Psi(e_{2}), \Psi(e_{1}), \Psi(e_{0})]\!]_{q}' \\
      &\quad = \big[\Psi(e_{2}), \big[[\Psi(e_{1}), \Psi(e_{2})]_{\nu}, [\Psi(e_{1}), \Psi(e_{0})]_{\nu^{-1}}\big]_{\nu^{-1}}\big]_{\nu} \\
      &\quad \overset{\eqref{eq:gen-Jacobi-L}}{=} \big[\big[\Psi(e_{2}), [\Psi(e_{1}), \Psi(e_{2})]_{\nu}\big]_{\nu^{-1}}, [\Psi(e_{1}), \Psi(e_{0})]_{\nu^{-1}}\big]_{\nu} \\
      &\qquad\qquad + \nu^{-1} \big[[\Psi(e_{1}), \Psi(e_{2})]_{\nu}, \big[\Psi(e_{2}), [\Psi(e_{1}), \Psi(e_{0})]_{\nu^{-1}}\big]_{\nu^{2}}\big] \\
      &\quad = \nu^{-1} \big[[\Psi(e_{1}), \Psi(e_{2})]_{\nu}, \big[\Psi(e_{2}), [\Psi(e_{1}), \Psi(e_{0})]_{\nu^{-1}}\big]_{\nu^{2}}\big] \,,
    \end{align*}
    where the first term vanishes since $\Psi(e_{2})^{2} = 0$ implies $\big[\Psi(e_{2}), [\Psi(e_{1}), \Psi(e_{2})]_{\nu}\big]_{\nu^{-1}} = 0$.
    Setting $\mu_{3} = \nu$ in the inner bracket yields
    \begin{equation*}
      \big[\Psi(e_{2}), [\Psi(e_{1}), \Psi(e_{0})]_{\nu^{-1}}\big]_{\nu^{2}}
      \overset{\eqref{eq:gen-Jacobi-L}}{=} \big[[\Psi(e_{2}), \Psi(e_{1})]_{\nu}, \Psi(e_{0})\big]
      - \nu \big[\Psi(e_{1}), [\Psi(e_{2}), \Psi(e_{0})]_{\nu}\big]_{\nu^{-2}} \,,
    \end{equation*}
    and substituting this above gives
    \begin{equation}\label{eq:N3-12-LHS}
    \begin{split}
      [\![\Psi(e_{2}), \Psi(e_{1}), \Psi(e_{2}), \Psi(e_{1}), \Psi(e_{0})]\!]_{q}'
      &= \nu^{-1} \big[[\Psi(e_{1}), \Psi(e_{2})]_{\nu}, \big[[\Psi(e_{2}), \Psi(e_{1})]_{\nu}, \Psi(e_{0})\big]\big] \\
      &\quad - \big[[\Psi(e_{1}), \Psi(e_{2})]_{\nu}, \big[\Psi(e_{1}), [\Psi(e_{2}), \Psi(e_{0})]_{\nu}\big]_{\nu^{-2}}\big] \,.
    \end{split}
    \end{equation}
    To simplify the second term, we first compute
    \begin{equation*}
      [\Psi(e_{2}), \Psi(e_{0})]_{\nu}
      \overset{\eqref{eq:Cartan-pullout}}{=} -[x^{+}_{2,0}, X_{1}] q^{c} q^{-h_{\theta}}
      \overset{\eqref{eq:Dr-vertex-swap}}{=} -\big[x^{+}_{2,0}, [\![x^{-}_{2,0}, x^{-}_{1,1}]\!]_{q}\big] q^{c} q^{-h_{\theta}}
      \overset{\eqref{eq:bracket-nested-R}}{=} -(-1)^{\ol{2}} x^{-}_{1,1} q^{c} q^{-h_{1}} \,.
    \end{equation*}
    Since $(x^{+}_{1,0})^{2} = 0$ implies $\big[[x^{+}_{1,0}, x^{+}_{2,0}]_{\nu}, x^{+}_{1,0}\big]_{\nu^{-1}} = 0$, setting $\mu_{3} = \nu^{-1}$ in~\eqref{eq:gen-Jacobi-L}, using $[x^{+}_{2,0}, x^{-}_{1,1}] = 0$ in~\eqref{eq:gen-Jacobi-R} (with $\mu_{3} = 1$), and applying~\eqref{eq:Cartan-pullout} and~\eqref{eq:Dr-h1-rel} repeatedly in the fifth equality yields
    \begin{align*}
      &\big[[\Psi(e_{1}), \Psi(e_{2})]_{\nu}, \big[\Psi(e_{1}), [\Psi(e_{2}), \Psi(e_{0})]_{\nu}\big]_{\nu^{-2}}\big] \\
      &\quad \overset{\eqref{eq:Cartan-pullout}}{=} -(-1)^{\ol{2}} \big[[x^{+}_{1,0}, x^{+}_{2,0}]_{\nu}, [x^{+}_{1,0}, x^{-}_{1,1}]_{\nu^{-2}}\big]_{\nu^{-1}} q^{c} q^{-h_{1}} \\
      &\quad \overset{\eqref{eq:gen-Jacobi-L}}{=} -(-1)^{\ol{2}} \Big(\big[\big[[x^{+}_{1,0}, x^{+}_{2,0}]_{\nu}, x^{+}_{1,0}\big]_{\nu^{-1}}, x^{-}_{1,1}\big]_{\nu^{-2}} + \nu^{-1} \big[x^{+}_{1,0}, \big[[x^{+}_{1,0}, x^{+}_{2,0}]_{\nu}, x^{-}_{1,1}\big]\big]_{\nu^{-1}}\Big) q^{c} q^{-h_{1}} \\
      &\quad = -(-1)^{\ol{2}} \nu^{-1} \big[x^{+}_{1,0}, \big[[x^{+}_{1,0}, x^{+}_{2,0}]_{\nu}, x^{-}_{1,1}\big]\big]_{\nu^{-1}} q^{c} q^{-h_{1}} \\
      &\quad \overset{\eqref{eq:commuting-swap-R}}{=} (-1)^{\ol{2}} \nu^{-1} \big[x^{+}_{1,0}, \big[[x^{+}_{1,0}, x^{-}_{1,1}], x^{+}_{2,0}\big]_{\nu}\big]_{\nu^{-1}} q^{c} q^{-h_{1}} \\
      &\quad \overset{\eqref{eq:Cartan-pullout},\,\eqref{eq:Dr-h1-rel}}{=} -[x^{+}_{1,0}, x^{+}_{2,1}]_{\nu^{-1}}
      \overset{\eqref{eq:q-comm-swap}}{=} -\nu^{-1} [\![x^{+}_{2,1}, x^{+}_{1,0}]\!]_{q} \,.
    \end{align*}
    Thus~\eqref{eq:N3-12-LHS} becomes
    \begin{equation*}
      [\![\Psi(e_{2}), \Psi(e_{1}), \Psi(e_{2}), \Psi(e_{1}), \Psi(e_{0})]\!]_{q}'
      = \nu^{-1} \big[[x^{+}_{1,0}, x^{+}_{2,0}]_{\nu}, \big[[x^{+}_{2,0}, x^{+}_{1,0}]_{\nu}, \Psi(e_{0})\big]\big] + \nu^{-1} [\![x^{+}_{2,1}, x^{+}_{1,0}]\!]_{q} \,,
    \end{equation*}
    and by symmetry,
    \begin{equation*}
      [\![\Psi(e_{1}), \Psi(e_{2}), \Psi(e_{1}), \Psi(e_{2}), \Psi(e_{0})]\!]_{q}'
      = \nu^{-1} \big[[x^{+}_{2,0}, x^{+}_{1,0}]_{\nu}, \big[[x^{+}_{1,0}, x^{+}_{2,0}]_{\nu}, \Psi(e_{0})\big]\big] + \nu^{-1} [\![x^{+}_{1,1}, x^{+}_{2,0}]\!]_{q} \,.
    \end{equation*}
    The second terms coincide by~\eqref{eq:Dr-vertex-modes}.
    For the first terms, setting $\mu_{3} = \nu$ in~\eqref{eq:gen-Jacobi-L} and using $(x^{+}_{1,0})^{2} = (x^{+}_{2,0})^{2} = 0$ gives
    \begin{equation*}
      \big[[x^{+}_{1,0}, x^{+}_{2,0}]_{\nu}, [x^{+}_{2,0}, x^{+}_{1,0}]_{\nu}\big]
      \overset{\eqref{eq:gen-Jacobi-L}}{=} \big[\big[[x^{+}_{1,0}, x^{+}_{2,0}]_{\nu}, x^{+}_{2,0}\big]_{\nu}, x^{+}_{1,0}\big]
      + \nu \big[x^{+}_{2,0}, \big[[x^{+}_{1,0}, x^{+}_{2,0}]_{\nu}, x^{+}_{1,0}\big]_{\nu^{-1}}\big] = 0 \,,
    \end{equation*}
    so the first terms coincide by~\eqref{eq:commuting-swap-L}.

    \item \emph{Subcase $\{i, j\} = \{0, 1\}$:}
    Here $\ol{2} = \ol{3} \neq \ol{1}$, so $\nu \coloneqq \nu_{1}^{-1} = \nu_{2} = \nu_{3}$, $\sigma_{1} = 1$, $|\Psi(e_{0})| = |\Psi(e_{1})| = \bbar{1}$, and $|\Psi(e_{2})| = \bbar{0}$.
    We compute the nested brackets on the left-hand side step by step:
    \begin{align*}
      [\![\Psi(e_{0}), \Psi(e_{2})]\!]_{q}
      &\overset{\eqref{eq:Cartan-pullout}}{=} \nu^{-1} [X_{1}, x^{+}_{2,0}] q^{c} q^{-h_{\theta}}
      \overset{\eqref{eq:Dr-vertex-swap}}{=} \nu^{-1} \big[x^{+}_{2,0}, [\![x^{-}_{2,0}, x^{-}_{1,1}]\!]_{q}\big] q^{c} q^{-h_{\theta}} \\
      &\overset{\eqref{eq:bracket-nested-R}}{=} (-1)^{\ol{2}} \nu^{-1} x^{-}_{1,1} q^{c} q^{-h_{1}} \,, \\
      [\![\Psi(e_{1}), \Psi(e_{0}), \Psi(e_{2})]\!]_{q}'
      &\overset{\eqref{eq:Cartan-pullout}}{=} (-1)^{\ol{2}} \nu^{-1} [x^{+}_{1,0}, x^{-}_{1,1}] q^{c} q^{-h_{1}}
      \overset{\eqref{eq:Dr-h1-rel}}{=} (-1)^{\ol{2}} \nu^{-1} h_{1,1} \,, \\
      [\![\Psi(e_{0}), \Psi(e_{1}), \Psi(e_{0}), \Psi(e_{2})]\!]_{q}'
      &\overset{\eqref{eq:Cartan-pullout}}{=} (-1)^{\ol{2}} \nu^{-1} [X_{1}, h_{1,1}] q^{c} q^{-h_{\theta}}
      \overset{\eqref{eq:Dr-h1-rel}}{=} -\nu^{-1} [\![x^{-}_{1,0}, x^{-}_{2,2}]\!]_{q} q^{2c} q^{-h_{\theta}} \,,
    \end{align*}
    where the last step uses $[h_{1,1}, x^{-}_{1,0}] = 0$ and $[h_{1,1}, x^{-}_{2,1}] = (-1)^{\ol{2}} q^{c} x^{-}_{2,2}$.
    Applying $[\![\Psi(e_{1}), -]\!]_{q}$ once more (with $\Psi(e_{1}) = x^{+}_{1,0}$) gives
    \begin{equation}\label{eq:N3-01-LHS}
      [\![\Psi(e_{1}), \Psi(e_{0}), \Psi(e_{1}), \Psi(e_{0}), \Psi(e_{2})]\!]_{q}'
      \overset{\eqref{eq:Cartan-pullout}}{=} -\nu^{-1} \big[x^{+}_{1,0}, [\![x^{-}_{1,0}, x^{-}_{2,2}]\!]_{q}\big]_{\nu^{2}} q^{2c} q^{-h_{\theta}} \,.
    \end{equation}
    For the right-hand side, we compute
    \begin{align*}
      [\![\Psi(e_{0}), \Psi(e_{1}), \Psi(e_{2})]\!]_{q}'
      &\overset{\eqref{eq:Cartan-pullout}}{=} \big[X_{1}, [x^{+}_{1,0}, x^{+}_{2,0}]_{\nu^{-1}}\big] q^{c} q^{-h_{\theta}} \\
      &\overset{\eqref{eq:std-Jacobi}}{=} \Big(\big[[X_{1}, x^{+}_{1,0}], x^{+}_{2,0}\big]_{\nu^{-1}} - \big[x^{+}_{1,0}, [X_{1}, x^{+}_{2,0}]\big]_{\nu^{-1}}\Big) q^{c} q^{-h_{\theta}} \\
      &\overset{\eqref{eq:Dr-vertex-swap}}{=} \Big(\big[[X_{1}, x^{+}_{1,0}], x^{+}_{2,0}\big]_{\nu^{-1}} + \big[x^{+}_{1,0}, \big[[\![x^{-}_{2,0}, x^{-}_{1,1}]\!]_{q}, x^{+}_{2,0}\big]\big]_{\nu^{-1}}\Big) q^{c} q^{-h_{\theta}} \\
      &\overset{\eqref{eq:bracket-nested-R}}{=} (-1)^{\ol{2}} \Big(\big[x^{-}_{2,1} q^{h_{1}}, x^{+}_{2,0}\big]_{\nu^{-1}} - \big[x^{+}_{1,0}, x^{-}_{1,1} q^{h_{2}}\big]_{\nu^{-1}}\Big) q^{c} q^{-h_{\theta}} \\
      &\overset{\eqref{eq:Cartan-pullout}}{=} (-1)^{\ol{2}} \Big(\nu^{-1} [x^{-}_{2,1}, x^{+}_{2,0}] q^{c} q^{-h_{2}} - [x^{+}_{1,0}, x^{-}_{1,1}]_{\nu^{-2}} q^{c} q^{-h_{1}}\Big) \\
      &\overset{\eqref{eq:Dr-h1-rel}}{=} -(-1)^{\ol{2}} \nu^{-1} h_{2,1} - (-1)^{\ol{2}} [x^{+}_{1,0}, x^{-}_{1,1}]_{\nu^{-2}} q^{c} q^{-h_{1}} \,.
    \end{align*}
    Applying $[\![\Psi(e_{1}), -]\!]_{q}$ (with $\Psi(e_{1}) = x^{+}_{1,0}$) together with~\eqref{eq:Cartan-pullout}, \eqref{eq:Dr-h1-rel}, and the identity
    \begin{equation*}
      \big[x^{+}_{1,0}, [x^{+}_{1,0}, x^{-}_{1,1}]_{\nu^{-2}}\big]
      = -\big[x^{+}_{1,0}, [x^{+}_{1,0}, x^{-}_{1,1}]\big]_{\nu^{-2}}
    \end{equation*}
    (which follows from $(x^{+}_{1,0})^{2} = 0$) gives
    \begin{equation*}
      [\![\Psi(e_{1}), \Psi(e_{0}), \Psi(e_{1}), \Psi(e_{2})]\!]_{q}'
      = -\nu^{-1} x^{+}_{1,1} + (-1)^{\ol{2}} [x^{+}_{1,0}, h_{1,1}]_{\nu^{-2}} \,.
    \end{equation*}
    Finally, applying $[\![\Psi(e_{0}), -]\!]_{q}$ (with $\Psi(e_{0}) = X_{1} q^{c} q^{-h_{\theta}}$) and using $[x^{+}_{1,1}, x^{-}_{1,0}] = q^{h_{1}} h_{1,1}$ (from~\eqref{eq:Dr-xplus-xminus}), $[X_{1}, x^{+}_{1,0}] = (-1)^{\ol{2}} x^{-}_{2,1} q^{h_{1}}$, and $[X_{1}, h_{1,1}] = -(-1)^{\ol{2}} q^{c} [\![x^{-}_{1,0}, x^{-}_{2,2}]\!]_{q}$ yields
    \begin{align*}
      &[\![\Psi(e_{0}), \Psi(e_{1}), \Psi(e_{0}), \Psi(e_{1}), \Psi(e_{2})]\!]_{q}' \\
      &\quad \overset{\eqref{eq:Cartan-pullout}}{=} \Big(-[X_{1}, x^{+}_{1,1}] + (-1)^{\ol{2}} \nu \big[X_{1}, [x^{+}_{1,0}, h_{1,1}]_{\nu^{-2}}\big]\Big) q^{c} q^{-h_{\theta}} \\
      &\quad \overset{\eqref{eq:std-Jacobi}}{=} \Big(-\nu [h_{1,1}, x^{-}_{2,1}]_{\nu^{-2}} + \nu [x^{-}_{2,1}, h_{1,1}]_{\nu^{-2}}\Big) q^{c} q^{-h_{2}} + \nu \big[x^{+}_{1,0}, [\![x^{-}_{1,0}, x^{-}_{2,2}]\!]_{q}\big]_{\nu^{-2}} q^{2c} q^{-h_{\theta}} \\
      &\quad \overset{\eqref{eq:Dr-h1-rel}}{=} -(-1)^{\ol{2}} (\nu + \nu^{-1}) x^{-}_{2,2} q^{2c} q^{-h_{2}} + \nu \big[x^{+}_{1,0}, [\![x^{-}_{1,0}, x^{-}_{2,2}]\!]_{q}\big]_{\nu^{-2}} q^{2c} q^{-h_{\theta}} \,.
    \end{align*}
    Subtracting~\eqref{eq:N3-01-LHS} yields
    \begin{equation*}
      (\nu + \nu^{-1}) \Big(\big[x^{+}_{1,0}, [\![x^{-}_{1,0}, x^{-}_{2,2}]\!]_{q}\big] q^{2c} q^{-h_{\theta}} - (-1)^{\ol{2}} x^{-}_{2,2} q^{2c} q^{-h_{2}}\Big) \overset{\eqref{eq:bracket-nested-R}}{=} 0 \,.
    \end{equation*}

    \item \emph{Subcase $\{i, j\} = \{0, 2\}$:}
    This is symmetric to subcase~(b).
  \end{enumerate}

  \item \emph{Case $N = 2$:}
  Since $(m,n) \neq (1,1)$, we have $\alpha_{1} \in \wh{\Phi}_{\bbar{0}}$ (so $\ol{1} = \ol{2}$).
  When $\ol{1} = \ol{2} = \bbar{0}$, the superalgebras $\uqasl$ and $U_{q}^{\Dr}(\wh{\ssl}(V))$ coincide with the standard non-super quantum affine algebras $U_{q}^{\DrJ}(\wh{\ssl}_{2})$ and $U_{q}^{\Dr}(\wh{\ssl}_{2})$.
  When $\ol{1} = \ol{2} = \bbar{1}$, they are isomorphic respectively to $U_{q^{-1}}^{\DrJ}(\wh{\ssl}_{2})$ (via $f_{i} \mapsto -f_{i}$ and $q^{\pm d} \mapsto q^{\mp d}$, fixing $e_{i}, q^{\pm h_{i}}$) and to $U_{q^{-1}}^{\Dr}(\wh{\ssl}_{2})$ (via $x^{-}_{1,r} \mapsto -x^{-}_{1,r}$ and $q^{\pm d} \mapsto q^{\mp d}$, fixing $x^{+}_{1,r}, k^{\pm}_{1,\pm m}, q^{\pm c}$).
  In either case, under this identification, $\Psi$ coincides (up to a rescaling of $e_{0}, f_{0}$) with the Drinfeld homomorphism from~\cite{d1}.
\end{itemize}


\subsection{Surjectivity}\label{ssec:Psi-surj-comp}
\

Clearly $q^{\pm c}, q^{\pm d}, K^{\pm}_{a,0}$ ($1 \leq a \leq N$) and $x^{\pm}_{i,0}$ ($1 \leq i < N$) lie in $\Im(\Psi)$ by~\eqref{eq:Psi-Cartan}--\eqref{eq:Psi-finite}.
Hence $X_{1} = \sigma_{1} \Psi(e_{0}) q^{-c} q^{h_{\theta}}$ and $Y_{1} = (-1)^{\ol{N}} q^{-\sum_{j=2}^{N-1}(-1)^{\ol{j}}} q^{c} q^{-h_{\theta}} \Psi(f_{0})$ lie in $\Im(\Psi)$ as well.
For each $1 \leq k \leq N - 2$, equation~\eqref{eq:bracket-nested-R} gives
\begin{equation*}
  [x^{+}_{k,0}, X_{k}] = (-1)^{\ol{k+1}} X_{k+1} q^{h_{k}} \,, \qquad
  [x^{-}_{k,0}, Y_{k}] = (-1)^{\ol{k}} Y_{k+1} q^{-h_{k}} \,,
\end{equation*}
so induction on $k = 1, \ldots, N - 2$ yields $x^{-}_{N-1,1} = X_{N-1} \in \Im(\Psi)$ and $x^{+}_{N-1,-1} = Y_{N-1} \in \Im(\Psi)$.
Recall $[x^{+}_{i,0}, x^{-}_{i,1}] = q^{-c} q^{h_{i}} h_{i,1}$ from~\eqref{eq:Dr-h1-rel}; similarly, comparing the $z^{1}w^{0}$-coefficients of~\eqref{eq:Dr-xplus-xminus} (together with~\eqref{eq:Dr-sl-log-def}) gives, for any $1 \leq i < N$:
\begin{equation}\label{eq:hi-pm1-from-x}
  [x^{+}_{i,-1}, x^{-}_{i,0}] = q^{c} q^{-h_{i}} h_{i,-1} \,.
\end{equation}
Specializing~\eqref{eq:Dr-h1-rel} and~\eqref{eq:hi-pm1-from-x} to $i = N - 1$ shows that $h_{N-1,\pm 1} \in \Im(\Psi)$.

On the other hand, specializing~\eqref{eq:Dr-sl-log-h-e}--\eqref{eq:Dr-sl-log-h-f} at $m = 1$ yields, for all $1 \leq i, j < N$ and $r \in \BZ$:
\begin{equation}\label{eq:h1-shift-modes}
\begin{alignedat}{2}
  [h_{j,1}, x^{+}_{i,r}] &= [a_{ji}]_{q} x^{+}_{i,r+1} \,, &\qquad
  [h_{j,-1}, x^{+}_{i,r}] &= [a_{ji}]_{q} q^{-c} x^{+}_{i,r-1} \,, \\
  [h_{j,1}, x^{-}_{i,r}] &= -[a_{ji}]_{q} q^{c} x^{-}_{i,r+1} \,, &\qquad
  [h_{j,-1}, x^{-}_{i,r}] &= -[a_{ji}]_{q} x^{-}_{i,r-1} \,.
\end{alignedat}
\end{equation}
\begin{itemize}[leftmargin=0.6cm]
  \item If $N = 2$ (so $\alpha_{1} \in \wh{\Phi}_{\bbar{0}}$), then $[a_{11}]_{q} = \pm [2]_{q} \neq 0$.
  Starting from $x^{\pm}_{1,0} \in \Im(\Psi)$ and taking repeated supercommutators with $h_{1,1}$ and $h_{1,-1}$ via~\eqref{eq:h1-shift-modes} (with $i = j = 1$), induction on $|r|$ yields $x^{\pm}_{1,r} \in \Im(\Psi)$ for all $r \in \BZ$.

  \item If $N \geq 3$, then $[a_{i,i\pm 1}]_{q} = \pm 1 \neq 0$ for every adjacent pair.
  We first prove by descending induction on $i = N - 1, \ldots, 1$ that $h_{i,\pm 1} \in \Im(\Psi)$: the base case $i = N - 1$ is already done, and assuming $h_{i+1,\pm 1} \in \Im(\Psi)$ for $1 \leq i \leq N - 2$, setting $(j, r) = (i + 1, 0)$ in~\eqref{eq:h1-shift-modes} gives $x^{-}_{i,1}, x^{+}_{i,-1} \in \Im(\Psi)$, whence $h_{i,\pm 1} \in \Im(\Psi)$ by~\eqref{eq:Dr-h1-rel} and~\eqref{eq:hi-pm1-from-x}.
  Next, for each $1 \leq i < N$, pick an adjacent index $j \in \{i - 1, i + 1\} \cap \{1, \ldots, N - 1\}$ (so $[a_{ji}]_{q} \neq 0$).
  Starting from $x^{\pm}_{i,0} \in \Im(\Psi)$ and taking repeated supercommutators with $h_{j,1}$ and $h_{j,-1}$ via~\eqref{eq:h1-shift-modes}, induction on $|r|$ yields $x^{\pm}_{i,r} \in \Im(\Psi)$ for all $r \in \BZ$.
\end{itemize}
Finally, comparing the $z^{-m}w^{0}$- and $z^{0}w^{m}$-coefficients of~\eqref{eq:Dr-xplus-xminus} gives, for all $1 \leq i < N$ and $m \geq 1$:
\begin{equation*}
  [x^{+}_{i,m}, x^{-}_{i,0}] = \frac{1}{q - q^{-1}} k^{+}_{i,m} \,, \qquad
  [x^{+}_{i,0}, x^{-}_{i,-m}] = -\frac{1}{q - q^{-1}} k^{-}_{i,-m} \,,
\end{equation*}
so all Cartan modes $k^{\pm}_{i,\pm m}$ lie in $\Im(\Psi)$ as well.

This completes the proof of Theorem~\ref{thm:DJ-to-Dr}. \hfill $\square$


\smallskip

\section{Compatible generalized double structures}\label{sec:double-structures}

In this section, we construct generalized double structures on $U_{q}^{\DrJ,\ext}(\wh{\ssl}(V))$ and $U(\ol{R}(z))$ and establish their compatibility under the composed homomorphism $\Upsilon = \Xi \circ \Psi$, deducing that $\Upsilon$ is injective when $m \neq n$.
We follow the conventions for skew-pairings and generalized doubles of superbialgebras from~\cite[Appendix~A]{ht2}.
Throughout this section, the dimensions $(m,n)$ and parity sequence $\gamma_{V}$ are arbitrary unless stated otherwise.


\subsection{Generalized double structure: Drinfeld--Jimbo realization}\label{ssec:DJ-double}
\

We first record a general extension lemma for skew-pairings on tensor superbialgebras.

\begin{Lem}\label{lem:tensor-skew-pairing}
Let $C^{+}$ and $C^{-}$ be supercoalgebras over a field $\BK$, and let $T(C^{\pm}) \coloneqq \bigoplus_{k \geq 0} (C^{\pm})^{\otimes k}$ be their tensor superalgebras, equipped with the unique superbialgebra structures whose comultiplication $\Delta$ and counit $\epsilon$ extend those of $C^{\pm}$.
Then any morphism $\langle \cdot,\cdot \rangle_{0} \colon C^{+} \otimes C^{-} \to \BK$ of superspaces extends uniquely to a skew-pairing $\langle \cdot,\cdot \rangle \colon T(C^{+}) \otimes T(C^{-}) \to \BK$ (cf.~\cite[(A.8)]{ht2}).
\end{Lem}

\begin{proof}
Recall from~\cite[Remarks~A.5 and~A.14]{ht2} that a morphism $\langle \cdot,\cdot \rangle \colon T(C^{+}) \otimes T(C^{-}) \to \BK$ is a skew-pairing if and only if both induced maps
\begin{equation*}
  T(C^{+}) \to (T(C^{-}))^{*} \qquad \text{and} \qquad T(C^{-})^{\opp} \to (T(C^{+}))^{*}
\end{equation*}
are superalgebra morphisms.
Since $T(C^{+})$ and $T(C^{-})^{\opp}$ are generated as superalgebras by $C^{+}$ and $C^{-}$, respectively, uniqueness is immediate.

For existence, let $T(C^{+})^{\circ}$ denote the \emph{restricted dual} of $T(C^{+})$ (cf.~\cite[Section~1.2.8]{ks}).
By~\cite[Remarks~A.5 and~A.14]{ht2}, the skew-pairing condition is equivalently characterized by requiring that the induced map $T(C^{-})^{\opp} \to (T(C^{+}))^{*}$ takes values in $T(C^{+})^{\circ}$ and defines a superbialgebra morphism $T(C^{-})^{\opp} \to T(C^{+})^{\circ}$, or equivalently, a superbialgebra morphism $T(C^{-}) \to (T(C^{+})^{\circ})^{\opp}$.
It therefore suffices to construct a superbialgebra morphism $T(C^{-}) \to (T(C^{+})^{\circ})^{\opp}$ whose associated pairing extends $\langle \cdot,\cdot \rangle_{0}$.

Since $C^{-}$ is a supercoalgebra, $(C^{-})^{*}$ is a superalgebra, and the universal property of $T(C^{+})$ lifts the morphism $C^{+} \to (C^{-})^{*}$ corresponding to $\langle \cdot,\cdot \rangle_{0}$ uniquely to a superalgebra morphism $\phi \colon T(C^{+}) \to (C^{-})^{*}$.
For each homogeneous $c \in C^{-}$, define $f_{c} \in (T(C^{+}))^{*}$ by $f_{c}(x) \coloneqq (-1)^{|x||c|} \phi(x)(c)$.
As $\phi$ is a superalgebra morphism and $\Delta(c) = \sum_{(c)} c_{1} \otimes c_{2} \in C^{-} \otimes C^{-}$ is a finite sum, we have $f_{c} \circ \mu_{T(C^{+})} = \sum_{(c)} f_{c_{1}} \otimes f_{c_{2}} \in T(C^{+})^{*} \otimes T(C^{+})^{*}$, where $\mu_{T(C^{+})}$ denotes the multiplication of $T(C^{+})$, so $f_{c} \in T(C^{+})^{\circ}$.
Since moreover $f_{c}(1) = \epsilon(c)$, the assignment $c \mapsto f_{c}$ defines a supercoalgebra morphism $C^{-} \to T(C^{+})^{\circ}$ (cf.~\cite[Remark~A.5]{ht2}).
Since $T(C^{+})^{\circ}$ and $(T(C^{+})^{\circ})^{\opp}$ share the same underlying supercoalgebra structure, the universal property of $T(C^{-})$ extends this uniquely to a superbialgebra morphism $T(C^{-}) \to (T(C^{+})^{\circ})^{\opp}$, completing the proof.
\end{proof}

\begin{Rem}\label{rem:tensor-skew-pairing-graded}
Let $G$ be an abelian group (e.g.\ $G = \wh{Q}$).
If $C^{+}$ and $C^{-}$ are $G$-graded supercoalgebras and $\langle \cdot,\cdot \rangle_{0} \colon C^{+} \otimes C^{-} \to \BK$ is of $G$-degree zero (i.e.\ $\langle x, y \rangle_{0} = 0$ whenever $\deg(x) + \deg(y) \neq 0$ for $G$-homogeneous $x \in C^{+}$, $y \in C^{-}$), then the unique extension $\langle \cdot,\cdot \rangle \colon T(C^{+}) \otimes T(C^{-}) \to \BK$ is also of $G$-degree zero with respect to the induced $G$-gradings on $T(C^{\pm})$.
\end{Rem}

For brevity, we write $U_{q}^{\DrJ,\ext,\geq}(\wh{\ssl}(V)) \coloneqq U_{q}^{\DrJ,\geq}(\wh{P}^{\vee} \oplus \BZ d)$ and $U_{q}^{\DrJ,\ext,\leq}(\wh{\ssl}(V)) \coloneqq U_{q}^{\DrJ,\leq}(\wh{P}^{\vee} \oplus \BZ d)$ for the Borel subalgebras of $U_{q}^{\DrJ,\ext}(\wh{\ssl}(V))$.

\begin{Prop}\label{prop:DJ-double}
Assume $(m,n) \neq (1,1),\,(2,2)$.
\begin{enumerate}[label=(\alph*),leftmargin=0.7cm]
  \item There exists a unique skew-pairing (cf.~\cite[(A.8)]{ht2})
  \begin{equation}\label{eq:DJ-skew-pairing}
    (\cdot,\cdot)_{\DrJ} \colon U_{q}^{\DrJ,\ext,\leq}(\wh{\ssl}(V)) \otimes U_{q}^{\DrJ,\ext,\geq}(\wh{\ssl}(V)) \to \BC(q)
  \end{equation}
  satisfying the following properties on the generators for all $0 \leq i, j < N$ and $H, H' \in \wh{P}^{\vee} \oplus \BZ d$:
  \begin{equation}\label{eq:DJ-pairing-gen}
    (f_{i}, q^{H})_{\DrJ} = 0 \,, \quad
    (q^{H}, e_{i})_{\DrJ} = 0 \,, \quad
    (f_{i}, e_{j})_{\DrJ} = \frac{\delta_{ij} (-1)^{|f_{i}||e_{j}|}}{q^{-1} - q} \,, \quad
    (q^{H}, q^{H'})_{\DrJ} = q^{-(H, H')} \,,
  \end{equation}
  where $(\cdot,\cdot)$ in the exponent is the extended bilinear form of~\eqref{eq:gl-str-form}--\eqref{eq:affine-gl-str-form}.
  Moreover, when $m \neq n$, this skew-pairing is non-degenerate.

  \item The superalgebra $U_{q}^{\DrJ,\ext}(\wh{\ssl}(V))$ is isomorphic to the quotient of the generalized double $\CD_{\DrJ} \coloneqq \CD\big(U_{q}^{\DrJ,\ext,\leq}(\wh{\ssl}(V)), U_{q}^{\DrJ,\ext,\geq}(\wh{\ssl}(V))\big)$ obtained by identifying the Cartan subalgebras $U_{q}^{\DrJ,0}(\wh{P}^{\vee} \oplus \BZ d)$ from both factors.
\end{enumerate}
\end{Prop}

\begin{proof}
(a) Set $\Gamma \coloneqq \wh{P}^{\vee} \oplus \BZ d$.
Consider the $\wh{Q}$-graded superspaces $C_{\DrJ}^{\geq}$ and $C_{\DrJ}^{\leq}$ with $\wh{Q}$-homogeneous bases $\{e_{i}\}_{i=0}^{N-1} \cup \{q^{H} \mid H \in \Gamma\}$ and $\{f_{i}\}_{i=0}^{N-1} \cup \{q^{H} \mid H \in \Gamma\}$ (with $q^{0} \coloneqq 1$), respectively, where the $\wh{Q}$-degrees are given by the exact same formulas as~\eqref{eq:uqasl-Q-grading} (with the compatible $\BZ_{2}$-gradings via~\eqref{eq:affine-grading-compatible}).
Endow $C_{\DrJ}^{\geq}$ and $C_{\DrJ}^{\leq}$ with the supercoalgebra structures whose comultiplication and counit are given by the exact same formulas as~\eqref{eq:affine-comult}.
By Lemma~\ref{lem:tensor-skew-pairing} and Remark~\ref{rem:tensor-skew-pairing-graded}, formulas~\eqref{eq:DJ-pairing-gen} uniquely extend to a skew-pairing $(\cdot,\cdot)_{\DrJ} \colon T(C_{\DrJ}^{\leq}) \otimes T(C_{\DrJ}^{\geq}) \to \BC(q)$ of $\wh{Q}$-degree zero.

Let $\CU_{q}^{\DrJ,\geq}$ and $\CU_{q}^{\DrJ,\leq}$ be the quotients of $T(C_{\DrJ}^{\geq})$ and $T(C_{\DrJ}^{\leq})$, respectively, by the two-sided ideals generated by the relations~\eqref{eq:q-affine-chevalley-rel-hh}--\eqref{eq:q-affine-chevalley-rel-he} (without the Serre relations).
In fact, these ideals are also coideals, and the quotients $\CU_{q}^{\DrJ,\geq}$ and $\CU_{q}^{\DrJ,\leq}$ can be endowed with the induced Hopf superalgebra structures (cf.~\cite[Subsection~6.1]{y}).
By~\cite[(6.1.1)]{y}, multiplication induces $\BC(q)$-superspace isomorphisms
\begin{equation*}
  \CU_{q}^{\DrJ,\geq} \simeq \CU_{q}^{\DrJ,>} \otimes \BC(q)[\Gamma] \,, \qquad
  \CU_{q}^{\DrJ,\leq} \simeq \CU_{q}^{\DrJ,<} \otimes \BC(q)[\Gamma] \,,
\end{equation*}
where $\CU_{q}^{\DrJ,>} \subset \CU_{q}^{\DrJ,\geq}$ and $\CU_{q}^{\DrJ,<} \subset \CU_{q}^{\DrJ,\leq}$ are the free subalgebras generated by $\{e_{i}\}_{i=0}^{N-1}$ and $\{f_{i}\}_{i=0}^{N-1}$, respectively, and $\BC(q)[\Gamma]$ is identified with the subalgebra generated by $\{q^{H} \mid H \in \Gamma\}$ in each of $\CU_{q}^{\DrJ,\geq}$ and $\CU_{q}^{\DrJ,\leq}$ (cf.\ Proposition~\ref{prop:affine-DJ-tri-decomp}).

Following the construction in the non-super setup~\cite[6.8--6.10, Proposition~6.12]{jan} (see also~\cite[Proposition~6.2.1]{y}), the defining ideals of $\CU_{q}^{\DrJ,\geq}$ and $\CU_{q}^{\DrJ,\leq}$ inside $T(C_{\DrJ}^{\geq})$ and $T(C_{\DrJ}^{\leq})$ lie in the radical of $(\cdot,\cdot)_{\DrJ}$, so $(\cdot,\cdot)_{\DrJ}$ descends to a unique skew-pairing $\CU_{q}^{\DrJ,\leq} \otimes \CU_{q}^{\DrJ,\geq} \to \BC(q)$.
This pairing is of $\wh{Q}$-degree zero, i.e.\ for any $\wh{Q}$-homogeneous $x \in \CU_{q}^{\DrJ,\geq}$ and $y \in \CU_{q}^{\DrJ,\leq}$:
\begin{equation}\label{eq:affine-skew-pairing-deg0}
  \deg(x) + \deg(y) \neq 0 \implies (y, x)_{\DrJ} = 0 \,.
\end{equation}
Set $(\CU_{q}^{\DrJ,>})_{\deg > 0} \coloneqq \{x \in \CU_{q}^{\DrJ,>} \mid \epsilon(x) = 0\}$ and $(\CU_{q}^{\DrJ,<})_{\deg < 0} \coloneqq \{y \in \CU_{q}^{\DrJ,<} \mid \epsilon(y) = 0\}$.
By~\eqref{eq:affine-comult}, for any $\wh{Q}$-homogeneous $e \in \CU_{q}^{\DrJ,>}$ and $f \in \CU_{q}^{\DrJ,<}$, we have
\begin{equation}\label{eq:affine-borel-comult}
  \Delta(e) \in e \otimes 1 + \CU_{q}^{\DrJ,\geq} \otimes (\CU_{q}^{\DrJ,>})_{\deg > 0} \,, \qquad
  \Delta(f) \in 1 \otimes f + (\CU_{q}^{\DrJ,<})_{\deg < 0} \otimes \CU_{q}^{\DrJ,\leq} \,.
\end{equation}
Hence, for any group-like $K, K' \in \BC(q)[\Gamma]$, the same calculation as in~\cite[(2.34)]{ht2} yields
{\small\medmuskip=2mu\thickmuskip=3mu
\begin{equation}\label{eq:affine-DrJ-pairing-factor}
\begin{split}
  (fK', eK)_{\DrJ}
  &= (f \otimes K', \Delta(e)\Delta(K))_{\DrJ}
   \overset{(\ref{eq:affine-skew-pairing-deg0},\,\ref{eq:affine-borel-comult})}{=} (f, eK)_{\DrJ} (K', K)_{\DrJ} \\
  &= (\Delta^{\opp}(f), e \otimes K)_{\DrJ} (K', K)_{\DrJ}
   \overset{(\ref{eq:affine-skew-pairing-deg0},\,\ref{eq:affine-borel-comult})}{=} (f, e)_{\DrJ} (1, K)_{\DrJ} (K', K)_{\DrJ}
   = (f, e)_{\DrJ} (K', K)_{\DrJ} \,,
\end{split}
\end{equation}}
which extends by bilinearity to all $K, K' \in \BC(q)[\Gamma]$.
By~\cite[Proposition~6.7.1, Lemma~6.7.2]{y} (and Remark~\ref{rem:opposite-q-commutator}), all Serre relations~\eqref{eq:q-affine-serre-rel-standard-1}--\eqref{eq:q-affine-serre-rel-N2-even} lie in the radical of the restricted pairing on $\CU_{q}^{\DrJ,<} \otimes \CU_{q}^{\DrJ,>}$, and therefore by~\eqref{eq:affine-DrJ-pairing-factor} they lie in the radical of $(\cdot,\cdot)_{\DrJ}$ on $\CU_{q}^{\DrJ,\leq} \otimes \CU_{q}^{\DrJ,\geq}$.
Thus $(\cdot,\cdot)_{\DrJ}$ descends to a unique skew-pairing~\eqref{eq:DJ-skew-pairing}.

When $m \neq n$, by the triangular decomposition~\eqref{eq:affine-DJ-tri-decomp} and~\eqref{eq:affine-DrJ-pairing-factor}, the non-degeneracy of~\eqref{eq:DJ-skew-pairing} reduces to that of its restrictions to $U_{q}^{\DrJ,<} \otimes U_{q}^{\DrJ,>}$ and $U_{q}^{\DrJ,0}(\Gamma) \otimes U_{q}^{\DrJ,0}(\Gamma)$.
For $U_{q}^{\DrJ,<} \otimes U_{q}^{\DrJ,>}$, non-degeneracy holds for $m \neq n$ by~\cite[Proposition~6.8.1]{y} (which shows that the radical of the pairing on $\CU_{q}^{\DrJ,<} \otimes \CU_{q}^{\DrJ,>}$ is generated precisely by the Serre relations~\eqref{eq:q-affine-serre-rel-standard-1}--\eqref{eq:q-affine-serre-rel-N2-even}).
For $U_{q}^{\DrJ,0}(\Gamma)$, the non-degeneracy follows directly from the non-degeneracy of the extended bilinear form $(\cdot,\cdot)$.

\smallskip
\noindent
(b) By~\cite[Propositions~A.16--A.17, Remark~A.18]{ht2}, the generalized double $\CD_{\DrJ}$ is the quotient of the free product $U_{q}^{\DrJ,\ext,\leq}(\wh{\ssl}(V)) * U_{q}^{\DrJ,\ext,\geq}(\wh{\ssl}(V))$ by the cross-relations~\cite[(2.35)]{ht2}:
\begin{equation}\label{eq:affine-DJ-cross-rel}
  \sum_{(x)(y)} (-1)^{|x_{2}||y|} (-1)^{|y_{1}||x_{1}|} \cdot (y_{1}, x_{1})_{\DrJ} \cdot y_{2} x_{2}
  = \sum_{(x)(y)} (-1)^{|x_{2}||y|} \cdot x_{1} y_{1} \cdot (y_{2}, x_{2})_{\DrJ} \,,
\end{equation}
which, by~\eqref{eq:affine-comult} and induction on $\wh{Q}$-degree via~\cite[Proposition~A.17]{ht2}, need only be imposed as $y$ and $x$ range over the generators $\{f_{j}\}_{j=0}^{N-1} \cup \{q^{H} \mid H \in \Gamma\}$ of $U_{q}^{\DrJ,\ext,\leq}(\wh{\ssl}(V))$ and $\{e_{i}\}_{i=0}^{N-1} \cup \{q^{H} \mid H \in \Gamma\}$ of $U_{q}^{\DrJ,\ext,\geq}(\wh{\ssl}(V))$, respectively.
To avoid confusion, we denote the Cartan generators of $U_{q}^{\DrJ,\ext,\geq}(\wh{\ssl}(V))$ and $U_{q}^{\DrJ,\ext,\leq}(\wh{\ssl}(V))$ by $\{q^{H^{e}}\}$ and $\{q^{H^{f}}\}$ ($H \in \Gamma$), respectively.
Evaluating~\eqref{eq:affine-DJ-cross-rel} on all pairs of generators using~\eqref{eq:DJ-pairing-gen} is similar to the finite case of~\cite[Proposition~2.11(b)]{ht2} and yields:
\begin{gather*}
  [e_{i}, f_{j}] = \delta_{ij} \frac{q^{h_{i}^{e}} - q^{-h_{i}^{f}}}{q - q^{-1}} \,, \\
  q^{H^{e}} f_{j} q^{-H^{e}} = q^{-\alpha_{j}(H)} f_{j} \,, \qquad
  q^{{H'}^{f}} e_{i} q^{-{H'}^{f}} = q^{\alpha_{i}(H')} e_{i} \,, \qquad
  q^{{H'}^{f}} q^{H^{e}} = q^{H^{e}} q^{{H'}^{f}} \,.
\end{gather*}
Quotienting $\CD_{\DrJ}$ by the two-sided ideal $\CJ \coloneqq \langle q^{H^{e}} - q^{H^{f}} \mid H \in \Gamma \rangle$ recovers~\eqref{eq:q-affine-chevalley-rel-hh}--\eqref{eq:q-affine-chevalley-rel-ef}, establishing $\CD_{\DrJ}/\CJ \simeq U_{q}^{\DrJ,\ext}(\wh{\ssl}(V))$.
\end{proof}

\begin{Rem}\label{rem:DJ-transposed-inverse}
By~\cite[Proposition~A.19]{ht2}, one may alternatively use the \emph{transposed inverse}
\begin{equation*}
  (\cdot,\cdot)_{\wt{\DrJ}} \colon U_{q}^{\DrJ,\ext,\geq}(\wh{\ssl}(V)) \otimes U_{q}^{\DrJ,\ext,\leq}(\wh{\ssl}(V)) \to \BC(q)
\end{equation*}
of $(\cdot,\cdot)_{\DrJ}$ in the double construction, which amounts to taking the Borel subalgebras in the opposite order (cf.~\cite[Remark~2.13]{ht2}).
Because both Borel subalgebras are Hopf superalgebras with invertible antipodes,~\cite[(A.4)]{ht2} ensures that $(\cdot,\cdot)_{\wt{\DrJ}}$ is also non-degenerate when $m \neq n$, and its evaluation on the generators is given for all $0 \leq i, j < N$ and $H, H' \in \wh{P}^{\vee} \oplus \BZ d$ by:
\begin{equation}\label{eq:DJ-transposed-pairing-gen}
  (e_{i}, q^{H})_{\wt{\DrJ}} = 0 \,, \quad
  (q^{H}, f_{i})_{\wt{\DrJ}} = 0 \,, \quad
  (e_{i}, f_{j})_{\wt{\DrJ}} = \frac{\delta_{ij}}{q - q^{-1}} \,, \quad
  (q^{H}, q^{H'})_{\wt{\DrJ}} = q^{(H, H')} \,.
\end{equation}
\end{Rem}


\subsection{Generalized double structure: RLL realization}\label{ssec:RLL-double}
\

We now equip $U(\ol{R}(z))$ with a generalized double structure (cf.~\cite{rs}).
We first construct abstract $\wh{Q}$-graded Borel Hopf superalgebras $\CU^{\geq}(\ol{R}(z))$ and $\CU^{\leq}(\ol{R}(z))$ in three steps:
\begin{enumerate}[leftmargin=0.7cm]
  \item \emph{The superbialgebras $\CU^{+}_{0}(\ol{R}(z))$ and $\CU^{-}_{0}(\ol{R}(z))$:}
  Let $C^{+}_{0}$ and $C^{-}_{0}$ be the $\wh{Q}$-graded superspaces with $\wh{Q}$-homogeneous bases
  \begin{align*}
    \big\{ \ell^{+}_{ij}[-r] \mid 1 \leq i, j \leq N,\, r \geq 0,\, \text{with } i \leq j \text{ if } r = 0 \big\} \,, \\
    \big\{ \ell^{-}_{kl}[s] \mid 1 \leq k, l \leq N,\, s \geq 0,\, \text{with } k \geq l \text{ if } s = 0 \big\} \,,
  \end{align*}
  where $\deg(\ell^{+}_{ij}[-r]) = -\varepsilon_{i} + \varepsilon_{j} - r\delta$ and $\deg(\ell^{-}_{kl}[s]) = -\varepsilon_{k} + \varepsilon_{l} + s\delta$, with the compatible $\BZ_{2}$-gradings via~\eqref{eq:affine-grading-compatible}.
  Adopting the convention $\ell^{+}_{ij}[0] = 0 = \ell^{-}_{ji}[0]$ for $i > j$ and assembling the generating matrices $L^{\pm}(z) \coloneqq \sum_{i,j=1}^{N} \big(\sum_{r \geq 0} \ell^{\pm}_{ij}[\mp r] z^{\pm r}\big) \otimes E_{ij}$, the matrix comultiplication and counit
  \begin{equation}\label{eq:C0-coalg}
    \Delta_{0}\big(L^{\pm}(z)\big) = L^{\pm}_{(1)}(z) L^{\pm}_{(2)}(z) \,, \qquad
    \epsilon_{0}\big(L^{\pm}(z)\big) = \ID
  \end{equation}
  make $C^{\pm}_{0}$ into $\wh{Q}$-graded supercoalgebras, and hence $T(C^{\pm}_{0})$ into $\wh{Q}$-graded superbialgebras.
  Define $\CU^{\pm}_{0}(\ol{R}(z)) \coloneqq T(C^{\pm}_{0}) / I^{\pm}_{0}$ where $I^{\pm}_{0} \subset T(C^{\pm}_{0})$ is the two-sided ideal generated by the coefficients of the relation $\ol{R}_{12}(u/v) L^{\pm}_{1}(u) L^{\pm}_{2}(v) = L^{\pm}_{2}(v) L^{\pm}_{1}(u) \ol{R}_{12}(u/v)$ (cf.~\eqref{eq:gl-rtt-rel-1}).

  \item \emph{Adjoining inverses of the diagonal zero-modes:}
  In $\CU^{+}_{0}(\ol{R}(z))$, evaluating the same-sign $\RLL$ relation at $u = 0$ (where $q^{-1}\ol{R}(0) = R$, cf.\ Remark~\ref{rem:finite-RLL-subalgebra}) gives $R_{12} L^{+}_{1}[0] L^{+}_{2}(v) = L^{+}_{2}(v) L^{+}_{1}[0] R_{12}$.
  Taking the $E_{aa} \otimes E_{ij}$ component (and analogously evaluating for $L^{-}$ at $v = \infty$, component $E_{ij} \otimes E_{aa}$) yields
  \begin{align}
    \ell^{+}_{aa}[0] \ell^{+}_{ij}(v) &= q^{(\varepsilon_{a}, \varepsilon_{i} - \varepsilon_{j})} \ell^{+}_{ij}(v) \ell^{+}_{aa}[0]
      \qquad (1 \leq a, i, j \leq N) \,, \label{eq:l0-comm-plus} \\
    \ell^{-}_{aa}[0] \ell^{-}_{ij}(u) &= q^{-(\varepsilon_{a}, \varepsilon_{i} - \varepsilon_{j})} \ell^{-}_{ij}(u) \ell^{-}_{aa}[0]
      \qquad (1 \leq a, i, j \leq N) \,. \label{eq:l0-comm-minus}
  \end{align}
  Define $\CU^{\geq}_{0}(\ol{R}(z))$ (resp.\ $\CU^{\leq}_{0}(\ol{R}(z))$) as the $\wh{Q}$-graded superalgebra obtained from $\CU^{+}_{0}(\ol{R}(z))$ (resp.\ $\CU^{-}_{0}(\ol{R}(z))$) by adjoining generators $\{\check{\ell}^{+}_{a}\}_{a=1}^{N}$ (resp.\ $\{\check{\ell}^{-}_{a}\}_{a=1}^{N}$) of $\wh{Q}$-degree zero subject to the relations
  \begin{equation*}
    \ell^{+}_{aa}[0] \check{\ell}^{+}_{a} = \check{\ell}^{+}_{a} \ell^{+}_{aa}[0] = 1
    \qquad \big(\text{resp.\ } \ell^{-}_{aa}[0] \check{\ell}^{-}_{a} = \check{\ell}^{-}_{a} \ell^{-}_{aa}[0] = 1\big)
    \qquad (1 \leq a \leq N) \,,
  \end{equation*}
  and henceforth denote $\check{\ell}^{+}_{a}$ by $(\ell^{+}_{aa}[0])^{-1}$ and $\check{\ell}^{-}_{a}$ by $(\ell^{-}_{aa}[0])^{-1}$.
  By construction, a superalgebra homomorphism from $\CU^{+}_{0}(\ol{R}(z))$ (resp.\ $\CU^{-}_{0}(\ol{R}(z))$) to any superalgebra $B$ extends uniquely to $\CU^{\geq}_{0}(\ol{R}(z))$ (resp.\ $\CU^{\leq}_{0}(\ol{R}(z))$) if and only if the image of each $\ell^{+}_{aa}[0]$ (resp.\ $\ell^{-}_{aa}[0]$) is invertible in $B$.

  \item \emph{Central and degree extensions $\CU^{\geq}(\ol{R}(z))$ and $\CU^{\leq}(\ol{R}(z))$:}
  For any $\wh{Q}$-homogeneous element $x$, let $\deg_{\delta}(x) \in \BZ$ denote the coefficient of $\delta$ in $\deg(x) \in \wh{Q} = Q \oplus \BZ\delta$ (so $\deg_{\delta}(\ell^{+}_{ij}[-r]) = -r$ and $\deg_{\delta}(\ell^{-}_{kl}[s]) = s$).
  Define the $\wh{Q}$-graded superalgebras
  \begin{equation*}
  \begin{split}
    \CU^{\geq}(\ol{R}(z)) &\coloneqq \big(\CU^{\geq}_{0}(\ol{R}(z)) \otimes \BC(q)[q^{\pm c}]\big) \rtimes \BC(q)[q^{\pm d}] \,, \\
    \CU^{\leq}(\ol{R}(z)) &\coloneqq \big(\CU^{\leq}_{0}(\ol{R}(z)) \otimes \BC(q)[q^{\pm c}]\big) \rtimes \BC(q)[q^{\pm d}] \,,
  \end{split}
  \end{equation*}
  where $q^{\pm c}$ are central of $\wh{Q}$-degree zero and $q^{\pm d}$ (of $\wh{Q}$-degree zero) act on $\CU^{\geq}_{0}(\ol{R}(z))$ and $\CU^{\leq}_{0}(\ol{R}(z))$ by $q^{\pm d} a q^{\mp d} = q^{\pm \deg_{\delta}(a)} a$ (equivalently, $q^{d} L^{\pm}(z) q^{-d} = L^{\pm}(q^{-1}z)$).
\end{enumerate}

\begin{Prop}\label{prop:RLL-double}
\begin{enumerate}[label=(\alph*),leftmargin=0.7cm]
  \item The superalgebras $\CU^{\geq}(\ol{R}(z))$ and $\CU^{\leq}(\ol{R}(z))$ carry $\wh{Q}$-graded Hopf superalgebra structures determined by the formulas~\eqref{eq:affine-gl-rtt-coalg} and~\eqref{eq:affine-gl-rtt-antipode}, with $q^{\pm c}$ and $q^{\pm d}$ group-like.

  \item There exists a unique skew-pairing (cf.~\cite[(A.8)]{ht2})
  \begin{equation*}
    (\cdot,\cdot)_{\ol{R}} \colon \CU^{\geq}(\ol{R}(z)) \otimes \CU^{\leq}(\ol{R}(z)) \to \BC(q)
  \end{equation*}
  determined on the generating series $\ell^{+}_{ij}(u), \ell^{-}_{kl}(v)$ and the elements $q^{c}, q^{d}$ by:
  \begin{equation}\label{eq:RLL-pairing-gen}
  \begin{split}
    \sum_{i,j,k,l=1}^{N} (-1)^{(\ol{i}+\ol{j})(\ol{k}+\ol{l})} \big(\ell^{+}_{ij}(u), \ell^{-}_{kl}(v)\big)_{\ol{R}} \, E_{ij} \otimes E_{kl}
      &= q^{-1} \ol{R}(u/v) \,, \\
    (q^{c}, q^{d})_{\ol{R}} = (q^{d}, q^{c})_{\ol{R}} = q \,, \qquad
    (q^{c}, q^{c})_{\ol{R}} &= (q^{d}, q^{d})_{\ol{R}} = 1 \,, \\
    \big(\ell^{+}_{ij}(u), q^{c}\big)_{\ol{R}} = \big(\ell^{+}_{ij}(u), q^{d}\big)_{\ol{R}} = \delta_{ij} \,, \qquad
    \big(q^{c}, \ell^{-}_{kl}(v)\big)_{\ol{R}} &= \big(q^{d}, \ell^{-}_{kl}(v)\big)_{\ol{R}} = \delta_{kl} \,,
  \end{split}
  \end{equation}
  where $q^{-1} \ol{R}(u/v)$ is expanded as a formal power series in $u/v$.

  \item The superalgebra $U(\ol{R}(z))$ is isomorphic to the quotient of the generalized double $\wt{\CD}_{\ol{R}} \coloneqq \CD\big(\CU^{\geq}(\ol{R}(z)), \CU^{\leq}(\ol{R}(z))\big)$ obtained by identifying the Cartan subalgebras of $\CU^{\geq}(\ol{R}(z))$ and $\CU^{\leq}(\ol{R}(z))$, generated respectively by $\{(\ell^{+}_{aa}[0])^{\pm 1}\}_{a=1}^{N} \cup \{q^{\pm c}, q^{\pm d}\}$ and $\{(\ell^{-}_{aa}[0])^{\pm 1}\}_{a=1}^{N} \cup \{q^{\pm c}, q^{\pm d}\}$, via $(\ell^{+}_{aa}[0])^{\pm 1} \leftrightarrow (\ell^{-}_{aa}[0])^{\mp 1}$, $q^{\pm c} \leftrightarrow q^{\pm c}$, and $q^{\pm d} \leftrightarrow q^{\pm d}$.
\end{enumerate}
\end{Prop}

\begin{Rem}\label{rem:RLL-pairing-matrix}
Setting $\sigma \coloneqq (\cdot,\cdot)_{\ol{R}}$ and using the leg-numbering notation of~\cite[Subsection~3.2]{ht2}, the first relation in~\eqref{eq:RLL-pairing-gen} reads (cf.~\cite[Remark~3.11]{ht2}):
\begin{equation*}
  \sigma\big(L^{+}_{(1),1}(u) L^{-}_{(2),2}(v)\big) = q^{-1} \ol{R}(u/v) \,.
\end{equation*}
Note that~\eqref{eq:RLL-pairing-gen} is compatible with the condition $\ell^{+}_{ij}[0] = 0 = \ell^{-}_{ji}[0]$ ($i > j$) in~\eqref{eq:gl-rtt-diag-rel} by~\eqref{eq:R-affine-A}, and that $(\cdot,\cdot)_{\ol{R}}$ is of $\wh{Q}$-degree zero (in particular, $(\ell^{+}_{ij}[-r], \ell^{-}_{kl}[s])_{\ol{R}} = 0$ unless $r = s$).
\end{Rem}

\smallskip

\begin{proof}[Proof of Proposition~\ref{prop:RLL-double}]
(a) By~\eqref{eq:C0-coalg} and commutativity of $L^{\pm}_{(i),a}(u)$ and $L^{\pm}_{(j),b}(v)$ for $i \neq j$, $a \neq b$ (as $|L^{\pm}(z)| = \bbar{0}$, cf.~\cite[(3.17)]{ht2}), we have
\begin{align*}
  \Delta_{0}\big(\ol{R}_{12}(u/v) L^{\pm}_{1}(u) L^{\pm}_{2}(v)\big)
  &= \ol{R}_{12}(u/v) L^{\pm}_{(1),1}(u) L^{\pm}_{(2),1}(u) L^{\pm}_{(1),2}(v) L^{\pm}_{(2),2}(v) \\
  &= \ol{R}_{12}(u/v) L^{\pm}_{(1),1}(u) L^{\pm}_{(1),2}(v) L^{\pm}_{(2),1}(u) L^{\pm}_{(2),2}(v) \\
  &\equiv L^{\pm}_{(1),2}(v) L^{\pm}_{(1),1}(u) L^{\pm}_{(2),2}(v) L^{\pm}_{(2),1}(u) \ol{R}_{12}(u/v) \\
  &= L^{\pm}_{(1),2}(v) L^{\pm}_{(2),2}(v) L^{\pm}_{(1),1}(u) L^{\pm}_{(2),1}(u) \ol{R}_{12}(u/v) \\
  &= \Delta_{0}\big(L^{\pm}_{2}(v) L^{\pm}_{1}(u) \ol{R}_{12}(u/v)\big)
\end{align*}
modulo $I^{\pm}_{0} \otimes T(C^{\pm}_{0}) + T(C^{\pm}_{0}) \otimes I^{\pm}_{0}$, and $\epsilon_{0}$ clearly annihilates $I^{\pm}_{0}$.
Thus $I^{\pm}_{0}$ are coideals and $\CU^{\pm}_{0}(\ol{R}(z))$ are $\wh{Q}$-graded superbialgebras.
Since $\Delta_{0}(\ell^{+}_{aa}[0]) = \ell^{+}_{aa}[0] \otimes \ell^{+}_{aa}[0]$ and $\epsilon_{0}(\ell^{+}_{aa}[0]) = 1$ are invertible in $\CU^{\geq}_{0}(\ol{R}(z))^{\otimes 2}$ and $\BC(q)$, respectively, $\Delta_{0}$ and $\epsilon_{0}$ extend uniquely to $\wh{Q}$-graded superbialgebra structures on $\CU^{\geq}_{0}(\ol{R}(z))$ (with each $(\ell^{+}_{aa}[0])^{-1}$ group-like), and identically on $\CU^{\leq}_{0}(\ol{R}(z))$.

Next, writing $\Delta_{0}(a) = \sum_{(a)_{0}} a_{1} \otimes a_{2}$ for $\delta$-homogeneous $a \in \CU^{\geq}_{0}(\ol{R}(z))$ and $\Delta_{0}(b) = \sum_{(b)_{0}} b_{1} \otimes b_{2}$ for $\delta$-homogeneous $b \in \CU^{\leq}_{0}(\ol{R}(z))$, define $\Delta$ and $\epsilon$ on $\CU^{\geq}(\ol{R}(z))$ and $\CU^{\leq}(\ol{R}(z))$ by setting $q^{\pm c}, q^{\pm d}$ to be group-like and
\begin{equation}\label{eq:wtU-twisted-comult}
\begin{aligned}
  \Delta(a) &\coloneqq \sum_{(a)_{0}} a_{1} q^{\deg_{\delta}(a_{2}) c} \otimes a_{2} \,, &\qquad
  \Delta(b) &\coloneqq \sum_{(b)_{0}} b_{1} \otimes b_{2} q^{\deg_{\delta}(b_{1}) c} \,, \\
  \epsilon(a) &\coloneqq \epsilon_{0}(a) \,, &\qquad
  \epsilon(b) &\coloneqq \epsilon_{0}(b) \,.
\end{aligned}
\end{equation}
In particular, $(\ell^{\pm}_{aa}[0])^{\pm 1}$ remain group-like.
We verify the superbialgebra axioms for $\CU^{\geq}(\ol{R}(z))$; the verification for $\CU^{\leq}(\ol{R}(z))$ is identical.
For $\delta$-homogeneous $a, a' \in \CU^{\geq}_{0}(\ol{R}(z))$, we have
\begin{equation*}
  \Delta(a)\Delta(a')
  = \sum_{(a)_{0}(a')_{0}} (-1)^{|a_{2}||a'_{1}|} a_{1}a'_{1} q^{(\deg_{\delta}(a_{2}) + \deg_{\delta}(a'_{2}))c} \otimes a_{2}a'_{2}
  = \Delta(aa') \,,
\end{equation*}
so $\Delta$ is a well-defined superalgebra morphism on $\CU^{\geq}_{0}(\ol{R}(z)) \otimes \BC(q)[q^{\pm c}]$.
Since $\Delta_{0}$ is $\wh{Q}$-graded, we have $\Delta(q^{\pm d})\Delta(a)\Delta(q^{\mp d}) = q^{\pm \deg_{\delta}(a)} \Delta(a) = \Delta(q^{\pm d} a q^{\mp d})$, so $\Delta$ extends to a superalgebra morphism on $\CU^{\geq}(\ol{R}(z))$.
Coassociativity and the counit axioms follow immediately (using $\epsilon_{0}(x) = 0$ whenever $\deg_{\delta}(x) \neq 0$):
\begin{gather*}
  (\Delta \otimes \Id)\Delta(a)
  = \sum_{(a)_{0}} a_{1} q^{(\deg_{\delta}(a_{2}) + \deg_{\delta}(a_{3}))c} \otimes a_{2} q^{\deg_{\delta}(a_{3})c} \otimes a_{3}
  = (\Id \otimes \Delta)\Delta(a) \,, \\
  (\epsilon \otimes \Id)\Delta(a) = \sum_{(a)_{0}} \epsilon_{0}(a_{1}) a_{2} = a \,, \qquad
  (\Id \otimes \epsilon)\Delta(a) = \sum_{(a)_{0}} a_{1} q^{\deg_{\delta}(a_{2})c} \epsilon_{0}(a_{2}) = \sum_{(a)_{0}} a_{1} \epsilon_{0}(a_{2}) = a \,.
\end{gather*}
On $L^{\pm}(z)$, formula~\eqref{eq:wtU-twisted-comult} reproduces~\eqref{eq:affine-gl-rtt-coalg}.

Finally, we construct the antipodes.
Since $L^{+}[0]$ is upper triangular with invertible diagonal entries $\ell^{+}_{aa}[0]$, the matrix $L^{+}(zq^{c})$ is invertible in $\CU^{\geq}(\ol{R}(z))[\![z]\!] \otimes \End(V_{q})$, with diagonal zero-mode entries $(\ell^{+}_{aa}[0])^{-1}$.
Define a superalgebra anti-homomorphism $S \colon T(C^{+}_{0}) \to \CU^{\geq}(\ol{R}(z))$ on the generating matrix by $S(L^{+}(z)) \coloneqq (L^{+}(zq^{c}))^{-1}$.
Applying $S \otimes \Id_{\End(V_{q})^{\otimes 2}}$ to $L^{+}_{1}(u)L^{+}_{2}(v)$ and $L^{+}_{2}(v)L^{+}_{1}(u)$ gives
\begin{align*}
  (S \otimes \Id)\big(L^{+}_{1}(u) L^{+}_{2}(v)\big) &= \big(L^{+}_{2}(vq^{c})\big)^{-1} \big(L^{+}_{1}(uq^{c})\big)^{-1} \,, \\
  (S \otimes \Id)\big(L^{+}_{2}(v) L^{+}_{1}(u)\big) &= \big(L^{+}_{1}(uq^{c})\big)^{-1} \big(L^{+}_{2}(vq^{c})\big)^{-1} \,.
\end{align*}
Hence $S \otimes \Id$ sends the defining relation of $I^{+}_{0}$ to
\begin{equation*}
  \ol{R}_{12}(u/v) \big(L^{+}_{2}(vq^{c})\big)^{-1} \big(L^{+}_{1}(uq^{c})\big)^{-1}
  = \big(L^{+}_{1}(uq^{c})\big)^{-1} \big(L^{+}_{2}(vq^{c})\big)^{-1} \ol{R}_{12}(u/v) \,,
\end{equation*}
which is equivalent in $\CU^{\geq}(\ol{R}(z))$ to $\ol{R}_{12}(u/v) L^{+}_{1}(uq^{c}) L^{+}_{2}(vq^{c}) = L^{+}_{2}(vq^{c}) L^{+}_{1}(uq^{c}) \ol{R}_{12}(u/v)$.
Thus $S$ descends to $\CU^{+}_{0}(\ol{R}(z))$.
Since $S(\ell^{+}_{aa}[0]) = (\ell^{+}_{aa}[0])^{-1}$ is invertible in $\CU^{\geq}(\ol{R}(z))$, $S$ extends uniquely to $\CU^{\geq}_{0}(\ol{R}(z))$ via $S((\ell^{+}_{aa}[0])^{-1}) = \ell^{+}_{aa}[0]$, and then to $\CU^{\geq}(\ol{R}(z))$ via $S(q^{\pm c}) = q^{\mp c}$ and $S(q^{\pm d}) = q^{\mp d}$, as
\begin{equation*}
  S(q^{-d}) S\big(L^{+}(z)\big) S(q^{d})
  = q^{d} \big(L^{+}(zq^{c})\big)^{-1} q^{-d}
  = \big(L^{+}(q^{-1}zq^{c})\big)^{-1}
  = S\big(L^{+}(q^{-1}z)\big)
  = S\big(q^{d} L^{+}(z) q^{-d}\big) \,.
\end{equation*}
Using~\eqref{eq:affine-gl-rtt-coalg}, the antipode axioms on $L^{+}(z)$ hold in matrix form:
\begin{align*}
  \mu(S \otimes \Id)\Delta\big(L^{+}(z)\big)
  &= \mu(S \otimes \Id)\big(L^{+}_{(1)}(z) L^{+}_{(2)}(z q^{-c_{(1)}})\big) \\
  &= \mu\Big(\big(L^{+}_{(1)}(z q^{c_{(1)}})\big)^{-1} L^{+}_{(2)}(z q^{c_{(1)}})\Big)
   = \big(L^{+}(zq^{c})\big)^{-1} L^{+}(zq^{c}) = \ID \,, \\
  \mu(\Id \otimes S)\Delta\big(L^{+}(z)\big)
  &= \mu(\Id \otimes S)\big(L^{+}_{(1)}(z) L^{+}_{(2)}(z q^{-c_{(1)}})\big) \\
  &= \mu\Big(L^{+}_{(1)}(z) \big(L^{+}_{(2)}(z q^{-c_{(1)}} q^{c_{(2)}})\big)^{-1}\Big)
   = L^{+}(z) \big(L^{+}(z)\big)^{-1} = \ID \,,
\end{align*}
while those on $(\ell^{+}_{aa}[0])^{-1}, q^{\pm c}, q^{\pm d}$ are immediate.
Identically, setting $S(L^{-}(z)) = (L^{-}(zq^{c}))^{-1}$, $S((\ell^{-}_{aa}[0])^{-1}) = \ell^{-}_{aa}[0]$, and $S(q^{\pm c}) = q^{\mp c}$, $S(q^{\pm d}) = q^{\mp d}$ makes $\CU^{\leq}(\ol{R}(z))$ a $\wh{Q}$-graded Hopf superalgebra.

\medskip
\noindent
(b) By Lemma~\ref{lem:tensor-skew-pairing} and Remark~\ref{rem:tensor-skew-pairing-graded}, the first formula in~\eqref{eq:RLL-pairing-gen} extends uniquely to a $\wh{Q}$-degree-zero skew-pairing $\sigma_{0} \colon T(C^{+}_{0}) \otimes T(C^{-}_{0}) \to \BC(q)$.
In matrix form (cf.\ Remark~\ref{rem:RLL-pairing-matrix}), simplifying signs via $\wh{Q}$-degree gives
\begin{align*}
  &\sigma_{0}\big(L^{+}_{(1),1}(w_{1}) L^{+}_{(1),2}(w_{2}) L^{-}_{(2),3}(v)\big) \\*
  &\quad = \sum_{i_{1},j_{1},i_{2},j_{2},k,l=1}^{N} (-1)^{(\ol{i_{1}}+\ol{j_{1}})(\ol{i_{2}}+\ol{j_{2}})} (-1)^{\ol{k}+\ol{l}}
    \cdot \sigma_{0}\big(\ell^{+}_{i_{1}j_{1}}(w_{1}) \ell^{+}_{i_{2}j_{2}}(w_{2}),\, \ell^{-}_{kl}(v)\big) \,
    E_{i_{1}j_{1}} \otimes E_{i_{2}j_{2}} \otimes E_{kl} \\
  &\quad = \sum_{i_{1},j_{1},i_{2},j_{2},k,l,b=1}^{N} (-1)^{(\ol{i_{1}}+\ol{j_{1}})(\ol{i_{2}}+\ol{j_{2}})} (-1)^{\ol{k}+\ol{l}} (-1)^{(\ol{k}+\ol{b})(\ol{b}+\ol{l})} \\*
  &\qquad\qquad\qquad\qquad \cdot \sigma_{0}\big(\ell^{+}_{i_{1}j_{1}}(w_{1}) \otimes \ell^{+}_{i_{2}j_{2}}(w_{2}),\, \ell^{-}_{kb}(v) \otimes \ell^{-}_{bl}(v)\big) \,
    E_{i_{1}j_{1}} \otimes E_{i_{2}j_{2}} \otimes E_{kl} \\
  &\quad = \sum_{i_{1},j_{1},i_{2},j_{2},k,l,b=1}^{N} (-1)^{(\ol{k}+\ol{b})(\ol{b}+\ol{l})} (-1)^{\ol{k}+\ol{l}} \\*
  &\qquad\qquad\qquad\qquad \cdot \sigma_{0}\big(\ell^{+}_{i_{1}j_{1}}(w_{1}), \ell^{-}_{kb}(v)\big) \sigma_{0}\big(\ell^{+}_{i_{2}j_{2}}(w_{2}), \ell^{-}_{bl}(v)\big) \,
    E_{i_{1}j_{1}} \otimes E_{i_{2}j_{2}} \otimes E_{kl} \\
  &\quad \overset{\eqref{eq:RLL-pairing-gen}}{=} q^{-2}\ol{R}_{13}(w_{1}/v)\ol{R}_{23}(w_{2}/v) \,.
\end{align*}
Pairing the defining relation of $I^{+}_{0}$ against $C^{-}_{0}$ therefore reduces to the Yang--Baxter equation~\eqref{eq:YBE}, as in~\cite[Proposition~3.10(a)]{ht2} (cf.~\cite[\S10.2.5, Example~16]{ks}).
Since $C^{-}_{0}$ is a subcoalgebra of $T(C^{-}_{0})$ and $I^{+}_{0}$ is a coideal of $T(C^{+}_{0})$, we have $\sigma_{0}(I^{+}_{0}, C^{-}_{0}) = 0$ and induction on tensor degree in $T(C^{-}_{0})$ yields $\sigma_{0}(I^{+}_{0}, T(C^{-}_{0})) = 0$.
Symmetrically, $\sigma_{0}(T(C^{+}_{0}), I^{-}_{0}) = 0$, so $\sigma_{0}$ descends to a unique $\wh{Q}$-degree-zero skew-pairing $\sigma_{0} \colon \CU^{+}_{0}(\ol{R}(z)) \otimes \CU^{-}_{0}(\ol{R}(z)) \to \BC(q)$.

Next, we extend $\sigma_{0}$ to $\CU^{\geq}_{0}(\ol{R}(z)) \otimes \CU^{\leq}_{0}(\ol{R}(z))$.
We note first that any superalgebra morphism $f$ from a superbialgebra to $\BC(q)$ is group-like in the restricted dual.
By~\cite[Remarks~A.5 and~A.14]{ht2}, $\sigma_{0}$ corresponds to the superbialgebra morphism $\psi_{L} \colon \CU^{+}_{0}(\ol{R}(z)) \to (\CU^{-}_{0}(\ol{R}(z))^{\circ})^{\copp}$, $\psi_{L}(a)(b) = \sigma_{0}(a, b)$.
For each $1 \leq a \leq N$, $\chi_{a} \coloneqq \psi_{L}(\ell^{+}_{aa}[0]) \colon \CU^{-}_{0}(\ol{R}(z)) \to \BC(q)$ is the superalgebra morphism sending $L^{-}(v) \mapsto D_{a}^{-1}$, where $D_{a} \coloneqq \sum_{k=1}^{N} q^{(\varepsilon_{a},\varepsilon_{k})} E_{kk}$.
Applying $\chi_{a}$ to the defining relation of $I^{-}_{0}$ yields $\ol{R}_{12}(u/v)(D_{a}^{-1})_{1}(D_{a}^{-1})_{2} = (D_{a}^{-1})_{2}(D_{a}^{-1})_{1}\ol{R}_{12}(u/v)$.
Since $(D_{a})_{1}$ and $(D_{a})_{2}$ commute, this implies $\ol{R}_{12}(u/v)(D_{a})_{1}(D_{a})_{2} = (D_{a})_{2}(D_{a})_{1}\ol{R}_{12}(u/v)$, so sending $L^{-}(v) \mapsto D_{a}$ defines a superalgebra morphism $\chi_{a}^{-1} \colon \CU^{-}_{0}(\ol{R}(z)) \to \BC(q)$.
Since $\chi_{a} \star \chi_{a}^{-1}$ and $\chi_{a}^{-1} \star \chi_{a}$ are superalgebra morphisms sending $L^{-}(v) \mapsto \ID$, $\chi_{a}^{-1}$ is inverse to $\chi_{a}$ and group-like in $(\CU^{-}_{0}(\ol{R}(z))^{\circ})^{\copp}$.
Thus $\psi_{L}$ extends uniquely to a superbialgebra morphism $\CU^{\geq}_{0}(\ol{R}(z)) \to (\CU^{-}_{0}(\ol{R}(z))^{\circ})^{\copp}$ via $(\ell^{+}_{aa}[0])^{-1} \mapsto \chi_{a}^{-1}$.
Analogously, for $\psi_{R} \colon \CU^{-}_{0}(\ol{R}(z)) \to (\CU^{\geq}_{0}(\ol{R}(z))^{\circ})^{\opp}$, $\psi_{R}(b)(a) = (-1)^{|a||b|} \sigma_{0}(a, b)$, each $\eta_{b} \coloneqq \psi_{R}(\ell^{-}_{bb}[0]) \colon \CU^{\geq}_{0}(\ol{R}(z)) \to \BC(q)$ sends $L^{+}(u) \mapsto D_{b}^{-1}$ and $(\ell^{+}_{aa}[0])^{-1} \mapsto q^{(\varepsilon_{a},\varepsilon_{b})}$, with inverse $\eta_{b}^{-1}$ sending $L^{+}(u) \mapsto D_{b}$ and $(\ell^{+}_{aa}[0])^{-1} \mapsto q^{-(\varepsilon_{a},\varepsilon_{b})}$.
Extending $\psi_{R}$ via $(\ell^{-}_{bb}[0])^{-1} \mapsto \eta_{b}^{-1}$ yields a unique $\wh{Q}$-degree-zero skew-pairing $\sigma_{0} \colon \CU^{\geq}_{0}(\ol{R}(z)) \otimes \CU^{\leq}_{0}(\ol{R}(z)) \to \BC(q)$ satisfying
\begin{equation*}
\begin{gathered}
  \sigma_{0}\big((\ell^{+}_{aa}[0])^{-1},\, \ell^{-}_{kl}[s]\big) = q^{(\varepsilon_{a},\varepsilon_{k})} \delta_{s0}\delta_{kl} \,, \qquad
  \sigma_{0}\big(\ell^{+}_{ij}[-r],\, (\ell^{-}_{bb}[0])^{-1}\big) = q^{(\varepsilon_{i},\varepsilon_{b})} \delta_{r0}\delta_{ij} \,, \\
  \sigma_{0}\big((\ell^{+}_{aa}[0])^{-1},\, (\ell^{-}_{bb}[0])^{-1}\big) = q^{-(\varepsilon_{a},\varepsilon_{b})} \,.
\end{gathered}
\end{equation*}

Next, we adjoin $q^{\pm c}$.
Set $A^{+}_{0} \coloneqq \CU^{\geq}_{0}(\ol{R}(z))$, $A^{-}_{0} \coloneqq \CU^{\leq}_{0}(\ol{R}(z))$, and $A^{\pm}_{c} \coloneqq A^{\pm}_{0} \otimes \BC(q)[q^{\pm c}]$.
By~\eqref{eq:wtU-twisted-comult}, $A^{+}_{c} \subset \CU^{\geq}(\ol{R}(z))$ and $A^{-}_{c} \subset \CU^{\leq}(\ol{R}(z))$ are $\wh{Q}$-graded subbialgebras, and setting $q^{\pm c} \mapsto 1$ defines $\wh{Q}$-graded superbialgebra projections $\pi_{\pm} \colon A^{\pm}_{c} \twoheadrightarrow A^{\pm}_{0}$.
Pulling back $\sigma_{0}$ along $\pi_{+} \otimes \pi_{-}$ yields a $\wh{Q}$-degree-zero skew-pairing $\sigma_{c} \coloneqq \sigma_{0} \circ (\pi_{+} \otimes \pi_{-}) \colon A^{+}_{c} \otimes A^{-}_{c} \to \BC(q)$.

Finally, we adjoin $q^{\pm d}$ successively on each side to obtain $A^{+} \coloneqq \CU^{\geq}(\ol{R}(z)) = A^{+}_{c} \rtimes \BC(q)[q^{\pm d}]$ and $A^{-} \coloneqq \CU^{\leq}(\ol{R}(z)) = A^{-}_{c} \rtimes \BC(q)[q^{\pm d}]$.
By~\cite[Remarks~A.5 and~A.14]{ht2}, $\sigma_{c}$ corresponds to a superbialgebra morphism $\wt{\psi}_{L} \colon A^{+}_{c} \to ((A^{-}_{c})^{\circ})^{\copp}$, $\wt{\psi}_{L}(x)(y) = \sigma_{c}(x, y)$.
To extend $\wt{\psi}_{L}$ to $A^{+}$, define the superalgebra morphism $\zeta_{L} \colon A^{-}_{c} \to \BC(q)$ by $\zeta_{L}(b q^{m_{2}c}) \coloneqq \epsilon_{0}(b) q^{m_{2}}$ ($b \in A^{-}_{0}$, $m_{2} \in \BZ$), which is invertible (with inverse $\zeta_{L}^{-1}(b q^{m_{2}c}) = \epsilon_{0}(b) q^{-m_{2}}$) and group-like in $((A^{-}_{c})^{\circ})^{\copp}$.
For $\delta$-homogeneous $x \in A^{+}_{c}$ and $y = b q^{m_{2}c} \in A^{-}_{c}$, evaluating via $\Delta(y) = \sum_{(b)_{0}} b_{1} q^{m_{2}c} \otimes b_{2} q^{(m_{2} + \deg_{\delta}(b_{1}))c}$ (and using $\sigma_{c}(x, b_{1}) = 0$ unless $\deg_{\delta}(b_{1}) = -\deg_{\delta}(x)$) gives
\begin{align*}
  \big(\zeta_{L} \star \wt{\psi}_{L}(x)\big)(y) &= q^{m_{2}} \sigma_{c}(x, b) \,, \\
  \big(\wt{\psi}_{L}(x) \star \zeta_{L}\big)(y) &= \sum_{(b)_{0}} \sigma_{c}(x, b_{1}) \epsilon_{0}(b_{2}) q^{m_{2} + \deg_{\delta}(b_{1})} = q^{m_{2} - \deg_{\delta}(x)} \sigma_{c}(x, b) \,,
\end{align*}
so $\zeta_{L} \star \wt{\psi}_{L}(x) \star \zeta_{L}^{-1} = q^{\deg_{\delta}(x)} \wt{\psi}_{L}(x)$.
Hence $\wt{\psi}_{L}$ extends uniquely to a superbialgebra morphism $\wt{\psi}_{L} \colon A^{+} \to ((A^{-}_{c})^{\circ})^{\copp}$ via $q^{\pm d} \mapsto \zeta_{L}^{\pm 1}$, defining a $\wh{Q}$-degree-zero skew-pairing $\sigma_{L} \colon A^{+} \otimes A^{-}_{c} \to \BC(q)$ with $\sigma_{L}(q^{m_{2}d} a q^{m_{1}c}, b q^{kc}) = q^{m_{2}k} \sigma_{0}(a, b)$.

Next, $\sigma_{L}$ corresponds to a superbialgebra morphism $\wt{\psi}_{R} \colon A^{-}_{c} \to ((A^{+})^{\circ})^{\opp}$, $\wt{\psi}_{R}(y)(x) = (-1)^{|x||y|} \sigma_{L}(x, y)$.
To extend $\wt{\psi}_{R}$ to $A^{-}$, define $\zeta_{R} \colon A^{+} \to \BC(q)$ by $\zeta_{R}(q^{m_{2}d} a q^{m_{1}c}) \coloneqq \epsilon_{0}(a) q^{m_{1}}$ ($a \in A^{+}_{0}$, $m_{1}, m_{2} \in \BZ$), which is a superalgebra morphism (as $\epsilon_{0}(a) = 0$ for $\deg_{\delta}(a) \neq 0$); it is therefore group-like in $((A^{+})^{\circ})^{\opp}$ and invertible with inverse $\zeta_{R}^{-1}(q^{m_{2}d} a q^{m_{1}c}) = \epsilon_{0}(a) q^{-m_{1}}$.
For $\delta$-homogeneous $y \in A^{-}_{c}$ and $x = q^{m_{2}d} a q^{m_{1}c} \in A^{+}$, evaluating via $\Delta(x) = \sum_{(a)_{0}} q^{m_{2}d} a_{1} q^{(m_{1} + \deg_{\delta}(a_{2}))c} \otimes q^{m_{2}d} a_{2} q^{m_{1}c}$ (using that $\wt{\psi}_{R}(y)(q^{m_{2}d} a' q^{m'_{1}c})$ is independent of $m'_{1}$ and vanishes unless $\deg_{\delta}(a') = -\deg_{\delta}(y)$) yields
\begin{align*}
  \big(\zeta_{R} \star_{\opp} \wt{\psi}_{R}(y)\big)(x)
  &= \big(\wt{\psi}_{R}(y) \star \zeta_{R}\big)(x) = q^{m_{1}} \wt{\psi}_{R}(y)(x) \,, \\
  \big(\wt{\psi}_{R}(y) \star_{\opp} \zeta_{R}\big)(x)
  &= \big(\zeta_{R} \star \wt{\psi}_{R}(y)\big)(x) \\
  &= \sum_{(a)_{0}} \epsilon_{0}(a_{1}) q^{m_{1} + \deg_{\delta}(a_{2})} \wt{\psi}_{R}(y)(q^{m_{2}d} a_{2} q^{m_{1}c})
   = q^{m_{1} - \deg_{\delta}(y)} \wt{\psi}_{R}(y)(x) \,,
\end{align*}
so $\zeta_{R} \star_{\opp} \wt{\psi}_{R}(y) \star_{\opp} \zeta_{R}^{-1} = q^{\deg_{\delta}(y)} \wt{\psi}_{R}(y)$.
Thus $\wt{\psi}_{R}$ extends uniquely to a superbialgebra morphism $\wt{\psi}_{R} \colon A^{-} \to ((A^{+})^{\circ})^{\opp}$ via $q^{\pm d} \mapsto \zeta_{R}^{\pm 1}$, giving a $\wh{Q}$-degree-zero skew-pairing $\sigma = (\cdot,\cdot)_{\ol{R}} \colon A^{+} \otimes A^{-} \to \BC(q)$.
By construction, it satisfies~\eqref{eq:RLL-pairing-gen} and
\begin{equation}\label{eq:sigma-closed-form}
  \sigma\big(q^{k_{1} d} a \, q^{m_{1} c},\; q^{k_{2} d} b \, q^{m_{2} c}\big) = \sigma_{0}(a, b)\, q^{m_{1} k_{2}} q^{k_{1} m_{2}}
\end{equation}
for $a \in A^{+}_{0}$, $b \in A^{-}_{0}$, and $m_{1}, k_{1}, m_{2}, k_{2} \in \BZ$.
It is unique because the generating sets determine any skew-pairing uniquely (with values on $(\ell^{\pm}_{aa}[0])^{-1}, q^{-c}, q^{-d}$ determined by invertibility in the restricted duals $(A^{-})^{\circ}$ and $(A^{+})^{\circ}$), and it is convolution invertible by~\cite[(A.4)]{ht2} since $A^{\pm}$ are Hopf superalgebras.

\medskip
\noindent
(c) Form the generalized double $\wt{\CD}_{\ol{R}} \coloneqq \CD\big(\CU^{\geq}(\ol{R}(z)), \CU^{\leq}(\ol{R}(z))\big)$.
To avoid confusion, denote $q^{\pm c}, q^{\pm d}$ in $\CU^{\geq}(\ol{R}(z))$ by $q^{\pm c_{+}}, q^{\pm d_{+}}$ and those in $\CU^{\leq}(\ol{R}(z))$ by $q^{\pm c_{-}}, q^{\pm d_{-}}$.
Consider the generating sets of $\CU^{\geq}(\ol{R}(z))$ and $\CU^{\leq}(\ol{R}(z))$ given by
\begin{align*}
  X^{+} &\coloneqq \big\{ \ell^{+}_{ij}[-r] q^{m_{1} c_{+}} \mid 1 \leq i, j \leq N,\, r \in \BZ_{\geq 0},\, m_{1} \in \BZ,\, \text{with } i \leq j \text{ if } r = 0 \big\} \\
  &\qquad \cup \big\{ (\ell^{+}_{aa}[0])^{-1} \mid 1 \leq a \leq N \big\} \cup \{ q^{\pm c_{+}}, q^{\pm d_{+}} \} \,, \\
  X^{-} &\coloneqq \big\{ \ell^{-}_{kl}[s] q^{m_{2} c_{-}} \mid 1 \leq k, l \leq N,\, s \in \BZ_{\geq 0},\, m_{2} \in \BZ,\, \text{with } k \geq l \text{ if } s = 0 \big\} \\
  &\qquad \cup \big\{ (\ell^{-}_{bb}[0])^{-1} \mid 1 \leq b \leq N \big\} \cup \{ q^{\pm c_{-}}, q^{\pm d_{-}} \} \,.
\end{align*}
By~\eqref{eq:wtU-twisted-comult}, $\Span_{\BC(q)}(X^{+})$ and $\Span_{\BC(q)}(X^{-})$ are subcoalgebras generating $\CU^{\geq}(\ol{R}(z))$ and $\CU^{\leq}(\ol{R}(z))$, respectively.
Hence, by~\cite[Propositions~A.16--A.17, Remark~A.18]{ht2}, $\wt{\CD}_{\ol{R}}$ is the quotient of $\CU^{\geq}(\ol{R}(z)) * \CU^{\leq}(\ol{R}(z))$ by the cross-relations~\eqref{eq:affine-DJ-cross-rel} (with $(\cdot,\cdot)_{\DrJ}$ replaced by $\sigma$) for all $(y, x) \in X^{+} \times X^{-}$.

Note first that by~\eqref{eq:sigma-closed-form},
\begin{equation*}
  \sigma(a q^{m_{1} c_{+}}, b q^{m_{2} c_{-}}) = \sigma_{0}(a, b) = \sigma(a, b)
  \qquad \big(a \in A^{+}_{0},\; b \in A^{-}_{0},\; m_{1}, m_{2} \in \BZ\big) \,.
\end{equation*}
Evaluating~\eqref{eq:affine-DJ-cross-rel} on $X^{+} \times X^{-}$ (cf.~\cite[Proposition~3.10(b)]{ht2}) then gives:
\begin{itemize}[leftmargin=0.6cm]
  \item \emph{Pairs $(y, x)$ of group-like elements with $y \in \{(\ell^{+}_{aa}[0])^{-1} \mid 1 \leq a \leq N\} \cup \{q^{\pm c_{+}}, q^{\pm d_{+}}\}$ and $x \in \{(\ell^{-}_{bb}[0])^{-1} \mid 1 \leq b \leq N\} \cup \{q^{\pm c_{-}}, q^{\pm d_{-}}\}$:}
  \begin{equation}\label{eq:double-cross-cd}
    yx = xy \,.
  \end{equation}

  \item \emph{Pairs $(q^{\nu c_{+}}, \ell^{-}_{kl}[s] q^{m_{2} c_{-}})$ and $(\ell^{+}_{ij}[-r] q^{m_{1} c_{+}}, q^{\nu c_{-}})$ ($\nu \in \{\pm 1\}$):}
  \begin{equation}\label{eq:double-cross-c}
    q^{\nu c_{+}} \ell^{-}_{kl}[s] = \ell^{-}_{kl}[s] q^{\nu c_{+}} \,, \qquad
    \ell^{+}_{ij}[-r] q^{\nu c_{-}} = q^{\nu c_{-}} \ell^{+}_{ij}[-r] \,.
  \end{equation}

  \item \emph{Pairs $(q^{\nu d_{+}}, \ell^{-}_{kl}[s] q^{m_{2} c_{-}})$ and $(\ell^{+}_{ij}[-r] q^{m_{1} c_{+}}, q^{\nu d_{-}})$ ($\nu \in \{\pm 1\}$):}
  \begin{equation}\label{eq:double-cross-d}
    q^{\nu d_{+}} \ell^{-}_{kl}[s] = q^{\nu s} \ell^{-}_{kl}[s] q^{\nu d_{+}} \,, \qquad
    q^{-\nu r} \ell^{+}_{ij}[-r] q^{\nu d_{-}} = q^{\nu d_{-}} \ell^{+}_{ij}[-r] \,.
  \end{equation}

  \item \emph{Pairs $((\ell^{+}_{aa}[0])^{-1}, \ell^{-}_{kl}[s] q^{m_{2} c_{-}})$ and $(\ell^{+}_{ij}[-r] q^{m_{1} c_{+}}, (\ell^{-}_{bb}[0])^{-1})$:}
  \begin{equation}\label{eq:double-cross-l0inv}
  \begin{split}
    (\ell^{+}_{aa}[0])^{-1} \ell^{-}_{kl}[s] &= q^{-(\varepsilon_{a}, \varepsilon_{k} - \varepsilon_{l})} \ell^{-}_{kl}[s] (\ell^{+}_{aa}[0])^{-1} \,, \\
    \ell^{+}_{ij}[-r] (\ell^{-}_{bb}[0])^{-1} &= q^{-(\varepsilon_{i} - \varepsilon_{j}, \varepsilon_{b})} (\ell^{-}_{bb}[0])^{-1} \ell^{+}_{ij}[-r] \,.
  \end{split}
  \end{equation}

  \item \emph{Pairs $(\ell^{+}_{ij}[-r] q^{m_{1} c_{+}}, \ell^{-}_{kl}[s] q^{m_{2} c_{-}})$:}
  Simplifying the $\BZ_{2}$-signs as in~$(\star)$ of the proof of~\cite[Proposition~3.10(b)]{ht2}, we obtain:
  \begin{align*}
    &\sum_{i,j,k,l=1}^{N} \sum_{a,b=1}^{N} \sum_{r'=0}^{r} \sum_{s'=0}^{s} (-1)^{(\ol{a}+\ol{j})(\ol{k}+\ol{l})}
    \Big\{ (-1)^{(\ol{i}+\ol{a})(\ol{k}+\ol{b})} \sigma\big(\ell^{+}_{ia}[-r'], \ell^{-}_{kb}[s']\big) \cdot (q^{c_{-}})^{s'} \ell^{+}_{aj}[-(r-r')] \ell^{-}_{bl}[s-s'] \\
    &\qquad - \sigma\big(\ell^{+}_{aj}[-(r-r')], \ell^{-}_{bl}[s-s']\big) \cdot (q^{-c_{+}})^{r-r'} \ell^{-}_{kb}[s'] \ell^{+}_{ia}[-r'] \Big\} \otimes E_{ij} \otimes E_{kl} = 0 \,.
  \end{align*}
  Multiplying by $q u^{r} v^{-s}$ and summing over $r, s \geq 0$ yields
  \begin{equation}\label{eq:double-cross-rll}
    \ol{R}_{12}(q^{c_{-}} u/v) L^{+}_{1}(u) L^{-}_{2}(v) = L^{-}_{2}(v) L^{+}_{1}(u) \ol{R}_{12}(q^{-c_{+}} u/v) \,.
  \end{equation}
  Note that evaluating~\eqref{eq:double-cross-rll} at $u = 0$ (component $E_{aa} \otimes E_{kl}$) and at $v = \infty$ (component $E_{ij} \otimes E_{bb}$) recovers~\eqref{eq:double-cross-l0inv} upon inverting $\ell^{+}_{aa}[0]$ and $\ell^{-}_{bb}[0]$.
\end{itemize}
Passing to the quotient of $\wt{\CD}_{\ol{R}}$ by the two-sided ideal
\begin{equation}\label{eq:wtCJ-def}
  \wt{\CJ} \coloneqq \big\langle \ell^{+}_{aa}[0] \ell^{-}_{aa}[0] - 1,\, q^{c_{+}} q^{-c_{-}} - 1,\, q^{d_{+}} q^{-d_{-}} - 1 \,\big|\, 1 \leq a \leq N \big\rangle
\end{equation}
identifies the two Cartan subalgebras via $\ell^{+}_{aa}[0] \leftrightarrow (\ell^{-}_{aa}[0])^{-1}$, $q^{\pm c_{+}} \leftrightarrow q^{\pm c_{-}}$, $q^{\pm d_{+}} \leftrightarrow q^{\pm d_{-}}$, and recovers~\eqref{eq:gl-rtt-center-rel}--\eqref{eq:gl-rtt-rel-2}, yielding $\wt{\CD}_{\ol{R}} / \wt{\CJ} \iso U(\ol{R}(z))$.
\end{proof}

We now deduce the triangular decomposition of $U(\ol{R}(z))$ and transfer the skew-pairing and generalized double presentation of Proposition~\ref{prop:RLL-double} to the subalgebras $U^{\geq}(\ol{R}(z))$ and $U^{\leq}(\ol{R}(z))$.

\begin{Cor}\label{cor:RLL-subalgebras-abstract}
\begin{enumerate}[label=(\alph*),leftmargin=0.7cm]
  \item Set $\Gamma \coloneqq \wh{P}^{\vee} \oplus \BZ d$, and let $U^{>}(\ol{R}(z)) \subset U^{\geq}(\ol{R}(z))$ and $U^{<}(\ol{R}(z)) \subset U^{\leq}(\ol{R}(z))$ denote the subalgebras of $U(\ol{R}(z))$ generated respectively by the coefficients of $L^{+}(z)(D^{+})^{-1}$ and $(D^{-})^{-1} L^{-}(z)$, where $D^{\pm} \coloneqq \sum_{a=1}^{N} \ell^{\pm}_{aa}[0] \otimes E_{aa}$.
  Then (cf.~\cite[Subsections~6.3 and~8.2]{mt}):
  \begin{itemize}[leftmargin=0.6cm]
    \item the Cartan subalgebra of $U(\ol{R}(z))$ generated by $\{\ell^{\pm}_{aa}[0]\}_{a=1}^{N} \cup \{q^{\pm c}, q^{\pm d}\}$ is canonically isomorphic to $\BC(q)[\Gamma]$ via $\ell^{\mp}_{aa}[0] \leftrightarrow q^{\pm H_{a}}$;
    \item multiplication induces $\wh{Q}$-graded superspace isomorphisms:
    \begin{equation}\label{eq:RLL-tri-decomp}
      U(\ol{R}(z)) \simeq U^{>}(\ol{R}(z)) \otimes \BC(q)[\Gamma] \otimes U^{<}(\ol{R}(z))
      \simeq U^{<}(\ol{R}(z)) \otimes \BC(q)[\Gamma] \otimes U^{>}(\ol{R}(z)) \,.
    \end{equation}
  \end{itemize}

  \item There exists a unique skew-pairing $(\cdot,\cdot)_{\ol{R}} \colon U^{\geq}(\ol{R}(z)) \otimes U^{\leq}(\ol{R}(z)) \to \BC(q)$ determined on generators by~\eqref{eq:RLL-pairing-gen}, and $U(\ol{R}(z))$ is isomorphic to the quotient of $\CD\big(U^{\geq}(\ol{R}(z)), U^{\leq}(\ol{R}(z))\big)$ obtained by identifying the Cartan subalgebras $\BC(q)[\Gamma]$ from both factors.
\end{enumerate}
\end{Cor}

\begin{proof}
Let $\CU^{>}(\ol{R}(z)) \subset \CU^{\geq}(\ol{R}(z))$ and $\CU^{<}(\ol{R}(z)) \subset \CU^{\leq}(\ol{R}(z))$ denote the subalgebras generated respectively by the coefficients of $L^{+}(z)(D^{+})^{-1}$ and $(D^{-})^{-1} L^{-}(z)$ inside $\CU^{\geq}(\ol{R}(z))$ and $\CU^{\leq}(\ol{R}(z))$.
Let $\Gamma_{+}$ be the free abelian group with basis $\{H^{+}_{1}, \ldots, H^{+}_{N}, c_{+}, d_{+}\}$.
By~\eqref{eq:l0-comm-plus}, the assignment $q^{-H^{+}_{a}} \mapsto \ell^{+}_{aa}[0]$, $q^{\pm c_{+}} \mapsto q^{\pm c_{+}}$, $q^{\pm d_{+}} \mapsto q^{\pm d_{+}}$ defines a Hopf superalgebra homomorphism $\BC(q)[\Gamma_{+}] \to \CU^{\geq}(\ol{R}(z))$, which admits a Hopf superalgebra left inverse $p_{+} \colon \CU^{\geq}(\ol{R}(z)) \to \BC(q)[\Gamma_{+}]$ (the projection onto the $\wh{Q}$-degree zero subalgebra) given by
\begin{equation*}
  p_{+}\big(L^{+}(z)\big) \coloneqq \sum_{a=1}^{N} q^{-H^{+}_{a}} \otimes E_{aa} \,, \qquad
  p_{+}(q^{\pm c_{+}}) \coloneqq q^{\pm c_{+}} \,, \qquad
  p_{+}(q^{\pm d_{+}}) \coloneqq q^{\pm d_{+}} \,.
\end{equation*}
Thus $\BC(q)[\Gamma_{+}]$ embeds into $\CU^{\geq}(\ol{R}(z))$, and we identify it with its image.

The map $\rho_{+} \coloneqq (\Id \otimes p_{+}) \circ \Delta$ endows $\CU^{\geq}(\ol{R}(z))$ with a right $\BC(q)[\Gamma_{+}]$-comodule superalgebra structure (equivalently, a $\Gamma_{+}$-grading).
By~\eqref{eq:affine-gl-rtt-coalg-component}, $\rho_{+}(\ell^{+}_{ij}[-r]) = \ell^{+}_{ij}[-r] \otimes q^{-H^{+}_{j}}$, so every $u \in \CU^{>}(\ol{R}(z))$ has $\Gamma_{+}$-degree $0$, whereas each $q^{H}$ ($H \in \Gamma_{+}$) has $\Gamma_{+}$-degree $H$.
Hence, if $\sum_{H \in \Gamma_{+}} u_{H} q^{H} = 0$ with $u_{H} \in \CU^{>}(\ol{R}(z))$, then each $\Gamma_{+}$-homogeneous component $u_{H} q^{H}$ vanishes, so $u_{H} = 0$.
Since $\BC(q)[\Gamma_{+}]$ normalizes $\CU^{>}(\ol{R}(z))$ (by~\eqref{eq:l0-comm-plus} and $q^{d_{+}} L^{+}(z) q^{-d_{+}} = L^{+}(q^{-1}z)$) and together they generate $\CU^{\geq}(\ol{R}(z))$, multiplication induces $\wh{Q}$-graded superspace isomorphisms:
\begin{equation*}
  \CU^{>}(\ol{R}(z)) \otimes \BC(q)[\Gamma_{+}] \iso \CU^{\geq}(\ol{R}(z)) \,, \qquad
  \BC(q)[\Gamma_{+}] \otimes \CU^{>}(\ol{R}(z)) \iso \CU^{\geq}(\ol{R}(z)) \,.
\end{equation*}
Symmetrically, letting $\Gamma_{-}$ be the free abelian group with basis $\{H^{-}_{1}, \ldots, H^{-}_{N}, c_{-}, d_{-}\}$, multiplication induces $\wh{Q}$-graded superspace isomorphisms:
\begin{equation*}
  \BC(q)[\Gamma_{-}] \otimes \CU^{<}(\ol{R}(z)) \iso \CU^{\leq}(\ol{R}(z)) \,, \qquad
  \CU^{<}(\ol{R}(z)) \otimes \BC(q)[\Gamma_{-}] \iso \CU^{\leq}(\ol{R}(z)) \,.
\end{equation*}

Combining these factorizations with $\wt{\CD}_{\ol{R}} \simeq \CU^{\geq}(\ol{R}(z)) \otimes \CU^{\leq}(\ol{R}(z))$ (cf.~\cite[Appendix~A]{ht2}) yields
\begin{equation*}
  \wt{\CD}_{\ol{R}} \simeq \CU^{>}(\ol{R}(z)) \otimes \big(\BC(q)[\Gamma_{+}] \otimes \BC(q)[\Gamma_{-}]\big) \otimes \CU^{<}(\ol{R}(z)) \,.
\end{equation*}
By~\eqref{eq:l0-comm-plus}--\eqref{eq:l0-comm-minus} and~\eqref{eq:double-cross-cd}--\eqref{eq:double-cross-l0inv}, the generators of $\wt{\CJ}$ in~\eqref{eq:wtCJ-def} are central in $\wt{\CD}_{\ol{R}}$, so $\wt{\CJ} = \CU^{>}(\ol{R}(z)) \otimes \wt{\CJ}_{0} \otimes \CU^{<}(\ol{R}(z))$, where $\wt{\CJ}_{0} \subset \BC(q)[\Gamma_{+}] \otimes \BC(q)[\Gamma_{-}]$ is the ideal generated by the same elements.
Since $\big(\BC(q)[\Gamma_{+}] \otimes \BC(q)[\Gamma_{-}]\big) / \wt{\CJ}_{0} \simeq \BC(q)[\Gamma]$, quotienting by $\wt{\CJ}$ and invoking Proposition~\ref{prop:RLL-double}(c) yields
\begin{equation*}
  U(\ol{R}(z)) \simeq \wt{\CD}_{\ol{R}} / \wt{\CJ} \simeq \CU^{>}(\ol{R}(z)) \otimes \BC(q)[\Gamma] \otimes \CU^{<}(\ol{R}(z)) \,.
\end{equation*}
In particular, the Cartan subalgebra of $U(\ol{R}(z))$ is canonically isomorphic to $\BC(q)[\Gamma]$, and the canonical projections $\CU^{\geq}(\ol{R}(z)) \twoheadrightarrow U^{\geq}(\ol{R}(z))$, $\CU^{\leq}(\ol{R}(z)) \twoheadrightarrow U^{\leq}(\ol{R}(z))$ (and hence their restrictions $\CU^{>}(\ol{R}(z)) \twoheadrightarrow U^{>}(\ol{R}(z))$, $\CU^{<}(\ol{R}(z)) \twoheadrightarrow U^{<}(\ol{R}(z))$) are isomorphisms.
This gives the first isomorphism in~\eqref{eq:RLL-tri-decomp}, while the second follows identically from the opposite double factorization $\wt{\CD}_{\ol{R}} \simeq \CU^{\leq}(\ol{R}(z)) \otimes \CU^{\geq}(\ol{R}(z))$ (cf.~\cite[Proposition~A.19]{ht2}), proving part~(a).
Part~(b) then follows immediately from Proposition~\ref{prop:RLL-double}(b)--(c) via the Hopf superalgebra isomorphisms $\CU^{\geq}(\ol{R}(z)) \iso U^{\geq}(\ol{R}(z))$ and $\CU^{\leq}(\ol{R}(z)) \iso U^{\leq}(\ol{R}(z))$.
\end{proof}

\begin{Rem}\label{rem:RLL-copp-double}
Given any skew-pairing $\sigma \colon A \otimes B \to \BK$ of superbialgebras, the swapped bilinear map $\sigma^{\copp} \coloneqq \sigma \circ \tau \colon B^{\copp} \otimes A^{\copp} \to \BK$, $\sigma^{\copp}(b, a) = (-1)^{|a||b|} \sigma(a, b)$, satisfies the skew-pairing axioms~\cite[(A.8)]{ht2} between $B^{\copp}$ and $A^{\copp}$ (as swapping the two arguments exchanges $\Delta_{A}^{\opp}$ with $\Delta_{A^{\copp}}$ and $\Delta_{B}$ with $\Delta_{B^{\copp}}^{\opp}$).
Applying this to Corollary~\ref{cor:RLL-subalgebras-abstract}(b) yields the $\wh{Q}$-graded skew-pairing
\begin{equation}\label{eq:RLL-copp-pairing-gen}
  (\cdot,\cdot)_{\ol{R}}^{\copp} \coloneqq (\cdot,\cdot)_{\ol{R}} \circ \tau \colon U^{\leq}(\ol{R}(z))^{\copp} \otimes U^{\geq}(\ol{R}(z))^{\copp} \to \BC(q) \,.
\end{equation}
\end{Rem}


\subsection{The composition \texorpdfstring{$\Upsilon = \Xi \circ \Psi$}{Upsilon = Xi o Psi} and skew-pairing compatibility}\label{ssec:Phi-compatibility}
\

Assume $(m,n) \neq (1,1),\,(2,2)$ with an arbitrary parity sequence $\gamma_{V}$, and consider the composed $\wh{Q}$-graded superalgebra homomorphism
\begin{equation}\label{eq:Upsilon-def}
  \Upsilon \coloneqq \Xi \circ \Psi \colon U_{q}^{\DrJ,\ext}(\wh{\ssl}(V)) \to U(\ol{R}(z)) \,,
\end{equation}
where $\Xi$ and $\Psi$ are the morphisms of Theorems~\ref{thm:Dr-gl-to-RLL} and~\ref{thm:DJ-to-Dr}, respectively.

\begin{Prop}\label{prop:compatibility-DJ-Dr-RLL}
The composition $\Upsilon = \Xi \circ \Psi \colon U_{q}^{\DrJ,\ext}(\wh{\ssl}(V)) \to U(\ol{R}(z))$ is given on all generators by (with indices understood modulo $N$, i.e.\ $0 \equiv N$):
\begin{align}
  q^{\pm c} &\mapsto q^{\pm c} \,, \qquad
  q^{\pm d} \mapsto q^{\pm d} \,, \qquad
  q^{\pm H_{a}} \mapsto \ell^{\mp}_{aa}[0] \qquad (1 \leq a \leq N) \,, \label{eq:comp-Cartan} \\
  e_{i} &\mapsto \frac{(-1)^{\ol{i+1}}}{q - q^{-1}} (\ell^{-}_{i+1,i+1}[0])^{-1} \ell^{-}_{i+1,i}[\delta_{i0}] \qquad (0 \leq i < N) \,, \label{eq:comp-ei} \\
  f_{i} &\mapsto -\frac{1}{q - q^{-1}} \ell^{+}_{i,i+1}[-\delta_{i0}] (\ell^{+}_{i+1,i+1}[0])^{-1} \qquad (0 \leq i < N) \,. \label{eq:comp-fi}
\end{align}
\end{Prop}

\begin{proof}
Formulas~\eqref{eq:comp-Cartan} and~\eqref{eq:comp-ei}--\eqref{eq:comp-fi} for $1 \leq i < N$ follow directly from~\eqref{eq:L-Gauss-entries}--\eqref{eq:Xi-xminus} and~\eqref{eq:Psi-Cartan}--\eqref{eq:Psi-finite}, since $\bfe^{+}_{i}[0] = 0 = \bff^{-}_{i}[0]$, $\ell^{-}_{i+1,i}[0] = \ell^{-}_{i+1,i+1}[0] \bfe^{-}_{i}[0]$, and $\ell^{+}_{i,i+1}[0] = \bff^{+}_{i}[0] \ell^{+}_{i+1,i+1}[0]$.

For $i = 0$, extracting the $u^{1}$-coefficient of~\eqref{eq:Xi-surj-e} (for ``$+$''-sign) and the $u^{-1}$-coefficient of~\eqref{eq:Xi-surj-f} (for ``$-$''-sign), together with the rank-reduction homomorphisms~\eqref{eq:rank-red-upper}--\eqref{eq:rank-red-lower}, yields for every $1 \leq k \leq N - 2$:
\begin{align*}
  [\![ \bfe^{-}_{k}[0], \bfe^{+}_{N,k+1}[-1] ]\!]_{q} &= (-1)^{\ol{k+1}}(q - q^{-1}) \bfe^{+}_{N,k}[-1] \,, \\
  [\![ \bff^{+}_{k}[0], \bff^{-}_{k+1,N}[1] ]\!]_{q} &= (-1)^{\ol{k+1}} (-1)^{(\ol{k}+\ol{k+1})(\ol{k+1}+\ol{N})} q^{-(\varepsilon_{k+1},\varepsilon_{k+1})} (q - q^{-1}) \bff^{-}_{k,N}[1] \,.
\end{align*}
Using
\begin{align*}
  \Xi(x^{+}_{k,0}) &= \frac{(-1)^{\ol{k+1}}}{q-q^{-1}} \bfe^{-}_{k}[0] \,, &
  \Xi(x^{+}_{N-1,-1}) &= -\frac{(-1)^{\ol{N}}}{q-q^{-1}} q^{-r_{N-1}} q^{c} \bfe^{+}_{N-1}[-1] \,, \\
  \Xi(x^{-}_{k,0}) &= -\frac{1}{q-q^{-1}} \bff^{+}_{k}[0] \,, &
  \Xi(x^{-}_{N-1,1}) &= \frac{1}{q-q^{-1}} q^{r_{N-1}} q^{-c} \bff^{-}_{N-1}[1] \,,
\end{align*}
a descending induction on $k = N-2, \ldots, 1$ (empty when $N = 2$) gives
\begin{align*}
  \Xi\big([\![x^{+}_{1,0}, \ldots, x^{+}_{N-2,0}, x^{+}_{N-1,-1}]\!]_{q}'\big)
    &= -\frac{(-1)^{\ol{N}}}{q - q^{-1}} q^{-r_{N-1}} q^{c} \bfe^{+}_{N,1}[-1] \,, \\
  \Xi\big([\![x^{-}_{1,0}, \ldots, x^{-}_{N-2,0}, x^{-}_{N-1,1}]\!]_{q}'\big)
    &= \frac{(-1)^{\ol{1}}\sigma_{1}}{q - q^{-1}} q^{r_{1}} q^{-c} \bff^{-}_{1,N}[1] \,,
\end{align*}
where we used $r_{N-1} - \sum_{k=1}^{N-2}(\varepsilon_{k+1},\varepsilon_{k+1}) = r_{1}$ and
\begin{equation*}
  \prod_{k=1}^{N-2} (-1) (-1)^{\ol{k+1}} (-1)^{(\ol{k}+\ol{k+1})(\ol{k+1}+\ol{N})}
  = (-1)^{N} (-1)^{\ol{1}\,\ol{N}} (-1)^{\sum_{k=1}^{N-1} \ol{k}\,\ol{k+1}}
  = (-1)^{\ol{1}} \sigma_{1} \,.
\end{equation*}
By~\eqref{eq:L-Gauss-entries}--\eqref{eq:Gauss-zero-modes}, we have $\ell^{+}_{N,1}[-1] = \ell^{+}_{NN}[0] \bfe^{+}_{N,1}[-1]$ and $\ell^{-}_{1,N}[1] = \bff^{-}_{1,N}[1] \ell^{-}_{NN}[0]$.
Using $\Xi(q^{-c} q^{h_{\theta}}) = q^{-c} (\ell^{+}_{11}[0])^{-1} \ell^{+}_{NN}[0]$ and $\Xi(q^{c} q^{-h_{\theta}}) = q^{c} \ell^{-}_{NN}[0] (\ell^{-}_{11}[0])^{-1}$, together with
\begin{equation*}
  (\ell^{+}_{11}[0])^{-1} \ell^{+}_{N,1}[-1] = q^{r_{1}} \ell^{+}_{N,1}[-1] (\ell^{+}_{11}[0])^{-1} \,, \qquad
  \ell^{-}_{1,N}[1] (\ell^{-}_{11}[0])^{-1} = q^{-r_{1}} (\ell^{-}_{11}[0])^{-1} \ell^{-}_{1,N}[1]
\end{equation*}
(by~\eqref{eq:l0-comm-plus}--\eqref{eq:l0-comm-minus}), we obtain~\eqref{eq:comp-ei}--\eqref{eq:comp-fi} for $i = 0$.
\end{proof}

Since $U(\ol{R}(z))$ and its co-opposite Hopf superalgebra $U(\ol{R}(z))^{\copp}$ share the same underlying superalgebra structure, the superalgebra homomorphism~\eqref{eq:Upsilon-def} may be viewed as a superalgebra homomorphism
\begin{equation}\label{eq:Upsilon-copp-def}
  \Upsilon \colon U_{q}^{\DrJ,\ext}(\wh{\ssl}(V)) \to U(\ol{R}(z))^{\copp} \,.
\end{equation}
We now verify that~\eqref{eq:Upsilon-copp-def} is in fact a Hopf superalgebra homomorphism compatible with the skew-pairings of Remarks~\ref{rem:DJ-transposed-inverse} and~\ref{rem:RLL-copp-double}.

\begin{Prop}\label{prop:Phi-Hopf-pairing}
\begin{enumerate}[label=(\alph*),leftmargin=0.7cm]
  \item The map $\Upsilon \colon U_{q}^{\DrJ,\ext}(\wh{\ssl}(V)) \to U(\ol{R}(z))^{\copp}$ of~\eqref{eq:Upsilon-copp-def} is a $\wh{Q}$-graded Hopf superalgebra homomorphism mapping the Borel subalgebras $U_{q}^{\DrJ,\ext,\geq}(\wh{\ssl}(V))$ and $U_{q}^{\DrJ,\ext,\leq}(\wh{\ssl}(V))$ into $U^{\leq}(\ol{R}(z))^{\copp}$ and $U^{\geq}(\ol{R}(z))^{\copp}$, respectively.

  \item The homomorphism $\Upsilon$ is compatible with the skew-pairings $(\cdot,\cdot)_{\wt{\DrJ}}$ of~\eqref{eq:DJ-transposed-pairing-gen} and $(\cdot,\cdot)_{\ol{R}}^{\copp}$ of~\eqref{eq:RLL-copp-pairing-gen}:
  \begin{equation}\label{eq:Phi-pairing-compat}
    \big(\Upsilon(x), \Upsilon(y)\big)_{\ol{R}}^{\copp} = (x, y)_{\wt{\DrJ}}
    \qquad \forall\, x \in U_{q}^{\DrJ,\ext,\geq}(\wh{\ssl}(V)),\; y \in U_{q}^{\DrJ,\ext,\leq}(\wh{\ssl}(V)) \,.
  \end{equation}
\end{enumerate}
\end{Prop}

\begin{proof}
(a) The inclusions $\Upsilon\big(U_{q}^{\DrJ,\ext,\geq}(\wh{\ssl}(V))\big) \subseteq U^{\leq}(\ol{R}(z))^{\copp}$ and $\Upsilon\big(U_{q}^{\DrJ,\ext,\leq}(\wh{\ssl}(V))\big) \subseteq U^{\geq}(\ol{R}(z))^{\copp}$ are immediate from~\eqref{eq:comp-Cartan}--\eqref{eq:comp-fi}.
Since $\Upsilon$ is a superalgebra homomorphism between Hopf superalgebras (cf.\ Remark~\ref{rem:RLL-involution}), it suffices to verify compatibility with $\Delta$ and $\epsilon$ on the generators (compatibility with the antipode then follows automatically).
Compatibility with $\Delta$ and $\epsilon$ on the group-like Cartan generators $\{q^{\pm H_{a}}\}_{a=1}^{N} \cup \{q^{\pm c}, q^{\pm d}\}$ is immediate.
For the remaining generators $e_{i}, f_{i}$ ($0 \leq i < N$), we clearly have $\epsilon\big(\Upsilon(e_{i})\big) = 0 = \epsilon(e_{i})$ and $\epsilon\big(\Upsilon(f_{i})\big) = 0 = \epsilon(f_{i})$ by~\eqref{eq:affine-comult}, \eqref{eq:affine-gl-rtt-coalg-component}, and~\eqref{eq:comp-ei}--\eqref{eq:comp-fi}.
For $\Delta$, relations~\eqref{eq:gl-rtt-diag-rel} and~\eqref{eq:affine-gl-rtt-coalg-component} together with~\eqref{eq:q-affine-h-from-H} and~\eqref{eq:comp-Cartan}--\eqref{eq:comp-fi} yield:
\begin{itemize}[leftmargin=0.6cm]
  \item For $e_{i}$ and $f_{i}$ ($1 \leq i < N$):
  \begin{align*}
    \Delta^{\copp}\big(\Upsilon(e_{i})\big)
    &= \frac{(-1)^{\ol{i+1}}}{q - q^{-1}} \big((\ell^{-}_{i+1,i+1}[0])^{-1} \otimes (\ell^{-}_{i+1,i+1}[0])^{-1}\big) \\
    &\qquad \cdot \big(\ell^{-}_{i+1,i}[0] \otimes \ell^{-}_{i+1,i+1}[0] + \ell^{-}_{ii}[0] \otimes \ell^{-}_{i+1,i}[0]\big) \\
    &= \Upsilon(e_{i}) \otimes 1 + \Upsilon(q^{h_{i}}) \otimes \Upsilon(e_{i})
    = (\Upsilon \otimes \Upsilon)\Delta(e_{i}) \,, \\
    \Delta^{\copp}\big(\Upsilon(f_{i})\big)
    &= -\frac{1}{q - q^{-1}} \big(\ell^{+}_{i,i+1}[0] \otimes \ell^{+}_{ii}[0] + \ell^{+}_{i+1,i+1}[0] \otimes \ell^{+}_{i,i+1}[0]\big) \\
    &\qquad \cdot \big((\ell^{+}_{i+1,i+1}[0])^{-1} \otimes (\ell^{+}_{i+1,i+1}[0])^{-1}\big) \\
    &= \Upsilon(f_{i}) \otimes \Upsilon(q^{-h_{i}}) + 1 \otimes \Upsilon(f_{i})
    = (\Upsilon \otimes \Upsilon)\Delta(f_{i}) \,.
  \end{align*}

  \item For $e_{0}$ and $f_{0}$:
  \begin{align*}
    \Delta^{\copp}\big(\Upsilon(e_{0})\big)
    &= \frac{(-1)^{\ol{1}}}{q - q^{-1}} \big((\ell^{-}_{11}[0])^{-1} \otimes (\ell^{-}_{11}[0])^{-1}\big)
      \big(\ell^{-}_{1,N}[1] \otimes \ell^{-}_{11}[0] + q^{c} \ell^{-}_{NN}[0] \otimes \ell^{-}_{1,N}[1]\big) \\
    &= \Upsilon(e_{0}) \otimes 1 + \Upsilon(q^{h_{0}}) \otimes \Upsilon(e_{0})
    = (\Upsilon \otimes \Upsilon)\Delta(e_{0}) \,, \\
    \Delta^{\copp}\big(\Upsilon(f_{0})\big)
    &= -\frac{1}{q - q^{-1}} \big(\ell^{+}_{N,1}[-1] \otimes q^{-c} \ell^{+}_{NN}[0] + \ell^{+}_{11}[0] \otimes \ell^{+}_{N,1}[-1]\big)
      \big((\ell^{+}_{11}[0])^{-1} \otimes (\ell^{+}_{11}[0])^{-1}\big) \\
    &= \Upsilon(f_{0}) \otimes \Upsilon(q^{-h_{0}}) + 1 \otimes \Upsilon(f_{0})
    = (\Upsilon \otimes \Upsilon)\Delta(f_{0}) \,.
  \end{align*}
\end{itemize}

\smallskip
\noindent
(b) Since $\Upsilon$ restricts to superbialgebra homomorphisms on both Borel subalgebras by part~(a), it suffices to verify~\eqref{eq:Phi-pairing-compat} on the generators $\{e_{i}\}_{i=0}^{N-1} \cup \{q^{\pm H_{a}}\}_{a=1}^{N} \cup \{q^{\pm c}, q^{\pm d}\}$ and $\{f_{j}\}_{j=0}^{N-1} \cup \{q^{\pm H_{b}}\}_{b=1}^{N} \cup \{q^{\pm c}, q^{\pm d}\}$.
Since both pairings are of $\wh{Q}$-degree zero, for all $0 \leq i, j < N$ and $H \in \wh{P}^{\vee} \oplus \BZ d$, we have
\begin{equation*}
  \big(\Upsilon(e_{i}), \Upsilon(q^{H})\big)_{\ol{R}}^{\copp} = 0 = (e_{i}, q^{H})_{\wt{\DrJ}} \,, \qquad
  \big(\Upsilon(q^{H}), \Upsilon(f_{j})\big)_{\ol{R}}^{\copp} = 0 = (q^{H}, f_{j})_{\wt{\DrJ}} \,,
\end{equation*}
as well as $\big(\Upsilon(e_{i}), \Upsilon(f_{j})\big)_{\ol{R}}^{\copp} = 0 = (e_{i}, f_{j})_{\wt{\DrJ}}$ for $i \neq j$.

On the group-like Cartan generators, since $(K^{-1}, K') = (K, K')^{-1} = (K, (K')^{-1})$ for any skew-pairing and group-like $K, K'$, it suffices to check the positive powers $q^{H_{a}}, q^{c}, q^{d}$.
Using~\eqref{eq:RLL-pairing-gen}, \eqref{eq:R-affine-A} at $z = 0$, and~\eqref{eq:comp-Cartan}, we obtain for all $1 \leq a, b \leq N$:
\begin{align*}
  \big(\Upsilon(q^{H_{a}}), \Upsilon(q^{H_{b}})\big)_{\ol{R}}^{\copp}
    &= \big((\ell^{+}_{bb}[0])^{-1}, \ell^{-}_{aa}[0]\big)_{\ol{R}} = q^{(\varepsilon_{a},\varepsilon_{b})} = (q^{H_{a}}, q^{H_{b}})_{\wt{\DrJ}} \,, \\
  \big(\Upsilon(q^{c}), \Upsilon(q^{d})\big)_{\ol{R}}^{\copp}
    &= (q^{d}, q^{c})_{\ol{R}} = q = (q^{c}, q^{d})_{\wt{\DrJ}} \,, \\
  \big(\Upsilon(q^{d}), \Upsilon(q^{c})\big)_{\ol{R}}^{\copp}
    &= (q^{c}, q^{d})_{\ol{R}} = q = (q^{d}, q^{c})_{\wt{\DrJ}} \,,
\end{align*}
while for all other choices of $x, y \in \{q^{H_{1}}, \ldots, q^{H_{N}}, q^{c}, q^{d}\}$, we have $\big(\Upsilon(x), \Upsilon(y)\big)_{\ol{R}}^{\copp} = 1 = (x, y)_{\wt{\DrJ}}$.

Finally, we evaluate $\big(\Upsilon(e_{i}), \Upsilon(f_{i})\big)_{\ol{R}}^{\copp} = (-1)^{|e_{i}||f_{i}|} \big(\Upsilon(f_{i}), \Upsilon(e_{i})\big)_{\ol{R}}$ for $0 \leq i < N$:
\begin{itemize}[leftmargin=0.6cm]
  \item For $1 \leq i < N$:
  \begin{align*}
    \big(\Upsilon(e_{i}), \Upsilon(f_{i})\big)_{\ol{R}}^{\copp}
    &= -\frac{(-1)^{\ol{i}}}{(q - q^{-1})^{2}} \Big( \ell^{+}_{i,i+1}[0] (\ell^{+}_{i+1,i+1}[0])^{-1},\, (\ell^{-}_{i+1,i+1}[0])^{-1} \ell^{-}_{i+1,i}[0] \Big)_{\ol{R}} \\
    &= -\frac{(-1)^{\ol{i}}}{(q - q^{-1})^{2}} \Big( \ell^{+}_{i,i+1}[0],\, (\ell^{-}_{i+1,i+1}[0])^{-1} \ell^{-}_{i+1,i}[0] \Big)_{\ol{R}} \\
    &\qquad\qquad\qquad \cdot \Big( (\ell^{+}_{i+1,i+1}[0])^{-1},\, (\ell^{-}_{i+1,i+1}[0])^{-1} \ell^{-}_{ii}[0] \Big)_{\ol{R}} \\
    &= -\frac{(-1)^{\ol{i}} q^{-(\varepsilon_{i+1},\varepsilon_{i+1})}}{(q - q^{-1})^{2}} \Big( \ell^{+}_{i+1,i+1}[0],\, (\ell^{-}_{i+1,i+1}[0])^{-1} \Big)_{\ol{R}}
      \Big( \ell^{+}_{i,i+1}[0],\, \ell^{-}_{i+1,i}[0] \Big)_{\ol{R}} \\
    &= -\frac{(-1)^{\ol{i}}}{(q - q^{-1})^{2}} \Big( \ell^{+}_{i,i+1}[0],\, \ell^{-}_{i+1,i}[0] \Big)_{\ol{R}}
    = \frac{1}{q - q^{-1}} = (e_{i}, f_{i})_{\wt{\DrJ}} \,.
  \end{align*}

  \item For $i = 0$:
  \begin{align*}
    \big(\Upsilon(e_{0}), \Upsilon(f_{0})\big)_{\ol{R}}^{\copp}
    &= -\frac{(-1)^{\ol{N}}}{(q - q^{-1})^{2}} \Big( \ell^{+}_{N,1}[-1] (\ell^{+}_{11}[0])^{-1},\, (\ell^{-}_{11}[0])^{-1} \ell^{-}_{1,N}[1] \Big)_{\ol{R}} \\
    &= -\frac{(-1)^{\ol{N}}}{(q - q^{-1})^{2}} \Big( \ell^{+}_{N,1}[-1],\, (\ell^{-}_{11}[0])^{-1} \ell^{-}_{1,N}[1] \Big)_{\ol{R}}
      \Big( (\ell^{+}_{11}[0])^{-1},\, q^{c} (\ell^{-}_{11}[0])^{-1} \ell^{-}_{NN}[0] \Big)_{\ol{R}} \\
    &= -\frac{(-1)^{\ol{N}} q^{-(\varepsilon_{1},\varepsilon_{1})}}{(q - q^{-1})^{2}} \Big( \ell^{+}_{11}[0],\, (\ell^{-}_{11}[0])^{-1} \Big)_{\ol{R}}
      \Big( \ell^{+}_{N,1}[-1],\, \ell^{-}_{1,N}[1] \Big)_{\ol{R}} \\
    &= -\frac{(-1)^{\ol{N}}}{(q - q^{-1})^{2}} \Big( \ell^{+}_{N,1}[-1],\, \ell^{-}_{1,N}[1] \Big)_{\ol{R}}
    = \frac{1}{q - q^{-1}} = (e_{0}, f_{0})_{\wt{\DrJ}} \,.
  \end{align*}
\end{itemize}
This completes the proof.
\end{proof}

Combining Proposition~\ref{prop:Phi-Hopf-pairing} with the generalized double realizations of Subsections~\ref{ssec:DJ-double}--\ref{ssec:RLL-double}, we deduce that $\Upsilon$ is injective when $m \neq n$:

\begin{Cor}\label{cor:Upsilon-injective}
Assume $m \neq n$ with an arbitrary parity sequence $\gamma_{V}$.
Then the homomorphism $\Upsilon = \Xi \circ \Psi \colon U_{q}^{\DrJ,\ext}(\wh{\ssl}(V)) \to U(\ol{R}(z))^{\copp}$ is injective.
\end{Cor}

\begin{proof}
Since $m \neq n$, the skew-pairing $(\cdot,\cdot)_{\wt{\DrJ}}$ on $U_{q}^{\DrJ,\ext,\geq}(\wh{\ssl}(V)) \otimes U_{q}^{\DrJ,\ext,\leq}(\wh{\ssl}(V))$ is non-degenerate by Proposition~\ref{prop:DJ-double}(a) and Remark~\ref{rem:DJ-transposed-inverse}.
By Proposition~\ref{prop:Phi-Hopf-pairing}(b), $\big(\Upsilon(x), \Upsilon(y)\big)_{\ol{R}}^{\copp} = (x, y)_{\wt{\DrJ}}$ for all $x \in U_{q}^{\DrJ,\ext,\geq}(\wh{\ssl}(V))$ and $y \in U_{q}^{\DrJ,\ext,\leq}(\wh{\ssl}(V))$, so $\Upsilon$ is injective on both Borel subalgebras $U_{q}^{\DrJ,\ext,\geq}(\wh{\ssl}(V))$ and $U_{q}^{\DrJ,\ext,\leq}(\wh{\ssl}(V))$.
Together with Proposition~\ref{prop:Phi-Hopf-pairing}, this yields an injective Hopf superalgebra homomorphism on the generalized doubles:
\begin{equation*}
  \CD\big(U_{q}^{\DrJ,\ext,\geq}(\wh{\ssl}(V)), U_{q}^{\DrJ,\ext,\leq}(\wh{\ssl}(V))\big)
  \hookrightarrow \CD\big(U^{\leq}(\ol{R}(z))^{\copp}, U^{\geq}(\ol{R}(z))^{\copp}\big) \,.
\end{equation*}
Set $\Gamma \coloneqq \wh{P}^{\vee} \oplus \BZ d$.
By Proposition~\ref{prop:affine-DJ-tri-decomp}(b), Corollary~\ref{cor:RLL-subalgebras-abstract}(a), and~\eqref{eq:comp-Cartan}, $\Upsilon$ maps the Cartan subalgebra $U_{q}^{\DrJ,0}(\Gamma) \simeq \BC(q)[\Gamma]$ isomorphically onto $\BC(q)[\Gamma] \subset U(\ol{R}(z))$.
By Proposition~\ref{prop:DJ-double}(b), Remark~\ref{rem:DJ-transposed-inverse}, Corollary~\ref{cor:RLL-subalgebras-abstract}(b), and Remark~\ref{rem:RLL-copp-double} together with the triangular decompositions~\eqref{eq:affine-DJ-tri-decomp} and~\eqref{eq:RLL-tri-decomp}, identifying the two copies of $\BC(q)[\Gamma]$ in each double descends this embedding to an injective Hopf superalgebra homomorphism $\Upsilon \colon U_{q}^{\DrJ,\ext}(\wh{\ssl}(V)) \hookrightarrow U(\ol{R}(z))^{\copp}$.
\end{proof}


\smallskip

\section{Isomorphisms of realizations for \texorpdfstring{$m \neq n$}{m != n}}\label{sec:isomorphisms}

In this section, we establish the isomorphisms among the Drinfeld--Jimbo, Drinfeld, and $\RLL$ realizations in the case $m \neq n$ for arbitrary parity sequences $\gamma_{V}$.
We first observe that in all three realizations, the degree operator $q^{\pm d}$ separates as a semidirect product:
\begin{equation}\label{eq:degree-semidirect}
\begin{aligned}
  U_{q}^{\DrJ,\ext}(\wh{\ssl}(V)) &\simeq U_{q}^{\DrJ,\ext}(\wt{\ssl}(V)) \rtimes \BC(q)[q^{\pm d}] \,, &
  \uqasl &\simeq U_{q}^{\DrJ}(\wt{\ssl}(V)) \rtimes \BC(q)[q^{\pm d}] \,, \\
  U_{q}^{\ol{\Dr}}(\wh{\gl}(V)) &\simeq U_{q}^{\ol{\Dr}}(\wt{\gl}(V)) \rtimes \BC(q)[q^{\pm d}] \,, &
  U_{q}^{\Dr,\ext}(\wh{\ssl}(V)) &\simeq U_{q}^{\Dr,\ext}(\wt{\ssl}(V)) \rtimes \BC(q)[q^{\pm d}] \,, \\
  U_{q}^{\Dr}(\wh{\ssl}(V)) &\simeq U_{q}^{\Dr}(\wt{\ssl}(V)) \rtimes \BC(q)[q^{\pm d}] \,, &
  U(\ol{R}(z)) &\simeq U'(\ol{R}(z)) \rtimes \BC(q)[q^{\pm d}] \,,
\end{aligned}
\end{equation}
which follow directly from the defining relations.
Accordingly, we first establish the tensor-product decompositions below without the degree operator $q^{\pm d}$; the versions with $q^{\pm d}$ follow immediately by taking semidirect products with $\BC(q)[q^{\pm d}]$.


\subsection{Tensor-product decomposition: Drinfeld realization}\label{ssec:Dr-tensor-decomp}
\

For arbitrary $(m,n)$, define the \emph{quantum Berezinian currents} in $U_{q}^{\ol{\Dr}}(\wt{\gl}(V))$ by
\begin{equation*}
  \mathrm{Ber}^{\pm}(z) \coloneqq \prod_{a=1}^{N} K_{a}^{\pm}\big(z q^{-r_{a-1} - r_{a}}\big)^{(-1)^{\ol{a}}}
  = \mathrm{Ber}_{0}^{\pm} \exp\left(\pm (q - q^{-1}) \sum_{k \geq 1} Z_{\pm k} z^{\mp k}\right) \,,
\end{equation*}
where
\begin{equation}\label{eq:Berezinian-modes}
  \mathrm{Ber}_{0}^{\pm} \coloneqq \prod_{a=1}^{N} (K_{a,0}^{\pm})^{(-1)^{\ol{a}}} \,, \qquad
  Z_{\pm k} \coloneqq \sum_{a=1}^{N} (-1)^{\ol{a}} q^{\pm k(r_{a-1} + r_{a})} H_{a,\pm k} \qquad (k \geq 1) \,.
\end{equation}

\begin{Lem}\label{lem:Berezinian-relations}
For arbitrary $(m,n)$, the elements $\{Z_{\pm k}\}_{k \geq 1} \subset U_{q}^{\ol{\Dr}}(\wt{\gl}(V))$ commute with $U_{q}^{\Dr,\ext}(\wt{\ssl}(V))$ and satisfy, for all $k, l \geq 1$:
\begin{align}
  [Z_{k}, Z_{l}] &= [Z_{-k}, Z_{-l}] = 0 \,, \label{eq:Z-heis-same} \\
  [Z_{k}, Z_{-l}] &= -\frac{\delta_{kl}}{k} \frac{[k(m-n)]_{q} [k(m - n - 1)]_{q}}{[k]_{q}} \frac{q^{kc} - q^{-kc}}{q - q^{-1}} \,. \label{eq:Z-heis-opp}
\end{align}
Moreover, the sum of the coefficients of $Z_{\pm k}$ in~\eqref{eq:Berezinian-modes} is
\begin{equation}\label{eq:Z-coeff-sum}
  \lambda_{\pm k} \coloneqq \sum_{a=1}^{N} (-1)^{\ol{a}} q^{\pm k(r_{a-1} + r_{a})}
  = q^{\pm k(m-n)} \frac{[k(m-n)]_{q}}{[k]_{q}} \,.
\end{equation}
In particular, when $m \neq n$, we have $\lambda_{\pm k} \neq 0$ and $\{h_{i,\pm k}\}_{i=1}^{N-1} \cup \{Z_{\pm k}\}$ forms a $\BC(q)$-basis of $\Span_{\BC(q)}\{H_{a,\pm k}\}_{a=1}^{N}$ for each $k \geq 1$.
\end{Lem}

\begin{proof}
Set $\varsigma_{a} \coloneqq (-1)^{\ol{a}} \in \{\pm 1\}$ for $1 \leq a \leq N$, so that $r_{a} - r_{a-1} = \varsigma_{a}$ and
\begin{equation}\label{eq:d-telescope}
  \varsigma_{a} q^{k(r_{a-1} + r_{a})} = \frac{q^{2k r_{a}} - q^{2k r_{a-1}}}{q^{k} - q^{-k}} \,, \qquad
  \varsigma_{a} q^{-k(r_{a-1} + r_{a})} = \frac{q^{-2k r_{a-1}} - q^{-2k r_{a}}}{q^{k} - q^{-k}} \qquad (k \geq 1) \,.
\end{equation}
Summing~\eqref{eq:d-telescope} over $1 \leq a \leq N$ (with $r_{0} = 0$ and $r_{N} = m - n$) immediately yields~\eqref{eq:Z-coeff-sum}.
Moreover, $h_{i,\pm k} = q^{\pm k r_{i}}(H_{i,\pm k} - H_{i+1,\pm k})$ ($1 \leq i < N$) span the $(N-1)$-dimensional subspace of $\Span_{\BC(q)}\{H_{a,\pm k}\}_{a=1}^{N}$ consisting of linear combinations whose coefficients sum to zero.
When $m \neq n$, we have $\lambda_{\pm k} \neq 0$, so $\{h_{i,\pm k}\}_{i=1}^{N-1} \cup \{Z_{\pm k}\}$ is a basis of $\Span_{\BC(q)}\{H_{a,\pm k}\}_{a=1}^{N}$.

We next verify that $\{Z_{\pm k}\}_{k \geq 1}$ commute with $U_{q}^{\Dr,\ext}(\wt{\ssl}(V))$.
For any $1 \leq i < N$ and $k \geq 1$, since $(\varepsilon_{a}, \alpha_{i}) = \varsigma_{i} \delta_{a,i} - \varsigma_{i+1} \delta_{a,i+1}$, we have
\begin{align*}
  \sum_{a=1}^{N} \varsigma_{a} q^{k(r_{a-1} + r_{a})} \big(q^{2k(\varepsilon_{a},\alpha_{i})} - 1\big)
  &= \varsigma_{i} q^{k(r_{i-1} + r_{i})} \big(q^{2k\varsigma_{i}} - 1\big) + \varsigma_{i+1} q^{k(r_{i} + r_{i+1})} \big(q^{-2k\varsigma_{i+1}} - 1\big) \\
  &= q^{2k r_{i}}(q^{k} - q^{-k}) - q^{2k r_{i}}(q^{k} - q^{-k}) = 0 \,, \\
  \sum_{a=1}^{N} \varsigma_{a} q^{-k(r_{a-1} + r_{a})} \big(1 - q^{-2k(\varepsilon_{a},\alpha_{i})}\big)
  &= \varsigma_{i} q^{-k(r_{i-1} + r_{i})} \big(1 - q^{-2k\varsigma_{i}}\big) + \varsigma_{i+1} q^{-k(r_{i} + r_{i+1})} \big(1 - q^{2k\varsigma_{i+1}}\big) \\
  &= q^{-2k r_{i}}(q^{k} - q^{-k}) - q^{-2k r_{i}}(q^{k} - q^{-k}) = 0 \,.
\end{align*}
Hence~\eqref{eq:Dr-gl-log-hp-e}--\eqref{eq:Dr-gl-log-hm-f} immediately imply $[Z_{\pm k}, x_{i}^{\pm}(w)] = [Z_{\pm k}, x_{i}^{\mp}(w)] = 0$ for all $1 \leq i < N$ and $k \geq 1$.
Moreover, by~\eqref{eq:Dr-gl-cd-rel} and~\eqref{eq:Dr-gl-log-same}, $Z_{k}$ and $Z_{-k}$ commute with $q^{\pm c}$ and $K_{a,0}^{\pm}$ ($1 \leq a \leq N$), and satisfy $[Z_{k}, h_{i,l}] = [Z_{-k}, h_{i,-l}] = 0$ for all $1 \leq i < N$ and $l \geq 1$.
For the opposite-sign Cartan modes, we compute $[Z_{k}, H_{b,-l}]$ for any $1 \leq b \leq N$ and $k, l \geq 1$ via~\eqref{eq:Dr-gl-log-opp-1}--\eqref{eq:Dr-gl-log-opp-2} and~\eqref{eq:d-telescope}:
\begin{align}
  [Z_{k}, H_{b,-l}]
  &= \delta_{kl} \frac{q^{kc} - q^{-kc}}{k(q - q^{-1})^{2}} \Bigg(
    (1 - q^{2k}) \sum_{a=1}^{b-1} \frac{q^{2k r_{a}} - q^{2k r_{a-1}}}{q^{k} - q^{-k}}
    + \varsigma_{b} q^{k(r_{b-1} + r_{b})} \big(q^{-2k} - q^{-2k\varsigma_{b}}\big) \nonumber\\
  &\hspace{110pt}
    + (q^{-2k} - 1) \sum_{a=b+1}^{N} \frac{q^{2k r_{a}} - q^{2k r_{a-1}}}{q^{k} - q^{-k}}
  \Bigg) \nonumber\\
  &= \delta_{kl} \frac{q^{kc} - q^{-kc}}{k(q - q^{-1})^{2}} \Big(
    -q^{k}(q^{2k r_{b-1}} - 1)
    + \big(q^{k} q^{2k r_{b-1}} - q^{-k} q^{2k r_{b}}\big)
    - q^{-k}(q^{2k r_{N}} - q^{2k r_{b}})
  \Big) \nonumber\\
  &= \delta_{kl} \frac{q^{kc} - q^{-kc}}{k(q - q^{-1})^{2}} \, q^{k(m-n)} \big(q^{k(1 - (m-n))} - q^{-k(1 - (m-n))}\big) \,, \label{eq:Z-H-opp-plus}
\end{align}
where we used $\varsigma_{b} q^{k(r_{b-1} + r_{b})} (q^{-2k} - q^{-2k\varsigma_{b}}) = q^{k} q^{2k r_{b-1}} - q^{-k} q^{2k r_{b}}$ (verified directly for $\varsigma_{b} = \pm 1$) and $r_{N} = m - n$.
Analogously, using $\varsigma_{b} q^{-k(r_{b-1} + r_{b})} (q^{-2k} - q^{-2k\varsigma_{b}}) = q^{k} q^{-2k r_{b}} - q^{-k} q^{-2k r_{b-1}}$, we obtain
\begin{equation}\label{eq:Z-H-opp-minus}
  [H_{b,l}, Z_{-k}]
  = \delta_{kl} \frac{q^{kc} - q^{-kc}}{k(q - q^{-1})^{2}} \, q^{-k(m-n)} \big(q^{k(1 - (m-n))} - q^{-k(1 - (m-n))}\big) \,.
\end{equation}
Since the right-hand sides of~\eqref{eq:Z-H-opp-plus}--\eqref{eq:Z-H-opp-minus} are independent of $b$, it follows immediately that $[Z_{k}, h_{i,-l}] = q^{-l r_{i}} [Z_{k}, H_{i,-l} - H_{i+1,-l}] = 0$ and $[h_{i,l}, Z_{-k}] = q^{l r_{i}} [H_{i,l} - H_{i+1,l}, Z_{-k}] = 0$ for all $1 \leq i < N$ and $k, l \geq 1$ (alternatively, $[Z_{\pm k}, h_{i,\mp l}] = 0$ follows directly from $[Z_{\pm k}, x_{i}^{\pm}(w)] = [Z_{\pm k}, x_{i}^{\mp}(w)] = 0$ via~\eqref{eq:Dr-xplus-xminus}).
Thus $\{Z_{\pm k}\}_{k \geq 1}$ commute with $U_{q}^{\Dr,\ext}(\wt{\ssl}(V))$.

We next verify the commutation relations~\eqref{eq:Z-heis-same}--\eqref{eq:Z-heis-opp} among $\{Z_{\pm k}\}_{k \geq 1}$.
Relation~\eqref{eq:Z-heis-same} follows immediately from~\eqref{eq:Dr-gl-log-same}.
For~\eqref{eq:Z-heis-opp}, multiplying~\eqref{eq:Z-H-opp-plus} by $\varsigma_{b} q^{-l(r_{b-1} + r_{b})}$, summing over $1 \leq b \leq N$, and applying~\eqref{eq:Z-coeff-sum} yields
\begin{align*}
  [Z_{k}, Z_{-l}]
  &= \sum_{b=1}^{N} \varsigma_{b} q^{-l(r_{b-1} + r_{b})} [Z_{k}, H_{b,-l}] \\
  &= \delta_{kl} \lambda_{-k} \frac{q^{kc} - q^{-kc}}{k(q - q^{-1})^{2}} \, q^{k(m-n)} \big(q^{k(1 - (m-n))} - q^{-k(1 - (m-n))}\big) \\
  &= -\frac{\delta_{kl}}{k} \frac{[k(m-n)]_{q} [k(m - n - 1)]_{q}}{[k]_{q}} \frac{q^{kc} - q^{-kc}}{q - q^{-1}} \,. \qedhere
\end{align*}
\end{proof}

For arbitrary $(m,n)$, consider the abstract purely even $\wh{Q}$-graded Heisenberg-type $\BC(q)$-superalgebra $\CH$ generated by $\{z_{\pm k} \mid k \geq 1\} \cup \{q^{\pm c}\}$ (with $\deg(z_{\pm k}) = \pm k\delta$ and $\deg(q^{\pm c}) = 0$, hence all of $\BZ_{2}$-degree $\bbar{0}$ by~\eqref{eq:affine-grading-compatible}), subject to $q^{\pm c} q^{\mp c} = 1$, $q^{\pm c}$ central, and
\begin{align*}
  [z_{k}, z_{l}] &= [z_{-k}, z_{-l}] = 0 \,, \\
  [z_{k}, z_{-l}] &= -\frac{\delta_{kl}}{k} \frac{[k(m-n)]_{q} [k(m - n - 1)]_{q}}{[k]_{q}} \frac{q^{kc} - q^{-kc}}{q - q^{-1}} \,,
\end{align*}
for all $k, l \geq 1$ (note that $\CH$ is commutative when $m - n \in \{0, 1\}$).
To establish tensor-product decompositions involving $\CH$, let $\CB \coloneqq \BC(q)[s_{k} \mid k \in \BZ \setminus \{0\}]$ be the purely even commutative polynomial Hopf superalgebra with primitive generators $s_{k}$ ($\Delta(s_{k}) = s_{k} \otimes 1 + 1 \otimes s_{k}$, $\epsilon(s_{k}) = 0$, $S(s_{k}) = -s_{k}$), and form the group-like formal power series
\begin{equation*}
  s^{\pm}(z) \coloneqq \exp\left(\pm(q - q^{-1}) \sum_{k \geq 1} s_{\pm k} z^{\mp k}\right) \in \CB[\![z^{\mp 1}]\!] \,.
\end{equation*}

\begin{Prop}\label{prop:Dr-Heisenberg-factorization}
Assume $m \neq n$.
The inclusion $U_{q}^{\Dr,\ext}(\wt{\ssl}(V)) \hookrightarrow U_{q}^{\ol{\Dr}}(\wt{\gl}(V))$ together with $z_{\pm k} \mapsto Z_{\pm k}$ ($k \geq 1$) induces a $\wh{Q}$-graded superalgebra isomorphism
\begin{equation}\label{eq:Dr-Heis-iso}
  \jmath_{\Dr} \colon U_{q}^{\Dr,\ext}(\wt{\ssl}(V)) \otimes_{\BC(q)[q^{\pm c}]} \CH \iso U_{q}^{\ol{\Dr}}(\wt{\gl}(V)) \,.
\end{equation}
\end{Prop}

\begin{proof}
By Lemma~\ref{lem:Berezinian-relations}, $\{Z_{\pm k}\}_{k \geq 1}$ commute with $U_{q}^{\Dr,\ext}(\wt{\ssl}(V))$ and satisfy the defining relations of $\CH$, so $\jmath_{\Dr}$ is a well-defined $\wh{Q}$-graded superalgebra homomorphism.
Since $m \neq n$, Lemma~\ref{lem:Berezinian-relations} implies that $\{h_{i,\pm k}\}_{i=1}^{N-1} \cup \{Z_{\pm k}\}$ spans $\Span_{\BC(q)}\{H_{a,\pm k}\}_{a=1}^{N}$ for each $k \geq 1$, whence $\jmath_{\Dr}$ is surjective.

For injectivity, it follows directly from~\eqref{eq:Dr-gl-cd-rel} and~\eqref{eq:Dr-gl-kk-same}--\eqref{eq:Dr-serre-3} (using commutativity of $\CB$ and $\Delta(s^{\pm}(z)) = s^{\pm}(z) \otimes s^{\pm}(z)$) that the assignment
\begin{equation}\label{eq:rho-Dr-def}
  \rho_{\Dr}\big(x_{i}^{\pm}(z)\big) \coloneqq x_{i}^{\pm}(z) \otimes 1 \,, \qquad
  \rho_{\Dr}(q^{\pm c}) \coloneqq q^{\pm c} \otimes 1 \,, \qquad
  \rho_{\Dr}\big(K_{a}^{\pm}(z)\big) \coloneqq K_{a}^{\pm}(z) \otimes s^{\pm}(z)
\end{equation}
endows $U_{q}^{\ol{\Dr}}(\wt{\gl}(V))$ with a right $\CB$-comodule superalgebra structure.
Equivalently, the last assignment of~\eqref{eq:rho-Dr-def} reads $\rho_{\Dr}(K_{a,0}^{\pm}) = K_{a,0}^{\pm} \otimes 1$ and $\rho_{\Dr}(H_{a,\pm k}) = H_{a,\pm k} \otimes 1 + 1 \otimes s_{\pm k}$ for all $1 \leq a \leq N$ and $k \geq 1$.
Thus $\rho_{\Dr}(u) = u \otimes 1$ for all $u \in U_{q}^{\Dr,\ext}(\wt{\ssl}(V))$, whereas by~\eqref{eq:Berezinian-modes} and~\eqref{eq:Z-coeff-sum},
\begin{equation}\label{eq:rho-Dr-Z}
  \rho_{\Dr}(Z_{\pm k}) = Z_{\pm k} \otimes 1 + 1 \otimes \lambda_{\pm k} s_{\pm k} \qquad (k \geq 1) \,.
\end{equation}
For each finitely supported tuple $\mathbf{j} = (j_{k})_{k \in \BZ \setminus \{0\}}$ of nonnegative integers, set
{\small
\begin{equation*}
  z^{\mathbf{j}} \coloneqq \Big(\prod_{k \geq 1} z_{k}^{j_{k}}\Big)\Big(\prod_{k \geq 1} z_{-k}^{j_{-k}}\Big) \in \CH \,, \quad
  Z^{\mathbf{j}} \coloneqq \Big(\prod_{k \geq 1} Z_{k}^{j_{k}}\Big)\Big(\prod_{k \geq 1} Z_{-k}^{j_{-k}}\Big) \in U_{q}^{\ol{\Dr}}(\wt{\gl}(V)) \,, \quad
  s^{\mathbf{j}} \coloneqq \prod_{k \in \BZ \setminus \{0\}} s_{k}^{j_{k}} \in \CB \,,
\end{equation*}}
along with $|\mathbf{j}| \coloneqq \sum_{k \in \BZ \setminus \{0\}} j_{k}$ and $\lambda^{\mathbf{j}} \coloneqq \prod_{k \in \BZ \setminus \{0\}} \lambda_{k}^{j_{k}} \in \BC(q)^{\times}$.
By the defining relations of $\CH$, the ordered monomials $\{z^{\mathbf{j}}\}$ span $\CH$ over $\BC(q)[q^{\pm c}]$, so any $x \in \ker(\jmath_{\Dr})$ admits a finite expression $x = \sum_{\mathbf{j}} u_{\mathbf{j}} \otimes z^{\mathbf{j}}$ with $u_{\mathbf{j}} \in U_{q}^{\Dr,\ext}(\wt{\ssl}(V))$.
By~\eqref{eq:rho-Dr-Z}, each term satisfies
\begin{equation*}
  \rho_{\Dr}\big(u_{\mathbf{j}} Z^{\mathbf{j}}\big) = \lambda^{\mathbf{j}}\, u_{\mathbf{j}} \otimes s^{\mathbf{j}} + \big(\text{terms of total degree $< |\mathbf{j}|$ in $\{s_{k}\}_{k \in \BZ \setminus \{0\}}$}\big) \,.
\end{equation*}
Suppose $u_{\mathbf{j}} \neq 0$ for some $\mathbf{j}$, and let $M \coloneqq \max\{|\mathbf{j}| \colon u_{\mathbf{j}} \neq 0\}$.
Applying $\rho_{\Dr}$ to $\jmath_{\Dr}(x) = \sum_{\mathbf{j}} u_{\mathbf{j}} Z^{\mathbf{j}} = 0$ and extracting the homogeneous component of total degree $M$ in $\{s_{k}\}_{k \in \BZ \setminus \{0\}}$ yields $\sum_{|\mathbf{j}| = M} \lambda^{\mathbf{j}}\, u_{\mathbf{j}} \otimes s^{\mathbf{j}} = 0$, forcing $u_{\mathbf{j}} = 0$ for all $|\mathbf{j}| = M$ (since $\{s^{\mathbf{j}}\}$ are $\BC(q)$-linearly independent in $\CB$ and $\lambda^{\mathbf{j}} \neq 0$), a contradiction.
Hence $x = 0$, proving that $\jmath_{\Dr}$ is an isomorphism.
\end{proof}


\subsection{Tensor-product decomposition: RLL realization}\label{ssec:RLL-tensor-decomp}
\

For arbitrary $(m,n)$ and any pair $g \coloneqq (g^{+}, g^{-})$ of series ${g^{\pm} = g^{\pm}(z) \in 1 + z^{\pm 1}\BC(q)[\![z^{\pm 1}]\!]}$, it follows directly from~\eqref{eq:gl-rtt-center-rel}, \eqref{eq:gl-rtt-diag-rel}--\eqref{eq:gl-rtt-rel-2} that the assignment
\begin{equation*}
  \mu_{g} \colon U'(\ol{R}(z)) \iso U'(\ol{R}(z)) \,, \qquad
  L^{\pm}(z) \mapsto g^{\pm}(z) L^{\pm}(z) \,, \qquad
  q^{\pm c} \mapsto q^{\pm c} \,,
\end{equation*}
gives rise to a superalgebra automorphism of $U'(\ol{R}(z))$.
Define the corresponding scaling-invariant subalgebra of $U'(\ol{R}(z))$ by
\begin{equation*}
  U'(\ol{R}(z))^{\inv} \coloneqq \big\{ y \in U'(\ol{R}(z)) \mid \mu_{g}(y) = y \text{ for all } g^{\pm}(z) \in 1 + z^{\pm 1}\BC(q)[\![z^{\pm 1}]\!] \big\} \,.
\end{equation*}
For any such pair $g = (g^{+}, g^{-})$, setting $g_{q} \coloneqq (g_{q}^{+}, g_{q}^{-})$ with $g_{q}^{\pm}(z) \coloneqq g^{\pm}(qz)$, the relation $q^{d} L^{\pm}(z) q^{-d} = L^{\pm}(q^{-1}z)$ from~\eqref{eq:gl-rtt-degree-rel} gives
\begin{equation*}
  q^{d} \mu_{g}\big(L^{\pm}(z)\big) q^{-d}
  = g^{\pm}(z) L^{\pm}(q^{-1}z)
  = g_{q}^{\pm}(q^{-1}z) L^{\pm}(q^{-1}z)
  = \mu_{g_{q}}\big(q^{d} L^{\pm}(z) q^{-d}\big) \,,
\end{equation*}
and hence $q^{d} \mu_{g}(y) q^{-d} = \mu_{g_{q}}(q^{d} y q^{-d})$ for all $y \in U'(\ol{R}(z))$.
In particular, conjugation by $q^{\pm d}$ stabilizes $U'(\ol{R}(z))^{\inv}$, so the subalgebra $U(\ol{R}(z))^{\inv} \subset U(\ol{R}(z))$ generated by $U'(\ol{R}(z))^{\inv}$ and $q^{\pm d}$ satisfies
\begin{equation}\label{eq:RLL-sl-invariants-d}
  U(\ol{R}(z))^{\inv} \simeq U'(\ol{R}(z))^{\inv} \rtimes \BC(q)[q^{\pm d}] \,.
\end{equation}

Define the \emph{quantum Berezinian currents} in $U'(\ol{R}(z))$ by
\begin{equation*}
  \mathbf{Ber}^{\pm}(z) \coloneqq \prod_{a=1}^{N} \bfK_{a}^{\pm}\big(z q^{-r_{a-1} - r_{a}}\big)^{(-1)^{\ol{a}}}
  = \Xi\big(\mathrm{Ber}^{\mp}(z)\big) \,.
\end{equation*}
Setting $\mathbf{Ber}_{0}^{\pm} \coloneqq \prod_{a=1}^{N} (\bfK_{a}^{\pm}[0])^{(-1)^{\ol{a}}} = \Xi(\mathrm{Ber}_{0}^{\mp})$, we define $\mathbf{Z}_{\pm k} \in U'(\ol{R}(z))$ ($k \geq 1$) via the expansion
\begin{equation*}
  \mathbf{Ber}^{\pm}(z) = \mathbf{Ber}_{0}^{\pm} \exp\left(\mp (q - q^{-1}) \sum_{k \geq 1} \mathbf{Z}_{\mp k} z^{\pm k}\right) \,,
\end{equation*}
so that $\mathbf{Z}_{\pm k} = \Xi(Z_{\pm k})$ for all $k \geq 1$.

\begin{Prop}\label{prop:RLL-Heisenberg-factorization}
Assume $m \neq n$. Then:
\begin{enumerate}[label=(\alph*),leftmargin=0.7cm]
  \item $U'(\ol{R}(z))^{\inv} = \Xi\big(U_{q}^{\Dr,\ext}(\wt{\ssl}(V))\big) = \Upsilon\big(U_{q}^{\DrJ,\ext}(\wt{\ssl}(V))\big)$.
  \item The inclusion $U'(\ol{R}(z))^{\inv} \hookrightarrow U'(\ol{R}(z))$ together with $z_{\pm k} \mapsto \mathbf{Z}_{\pm k}$ ($k \geq 1$) induces a $\wh{Q}$-graded superalgebra isomorphism
  \begin{equation*}
    \jmath_{\RLL} \colon U'(\ol{R}(z))^{\inv} \otimes_{\BC(q)[q^{\pm c}]} \CH \iso U'(\ol{R}(z)) \,.
  \end{equation*}
\end{enumerate}
\end{Prop}

\begin{proof}
It follows directly from~\eqref{eq:gl-rtt-center-rel}, \eqref{eq:gl-rtt-diag-rel}--\eqref{eq:gl-rtt-rel-2} (using commutativity of $\CB$ and $\Delta(s^{\pm}(z)) = s^{\pm}(z) \otimes s^{\pm}(z)$) that the assignment
\begin{equation*}
  \rho_{\RLL}\big(L^{\pm}(z)\big) \coloneqq L^{\pm}(z) \otimes s^{\mp}(z) \,, \qquad
  \rho_{\RLL}(q^{\pm c}) \coloneqq q^{\pm c} \otimes 1
\end{equation*}
endows $U'(\ol{R}(z))$ with a right $\CB$-comodule superalgebra structure.
Every $g^{\pm}(z) \in 1 + z^{\pm 1}\BC(q)[\![z^{\pm 1}]\!]$ can be written uniquely as $g^{\pm}(z) = \exp\big(\mp(q - q^{-1}) \sum_{k \geq 1} g_{\mp k} z^{\pm k}\big)$ with $g_{\pm k} \in \BC(q)$, and letting $\mathrm{ev}_{g} \colon \CB \to \BC(q)$ be the evaluation homomorphism $s_{\pm k} \mapsto g_{\pm k}$ gives $\mu_{g} = (\Id \otimes \mathrm{ev}_{g}) \circ \rho_{\RLL}$.
Since a polynomial in $\CB$ vanishes under all $\mathrm{ev}_{g}$ if and only if it is zero, we note that $U'(\ol{R}(z))^{\inv}$ coincides with the coinvariant subalgebra
\begin{equation*}
  U'(\ol{R}(z))^{\mathrm{co}\,\CB} \coloneqq \big\{ y \in U'(\ol{R}(z)) \mid \rho_{\RLL}(y) = y \otimes 1 \big\} \,.
\end{equation*}

Applying $\rho_{\RLL}$ entrywise to the UDL Gauss decomposition~\eqref{eq:L-Gauss-decomp} gives
\begin{align*}
  \rho_{\RLL}\big(\bfF^{\pm}(z)\big)\, \rho_{\RLL}\big(\bfK^{\pm}(z)\big)\, \rho_{\RLL}\big(\bfE^{\pm}(z)\big)
  &= \rho_{\RLL}\big(L^{\pm}(z)\big) = L^{\pm}(z) \otimes s^{\mp}(z) \\
  &= \big(\bfF^{\pm}(z) \otimes 1\big)\big(\bfK^{\pm}(z) \otimes s^{\mp}(z)\big)\big(\bfE^{\pm}(z) \otimes 1\big) \,,
\end{align*}
and by uniqueness of the UDL Gauss decomposition in $(U'(\ol{R}(z)) \otimes \CB)[\![z^{\pm 1}]\!] \otimes \End(V_{q})$, the three factors coincide:
\begin{gather*}
  \rho_{\RLL}\big(\bfF^{\pm}(z)\big) = \bfF^{\pm}(z) \otimes 1 \,, \qquad
  \rho_{\RLL}\big(\bfE^{\pm}(z)\big) = \bfE^{\pm}(z) \otimes 1 \,, \\
  \rho_{\RLL}\big(\bfK_{a}^{\pm}(z)\big) = \bfK_{a}^{\pm}(z) \otimes s^{\mp}(z) \qquad (1 \leq a \leq N) \,.
\end{gather*}
Comparing with~\eqref{eq:Xi-cd}--\eqref{eq:Xi-xminus} (and $\rho_{\Dr}$ from the proof of Proposition~\ref{prop:Dr-Heisenberg-factorization}), we see that $\Xi$ is a homomorphism of right $\CB$-comodule superalgebras, i.e.\ $\rho_{\RLL} \circ \Xi = (\Xi \otimes \Id_{\CB}) \circ \rho_{\Dr}$.
In particular, applying this to~\eqref{eq:rho-Dr-Z} yields
\begin{equation}\label{eq:rho-RLL-Z}
  \rho_{\RLL}(\mathbf{Z}_{\pm k}) = \mathbf{Z}_{\pm k} \otimes 1 + 1 \otimes \lambda_{\pm k} s_{\pm k} \qquad (k \geq 1) \,.
\end{equation}

\smallskip
\noindent
(a) Since $\rho_{\Dr}(u) = u \otimes 1$ for all $u \in U_{q}^{\Dr,\ext}(\wt{\ssl}(V))$, the compatibility $\rho_{\RLL} \circ \Xi = (\Xi \otimes \Id_{\CB}) \circ \rho_{\Dr}$ gives $\Xi\big(U_{q}^{\Dr,\ext}(\wt{\ssl}(V))\big) \subseteq U'(\ol{R}(z))^{\mathrm{co}\,\CB} = U'(\ol{R}(z))^{\inv}$.
Conversely, take any $y \in U'(\ol{R}(z))^{\inv}$.
By surjectivity of $\jmath_{\Dr}$ in~\eqref{eq:Dr-Heis-iso} and $\Xi$ (Theorem~\ref{thm:Dr-gl-to-RLL}), $y$ admits a finite expression $y = \sum_{\mathbf{j}} u_{\mathbf{j}} \mathbf{Z}^{\mathbf{j}}$ with $u_{\mathbf{j}} \in \Xi\big(U_{q}^{\Dr,\ext}(\wt{\ssl}(V))\big) \subseteq U'(\ol{R}(z))^{\mathrm{co}\,\CB}$, where $\mathbf{Z}^{\mathbf{j}} \coloneqq \big(\prod_{k \geq 1} \mathbf{Z}_{k}^{j_{k}}\big)\big(\prod_{k \geq 1} \mathbf{Z}_{-k}^{j_{-k}}\big)$.
Suppose $u_{\mathbf{j}} \neq 0$ for some $\mathbf{j} \neq \mathbf{0}$, and let $M \coloneqq \max\{|\mathbf{j}| \colon u_{\mathbf{j}} \neq 0\} > 0$.
Applying $\rho_{\RLL}$ and extracting the homogeneous component of total degree $M$ in $\{s_{k}\}_{k \in \BZ \setminus \{0\}}$ (using $\rho_{\RLL}(y) = y \otimes 1$, $\rho_{\RLL}(u_{\mathbf{j}}) = u_{\mathbf{j}} \otimes 1$, and~\eqref{eq:rho-RLL-Z}) yields $\sum_{|\mathbf{j}| = M} \lambda^{\mathbf{j}}\, u_{\mathbf{j}} \otimes s^{\mathbf{j}} = 0$, forcing $u_{\mathbf{j}} = 0$ for all $|\mathbf{j}| = M$, a contradiction.
Hence $y = u_{\mathbf{0}} \in \Xi\big(U_{q}^{\Dr,\ext}(\wt{\ssl}(V))\big)$, proving $U'(\ol{R}(z))^{\inv} = \Xi\big(U_{q}^{\Dr,\ext}(\wt{\ssl}(V))\big)$.
The equality $\Xi\big(U_{q}^{\Dr,\ext}(\wt{\ssl}(V))\big) = \Upsilon\big(U_{q}^{\DrJ,\ext}(\wt{\ssl}(V))\big)$ follows immediately from $\Upsilon = \Xi \circ \Psi$ and surjectivity of $\Psi$ (Theorem~\ref{thm:DJ-to-Dr}).

\smallskip
\noindent
(b) By part~(a) and Lemma~\ref{lem:Berezinian-relations} (applied via $\Xi$), the elements $\{\mathbf{Z}_{\pm k}\}_{k \geq 1}$ commute with $U'(\ol{R}(z))^{\inv}$ and satisfy the defining relations of $\CH$, so $\jmath_{\RLL}$ is a well-defined $\wh{Q}$-graded superalgebra homomorphism.
Since $\jmath_{\Dr}$ in~\eqref{eq:Dr-Heis-iso} and $\Xi$ (Theorem~\ref{thm:Dr-gl-to-RLL}) are surjective, part~(a) implies that $U'(\ol{R}(z))$ is generated by $U'(\ol{R}(z))^{\inv}$ and $\{\mathbf{Z}_{\pm k}\}_{k \geq 1}$, whence $\jmath_{\RLL}$ is surjective.
Finally, for injectivity, any $x \in \ker(\jmath_{\RLL})$ admits a finite expression $x = \sum_{\mathbf{j}} u_{\mathbf{j}} \otimes z^{\mathbf{j}}$ with $u_{\mathbf{j}} \in U'(\ol{R}(z))^{\inv}$, and the same argument via $\rho_{\RLL}$ and~\eqref{eq:rho-RLL-Z} as in the proof of Proposition~\ref{prop:Dr-Heisenberg-factorization} forces $u_{\mathbf{j}} = 0$ for all $\mathbf{j}$, hence $x = 0$.
Thus $\jmath_{\RLL}$ is an isomorphism.
\end{proof}


\subsection{Main theorems for \texorpdfstring{$m \neq n$}{m != n}}\label{ssec:isomorphisms-main}
\

We now establish the main isomorphism theorem for $m \neq n$.

\begin{Thm}\label{thm:main-iso-m-neq-n}
Assume $m \neq n$ with an arbitrary parity sequence $\gamma_{V}$.
Then:
\begin{enumerate}[label=(\alph*),leftmargin=0.7cm]
  \item The homomorphism $\Psi \colon U_{q}^{\DrJ,\ext}(\wh{\ssl}(V)) \iso U_{q}^{\Dr,\ext}(\wh{\ssl}(V))$ of Theorem~\ref{thm:DJ-to-Dr} (as well as its restrictions $\uqasl \iso U_{q}^{\Dr}(\wh{\ssl}(V))$, $U_{q}^{\DrJ,\ext}(\wt{\ssl}(V)) \iso U_{q}^{\Dr,\ext}(\wt{\ssl}(V))$, $U_{q}^{\DrJ}(\wt{\ssl}(V)) \iso U_{q}^{\Dr}(\wt{\ssl}(V))$) is an isomorphism.
  \item The homomorphism $\Xi \colon U_{q}^{\ol{\Dr}}(\wh{\gl}(V)) \iso U(\ol{R}(z))$ of Theorem~\ref{thm:Dr-gl-to-RLL} (as well as its restrictions $U_{q}^{\ol{\Dr}}(\wt{\gl}(V)) \iso U'(\ol{R}(z))$, $U_{q}^{\Dr,\ext}(\wh{\ssl}(V)) \iso U(\ol{R}(z))^{\inv}$, $U_{q}^{\Dr,\ext}(\wt{\ssl}(V)) \iso U'(\ol{R}(z))^{\inv}$) is an isomorphism.
\end{enumerate}
\end{Thm}

\begin{proof}
(a) By Corollary~\ref{cor:Upsilon-injective}, the composition $\Upsilon = \Xi \circ \Psi \colon U_{q}^{\DrJ,\ext}(\wh{\ssl}(V)) \to U(\ol{R}(z))$ is injective.
Since $\Psi$ is surjective by Theorem~\ref{thm:DJ-to-Dr}, $\Psi$ is an isomorphism, and hence so are its restrictions (which are surjective by Theorem~\ref{thm:DJ-to-Dr}).

\smallskip
\noindent
(b) Since $\Upsilon = \Xi \circ \Psi$ is injective on $U_{q}^{\DrJ,\ext}(\wh{\ssl}(V))$ by Corollary~\ref{cor:Upsilon-injective} and $\Im(\Psi) = U_{q}^{\Dr,\ext}(\wh{\ssl}(V))$, the restriction of $\Xi$ to $U_{q}^{\Dr,\ext}(\wh{\ssl}(V))$ is injective.
By Proposition~\ref{prop:RLL-Heisenberg-factorization}(a), $\Xi$ therefore restricts to an isomorphism $U_{q}^{\Dr,\ext}(\wt{\ssl}(V)) \iso U'(\ol{R}(z))^{\inv}$.
In the commutative diagram
\begin{equation*}
\begin{tikzcd}[column sep=large, row sep=large]
  U_{q}^{\Dr,\ext}(\wt{\ssl}(V)) \otimes_{\BC(q)[q^{\pm c}]} \CH \arrow[r, "\Xi \otimes \Id_{\CH}"] \arrow[d, "\jmath_{\Dr}"'] & U'(\ol{R}(z))^{\inv} \otimes_{\BC(q)[q^{\pm c}]} \CH \arrow[d, "\jmath_{\RLL}"] \\
  U_{q}^{\ol{\Dr}}(\wt{\gl}(V)) \arrow[r, "\Xi"'] & U'(\ol{R}(z))
\end{tikzcd}
\end{equation*}
the vertical maps are isomorphisms by Propositions~\ref{prop:Dr-Heisenberg-factorization} and~\ref{prop:RLL-Heisenberg-factorization}(b) and the top horizontal map is an isomorphism, so the bottom map $\Xi \colon U_{q}^{\ol{\Dr}}(\wt{\gl}(V)) \iso U'(\ol{R}(z))$ is an isomorphism.
Taking semidirect products with $\BC(q)[q^{\pm d}]$ via~\eqref{eq:degree-semidirect} and~\eqref{eq:RLL-sl-invariants-d} yields $\Xi \colon U_{q}^{\ol{\Dr}}(\wh{\gl}(V)) \iso U(\ol{R}(z))$ as well as its restriction $U_{q}^{\Dr,\ext}(\wh{\ssl}(V)) \iso U(\ol{R}(z))^{\inv}$.
\end{proof}


\smallskip

\section{Isomorphisms of realizations for \texorpdfstring{$m = n$}{m = n}}\label{sec:iso-m-eq-n}

In this section, we establish the isomorphisms between $U_{q}^{\ol{\Dr}}(\wh{\gl}(V))$ and $U(\ol{R}(z))$, as well as between $\uqasl$ and $U_{q}^{\Dr}(\wh{\ssl}(V))$, in the case $m = n$ (with $(m,n) \neq (1,1),\,(2,2)$ for the latter) for arbitrary parity sequences $\gamma_{V}$.


\subsection{Isomorphism \texorpdfstring{$\Xi$}{Xi}}\label{ssec:Dr-RLL-m-eq-n}
\

We extend the isomorphism $\Xi \colon U_{q}^{\ol{\Dr}}(\wh{\gl}(V)) \iso U(\ol{R}(z))$ from the $m \neq n$ case (Theorem~\ref{thm:main-iso-m-neq-n}(b)) to arbitrary dimensions $(m,n)$, including $m = n \geq 1$.

\begin{Thm}\label{thm:Dr-RLL-iso-all}
For arbitrary dimensions $(m,n)$ and arbitrary parity sequences $\gamma_{V}$, the homomorphism $\Xi \colon U_{q}^{\ol{\Dr}}(\wh{\gl}(V)) \iso U(\ol{R}(z))$ of Theorem~\ref{thm:Dr-gl-to-RLL} is an isomorphism.
\end{Thm}

\begin{proof}
By Theorem~\ref{thm:main-iso-m-neq-n}(b), it remains to consider the case $m = n$.
Embed $V^{[N]} = V$ into an $(N+1)$-dimensional superspace $V^{[N+1]} \coloneqq V^{[N]} \oplus \BC v_{N+1}$, so that $V^{[N+1]}$ has dimension $(m+1, m)$ or $(m, m+1)$, and in either case its even and odd dimensions are distinct.
Since the parameters $r_{i}$ ($1 \leq i < N$) and the defining relations of Definition~\ref{def:Dr-affine-gl-unitary} involving only indices $1 \leq i < N$ and $1 \leq a \leq N$ coincide in $U_{q}^{\ol{\Dr}}(\wh{\gl}(V^{[N]}))$ and $U_{q}^{\ol{\Dr}}(\wh{\gl}(V^{[N+1]}))$, there is a canonical $\wh{Q}$-graded superalgebra homomorphism
\begin{equation*}
  \iota_{1}^{\Dr} \colon U_{q}^{\ol{\Dr}}\big(\wh{\gl}(V^{[N]})\big) \to U_{q}^{\ol{\Dr}}\big(\wh{\gl}(V^{[N+1]})\big)
\end{equation*}
sending $x_{i,r}^{\pm} \mapsto x_{i,r}^{\pm}$ ($1 \leq i < N$, $r \in \BZ$), $K_{a,\pm k}^{\pm} \mapsto K_{a,\pm k}^{\pm}$ ($1 \leq a \leq N$, $k \geq 0$), and $q^{\pm c} \mapsto q^{\pm c}$, $q^{\pm d} \mapsto q^{\pm d}$.

We claim that $\iota_{1}^{\Dr}$ is injective.
By the triangular decomposition~\eqref{eq:Dr-gl-tri-decomp}, it suffices to verify injectivity on each factor:
\begin{itemize}[leftmargin=0.6cm]
  \item On $U_{q}^{\ol{\Dr},>}$ (and identically on $U_{q}^{\ol{\Dr},<}$), setting $x_{i,r}^{+} \mapsto x_{i,r}^{+}$ ($1 \leq i < N$) and $x_{N,r}^{+} \mapsto 0$ defines a superalgebra homomorphism $U_{q}^{\ol{\Dr},>}(\wh{\gl}(V^{[N+1]})) \to U_{q}^{\ol{\Dr},>}(\wh{\gl}(V^{[N]}))$ whose composition with $\iota_{1}^{\Dr}$ is the identity.
  \item On $U_{q}^{\ol{\Dr},0}$, injectivity follows directly from the PBW theorem for the purely even Heisenberg-type superalgebras generated by the logarithmic modes $\{H_{a,\pm k}\}$ (see~\eqref{eq:Dr-gl-log-same}--\eqref{eq:Dr-gl-log-opp-2}) together with the lattice inclusion $\wh{P}^{\vee\,[N]} \oplus \BZ d \hookrightarrow \wh{P}^{\vee\,[N+1]} \oplus \BZ d$.
\end{itemize}
Recall the homomorphism $\iota_{1} \colon U(\ol{R}^{[N]}(z)) \to U(\ol{R}^{[N+1]}(z))$ of~\eqref{eq:rank-red-upper}.
By the compatibility of $\iota_{1}$ with the Gauss decomposition~\eqref{eq:rank-red-Gauss-upper} and the explicit formulas~\eqref{eq:Xi-cd}--\eqref{eq:Xi-xminus} for $\Xi$, we obtain a commutative diagram
\begin{equation*}
\begin{tikzcd}[column sep=large, row sep=large]
  U_{q}^{\ol{\Dr}}\big(\wh{\gl}(V^{[N+1]})\big) \arrow[r, "\Xi^{[N+1]}"] & U\big(\ol{R}^{[N+1]}(z)\big) \\
  U_{q}^{\ol{\Dr}}\big(\wh{\gl}(V^{[N]})\big) \arrow[u, "\iota_{1}^{\Dr}"] \arrow[r, "\Xi^{[N]}"'] & U\big(\ol{R}^{[N]}(z)\big) \arrow[u, "\iota_{1}"', "{\eqref{eq:rank-red-upper}}"]
\end{tikzcd}
\end{equation*}
Since $\Xi^{[N+1]}$ is an isomorphism by Theorem~\ref{thm:main-iso-m-neq-n}(b) and $\iota_{1}^{\Dr}$ is injective, $\Xi^{[N]}$ must be injective, and hence an isomorphism by Theorem~\ref{thm:Dr-gl-to-RLL}.
\end{proof}


\subsection{Isomorphism \texorpdfstring{$\Psi$}{Psi}}\label{ssec:DJ-Dr-m-eq-n}
\

Throughout this subsection, we assume $(m,n) \neq (1,1),\,(2,2)$ (in particular, this covers all cases with $m = n \geq 3$).
We establish that the surjection $\Psi \colon \uqasl \twoheadrightarrow U_{q}^{\Dr}(\wh{\ssl}(V))$ of Theorem~\ref{thm:DJ-to-Dr} is an isomorphism by comparing it with the homomorphism constructed by Yamane:\footnote{We are grateful to H.~Yamane for pointing out the reference~\cite{hsty}, which allows one to extend~\cite[Theorem~8.5.1]{y} to the $m = n$ case (see Remark~\ref{rem:Yamane-sl-lift}(a)).}
\begin{Prop}[{\cite[Theorem~8.5.1]{y}, \cite[Lemma~5.8]{hsty}}]\label{prop:Yamane-map}
There exists a surjective $\wh{Q}$-graded superalgebra homomorphism
\begin{equation*}
  \Phi_{\mathrm{Y}} \colon U_{q}^{\Dr}(\wh{\ssl}(V)) \twoheadrightarrow \uqasl
\end{equation*}
satisfying
\begin{equation}\label{eq:Yamane-map-finite}
\begin{split}
  \Phi_{\mathrm{Y}}(x^{+}_{i,0}) &= e_{i} \,, \qquad
  \Phi_{\mathrm{Y}}(x^{-}_{i,0}) = f_{i} \,, \qquad
  \Phi_{\mathrm{Y}}(k^{\pm}_{i,0}) = q^{\pm h_{i}} \qquad (1 \leq i < N) \,, \\
  \Phi_{\mathrm{Y}}(q^{\pm c}) &= q^{\pm c} \,, \qquad
  \Phi_{\mathrm{Y}}(q^{\pm d}) = q^{\pm d} \,,
\end{split}
\end{equation}
together with
\begin{align}
  \Phi_{\mathrm{Y}}(x^{-}_{1,1})
  &= (-1)^{\ol{1}+\ol{2}} \sigma_{1} q^{h_{1} - c} [\![e_{0}, e_{N-1}, \ldots, e_{2}]\!]_{q} \,, \label{eq:Yamane-map-x11} \\
  \Phi_{\mathrm{Y}}(x^{+}_{1,-1})
  &= (-1)^{\ol{1}} q^{\sum_{s=3}^{N} (-1)^{\ol{s}}} [\![f_{0}, f_{N-1}, \ldots, f_{2}]\!]_{q} \, q^{c - h_{1}} \,. \label{eq:Yamane-map-x1m1}
\end{align}
\end{Prop}

\begin{Rem}\label{rem:Yamane-sl-lift}
\begin{enumerate}[label=(\alph*),leftmargin=0.7cm]
  \item In~\cite[Theorem~8.5.1]{y}, the homomorphism $\Phi_{\mathrm{Y}}$ was stated for the quantum affine superalgebra of simple type $A(m-1,n-1)^{(1)}$, which coincides with $\uqasl$ when $m \neq n$ and with the quotient $U_{q}(\wh{\psl}(V))$ when $m = n \geq 3$ (cf.\ Remark~\ref{rem:intertwiner-vs-universal-R}(b)).
  The proof of~\cite[Theorem~8.5.1]{y} relies on Beck's argument via~\cite[Lemma~8.3.6, Proposition~6.5.1]{y}, which uses the non-degeneracy of the skew-pairing and therefore fails for $\uqasl$ when $m = n$.
  Replacing that step with~\cite[Lemma~5.8]{hsty} avoids the non-degeneracy of the pairing and yields the homomorphism $\Phi_{\mathrm{Y}} \colon U_{q}^{\Dr}(\wh{\ssl}(V)) \twoheadrightarrow \uqasl$ of Proposition~\ref{prop:Yamane-map} for all $(m,n) \neq (1,1),\,(2,2)$.

  \item Explicitly,~\cite[Subsection~8.5]{y} defines $\Phi_{\mathrm{Y}}$ via the braid operators of~\cite[Proposition~8.2.1]{y}, whose evaluation on $x^{\mp}_{1,\pm 1}$ yields~\eqref{eq:Yamane-map-x11}--\eqref{eq:Yamane-map-x1m1}.
\end{enumerate}
\end{Rem}

We first record the Drinfeld--Jimbo counterpart of Lemma~\ref{lem:bracket-nested}, whose proof is identical (using~\eqref{eq:q-affine-chevalley-rel-ef} and~\eqref{eq:Cartan-pullout} in $\uqasl$):

\begin{Lem}\label{lem:DJ-bracket-nested}
Let $r \geq 2$ and $i, i_{1}, \ldots, i_{r} \in \{0, 1, \ldots, N-1\}$ with $i \neq i_{1}$.
Setting $n_{s} \coloneqq \sum_{1 \leq s' < s} (\alpha_{i_{s}}, \alpha_{i_{s'}})$ for $2 \leq s \leq r$, we have in $\uqasl$:
{\small
\begin{align}
  \big[f_{i}, [\![e_{i_{1}}, e_{i_{2}}, \ldots, e_{i_{r}}]\!]_{q}\big]
  &= \sum_{s=2}^{r} \delta_{i,i_{s}} (-1)^{\sum_{s'=1}^{s} (\ol{i}+\ol{i+1})(\ol{i_{s'}}+\ol{i_{s'}+1})} [n_{s}]_{q}\, q^{h_{i}} [\![e_{i_{1}}, e_{i_{2}}, \ldots, \wh{e_{i_{s}}}, \ldots, e_{i_{r}}]\!]_{q} \,, \label{eq:DJ-bracket-nested-e} \\
  \big[e_{i}, [\![f_{i_{1}}, f_{i_{2}}, \ldots, f_{i_{r}}]\!]_{q}\big]
  &= \sum_{s=2}^{r} \delta_{i,i_{s}} (-1)^{\sum_{s'=1}^{s-1} (\ol{i}+\ol{i+1})(\ol{i_{s'}}+\ol{i_{s'}+1})} [n_{s}]_{q}\, q^{-h_{i}} [\![f_{i_{1}}, f_{i_{2}}, \ldots, \wh{f_{i_{s}}}, \ldots, f_{i_{r}}]\!]_{q} \,, \label{eq:DJ-bracket-nested-f}
\end{align}}
with indices understood modulo $N$ and the hat $\wh{\,\cdot\,}$ denoting omission of the corresponding entry.
\end{Lem}

Combining Proposition~\ref{prop:Yamane-map} with Lemma~\ref{lem:DJ-bracket-nested}, we obtain the isomorphism between the Drinfeld--Jimbo and Drinfeld realizations in full generality:

\begin{Thm}\label{thm:DJ-Dr-iso-all}
For all $(m,n) \neq (1,1),\,(2,2)$ (in particular, for $m = n \geq 3$) and arbitrary parity sequences $\gamma_{V}$, the homomorphisms
\begin{equation*}
  \Psi \colon \uqasl \iso U_{q}^{\Dr}(\wh{\ssl}(V)) \,, \qquad
  \Phi_{\mathrm{Y}} \colon U_{q}^{\Dr}(\wh{\ssl}(V)) \iso \uqasl
\end{equation*}
of Theorem~\ref{thm:DJ-to-Dr} and Proposition~\ref{prop:Yamane-map} are isomorphisms.
\end{Thm}

\begin{proof}
Since both $\Psi$ and $\Phi_{\mathrm{Y}}$ are surjective, it suffices to show that the composition $\Phi_{\mathrm{Y}} \circ \Psi \colon \uqasl \to \uqasl$ is an automorphism.
By~\eqref{eq:Psi-Cartan}--\eqref{eq:Psi-finite} and~\eqref{eq:Yamane-map-finite}, we immediately have
\begin{equation*}
  (\Phi_{\mathrm{Y}} \circ \Psi)(e_{i}) = e_{i} \,, \qquad
  (\Phi_{\mathrm{Y}} \circ \Psi)(f_{i}) = f_{i} \,, \qquad
  (\Phi_{\mathrm{Y}} \circ \Psi)(q^{\pm h_{j}}) = q^{\pm h_{j}} \,, \qquad
  (\Phi_{\mathrm{Y}} \circ \Psi)(q^{\pm d}) = q^{\pm d}
\end{equation*}
for all $1 \leq i < N$ and $0 \leq j < N$.
It remains to compute $(\Phi_{\mathrm{Y}} \circ \Psi)(e_{0})$ and $(\Phi_{\mathrm{Y}} \circ \Psi)(f_{0})$.

Recall $\nu_{a} \coloneqq q^{(\varepsilon_{a},\varepsilon_{a})} = q^{(-1)^{\ol{a}}}$ for $1 \leq a \leq N$.
Applying~\eqref{eq:index-reversal-full} (with $i = 1$ and $k = N - 1$) to~\eqref{eq:Psi-e0}, and then applying $\Phi_{\mathrm{Y}}$ via~\eqref{eq:Yamane-map-finite}--\eqref{eq:Yamane-map-x11}, we obtain
\begin{equation}\label{eq:PhiY-Psi-e0}
\begin{split}
  (\Phi_{\mathrm{Y}} \circ \Psi)(e_{0})
  &= \sigma_{1} (-1)^{N-2} (-1)^{\sum_{s=2}^{N-1} (\ol{1}+\ol{s})(\ol{s}+\ol{s+1})} \Phi_{\mathrm{Y}}\Big([\![x^{-}_{N-1,0}, \ldots, x^{-}_{2,0}, x^{-}_{1,1}]\!]_{q}' \, q^{c - h_{\theta}}\Big) \\
  &= (-1)^{N-2} (-1)^{\ol{1}+\ol{2}} (-1)^{\sum_{s=2}^{N-1} (\ol{1}+\ol{s})(\ol{s}+\ol{s+1})} \\
  &\qquad \cdot [\![f_{N-1}, \ldots, f_{2}, q^{h_{1} - c} [\![e_{0}, e_{N-1}, \ldots, e_{2}]\!]_{q}]\!]_{q}' \, q^{h_{0}} \,.
\end{split}
\end{equation}
For $1 \leq i \leq N - 1$, define
\begin{equation*}
  \mathsf{X}_{i} \coloneqq [\![f_{i}, \ldots, f_{2}, q^{h_{1} - c} [\![e_{0}, e_{N-1}, \ldots, e_{2}]\!]_{q}]\!]_{q}' \,, \qquad
  \mathsf{Y}_{i} \coloneqq [\![e_{0}, e_{N-1}, \ldots, e_{i+1}]\!]_{q} \,,
\end{equation*}
where $\mathsf{X}_{1} = q^{h_{1} - c} [\![e_{0}, e_{N-1}, \ldots, e_{2}]\!]_{q}$ and $\mathsf{Y}_{N-1} = e_{0}$.
We prove by induction on $1 \leq i \leq N - 1$ that
\begin{equation}\label{eq:Yamane-ind-step}
  \mathsf{X}_{i}
  = (-1)^{i-1} (-1)^{\sum_{s=2}^{i} \ol{s+1}} (-1)^{\sum_{s=2}^{i} (\ol{1}+\ol{s})(\ol{s}+\ol{s+1})} \Big(\prod_{s=2}^{i} \nu_{s}^{-1}\Big) q^{-c + \sum_{s=1}^{i} h_{s}} \mathsf{Y}_{i} \,.
\end{equation}
The base case $i = 1$ holds by definition.
For the induction step ($2 \leq i \leq N - 1$), assuming~\eqref{eq:Yamane-ind-step} for $i - 1$, we compute
\begin{align*}
  \mathsf{X}_{i}
  &= [\![f_{i}, \mathsf{X}_{i-1}]\!]_{q} \\
  &= (-1)^{i-2} (-1)^{\sum_{s=2}^{i-1} \ol{s+1}} (-1)^{\sum_{s=2}^{i-1} (\ol{1}+\ol{s})(\ol{s}+\ol{s+1})} \Big(\prod_{s=2}^{i-1} \nu_{s}^{-1}\Big) \big[f_{i}, q^{-c + \sum_{s=1}^{i-1} h_{s}} \mathsf{Y}_{i-1}\big]_{\nu_{i}^{-1}} \\
  &\overset{\eqref{eq:Cartan-pullout}}{=} (-1)^{i-2} (-1)^{\sum_{s=2}^{i-1} \ol{s+1}} (-1)^{\sum_{s=2}^{i-1} (\ol{1}+\ol{s})(\ol{s}+\ol{s+1})} \Big(\prod_{s=2}^{i} \nu_{s}^{-1}\Big) q^{-c + \sum_{s=1}^{i-1} h_{s}} [f_{i}, \mathsf{Y}_{i-1}] \\
  &\overset{\eqref{eq:DJ-bracket-nested-e}}{=} (-1)^{i-1} (-1)^{\sum_{s=2}^{i} \ol{s+1}} (-1)^{\sum_{s=2}^{i} (\ol{1}+\ol{s})(\ol{s}+\ol{s+1})} \Big(\prod_{s=2}^{i} \nu_{s}^{-1}\Big) q^{-c + \sum_{s=1}^{i} h_{s}} \mathsf{Y}_{i} \,,
\end{align*}
completing the induction.
Setting $i = N - 1$ in~\eqref{eq:Yamane-ind-step} gives
\begin{align*}
  &[\![f_{N-1}, \ldots, f_{2}, q^{h_{1} - c} [\![e_{0}, e_{N-1}, \ldots, e_{2}]\!]_{q}]\!]_{q}' \\
  &\qquad = (-1)^{N-2} (-1)^{\sum_{s=2}^{N-1} \ol{s+1}} (-1)^{\sum_{s=2}^{N-1} (\ol{1}+\ol{s})(\ol{s}+\ol{s+1})} \Big(\prod_{s=2}^{N-1} \nu_{s}^{-1}\Big) q^{-h_{0}} e_{0} \,.
\end{align*}
Substituting this into~\eqref{eq:PhiY-Psi-e0} yields
\begin{equation*}
  (\Phi_{\mathrm{Y}} \circ \Psi)(e_{0})
  = (-1)^{\sum_{s=1}^{N} \ol{s}} \Big(\prod_{s=2}^{N-1} \nu_{s}^{-1}\Big) q^{-h_{0}} e_{0} q^{h_{0}}
  = \left(\prod_{s=1}^{N} (-1)^{\ol{s}} \nu_{s}^{-1}\right) e_{0} \,.
\end{equation*}
An analogous computation using~\eqref{eq:Yamane-map-x1m1} and~\eqref{eq:DJ-bracket-nested-f} yields
\begin{equation*}
  (\Phi_{\mathrm{Y}} \circ \Psi)(f_{0})
  = \left(\prod_{s=1}^{N} (-1)^{\ol{s}} \nu_{s}\right) f_{0} \,.
\end{equation*}
Thus $\Phi_{\mathrm{Y}} \circ \Psi$ rescales $e_{0}$ and $f_{0}$ by mutually inverse nonzero scalars while fixing all other generators of $\uqasl$, so it is an automorphism.
Therefore, $\Psi$ and $\Phi_{\mathrm{Y}}$ are isomorphisms.
\end{proof}


\medskip

\appendix
\addtocontents{toc}{\protect\setcounter{tocdepth}{1}}
\section{Scalar prefactor in the universal \texorpdfstring{$R$}{R}-matrix for \texorpdfstring{$m \neq n$}{m != n}}\label{sec:prefactor}

In this Appendix, we assume $m \neq n$ and compute the scalar prefactor $f(z)$ relating the evaluated universal $R$-matrix $R(z)$ of $U_{q}^{\DrJ,\ext}(\wh{\ssl}(V))$ to the unitary $R$-matrix $\ol{R}(z)$ of~\eqref{eq:R-affine-A}, thus refining~\cite[Theorem~A.18]{ht1}.
Our analysis runs parallel to~\cite[Appendix~A]{ht3}.


\subsection{Weyl vector and dual Coxeter number}\label{ssec:weyl-coxeter-A}
\

Recall the positive root system $\Phi^{+} = \Phi_{\bbar{0}}^{+} \cup \Phi_{\bbar{1}}^{+}$ of $\gl(V)$ from~\eqref{eq:gl-polarization}, where $\Phi_{\bbar{0}}^{+}$ and $\Phi_{\bbar{1}}^{+}$ denote the subsets of even and odd positive roots, respectively.
We define the \emph{Weyl vector} $\rho \in \fh_{\gl}^{*}$ via
\begin{equation*}
  \rho \coloneqq 
  \frac{1}{2} {\sum}_{\alpha \in \Phi_{\bbar{0}}^{+}} \alpha 
  - \frac{1}{2} {\sum}_{\alpha \in \Phi_{\bbar{1}}^{+}} \alpha \,.
\end{equation*}
We recall the following property of the Weyl vector $\rho$ (see~\cite[Corollary~1.33]{cw}):
\begin{equation}\label{eq:rho-simple-roots-A}
  (2\rho, \alpha_{i}) = (\alpha_{i}, \alpha_{i}) \qquad \text{for all} \quad 1 \leq i < N \,.
\end{equation}
For the highest root $\theta = \varepsilon_{1} - \varepsilon_{N} = \sum_{i=1}^{N-1} \alpha_{i}$ and the affine simple root $\alpha_{0} = \delta - \theta$, the \emph{dual Coxeter number}
\begin{equation*}
  h^{\vee} \coloneqq \sfrac{1}{2}(\theta, \theta + 2\rho)
\end{equation*}
is given independently of the parity sequence $\gamma_{V}$ by
\begin{equation}\label{eq:dual-coxeter-A}
  2h^{\vee} = (\theta, \theta + 2\rho) = (\alpha_{0}, \alpha_{0}) - (2\rho, \alpha_{0}) = 2(m - n) \,.
\end{equation}
Henceforth, we assume $m \neq n$ and set
\begin{equation}\label{eq:q-coxeter-xi-A}
  \xi \coloneqq q^{-h^{\vee}} = q^{-m+n} \,.
\end{equation}


\subsection{Prefactor for the \texorpdfstring{$R$}{R}-matrix}\label{ssec:determine-prefactor-A}
\

Recall the evaluation representation $\varrho_{u}$ of Definition~\ref{def:eval-module} on $V_{q,u} = V_{q}[u,u^{-1}]$.
By Remark~\ref{rem:eval-module-target}, its restriction to $U_{q}^{\DrJ,\ext}(\wt{\ssl}(V))$ takes values in $\End_{\BC(q)}(V_{q})[u,u^{-1}]$ and is given on the generators by:
\begin{align}
  \varrho_{u}(q^{H}) &= \sum_{a=1}^{N} q^{\varepsilon_{a}(H)} E_{aa} \qquad (H \in \wh{P}^{\vee}) \,, \label{eq:eval-cartan-A} \\
  \varrho_{u}(e_{i}) &= E_{i,i+1} \,, \qquad \varrho_{u}(f_{i}) = (-1)^{\ol{i}} E_{i+1,i} \qquad (1 \leq i < N) \,, \label{eq:eval-finite-A} \\
  \varrho_{u}(e_{0}) &= u E_{N,1} \,, \qquad \varrho_{u}(f_{0}) = (-1)^{\ol{N}} u^{-1} E_{1,N} \,, \label{eq:eval-affine-A}
\end{align}
while $q^{\pm d}$ acts on $V_{q,u}$ via $\varrho_{u}(q^{\pm d})(v \otimes u^{k}) = q^{\pm k} \cdot v \otimes u^{k}$ for all $v \in V_{q}$ and $k \in \BZ$.

When $m \neq n$, the skew-pairing on $U_{q}^{\DrJ,\ext}(\wh{\ssl}(V))$ is non-degenerate by Proposition~\ref{prop:DJ-double}(a) (cf.~\cite[Proposition~6.2.1, Theorem~6.8.2]{y}).
This endows $U_{q}^{\DrJ,\ext}(\wh{\ssl}(V))$ with a universal $R$-matrix $\fR \in U_{q}^{\DrJ,\ext,\geq}(\wh{\ssl}(V)) \hat{\otimes} U_{q}^{\DrJ,\ext,\leq}(\wh{\ssl}(V))$ of $\wh{Q}$-degree zero, where $\hat{\otimes}$ denotes the completed tensor product.
Recall that $\fR$ factors as
\begin{equation}\label{eq:R-aff-factorization-A}
  \fR = \fR_{\rmu} \fR_{\rms} \qquad \text{with} \qquad
  \fR_{\rmu} \in U_{q}^{\DrJ,>} \hat{\otimes} U_{q}^{\DrJ,<} \,,
\end{equation}
where the semisimple part $\fR_{\rms} = \fR_{0,\rms} q^{-c \otimes d - d \otimes c}$ is the product of the semisimple part $\fR_{0,\rms} = q^{-\sum_{k=1}^{N} (-1)^{\ol{k}} H_{k} \otimes H_{k}}$ of the universal $R$-matrix $\fR_{0} = \fR_{0,\rmu} \fR_{0,\rms}$ of $\uqgl$ from~\cite[(3.3)]{ht2} and the factor $q^{-c \otimes d - d \otimes c}$.
Setting $\wt{\fR} \coloneqq \fR_{\rmu} \fR_{0,\rms} \in U_{q}^{\DrJ,\ext,\geq}(\wt{\ssl}(V)) \hat{\otimes} U_{q}^{\DrJ,\ext,\leq}(\wt{\ssl}(V))$, we thus have $\fR = \wt{\fR} q^{-c \otimes d - d \otimes c}$.

Since the supertranspose $\st \colon \End_{\BC(q)}(V_{q}) \to \End_{\BC(q)}(V_{q})$ of~\eqref{eq:supertranspose} and the antipode $S$ are both superalgebra anti-automorphisms, the composition
\begin{equation*}
  \pi_{u} \coloneqq \st \circ \varrho_{u} \circ S \colon U_{q}^{\DrJ,\ext}(\wt{\ssl}(V)) \to \End_{\BC(q)}(V_{q})[u,u^{-1}]
\end{equation*}
is also a superalgebra homomorphism, which extends to a representation of $U_{q}^{\DrJ,\ext}(\wh{\ssl}(V))$ on $V_{q,u}$ by setting $\pi_{u}(q^{\pm d}) \coloneqq \varrho_{u}(q^{\pm d})$.
Recall from Remark~\ref{rem:RLL-involution} the partial supertranspose $\st_{1} = \st \otimes \Id$ on $\End_{\BC(q)}(V_{q})^{\otimes 2}$.

\begin{Rem}\label{rem:cd-trivial-A}
Since $\varepsilon_{a}(c) = 0$ for all $1 \leq a \leq N$, we have $\varrho_{u}(q^{\pm c}) = \ID$, and hence also $\pi_{u}(q^{\pm c}) = \ID$.
In the $\hbar$-adic setup (with $q = e^{\hbar}$), this corresponds to $c \mapsto 0$ under both $\varrho_{u}$ and $\pi_{u}$.
Expanding $q^{y} = e^{\hbar y} = \sum_{k=0}^{\infty} \frac{\hbar^{k}}{k!} y^{k}$ for $y = -(c \otimes d + d \otimes c)$, we obtain
\begin{equation}\label{eq:R-aff-series-A}
  \fR = \wt{\fR} + \sum_{k=1}^{\infty} \frac{\hbar^{k}}{k!} \wt{\fR} y^{k} \,.
\end{equation}
Every $k \geq 1$ summand in~\eqref{eq:R-aff-series-A} involves $c$ and thus vanishes upon applying any representation morphism sending $c \mapsto 0$ (i.e.\ $q^{\pm c} \mapsto \ID$).
In particular, we have
\begin{equation}\label{eq:cd-trivial-2-A}
  (\varrho_{u} \otimes \varrho_{v})\fR = (\varrho_{u} \otimes \varrho_{v})\wt{\fR} \,, \qquad
  (\pi_{u} \otimes \varrho_{v})\fR = (\pi_{u} \otimes \varrho_{v})\wt{\fR} \,,
\end{equation}
and, since $S(c) = -c$, applying $S \otimes \Id$ term-by-term to~\eqref{eq:R-aff-series-A} likewise yields
\begin{equation}\label{eq:cd-trivial-S-A}
\begin{split}
  (\varrho_{u} \otimes \varrho_{v})(S \otimes \Id)\fR &= (\varrho_{u} \otimes \varrho_{v})(S \otimes \Id)\wt{\fR} \,, \\
  (\pi_{u} \otimes \varrho_{v})(S \otimes \Id)\fR &= (\pi_{u} \otimes \varrho_{v})(S \otimes \Id)\wt{\fR} \,.
\end{split}
\end{equation}
\end{Rem}

In light of Remark~\ref{rem:eval-module-target} and~\eqref{eq:cd-trivial-2-A}, evaluating $\fR$ under $\varrho_{u} \otimes \varrho_{v}$ eliminates any dependence on the degree operator $d$, and since $\fR$ is of $\wh{Q}$-degree zero, the evaluated universal $R$-matrix depends only on $z \coloneqq u/v$.
By~\cite[Theorem~A.18]{ht1}, it is given by
\begin{equation}\label{eq:R-univ-eval-A}
  R(z) \coloneqq (\varrho_{u} \otimes \varrho_{v})\fR = f(z) \ol{R}(z) \quad \in \quad \End(V_{q})^{\otimes 2}[\![z]\!]\,,
\end{equation}
where $\ol{R}(z)$ is the unitary $R$-matrix~\eqref{eq:R-affine-A} and $f(z) \in \BC(q)[\![z]\!]^{\times}$ is an invertible scalar power series.
We shall now determine this prefactor $f(z)$ explicitly.

Using the identity $(S \otimes \Id)\fR = \fR^{-1}$ (see~\cite[Proposition~A.22]{ht2}) together with the fact that $\pi_{u} \otimes \varrho_{v}$ is a superalgebra homomorphism, we obtain
\begin{equation}\label{eq:crossing-1-A}
  (\pi_{u} \otimes \varrho_{v})(S \otimes \Id)\fR = (\pi_{u} \otimes \varrho_{v})(\fR^{-1}) 
  = \big((\pi_{u} \otimes \varrho_{v})\fR\big)^{-1} \,.
\end{equation}
On the other hand, unfolding the definition of $\pi_{u}$ and using~\eqref{eq:cd-trivial-2-A}--\eqref{eq:cd-trivial-S-A} directly yields
\begin{equation}\label{eq:crossing-2-A}
\begin{split}
  (\pi_{u} \otimes \varrho_{v})\fR &= (\pi_{u} \otimes \varrho_{v})\wt{\fR} 
  = \big((\varrho_{u} \otimes \varrho_{v})(S \otimes \Id)\wt{\fR}\big)^{\st_{1}} \\
  &= \big((\varrho_{u} \otimes \varrho_{v})(S \otimes \Id)\fR\big)^{\st_{1}} 
   = \big((\varrho_{u} \otimes \varrho_{v}) \fR^{-1} \big)^{\st_{1}} = \big(R(z)^{-1}\big)^{\st_{1}}
\end{split}
\end{equation}
as well as
\begin{equation}\label{eq:crossing-3-A}
  (\pi_{u} \otimes \varrho_{v})(S \otimes \Id)\fR 
  = (\pi_{u} \otimes \varrho_{v})(S \otimes \Id)\wt{\fR} 
  = \big((\varrho_{u} \otimes \varrho_{v})(S^{2} \otimes \Id)\wt{\fR}\big)^{\st_{1}} \,.
\end{equation}
Combining~\eqref{eq:crossing-1-A}--\eqref{eq:crossing-3-A}, we therefore get
\begin{equation}\label{eq:crossing-combined-A}
  \big((\varrho_{u} \otimes \varrho_{v})(S^{2} \otimes \Id)\wt{\fR}\big)^{\st_{1}} 
  = \Big(\big(R(z)^{-1}\big)^{\st_{1}}\Big)^{-1} \,.
\end{equation}

Since the first tensor factor of $\wt{\fR}$ lies in $U_{q}^{\DrJ,\ext,\geq}(\wt{\ssl}(V))$, to evaluate the left-hand side of~\eqref{eq:crossing-combined-A} it suffices to compute the square of the antipode on $\{e_{i}\}_{i=0}^{N-1}$ and $\{q^{H}\}_{H \in \wh{P}^{\vee}}$.
From~\eqref{eq:affine-comult}, we have $S^{2}(q^{H}) = q^{H}$ for all $H \in \wh{P}^{\vee}$ and $S^{2}(e_{i}) = q^{-h_{i}}e_{i}q^{h_{i}} = q^{-(\alpha_{i},\alpha_{i})} e_{i}$ for all $0 \leq i < N$.
Combining this with~\eqref{eq:rho-simple-roots-A}--\eqref{eq:q-coxeter-xi-A} gives
\begin{equation*}
  S^{2}(e_{i}) =
  \begin{cases}
    q^{-(2\rho,\alpha_{i})} e_{i} & \mathrm{if} \ \ 1 \leq i < N \,, \\
    q^{-(2\rho,\alpha_{0})} \xi^{2} e_{0} & \mathrm{if} \ \ i = 0 \,.
  \end{cases}
\end{equation*}
Setting $q^{\pm 2\sfh_{\rho}} \coloneqq \sum_{a=1}^{N} q^{\pm(2\rho,\varepsilon_{a})} E_{aa} \in \End_{\BC(q)}(V_{q})$, it follows from~\eqref{eq:eval-cartan-A}--\eqref{eq:eval-affine-A} that
\begin{equation*}
  \varrho_{u}\big(S^{2}(y)\big) = q^{-2\sfh_{\rho}} \varrho_{\xi^{2}u}(y) q^{2\sfh_{\rho}} 
  \qquad \text{for all} \quad y \in U_{q}^{\DrJ,\ext,\geq}(\wt{\ssl}(V)) \,,
\end{equation*}
and hence (cf.~\eqref{eq:cd-trivial-2-A})
\begin{equation*}
  (\varrho_{u} \otimes \varrho_{v})(S^{2} \otimes \Id)\wt{\fR} 
  = (q^{-2\sfh_{\rho}} \otimes \ID) R(\xi^{2}z) (q^{2\sfh_{\rho}} \otimes \ID) \,.
\end{equation*}
Substituting this into~\eqref{eq:crossing-combined-A} finally yields the following relation:
\begin{equation}\label{eq:crossing-master-A}
  \Big((q^{-2\sfh_{\rho}} \otimes \ID) R(\xi^{2}z) (q^{2\sfh_{\rho}} \otimes \ID)\Big)^{\st_{1}} 
  = \Big(\big(R(z)^{-1}\big)^{\st_{1}}\Big)^{-1} \,.
\end{equation}

One can now derive the difference equation on the prefactor $f(z)$ from~\eqref{eq:R-univ-eval-A} by evaluating both sides of~\eqref{eq:crossing-master-A} on the vector $v_{N} \otimes v_{1} \in V_{q} \otimes V_{q}$:
\begin{itemize}[leftmargin=0.7cm]

\item [$\bullet$] 
\emph{Action of the left-hand side of~\eqref{eq:crossing-master-A} on $v_{N} \otimes v_{1}$.}

By direct computation using the explicit formula~\eqref{eq:R-affine-A}, we find
\begin{equation}\label{eq:crossing-LHS-eigenval-A}
  \Big((q^{-2\sfh_{\rho}} \otimes \ID) R(\xi^{2}z) (q^{2\sfh_{\rho}} \otimes \ID)\Big)^{\st_{1}} (v_{N} \otimes v_{1}) 
  = f(\xi^{2}z) \frac{\xi^{2}z-1}{q\xi^{2}z - q^{-1}} \cdot v_{N} \otimes v_{1} \,.
\end{equation}

\item [$\bullet$] 
\emph{Action of the right-hand side of~\eqref{eq:crossing-master-A} on $v_{N} \otimes v_{1}$.}

By unitarity~\eqref{eq:R-unitary} and~\eqref{eq:R-univ-eval-A}, we have $R(z)^{-1} = f(z)^{-1} \ol{R}_{21}(z^{-1})$.
By direct computation using~\eqref{eq:R-affine-A}, one sees that $v_{N} \otimes v_{1}$ is an eigenvector of the operator $\big(R(z)^{-1}\big)^{\st_{1}}$:
\begin{equation*}
  \big(R(z)^{-1}\big)^{\st_{1}} (v_{N} \otimes v_{1}) 
  = f(z)^{-1} \frac{z^{-1}-1}{qz^{-1} - q^{-1}} \cdot v_{N} \otimes v_{1} \,.
\end{equation*}
Inverting this scalar eigenvalue immediately gives the action of $\big((R(z)^{-1})^{\st_{1}}\big)^{-1}$ on $v_{N} \otimes v_{1}$:
\begin{equation}\label{eq:crossing-RHS-eigenval-A}
  \Big(\big(R(z)^{-1}\big)^{\st_{1}}\Big)^{-1} (v_{N} \otimes v_{1}) 
  = f(z) \frac{q^{-1}z - q}{z-1} \cdot v_{N} \otimes v_{1} \,.
\end{equation}

\end{itemize}
Equating the eigenvalues in~\eqref{eq:crossing-LHS-eigenval-A} and~\eqref{eq:crossing-RHS-eigenval-A}, we arrive at the difference equation
\begin{equation}\label{eq:f-diff-eq-A}
  \frac{f(z)}{f(\xi^{2}z)} 
  = \frac{(1 - z)(1 - \xi^{2}z)}{(1 - q^{-2}z)(1 - q^{2}\xi^{2}z)} \,.
\end{equation}

Consider the $\BZ$-grading on $U_{q}^{\DrJ,\ext}(\wh{\ssl}(V))$ induced by the conjugation action of $q^{d}$, under which $\deg(e_{i}) = \delta_{0i}$, $\deg(f_{i}) = -\delta_{0i}$, and $\deg(q^{H}) = 0$ ($0 \leq i < N$, $H \in \wh{P}^{\vee} \oplus \BZ d$), together with the induced $\BZ \times \BZ$-grading on $U_{q}^{\DrJ,\ext}(\wh{\ssl}(V))^{\otimes 2}$.
The degree-$0$ subalgebras of $U_{q}^{\DrJ,>}$ and $U_{q}^{\DrJ,<}$ are the subalgebras $U_{q}^{\DrJ,>}(\gl(V))$ and $U_{q}^{\DrJ,<}(\gl(V))$ of $\uqgl$ generated by $\{e_{i}\}_{i=1}^{N-1}$ and $\{f_{i}\}_{i=1}^{N-1}$, respectively (cf.\ Remark~\ref{rem:finite-DJ-subalgebra}), whereas the direct sums of the homogeneous components of degrees $k \geq 1$ and $-k \leq -1$ equal the two-sided ideals of $U_{q}^{\DrJ,>}$ and $U_{q}^{\DrJ,<}$ generated by $e_{0}$ and $f_{0}$, respectively.
Since every term of $\fR_{\rmu}$ in~\eqref{eq:R-aff-factorization-A} has $\BZ \times \BZ$-degree $(k, -k)$ for some $k \geq 0$, it decomposes as $\fR_{\rmu} = \fR_{0,\rmu} + \sum_{k \geq 1} \fR_{\rmu}^{(k)}$, where $\fR_{0,\rmu} \in U_{q}^{\DrJ,>}(\gl(V)) \hat{\otimes} U_{q}^{\DrJ,<}(\gl(V))$ has $\BZ \times \BZ$-degree $(0,0)$ and $\fR_{\rmu}^{(k)}$ has $\BZ \times \BZ$-degree $(k, -k)$.
By~\eqref{eq:eval-cartan-A}--\eqref{eq:eval-affine-A}, $(\varrho_{u} \otimes \varrho_{v})(\fR_{\rmu}^{(k)}) \in z^{k} \End_{\BC(q)}(V_{q})^{\otimes 2}$ vanishes at $z = u/v = 0$ for all $k \geq 1$, while the restriction of $\varrho_{u}$ to $\uqgl \subset U_{q}^{\DrJ,\ext}(\wt{\ssl}(V))$ is independent of $u$ and coincides with the first fundamental representation $\varrho \colon \uqgl \to \End_{\BC(q)}(V_{q})$ from~\cite[Subsection~3.1]{ht2}.
Consequently, in view of~\eqref{eq:cd-trivial-2-A}, $R(0) = (\varrho \otimes \varrho)\fR_{0}$ is the evaluated universal $R$-matrix of $\uqgl$ on $V_{q} \otimes V_{q}$, which coincides with $R = q^{-1}\ol{R}(0)$ by~\cite[(3.5)]{ht2} and Remark~\ref{rem:finite-RLL-subalgebra}.
This implies the initial condition
\begin{equation}\label{eq:initial-A}
  f(0) = q^{-1} \,.
\end{equation}
Solving~(\ref{eq:f-diff-eq-A},~\ref{eq:initial-A}) in $\BC(q)[\![z]\!]$ provides the following refinement of~\cite[Theorem~A.18]{ht1}:

\begin{Prop}\label{prop:R-univ-explicit-A}
Assume $m \neq n$, and set $\xi = q^{-m+n}$.
The evaluation $R(z) = (\varrho_{u} \otimes \varrho_{v})\fR$ of the universal $R$-matrix $\fR$ on $V_{q,u} \otimes V_{q,v}$ (with $z = u/v$) is given explicitly by
\begin{equation*}
  R(z) = f(z) \ol{R}(z) \,,
\end{equation*}
where $\ol{R}(z)$ is the unitary $R$-matrix from~\eqref{eq:R-affine-A} and
\begin{equation*}
  f(z) \coloneqq q^{-1} \prod_{k=0}^{\infty} 
    \frac{(1 - \xi^{2k}z)(1 - \xi^{2k+2}z)}
         {(1 - q^{-2}\xi^{2k}z)(1 - q^{2}\xi^{2k+2}z)} \,.
\end{equation*}
Explicitly, we have
\begin{equation*}
\begin{split}
  R(z) 
  &= \frac{f_{0}(z)}{z - 1} \Bigg\{ \sum_{i,j=1}^{N} \big(zq^{(\varepsilon_{i},\varepsilon_{j})} - q^{-(\varepsilon_{i},\varepsilon_{j})}\big) E_{ii} \otimes E_{jj} \\ 
  &\hspace{50pt} + z(q-q^{-1}) \sum_{i>j} (-1)^{\ol{j}} E_{ij} \otimes E_{ji} + (q-q^{-1}) \sum_{i<j} (-1)^{\ol{j}} E_{ij} \otimes E_{ji} \Bigg\} \,,
\end{split}
\end{equation*}
where $f_{0}(z) \in 1 + z\BC(q)[\![z]\!]$ is given by
\begin{equation*}
  f_{0}(z) \coloneqq \frac{z-1}{zq-q^{-1}} f(z) = \prod_{k=0}^{\infty} 
  \frac{(1 - \xi^{2k}z)^{2}}
       {(1 - q^{-2}\xi^{2k}z)(1 - q^{2}\xi^{2k}z)} \,.
\end{equation*}
\end{Prop}


\section{Verification of quadratic relations for \texorpdfstring{$\Xi$}{Xi}}\label{sec:RLL-computations}

In this Appendix, we record the component-wise verifications of the Cartan and quadratic relations~\eqref{eq:Gauss-kk-same}--\eqref{eq:Gauss-e-f} in $U(\ol{R}(z))$ for the $N = 2$, $N = 3$, and $N > 3$ cases.
All matrix products are evaluated in $U(\ol{R}(z))[\![u^{\pm 1}]\!] \otimes \End(V_{q})$ and $U(\ol{R}(z))[\![u^{\pm 1}, v^{\pm 1}]\!] \otimes \End(V_{q})^{\otimes 2}$.
Throughout, for all $1 \leq a < b \leq N$, we denote the shifted half-currents by
\begin{equation*}
  \tilde{\bfe}^{+}_{ba}(u) \coloneqq \bfe^{+}_{ba}(q^{c}u)\,, \qquad
  \tilde{\bfe}^{-}_{ba}(u) \coloneqq \bfe^{-}_{ba}(u)\,, \qquad
  \tilde{\bff}^{+}_{ab}(u) \coloneqq \bff^{+}_{ab}(u)\,, \qquad
  \tilde{\bff}^{-}_{ab}(u) \coloneqq \bff^{-}_{ab}(q^{c}u)\,,
\end{equation*}
and set $\tilde{\bfe}^{\pm}_{i}(u) \coloneqq \tilde{\bfe}^{\pm}_{i+1,i}(u)$, $\tilde{\bff}^{\pm}_{i}(u) \coloneqq \tilde{\bff}^{\pm}_{i,i+1}(u)$ for $1 \leq i < N$, so that $\bfe_{i}(u) = \tilde{\bfe}^{+}_{i}(u) - \tilde{\bfe}^{-}_{i}(u)$ and $\bff_{i}(u) = \tilde{\bff}^{+}_{i}(u) - \tilde{\bff}^{-}_{i}(u)$.


\subsection{Rank \texorpdfstring{$1$}{1} case (\texorpdfstring{$N = 2$}{N = 2})}\label{ssec:app-rank1}
\

For $N = 2$, write $\bfe^{\pm}(u) \coloneqq \bfe^{\pm}_{21}(u)$, $\bff^{\pm}(u) \coloneqq \bff^{\pm}_{12}(u)$, $\tilde{\bfe}^{\pm}(u) \coloneqq \tilde{\bfe}^{\pm}_{21}(u)$, and $\tilde{\bff}^{\pm}(u) \coloneqq \tilde{\bff}^{\pm}_{12}(u)$, so that $\bfe(u) = \tilde{\bfe}^{+}(u) - \tilde{\bfe}^{-}(u)$ and $\bff(u) = \tilde{\bff}^{+}(u) - \tilde{\bff}^{-}(u)$.
Expanding~\eqref{eq:L-Gauss-decomp} and its inverse gives:
\begin{align*}
  L^{\pm}(u) &=
  \begin{bsmallmatrix}
    \bfK^{\pm}_{1}(u) + (-1)^{\ol{1}+\ol{2}} \bff^{\pm}(u)\bfK^{\pm}_{2}(u)\bfe^{\pm}(u) &\;\, \bff^{\pm}(u)\bfK^{\pm}_{2}(u)\\
    \bfK^{\pm}_{2}(u)\bfe^{\pm}(u) & \bfK^{\pm}_{2}(u)
  \end{bsmallmatrix}\,,\\
  (L^{\pm}(u))^{-1} &=
  \begin{bsmallmatrix}
    \bfK^{\pm}_{1}(u)^{-1} &\;\, -\bfK^{\pm}_{1}(u)^{-1}\bff^{\pm}(u)\\
    -\bfe^{\pm}(u)\bfK^{\pm}_{1}(u)^{-1} &\;\, (-1)^{\ol{1}+\ol{2}} \bfe^{\pm}(u)\bfK^{\pm}_{1}(u)^{-1}\bff^{\pm}(u) + \bfK^{\pm}_{2}(u)^{-1}
  \end{bsmallmatrix}\,.
\end{align*}

Table~\ref{table:app-rank1} lists the $\RLL$ relation (among~\eqref{eq:gl-rtt-rel-1}--\eqref{eq:gl-rtt-rel-2} and their variants~\eqref{eq:rll-var-1}--\eqref{eq:rll-var-7}) and matrix component used to derive each half-current relation (possibly swapping $u \leftrightarrow v$), with rational functions expanded as in Remark~\ref{rem:expansion-convention}.
In the mixed $(\pm, \mp)$ rows, we repeatedly use the following identity:
\begin{equation}\label{eq:factor-parity-sym}
  \left(q^{(\varepsilon_{a},\varepsilon_{a})}q^{\pm c}\frac{u}{v} - q^{-(\varepsilon_{a},\varepsilon_{a})}\right)
  \left(q^{-(\varepsilon_{a},\varepsilon_{a})}q^{\pm c}\frac{u}{v} - q^{(\varepsilon_{a},\varepsilon_{a})}\right)
  =
  \left(q \cdot q^{\pm c}\frac{u}{v} - q^{-1}\right)
  \left(q^{-1} \cdot q^{\pm c}\frac{u}{v} - q\right)\,.
\end{equation}
In particular, since~\eqref{eq:app-k1k1-opp}--\eqref{eq:app-k2k2-opp} give the upper-sign $(+, -)$ case of~\eqref{eq:Gauss-kk-opp} for $a = b$, swapping $u \leftrightarrow v$ in~\eqref{eq:app-k1k1-opp}--\eqref{eq:app-k2k2-opp} and applying~\eqref{eq:factor-parity-sym} yields the lower-sign $(-, +)$ case of~\eqref{eq:Gauss-kk-opp}.

{\renewcommand{\arraystretch}{1.85}
\begin{xltabular}{\textwidth}{|l@{\hskip 5pt}c@{\hskip 5pt}c@{\hskip 6pt}>{\raggedright\arraybackslash}X@{\hskip 4pt}r|}
  \hline
  Pair & Relation & Component & Resulting half-current identity & \\
  \hline
  \endfirsthead
  \hline
  Pair & Relation & Component & Resulting half-current identity & \\
  \hline
  \endhead
  \hline
  \endfoot
  \hline
  \caption{Rank $1$ ($N = 2$) half-current relations in $U(\ol{R}(z))$.}
  \label{table:app-rank1} \\
  \endlastfoot

  $\bfK^{\pm}_{1}, \bfK^{\pm}_{1}$ & \eqref{eq:rll-var-3} & $E_{11} \otimes E_{11}$
    & $\bfK^{\pm}_{1}(u)\bfK^{\pm}_{1}(v) = \bfK^{\pm}_{1}(v)\bfK^{\pm}_{1}(u)$ & \AddLabel{eq:app-k1k1-same} \\
  $\bfK^{\pm}_{2}, \bfK^{\pm}_{2}$ & \eqref{eq:gl-rtt-rel-1} & $E_{22} \otimes E_{22}$
    & $\bfK^{\pm}_{2}(u)\bfK^{\pm}_{2}(v) = \bfK^{\pm}_{2}(v)\bfK^{\pm}_{2}(u)$ & \AddLabel{eq:app-k2k2-same} \\
  $\bfK^{\pm}_{1}, \bfK^{\pm}_{2}$ & \eqref{eq:rll-var-1} & $E_{22} \otimes E_{11}$
    & $\bfK^{\pm}_{1}(u)\bfK^{\pm}_{2}(v) = \bfK^{\pm}_{2}(v)\bfK^{\pm}_{1}(u)$ & \AddLabel{eq:app-k1k2-same} \\
  $\bfK^{+}_{1}, \bfK^{-}_{1}$ & \eqref{eq:rll-var-4} & $E_{11} \otimes E_{11}$
    & $\frac{q^{(\varepsilon_{1},\varepsilon_{1})}q^{c}u/v - q^{-(\varepsilon_{1},\varepsilon_{1})}}{q \cdot q^{c}u/v - q^{-1}} \bfK^{+}_{1}(u)\bfK^{-}_{1}(v) = \frac{q^{(\varepsilon_{1},\varepsilon_{1})}q^{-c}u/v - q^{-(\varepsilon_{1},\varepsilon_{1})}}{q \cdot q^{-c}u/v - q^{-1}} \bfK^{-}_{1}(v)\bfK^{+}_{1}(u)$ & \AddLabel{eq:app-k1k1-opp} \\
  $\bfK^{+}_{2}, \bfK^{-}_{2}$ & \eqref{eq:gl-rtt-rel-2} & $E_{22} \otimes E_{22}$
    & $\frac{q^{(\varepsilon_{2},\varepsilon_{2})}q^{c}u/v - q^{-(\varepsilon_{2},\varepsilon_{2})}}{q \cdot q^{c}u/v - q^{-1}} \bfK^{+}_{2}(u)\bfK^{-}_{2}(v) = \frac{q^{(\varepsilon_{2},\varepsilon_{2})}q^{-c}u/v - q^{-(\varepsilon_{2},\varepsilon_{2})}}{q \cdot q^{-c}u/v - q^{-1}} \bfK^{-}_{2}(v)\bfK^{+}_{2}(u)$ & \AddLabel{eq:app-k2k2-opp} \\
  $\bfK^{+}_{1}, \bfK^{-}_{2}$ & \eqref{eq:rll-var-6} & $E_{22} \otimes E_{11}$
    & $\frac{q^{-c}u/v - 1}{q \cdot q^{-c}u/v - q^{-1}} \bfK^{-}_{2}(u)\bfK^{+}_{1}(v) = \frac{q^{c}u/v - 1}{q \cdot q^{c}u/v - q^{-1}} \bfK^{+}_{1}(v)\bfK^{-}_{2}(u)$ & \AddLabel{eq:app-k1p-k2m} \\
  $\bfK^{-}_{1}, \bfK^{+}_{2}$ & \eqref{eq:rll-var-2} & $E_{22} \otimes E_{11}$
    & $\frac{q^{c}u/v - 1}{q \cdot q^{c}u/v - q^{-1}} \bfK^{+}_{2}(u)\bfK^{-}_{1}(v) = \frac{q^{-c}u/v - 1}{q \cdot q^{-c}u/v - q^{-1}} \bfK^{-}_{1}(v)\bfK^{+}_{2}(u)$ & \AddLabel{eq:app-k1m-k2p} \\
  \hline
  $\bfK^{\pm}_{1}, \bfe^{\pm}$ & \eqref{eq:rll-var-3} & $E_{21} \otimes E_{11}$
    & $\bfK^{\pm}_{1}(u)^{-1}\bfe^{\pm}(v)\bfK^{\pm}_{1}(u) = \frac{q^{-(\varepsilon_{1},\varepsilon_{1})}u/v - q^{(\varepsilon_{1},\varepsilon_{1})}}{u/v - 1}\bfe^{\pm}(v) + \frac{(-1)^{\ol{1}}(q-q^{-1})}{u/v - 1}\bfe^{\pm}(u)$ & \AddLabel{eq:app-k1-e-same} \\
  $\bfK^{-}_{1}, \bfe^{+}$ & \eqref{eq:rll-var-4} & $E_{21} \otimes E_{11}$
    & $\bfK^{-}_{1}(u)^{-1}\bfe^{+}(v)\bfK^{-}_{1}(u) = \frac{q^{-(\varepsilon_{1},\varepsilon_{1})}q^{c}u/v - q^{(\varepsilon_{1},\varepsilon_{1})}}{q^{c}u/v - 1}\bfe^{+}(v) + \frac{(-1)^{\ol{1}}(q-q^{-1})}{q^{c}u/v - 1}\bfe^{-}(u)$ & \AddLabel{eq:app-k1m-ep} \\
  $\bfK^{+}_{1}, \bfe^{-}$ & \eqref{eq:rll-var-7} & $E_{21} \otimes E_{11}$
    & $\bfK^{+}_{1}(u)^{-1}\bfe^{-}(v)\bfK^{+}_{1}(u) = \frac{q^{-(\varepsilon_{1},\varepsilon_{1})}q^{-c}u/v - q^{(\varepsilon_{1},\varepsilon_{1})}}{q^{-c}u/v - 1}\bfe^{-}(v) + \frac{(-1)^{\ol{1}}(q-q^{-1})}{q^{-c}u/v - 1}\bfe^{+}(u)$ & \AddLabel{eq:app-k1p-em} \\
  $\bfK^{\pm}_{1}, \bff^{\pm}$ & \eqref{eq:rll-var-3} & $E_{12} \otimes E_{11}$
    & $\bfK^{\pm}_{1}(u)\bff^{\pm}(v)\bfK^{\pm}_{1}(u)^{-1} = \frac{q^{-(\varepsilon_{1},\varepsilon_{1})}u/v - q^{(\varepsilon_{1},\varepsilon_{1})}}{u/v - 1}\bff^{\pm}(v) + \frac{(-1)^{\ol{1}}(q-q^{-1})u/v}{u/v - 1}\bff^{\pm}(u)$ & \AddLabel{eq:app-k1-f-same} \\
  $\bfK^{-}_{1}, \bff^{+}$ & \eqref{eq:rll-var-4} & $E_{12} \otimes E_{11}$
    & $\bfK^{-}_{1}(u)\bff^{+}(v)\bfK^{-}_{1}(u)^{-1} = \frac{q^{-(\varepsilon_{1},\varepsilon_{1})}q^{-c}u/v - q^{(\varepsilon_{1},\varepsilon_{1})}}{q^{-c}u/v - 1}\bff^{+}(v) + \frac{(-1)^{\ol{1}}(q-q^{-1})q^{-c}u/v}{q^{-c}u/v - 1}\bff^{-}(u)$ & \AddLabel{eq:app-k1m-fp} \\
  $\bfK^{+}_{1}, \bff^{-}$ & \eqref{eq:rll-var-7} & $E_{12} \otimes E_{11}$
    & $\bfK^{+}_{1}(u)\bff^{-}(v)\bfK^{+}_{1}(u)^{-1} = \frac{q^{-(\varepsilon_{1},\varepsilon_{1})}q^{c}u/v - q^{(\varepsilon_{1},\varepsilon_{1})}}{q^{c}u/v - 1}\bff^{-}(v) + \frac{(-1)^{\ol{1}}(q-q^{-1})q^{c}u/v}{q^{c}u/v - 1}\bff^{+}(u)$ & \AddLabel{eq:app-k1p-fm} \\
  $\bfK^{\pm}_{2}, \bfe^{\pm}$ & \eqref{eq:gl-rtt-rel-1} & $E_{22} \otimes E_{21}$
    & $\bfK^{\pm}_{2}(u)^{-1}\bfe^{\pm}(v)\bfK^{\pm}_{2}(u) = \frac{q^{(\varepsilon_{2},\varepsilon_{2})}u/v - q^{-(\varepsilon_{2},\varepsilon_{2})}}{u/v - 1}\bfe^{\pm}(v) - \frac{(-1)^{\ol{2}}(q-q^{-1})}{u/v - 1}\bfe^{\pm}(u)$ & \AddLabel{eq:app-k2-e-same} \\
  $\bfK^{+}_{2}, \bfe^{-}$ & \eqref{eq:gl-rtt-rel-2} & $E_{22} \otimes E_{21}$
    & $\bfK^{+}_{2}(u)^{-1}\bfe^{-}(v)\bfK^{+}_{2}(u) = \frac{q^{(\varepsilon_{2},\varepsilon_{2})}q^{-c}u/v - q^{-(\varepsilon_{2},\varepsilon_{2})}}{q^{-c}u/v - 1}\bfe^{-}(v) - \frac{(-1)^{\ol{2}}(q-q^{-1})}{q^{-c}u/v - 1}\bfe^{+}(u)$ & \AddLabel{eq:app-k2p-em} \\
  $\bfK^{-}_{2}, \bfe^{+}$ & \eqref{eq:rll-var-5} & $E_{22} \otimes E_{21}$
    & $\bfK^{-}_{2}(u)^{-1}\bfe^{+}(v)\bfK^{-}_{2}(u) = \frac{q^{(\varepsilon_{2},\varepsilon_{2})}q^{c}u/v - q^{-(\varepsilon_{2},\varepsilon_{2})}}{q^{c}u/v - 1}\bfe^{+}(v) - \frac{(-1)^{\ol{2}}(q-q^{-1})}{q^{c}u/v - 1}\bfe^{-}(u)$ & \AddLabel{eq:app-k2m-ep} \\
  $\bfK^{\pm}_{2}, \bff^{\pm}$ & \eqref{eq:gl-rtt-rel-1} & $E_{22} \otimes E_{12}$
    & $\bfK^{\pm}_{2}(u)\bff^{\pm}(v)\bfK^{\pm}_{2}(u)^{-1} = \frac{q^{(\varepsilon_{2},\varepsilon_{2})}u/v - q^{-(\varepsilon_{2},\varepsilon_{2})}}{u/v - 1}\bff^{\pm}(v) - \frac{(-1)^{\ol{2}}(q-q^{-1})u/v}{u/v - 1}\bff^{\pm}(u)$ & \AddLabel{eq:app-k2-f-same} \\
  $\bfK^{+}_{2}, \bff^{-}$ & \eqref{eq:gl-rtt-rel-2} & $E_{22} \otimes E_{12}$
    & $\bfK^{+}_{2}(u)\bff^{-}(v)\bfK^{+}_{2}(u)^{-1} = \frac{q^{(\varepsilon_{2},\varepsilon_{2})}q^{c}u/v - q^{-(\varepsilon_{2},\varepsilon_{2})}}{q^{c}u/v - 1}\bff^{-}(v) - \frac{(-1)^{\ol{2}}(q-q^{-1})q^{c}u/v}{q^{c}u/v - 1}\bff^{+}(u)$ & \AddLabel{eq:app-k2p-fm} \\
  $\bfK^{-}_{2}, \bff^{+}$ & \eqref{eq:rll-var-5} & $E_{22} \otimes E_{12}$
    & $\bfK^{-}_{2}(u)\bff^{+}(v)\bfK^{-}_{2}(u)^{-1} = \frac{q^{(\varepsilon_{2},\varepsilon_{2})}q^{-c}u/v - q^{-(\varepsilon_{2},\varepsilon_{2})}}{q^{-c}u/v - 1}\bff^{+}(v) - \frac{(-1)^{\ol{2}}(q-q^{-1})q^{-c}u/v}{q^{-c}u/v - 1}\bff^{-}(u)$ & \AddLabel{eq:app-k2m-fp} \\
  \hline
  $\bfe^{\pm}, \bfe^{\pm}$ & \eqref{eq:gl-rtt-rel-1} & $E_{21} \otimes E_{21}$
    & See~\eqref{eq:app-ee-half} below & \\
  $\bfe^{+}, \bfe^{-}$ & \eqref{eq:gl-rtt-rel-2} & $E_{21} \otimes E_{21}$
    & See~\eqref{eq:app-ee-half} below & \\
  $\bff^{\pm}, \bff^{\pm}$ & \eqref{eq:gl-rtt-rel-1} & $E_{12} \otimes E_{12}$
    & See~\eqref{eq:app-ff-half} below & \\
  $\bff^{+}, \bff^{-}$ & \eqref{eq:gl-rtt-rel-2} & $E_{12} \otimes E_{12}$
    & See~\eqref{eq:app-ff-half} below & \\
  $\bfe^{\pm}, \bff^{\pm}$ & \eqref{eq:rll-var-1} & $E_{21} \otimes E_{12}$
    & \begin{tabular}{@{}l@{}}
        $[\bfe^{\pm}(u),\bff^{\pm}(v)] = \frac{(-1)^{\ol{2}}(q-q^{-1})u/v}{u/v - 1}\big(\bfK^{\pm}_{1}(v)\bfK^{\pm}_{2}(v)^{-1}$ \\
        $\hspace{142pt} - \bfK^{\pm}_{1}(u)\bfK^{\pm}_{2}(u)^{-1}\big)$
      \end{tabular} & \AddLabel{eq:app-ef-same} \\
  $\bfe^{+}, \bff^{-}$ & \eqref{eq:rll-var-2} & $E_{21} \otimes E_{12}$
    & \begin{tabular}{@{}l@{}}
        $[\bfe^{+}(u),\bff^{-}(v)] = \frac{(-1)^{\ol{2}}(q-q^{-1})q^{-c}u/v}{q^{-c}u/v - 1}\bfK^{-}_{1}(v)\bfK^{-}_{2}(v)^{-1}$ \\
        $\hspace{62pt} - \frac{(-1)^{\ol{2}}(q-q^{-1})q^{c}u/v}{q^{c}u/v - 1}\bfK^{+}_{1}(u)\bfK^{+}_{2}(u)^{-1}$
      \end{tabular} & \AddLabel{eq:app-ep-fm} \\
  $\bfe^{-}, \bff^{+}$ & \eqref{eq:rll-var-6} & $E_{21} \otimes E_{12}$
    & \begin{tabular}{@{}l@{}}
        $[\bfe^{-}(u),\bff^{+}(v)] = \frac{(-1)^{\ol{2}}(q-q^{-1})q^{c}u/v}{q^{c}u/v - 1}\bfK^{+}_{1}(v)\bfK^{+}_{2}(v)^{-1}$ \\
        $\hspace{62pt} - \frac{(-1)^{\ol{2}}(q-q^{-1})q^{-c}u/v}{q^{-c}u/v - 1}\bfK^{-}_{1}(u)\bfK^{-}_{2}(u)^{-1}$
      \end{tabular} & \AddLabel{eq:app-em-fp} \\
\end{xltabular}}

We now briefly explain the three full-current assemblies that require extra care:
\begin{itemize}[leftmargin=0.7cm]
  \item \emph{Relations~\eqref{eq:Gauss-kplus-e}--\eqref{eq:Gauss-kminus-f} ($\bfK^{\pm}_{a}, \bfe$ and $\bfK^{\pm}_{a}, \bff$):}
  For $\tilde{\bfe}^{\nu}$ ($\nu \in \{\pm\}$), replacing $v$ by $q^{c}v$ in~\eqref{eq:app-k1-e-same} (for ``$+$''-sign), \eqref{eq:app-k1m-ep}, \eqref{eq:app-k2-e-same} (for ``$+$''-sign), and~\eqref{eq:app-k2m-ep} gives the $\nu = +$ cases below, while~\eqref{eq:app-k1p-em}, \eqref{eq:app-k1-e-same} (for ``$-$''-sign), \eqref{eq:app-k2p-em}, and~\eqref{eq:app-k2-e-same} (for ``$-$''-sign) give the $\nu = -$ cases, respectively:
  \begin{align*}
    \bfK^{+}_{1}(u)^{-1}\tilde{\bfe}^{\nu}(v)\bfK^{+}_{1}(u)
      &= \frac{q^{-(\varepsilon_{1},\varepsilon_{1})}q^{-c}\frac{u}{v} - q^{(\varepsilon_{1},\varepsilon_{1})}}{q^{-c}\frac{u}{v} - 1}\tilde{\bfe}^{\nu}(v)
      + \frac{(-1)^{\ol{1}}(q - q^{-1})}{q^{-c}\frac{u}{v} - 1}\bfe^{+}(u)\,,\\
    \bfK^{-}_{1}(u)^{-1}\tilde{\bfe}^{\nu}(v)\bfK^{-}_{1}(u)
      &= \frac{q^{-(\varepsilon_{1},\varepsilon_{1})}\frac{u}{v} - q^{(\varepsilon_{1},\varepsilon_{1})}}{\frac{u}{v} - 1}\tilde{\bfe}^{\nu}(v)
      + \frac{(-1)^{\ol{1}}(q - q^{-1})}{\frac{u}{v} - 1}\bfe^{-}(u)\,,\\
    \bfK^{+}_{2}(u)^{-1}\tilde{\bfe}^{\nu}(v)\bfK^{+}_{2}(u)
      &= \frac{q^{(\varepsilon_{2},\varepsilon_{2})}q^{-c}\frac{u}{v} - q^{-(\varepsilon_{2},\varepsilon_{2})}}{q^{-c}\frac{u}{v} - 1}\tilde{\bfe}^{\nu}(v)
      - \frac{(-1)^{\ol{2}}(q - q^{-1})}{q^{-c}\frac{u}{v} - 1}\bfe^{+}(u)\,,\\
    \bfK^{-}_{2}(u)^{-1}\tilde{\bfe}^{\nu}(v)\bfK^{-}_{2}(u)
      &= \frac{q^{(\varepsilon_{2},\varepsilon_{2})}\frac{u}{v} - q^{-(\varepsilon_{2},\varepsilon_{2})}}{\frac{u}{v} - 1}\tilde{\bfe}^{\nu}(v)
      - \frac{(-1)^{\ol{2}}(q - q^{-1})}{\frac{u}{v} - 1}\bfe^{-}(u)\,.
  \end{align*}
  Since the last term in each identity is independent of $\nu$, subtracting $\nu = -$ from $\nu = +$ yields~\eqref{eq:Gauss-kplus-e}--\eqref{eq:Gauss-kminus-e}.

  Similarly, for $\tilde{\bff}^{\nu}$ ($\nu \in \{\pm\}$), combining~\eqref{eq:app-k1-f-same} (for ``$+$''-sign), \eqref{eq:app-k1m-fp}, \eqref{eq:app-k2-f-same} (for ``$+$''-sign), and~\eqref{eq:app-k2m-fp} (for $\nu = +$) with~\eqref{eq:app-k1p-fm}, \eqref{eq:app-k1-f-same} (for ``$-$''-sign), \eqref{eq:app-k2p-fm}, and~\eqref{eq:app-k2-f-same} (for ``$-$''-sign) after replacing $v$ by $q^{c}v$ (for $\nu = -$) gives:
  \begin{align*}
    \bfK^{+}_{1}(u)\tilde{\bff}^{\nu}(v)\bfK^{+}_{1}(u)^{-1}
      &= \frac{q^{-(\varepsilon_{1},\varepsilon_{1})}\frac{u}{v} - q^{(\varepsilon_{1},\varepsilon_{1})}}{\frac{u}{v} - 1}\tilde{\bff}^{\nu}(v)
      + \frac{(-1)^{\ol{1}}(q - q^{-1})\frac{u}{v}}{\frac{u}{v} - 1}\bff^{+}(u)\,,\\
    \bfK^{-}_{1}(u)\tilde{\bff}^{\nu}(v)\bfK^{-}_{1}(u)^{-1}
      &= \frac{q^{-(\varepsilon_{1},\varepsilon_{1})}q^{-c}\frac{u}{v} - q^{(\varepsilon_{1},\varepsilon_{1})}}{q^{-c}\frac{u}{v} - 1}\tilde{\bff}^{\nu}(v)
      + \frac{(-1)^{\ol{1}}(q - q^{-1})q^{-c}\frac{u}{v}}{q^{-c}\frac{u}{v} - 1}\bff^{-}(u)\,,\\
    \bfK^{+}_{2}(u)\tilde{\bff}^{\nu}(v)\bfK^{+}_{2}(u)^{-1}
      &= \frac{q^{(\varepsilon_{2},\varepsilon_{2})}\frac{u}{v} - q^{-(\varepsilon_{2},\varepsilon_{2})}}{\frac{u}{v} - 1}\tilde{\bff}^{\nu}(v)
      - \frac{(-1)^{\ol{2}}(q - q^{-1})\frac{u}{v}}{\frac{u}{v} - 1}\bff^{+}(u)\,,\\
    \bfK^{-}_{2}(u)\tilde{\bff}^{\nu}(v)\bfK^{-}_{2}(u)^{-1}
      &= \frac{q^{(\varepsilon_{2},\varepsilon_{2})}q^{-c}\frac{u}{v} - q^{-(\varepsilon_{2},\varepsilon_{2})}}{q^{-c}\frac{u}{v} - 1}\tilde{\bff}^{\nu}(v)
      - \frac{(-1)^{\ol{2}}(q - q^{-1})q^{-c}\frac{u}{v}}{q^{-c}\frac{u}{v} - 1}\bff^{-}(u)\,.
  \end{align*}
  Subtracting $\nu = -$ from $\nu = +$ cancels the last term in each identity and yields~\eqref{eq:Gauss-kplus-f}--\eqref{eq:Gauss-kminus-f}.
  \item \emph{Relations~\eqref{eq:Gauss-e-e}--\eqref{eq:Gauss-f-f} ($\bfe, \bfe$ and $\bff, \bff$):}
  Using~\eqref{eq:app-k2-e-same}--\eqref{eq:app-k2m-ep} and~\eqref{eq:factor-parity-sym}, the $E_{21} \otimes E_{21}$ components of~\eqref{eq:gl-rtt-rel-1}--\eqref{eq:gl-rtt-rel-2} (and swapping $u \leftrightarrow v$ for $(\nu,\eta) = (-,+)$) yield, for all $\nu,\eta \in \{\pm\}$:
  \begin{equation}\label{eq:app-ee-half}
  \begin{split}
    &(-1)^{\ol{2}} \frac{q^{-(\varepsilon_{2},\varepsilon_{2})}\frac{u}{v} - q^{(\varepsilon_{2},\varepsilon_{2})}}{q-q^{-1}} \tilde{\bfe}^{\nu}(u)\tilde{\bfe}^{\eta}(v)
    - (-1)^{\ol{1}} \frac{q^{(\varepsilon_{1},\varepsilon_{1})}\frac{u}{v} - q^{-(\varepsilon_{1},\varepsilon_{1})}}{q-q^{-1}} \tilde{\bfe}^{\eta}(v)\tilde{\bfe}^{\nu}(u) \\
    &\hspace{45pt}= -(-1)^{\ol{1}+\ol{2}} \frac{q^{(\varepsilon_{1},\varepsilon_{1})}\frac{u}{v} - q^{-(\varepsilon_{1},\varepsilon_{1})}}{q^{(\varepsilon_{2},\varepsilon_{2})}\frac{u}{v} - q^{-(\varepsilon_{2},\varepsilon_{2})}} \tilde{\bfe}^{\nu}(u)^{2}
    - \frac{u}{v} \tilde{\bfe}^{\eta}(v)^{2}\,.
  \end{split}
  \end{equation}
  Here, the right-hand side is expanded in $u/v$ for $\nu = +$ and in $v/u$ for $\nu = -$.
  Adding the $(\nu,\eta) = (+,+), (-,-)$ cases and subtracting the $(+,-), (-,+)$ cases cancels the right-hand side and yields~\eqref{eq:Gauss-e-e}.
  Similarly, using~\eqref{eq:app-k2-f-same}--\eqref{eq:app-k2m-fp} and~\eqref{eq:factor-parity-sym}, the $E_{12} \otimes E_{12}$ components of~\eqref{eq:gl-rtt-rel-1}--\eqref{eq:gl-rtt-rel-2} (and swapping $u \leftrightarrow v$ for $(\nu,\eta) = (-,+)$) yield, for all $\nu,\eta \in \{\pm\}$:
  \begin{equation}\label{eq:app-ff-half}
  \begin{split}
    &(-1)^{\ol{1}} \frac{q^{(\varepsilon_{1},\varepsilon_{1})}\frac{u}{v} - q^{-(\varepsilon_{1},\varepsilon_{1})}}{q-q^{-1}} \tilde{\bff}^{\nu}(u)\tilde{\bff}^{\eta}(v)
    - (-1)^{\ol{2}} \frac{q^{-(\varepsilon_{2},\varepsilon_{2})}\frac{u}{v} - q^{(\varepsilon_{2},\varepsilon_{2})}}{q-q^{-1}} \tilde{\bff}^{\eta}(v)\tilde{\bff}^{\nu}(u) \\
    &\hspace{45pt}= (-1)^{\ol{1}+\ol{2}} \frac{q^{(\varepsilon_{1},\varepsilon_{1})}\frac{u}{v} - q^{-(\varepsilon_{1},\varepsilon_{1})}}{q^{(\varepsilon_{2},\varepsilon_{2})}\frac{u}{v} - q^{-(\varepsilon_{2},\varepsilon_{2})}} \frac{u}{v} \tilde{\bff}^{\nu}(u)^{2}
    + \tilde{\bff}^{\eta}(v)^{2}\,,
  \end{split}
  \end{equation}
  where the right-hand side is expanded in $u/v$ for $\nu = +$ and in $v/u$ for $\nu = -$; adding the $(\nu,\eta) = (+,+), (-,-)$ cases and subtracting the $(+,-), (-,+)$ cases cancels the right-hand side and yields~\eqref{eq:Gauss-f-f}.
  \item \emph{Relation~\eqref{eq:Gauss-e-f} ($\bfe, \bff$):}
  Shifting $u \mapsto q^{c}u$ in~\eqref{eq:app-ef-same} (for ``$+$''-sign) and subtracting~\eqref{eq:app-em-fp} eliminates $\bfK^{+}_{1}(v)\bfK^{+}_{2}(v)^{-1}$, while shifting $(u,v) \mapsto (q^{c}u, q^{c}v)$ in~\eqref{eq:app-ep-fm} and subtracting~\eqref{eq:app-ef-same} (for ``$-$''-sign, with $v \mapsto q^{c}v$) eliminates $\bfK^{-}_{1}(q^{c}v)\bfK^{-}_{2}(q^{c}v)^{-1}$.
  Although both $[\bfe(u), \tilde{\bff}^{+}(v)]$ and $[\bfe(u), \tilde{\bff}^{-}(v)]$ take the same formal shape
  \begin{equation*}
    [\bfe(u), \tilde{\bff}^{\pm}(v)]
    = (-1)^{\ol{2}}(q - q^{-1}) \left(
      \frac{q^{-c}u/v}{q^{-c}u/v - 1}\bfK^{-}_{1}(u)\bfK^{-}_{2}(u)^{-1}
      - \frac{q^{c}u/v}{q^{c}u/v - 1}\bfK^{+}_{1}(q^{c}u)\bfK^{+}_{2}(q^{c}u)^{-1}
    \right)\,,
  \end{equation*}
  the rational coefficients $\frac{q^{\mp c}u/v}{q^{\mp c}u/v - 1}$ are expanded in opposite directions: in $v/u$ for $[\bfe(u), \tilde{\bff}^{+}(v)]$ and in $u/v$ for $[\bfe(u), \tilde{\bff}^{-}(v)]$.
  Subtracting the ``$-$'' identity from the ``$+$'' identity (using $\delta(q^{c}u/v)\bfK^{+}_{1}(q^{c}u)\bfK^{+}_{2}(q^{c}u)^{-1} = \delta(q^{c}u/v)\bfK^{+}_{1}(v)\bfK^{+}_{2}(v)^{-1}$) gives~\eqref{eq:Gauss-e-f}.
\end{itemize}


\subsection{Rank \texorpdfstring{$2$}{2} case (\texorpdfstring{$N = 3$}{N = 3})}\label{ssec:app-rank2}
\

For $N = 3$, write $\bfe^{\pm}_{1}(u) = \bfe^{\pm}_{21}(u)$, $\bfe^{\pm}_{2}(u) = \bfe^{\pm}_{32}(u)$, $\bff^{\pm}_{1}(u) = \bff^{\pm}_{12}(u)$, and $\bff^{\pm}_{2}(u) = \bff^{\pm}_{23}(u)$.
Expanding~\eqref{eq:L-Gauss-decomp} and its inverse gives:
\begin{align*}
  L^{\pm}(u) &=
  \begin{bsmallmatrix}
    * &\;\, * &\;\, \bff^{\pm}_{13}(u)\bfK^{\pm}_{3}(u)\\
    * &\;\, * &\;\, \bff^{\pm}_{2}(u)\bfK^{\pm}_{3}(u)\\
    \bfK^{\pm}_{3}(u)\bfe^{\pm}_{31}(u) &\;\, \bfK^{\pm}_{3}(u)\bfe^{\pm}_{2}(u) &\;\, \bfK^{\pm}_{3}(u)
  \end{bsmallmatrix}\,,\\
  (L^{\pm}(u))^{-1} &=
  \begin{bsmallmatrix}
    \bfK^{\pm}_{1}(u)^{-1} &\;\, -\bfK^{\pm}_{1}(u)^{-1}\bff^{\pm}_{1}(u) &\;\, -\bfK^{\pm}_{1}(u)^{-1}\mathbf{b}^{\pm}(u)\\
    -\bfe^{\pm}_{1}(u)\bfK^{\pm}_{1}(u)^{-1} &\;\, * &\;\, *\\
    -\mathbf{a}^{\pm}(u)\bfK^{\pm}_{1}(u)^{-1} &\;\, * &\;\, *
  \end{bsmallmatrix}\,,
\end{align*}
where
\begin{align*}
  \mathbf{a}^{\pm}(u) &\coloneqq \bfe^{\pm}_{31}(u) - (-1)^{(\ol{1}+\ol{2})(\ol{2}+\ol{3})}\bfe^{\pm}_{2}(u)\bfe^{\pm}_{1}(u)\,,\\
  \mathbf{b}^{\pm}(u) &\coloneqq \bff^{\pm}_{13}(u) - (-1)^{(\ol{1}+\ol{2})(\ol{2}+\ol{3})}\bff^{\pm}_{1}(u)\bff^{\pm}_{2}(u)\,.
\end{align*}

Table~\ref{table:app-rank2} summarizes the $\RLL$ relations and matrix components yielding all remaining relations for $N = 3$ (for each full-current pair, the $(\pm,\pm)$, $(+,-)$, and $(-,+)$ half-current relations come from~\eqref{eq:rll-var-1}, \eqref{eq:rll-var-2}, and~\eqref{eq:rll-var-6}, respectively).

\begin{table}[H]
\centering
\begin{tabularx}{\textwidth}{|l@{\hskip 6pt}c@{\hskip 6pt}c@{\hskip 8pt}>{\raggedright\arraybackslash}X|}
  \hline
  Pair & Relation & Component & Resulting identity \\
  \hline
  $\bfK^{\pm}_{1}, \bfK^{\pm}_{3}$ & \eqref{eq:rll-var-1} & $E_{33} \otimes E_{11}$
    & $\bfK^{\pm}_{1}(u)\bfK^{\pm}_{3}(v) = \bfK^{\pm}_{3}(v)\bfK^{\pm}_{1}(u)$ \\
  $\bfK^{\pm}_{1}, \bfK^{\mp}_{3}$ & \eqref{eq:rll-var-2}, \eqref{eq:rll-var-6} & $E_{33} \otimes E_{11}$
    & \eqref{eq:Gauss-kk-opp} with $(a,b) = (1,3)$ \\
  $\bfK^{\pm}_{1}, \bfe_{2}$ & \eqref{eq:rll-var-1}, \eqref{eq:rll-var-2}, \eqref{eq:rll-var-6} & $E_{32} \otimes E_{11}$
    & $[\bfK^{\pm}_{1}(u), \bfe_{2}(v)] = 0$ \\
  $\bfK^{\pm}_{1}, \bff_{2}$ & \eqref{eq:rll-var-1}, \eqref{eq:rll-var-2}, \eqref{eq:rll-var-6} & $E_{23} \otimes E_{11}$
    & $[\bfK^{\pm}_{1}(u), \bff_{2}(v)] = 0$ \\
  $\bfK^{\pm}_{3}, \bfe_{1}$ & \eqref{eq:rll-var-1}, \eqref{eq:rll-var-2}, \eqref{eq:rll-var-6} & $E_{33} \otimes E_{21}$
    & $[\bfK^{\pm}_{3}(u), \bfe_{1}(v)] = 0$ \\
  $\bfK^{\pm}_{3}, \bff_{1}$ & \eqref{eq:rll-var-1}, \eqref{eq:rll-var-2}, \eqref{eq:rll-var-6} & $E_{33} \otimes E_{12}$
    & $[\bfK^{\pm}_{3}(u), \bff_{1}(v)] = 0$ \\
  $\bfe_{1}, \bff_{2}$ & \eqref{eq:rll-var-1}, \eqref{eq:rll-var-2}, \eqref{eq:rll-var-6} & $E_{23} \otimes E_{21}$
    & $[\bfe_{1}(u), \bff_{2}(v)] = 0$ \\
  $\bfe_{2}, \bff_{1}$ & \eqref{eq:rll-var-1}, \eqref{eq:rll-var-2}, \eqref{eq:rll-var-6} & $E_{32} \otimes E_{12}$
    & $[\bfe_{2}(u), \bff_{1}(v)] = 0$ \\
  $\bfe_{1}, \bfe_{2}$ & \eqref{eq:rll-var-1}, \eqref{eq:rll-var-2}, \eqref{eq:rll-var-6} & $E_{32} \otimes E_{21}$
    & \eqref{eq:Gauss-e-e} for $(i,j) = (2,1)$ via~\eqref{eq:app-e31-half} \\
  $\bff_{1}, \bff_{2}$ & \eqref{eq:rll-var-1}, \eqref{eq:rll-var-2}, \eqref{eq:rll-var-6} & $E_{23} \otimes E_{12}$
    & \eqref{eq:Gauss-f-f} for $(i,j) = (2,1)$ via~\eqref{eq:app-f13-half} \\
  \hline
\end{tabularx}
\caption{Rank $2$ ($N = 3$) relations in $U(\ol{R}(z))$.}
\label{table:app-rank2}
\end{table}

For the adjacent-root pairs $(\bfe_{1}, \bfe_{2})$ and $(\bff_{1}, \bff_{2})$, the $E_{32} \otimes E_{21}$ and $E_{23} \otimes E_{12}$ components of~\eqref{eq:rll-var-1}, \eqref{eq:rll-var-2}, and~\eqref{eq:rll-var-6} yield, for all $\nu, \eta \in \{\pm\}$:
\begin{align}
  \begin{split}\label{eq:app-e31-half}
    &(-1)^{\ol{2}}(q-q^{-1})\Big(\tilde{\bfe}^{\nu}_{31}(u) - \frac{u}{v}\tilde{\bfe}^{\eta}_{31}(v)\Big) \\
    &\quad = (-1)^{(\ol{1}+\ol{2})(\ol{2}+\ol{3})} \Big(q^{(\varepsilon_{2},\varepsilon_{2})}\frac{u}{v} - q^{-(\varepsilon_{2},\varepsilon_{2})}\Big) \tilde{\bfe}^{\nu}_{2}(u)\tilde{\bfe}^{\eta}_{1}(v)
    - \Big(\frac{u}{v} - 1\Big) \tilde{\bfe}^{\eta}_{1}(v)\tilde{\bfe}^{\nu}_{2}(u) \\
    &\qquad - (-1)^{(\ol{1}+\ol{2})(\ol{2}+\ol{3})}(-1)^{\ol{2}}(q-q^{-1})\frac{u}{v} \tilde{\bfe}^{\eta}_{2}(v)\tilde{\bfe}^{\eta}_{1}(v)\,,
  \end{split} \\
  \begin{split}\label{eq:app-f13-half}
    &(-1)^{\ol{2}}(q-q^{-1})\Big(\frac{u}{v}\tilde{\bff}^{\nu}_{13}(u) - \tilde{\bff}^{\eta}_{13}(v)\Big) \\
    &\quad = (-1)^{(\ol{1}+\ol{2})(\ol{2}+\ol{3})} \Big(q^{(\varepsilon_{2},\varepsilon_{2})}\frac{u}{v} - q^{-(\varepsilon_{2},\varepsilon_{2})}\Big) \tilde{\bff}^{\eta}_{1}(v)\tilde{\bff}^{\nu}_{2}(u)
    - \Big(\frac{u}{v} - 1\Big) \tilde{\bff}^{\nu}_{2}(u)\tilde{\bff}^{\eta}_{1}(v) \\
    &\qquad - (-1)^{(\ol{1}+\ol{2})(\ol{2}+\ol{3})}(-1)^{\ol{2}}(q-q^{-1}) \tilde{\bff}^{\eta}_{1}(v)\tilde{\bff}^{\eta}_{2}(v)\,.
  \end{split}
\end{align}
Adding the $(\nu,\eta) = (+,+), (-,-)$ cases and subtracting the $(+,-), (-,+)$ cases eliminates $\tilde{\bfe}^{\pm}_{31}$, $\tilde{\bff}^{\pm}_{13}$, and the terms $\tilde{\bfe}^{\eta}_{2}(v)\tilde{\bfe}^{\eta}_{1}(v)$ and $\tilde{\bff}^{\eta}_{1}(v)\tilde{\bff}^{\eta}_{2}(v)$, leaving~\eqref{eq:Gauss-e-e}--\eqref{eq:Gauss-f-f} for $(i,j) = (2,1)$ (and hence also for $(i,j) = (1,2)$ by Remark~\ref{rem:Gauss-ef-ij-sym}).


\subsection{Higher rank case (\texorpdfstring{$N > 3$}{N > 3})}\label{ssec:app-higher-rank}
\

For $N > 3$, the border entries of $L^{\pm}(u)$ and $(L^{\pm}(u))^{-1}$ take the form
\begin{equation*}
  L^{\pm}(u) =
  \begin{bsmallmatrix}
    \ddots & \ddots & \vdots\\
    \ddots & \ddots & \bff^{\pm}_{N-1}(u)\bfK^{\pm}_{N}(u)\\
    \cdots & \bfK^{\pm}_{N}(u)\bfe^{\pm}_{N-1}(u) & \bfK^{\pm}_{N}(u)
  \end{bsmallmatrix}\,,\qquad
  (L^{\pm}(u))^{-1} =
  \begin{bsmallmatrix}
    \bfK^{\pm}_{1}(u)^{-1} & -\bfK^{\pm}_{1}(u)^{-1}\bff^{\pm}_{1}(u) & \cdots\\
    -\bfe^{\pm}_{1}(u)\bfK^{\pm}_{1}(u)^{-1} & \ddots & \ddots\\
    \vdots & \ddots & \ddots
  \end{bsmallmatrix}\,.
\end{equation*}

Table~\ref{table:app-higher} lists the $\RLL$ relations and matrix components establishing all distant-index relations (again with~\eqref{eq:rll-var-1}, \eqref{eq:rll-var-2}, and~\eqref{eq:rll-var-6} giving the $(\pm,\pm)$, $(+,-)$, and $(-,+)$ half-current relations, respectively).

\begin{table}[H]
\centering
\begin{tabularx}{\textwidth}{|l@{\hskip 6pt}c@{\hskip 6pt}c@{\hskip 8pt}>{\raggedright\arraybackslash}X|}
  \hline
  Pair & Relation & Component & Resulting identity \\
  \hline
  $\bfK^{\pm}_{1}, \bfK^{\pm}_{N}$ & \eqref{eq:rll-var-1} & $E_{NN} \otimes E_{11}$
    & $\bfK^{\pm}_{1}(u)\bfK^{\pm}_{N}(v) = \bfK^{\pm}_{N}(v)\bfK^{\pm}_{1}(u)$ \\
  $\bfK^{\pm}_{1}, \bfK^{\mp}_{N}$ & \eqref{eq:rll-var-2}, \eqref{eq:rll-var-6} & $E_{NN} \otimes E_{11}$
    & \eqref{eq:Gauss-kk-opp} with $(a,b) = (1,N)$ \\
  $\bfK^{\pm}_{1}, \bfe_{N-1}$ & \eqref{eq:rll-var-1}, \eqref{eq:rll-var-2}, \eqref{eq:rll-var-6} & $E_{N,N-1} \otimes E_{11}$
    & $[\bfK^{\pm}_{1}(u), \bfe_{N-1}(v)] = 0$ \\
  $\bfK^{\pm}_{1}, \bff_{N-1}$ & \eqref{eq:rll-var-1}, \eqref{eq:rll-var-2}, \eqref{eq:rll-var-6} & $E_{N-1,N} \otimes E_{11}$
    & $[\bfK^{\pm}_{1}(u), \bff_{N-1}(v)] = 0$ \\
  $\bfK^{\pm}_{N}, \bfe_{1}$ & \eqref{eq:rll-var-1}, \eqref{eq:rll-var-2}, \eqref{eq:rll-var-6} & $E_{NN} \otimes E_{21}$
    & $[\bfK^{\pm}_{N}(u), \bfe_{1}(v)] = 0$ \\
  $\bfK^{\pm}_{N}, \bff_{1}$ & \eqref{eq:rll-var-1}, \eqref{eq:rll-var-2}, \eqref{eq:rll-var-6} & $E_{NN} \otimes E_{12}$
    & $[\bfK^{\pm}_{N}(u), \bff_{1}(v)] = 0$ \\
  $\bfe_{1}, \bff_{N-1}$ & \eqref{eq:rll-var-1}, \eqref{eq:rll-var-2}, \eqref{eq:rll-var-6} & $E_{N-1,N} \otimes E_{21}$
    & $[\bfe_{1}(u), \bff_{N-1}(v)] = 0$ \\
  $\bfe_{N-1}, \bff_{1}$ & \eqref{eq:rll-var-1}, \eqref{eq:rll-var-2}, \eqref{eq:rll-var-6} & $E_{N,N-1} \otimes E_{12}$
    & $[\bfe_{N-1}(u), \bff_{1}(v)] = 0$ \\
  $\bfe_{1}, \bfe_{N-1}$ & \eqref{eq:rll-var-1}, \eqref{eq:rll-var-2}, \eqref{eq:rll-var-6} & $E_{N,N-1} \otimes E_{21}$
    & $[\bfe_{1}(u), \bfe_{N-1}(v)] = 0$ \\
  $\bff_{1}, \bff_{N-1}$ & \eqref{eq:rll-var-1}, \eqref{eq:rll-var-2}, \eqref{eq:rll-var-6} & $E_{N-1,N} \otimes E_{12}$
    & $[\bff_{1}(u), \bff_{N-1}(v)] = 0$ \\
  \hline
\end{tabularx}
\caption{Higher-rank ($N > 3$) distant-index relations in $U(\ol{R}(z))$.}
\label{table:app-higher}
\end{table}


\smallskip

\addtocontents{toc}{\protect\setcounter{tocdepth}{2}}

\end{document}